\documentclass[11pt]{article}
\usepackage[T1]{fontenc}
\usepackage{lmodern}
\usepackage{amsmath,amssymb,amsthm}
\usepackage[margin=1in]{geometry}
\usepackage[hidelinks]{hyperref}
\hypersetup{pdftitle={Slow variation, logarithmic shells and logical limit laws for G\"odel counting functions},
  pdfauthor={Andreas Weiermann},
  pdfsubject={Asymptotic enumeration and logical limit laws for ordinal segments},
  pdfkeywords={G\"odel coding, slow variation, Cantor coefficients, ordinal segments, monadic second-order logic}}
\newtheorem{theorem}{Theorem}[section]
\newtheorem{lemma}[theorem]{Lemma}
\newtheorem{primelemma}{Lemma}[section]

\newtheorem{wordproposition}[primelemma]{Proposition}
\newtheorem{proposition}[theorem]{Proposition}
\newtheorem{corollary}[theorem]{Corollary}
\theoremstyle{remark}
\newtheorem{remark}[theorem]{Remark}
\numberwithin{equation}{section}
\newcommand{\Hht}{H^{\mathrm{ht}}}
\newcommand{\weight}{W}
\newcommand{\code}{G}
\newcommand{\RV}{\mathrm{RV}}
\title{Slow variation, logarithmic shells and logical limit laws\\
for G\"odel counting functions}
\author{Andreas Weiermann}
\date{21 December 2026}
\begin{document}
\maketitle

\begin{abstract}
Choose $\alpha$ uniformly among the ordinals below $\beta$ whose
G\"odel number is at most $x$. We prove pointwise limit laws for
first-order and full monadic second-order sentences about $(\alpha,<)$
as $x\to\infty$. The laws hold on every nonempty initial segment
for the classical G\"odel code up to $\varepsilon_0$ and for a class
of paired Veblen codes up to $\Gamma_0$.

For $\beta\ge\omega^\omega$ the limit depends only on the sentence,
with error $O((\log x)^{-1+\epsilon})$ uniformly in $\beta$ for
every $\epsilon>0$. First-order sentences have limit zero or one in
this range, settling the conjecture formulated by Weiermann and Woods
for the classical code. At each infinite endpoint the monadic
second-order limits are computable and fill $\mathbb Q\cap[0,1]$.
At $\omega^\omega$ the Ramanujan coding that assigns prime exponent
$d+1$ to $\omega^d$ gives the same limits. For this coding and
the literal coding by positive exponents $d$ we classify the
convergence rate of every first-order sentence. Every positive
integral power of $\sqrt{\log\log x/\log x}$ occurs. We compute
the leading constant and the first relative correction in each
such case and give an exact criterion for faster convergence.

For the sample size $H_\beta(x)$ we prove
$H_\beta(x\log x)\sim H_\beta(x)$ uniformly in $\beta$.
For the classical and canonical paired codes we determine the
scale of a constant-factor change in $H_\beta$ for
$\beta\ge\omega^\omega$. The joint law of any fixed finite set
of Cantor coefficients at powers $\omega^i$, $i<\omega$, is then
asymptotic in total variation to a product of geometric laws.
For one irregular pairing at $\omega^\omega$ we exhibit
two transitions at the same digit count and determine a scale
valid at all large budgets for prime start zero.

For the classical code we obtain asymptotic equivalents at every
fixed finite tower. At $\omega^{\omega^k}$ we give explicit
products of scalar factors for $k=1,2$. For each fixed $k\ge3$
a joint correction involving a vanishing fraction of the digits
suffices.
At $\varepsilon_0$ and $\Gamma_0$ we derive asymptotic equivalents
for the classical and canonical paired counts, respectively, from
derivatives of functions that commute with exponentiation.
\end{abstract}


\section{Introduction and main theorem}\label{sec:introduction}

A bound on the G\"odel number gives a finite sample from an infinite
ordinal segment. How much does that sample grow when its code bound
increases from $x$ to $x\log x$? The answer controls the distribution
of the final Cantor coefficients. Adding copies of a fixed Cantor
summand gives disjoint images of the ordinals having a prescribed
coefficient at that level. Control of the enlarged code bound then
bounds the proportion at a single coefficient value. This estimate
gives the error when counting a progression along each coordinate.

\begin{samepage}
This article brings together ideas on ordinal counting and logical
limit laws that the author developed over the past twenty years
without AI assistance. In preparing the article, the author used
current AI tools to refine these ideas and develop further arguments,
as detailed in the acknowledgements.\par
\end{samepage}

For the primes $p_1=2,p_2=3,\dots$, define the classical positional
code on $\alpha<\varepsilon_0$ by recursion
\[
  G(0)=1,\qquad
  G(\omega^{\alpha_1}+\cdots+\omega^{\alpha_r})
   =\prod_{i=1}^r p_i^{G(\alpha_i)}
   \quad(\alpha_1\ge\cdots\ge\alpha_r,\ r\ge1).
\]
It is injective by recursive prime factorization
(Lemma~\ref{lem:H-subpower}). For a nonnegative integer $s$, write
$G_s$ for the same product with $p_{s+i}$ in the outermost positions,
keeping the original $G(\alpha_i)$ in its exponents, and set $G_s(0)=1$.
Define
\[
 H^{(s)}_\beta(x)=\#\{\alpha<\beta:G_s(\alpha)\le x\},\qquad
 H_\beta=H^{(0)}_\beta,\qquad H=H_{\varepsilon_0}.
\]
Every nonempty segment contains $0$, so the count is positive for
$x\ge1$. Throughout, when we write a positive endpoint below
$\omega^\omega$ as $\omega^k c+\rho$ with $\rho<\omega^k$,
we take $\omega^k c$ to be its leading Cantor term, with $k<\omega$
and $1\le c<\omega$. The same convention applies with other letters.

We write $\log$ for the natural logarithm and
$\log_1 x=\log x$, $\log_{j+1}x=\log(\log_j x)$ for its iterates.
In particular $\log_2 x=\log\log x$, whereas $\log 2$ is a constant.
Let $\operatorname{Exp}_j$ denote $j$ iterations of the real exponential,
with $\operatorname{Exp}_0(t)=t$. For $j\ge0$ and $0<a<1$ put
\[
 B_j(z;a)=\operatorname{Exp}_j((\log_{j+1}z)^a)
\]
for sufficiently large $z$. Thus $B_0(z;a)=(\log z)^a$ and
$B_1(z;a)=\exp((\log_2 z)^a)$.
A positive function $F$ is \emph{slowly varying}, written
$F\in\RV_0$, if $F(\lambda x)/F(x)\to1$ for every fixed $\lambda>0$
\cite[Chap.~1]{BGT1987}.

\paragraph{The exact scale and the coefficient law.}
Write $U=\log x$, $\ell_s=\log p_{s+1}$ and $T=U/\ell_s$. We use
$F_\beta$ for the segment count at outer start $s$ and $\Omega$
for the full endpoint of the chosen code $C$. The principal digits
are the nonzero additively indecomposable summands in the expanded
normal form. Their costs are the exponents of the corresponding
primes. Write $q_i$ for the cost of $\omega^i$.

For the canonical paired code we use the positive-integer Cantor
bijection
\[
 P(u,v)=\pi_+(u,v)=\binom{u+v-1}{2}+v\qquad(u,v\ge1),
\]
so that $P(1,1)=1$; the precise normal form and the inverse pairing
are given in Section~\ref{sec:gamma0}. In particular the classical and
canonical paired codes agree on finite ordinals.

For $\omega^\omega\le\beta\le\Omega$, let $K=K_\beta(T)$ count
the digits of cost at most $2T$ strictly below the largest principal
summand of $\beta$. At $\Omega$ use the whole alphabet with the
same cost bound. For the classical code and for fixed injective
pairings satisfying \eqref{eq:log-power-P}, including
$P(u,v)\asymp_P(u+v)^\kappa$ with $\kappa\ge2$,
Theorem~\ref{thm:exact-transition} gives
\[
 \frac{F_\beta(\exp(U+tU/K))}{F_\beta(e^U)}
     =e^t+o(1)\qquad(T\to\infty).
\]
The error is uniform in the endpoint, the start and $t$ in any
fixed compact real interval. At $\omega^\omega$ and fixed $s$ the
scale $U/K$ is asymptotic to $\zeta U\log_2 U/\log U$, where
$\zeta=1$ classically and $\zeta=\kappa P(1,1)$ for these pairings.
At this single endpoint, Corollary~\ref{cor:height-two-digit-law}
derives the transition and the coefficient law directly from
$\log q_i\sim\zeta i\log i$. Corollary~\ref{thm:explicit-divergent}
settles the height-three boundary at a fixed outer start for the
classical code and the pairings satisfying \eqref{eq:log-power-P}.

All moving-start limits are taken as $T=U/\ell_s\to\infty$,
with $s$ allowed to vary arbitrarily. Set $N_s=U/\log(s+T+2)$.
For the classical code and each fixed injective pairing satisfying
\eqref{eq:log-power-P}, take $\omega^\omega\le\beta\le\Omega$
and a fixed finite set $I$ of nonnegative integer indices.
Theorem~\ref{thm:joint-local} and Corollaries~\ref{cor:moving-local}
and~\ref{cor:tv} give the joint law of the coefficients $n_i$ of
$\omega^i$ down to individual lattice points. In total variation it
is asymptotic to the product of laws
\[
  \mathbb P(Y_i=m)=(1-e^{-\lambda_{i,s}})e^{-m\lambda_{i,s}},
  \qquad \lambda_{i,s}=q_iK/N_s,\quad m\in\mathbb N_0 .
\]
For each fixed monadic second-order sentence $\varphi$ the error in
the limiting probability is $O_{C,\varphi}(K/N_s)$. The first-order
sentence asserting that a greatest element exists attains this
order. At each fixed positive $\beta<\omega^\omega$ the error
is $O_{C,\beta,\varphi}(1/N_s)$ by
Theorem~\ref{thm:moving-finite-rank}.

\paragraph{Growth at finite towers.}
For the classical code put $\omega_0(k)=k$,
$\omega_{h+1}(k)=\omega^{\omega_h(k)}$ and
$c_h^k(x)=H_{\omega_h(k)}(x)$. With $l_j$ the $j$th primorial
and $l_0=1$, Theorem~\ref{thm:finite-tower-weak} gives, for fixed
$k\ge1$ and $h\ge2$,
\[
 \log_{h-1} c_h^k(x)\sim
 \frac{1}{(k+1)!\prod_{j<k}l_j}
 \frac{(\log_h x)^{k+1}}{(\log_{h+1}x)^k}.
\]
Section~\ref{sec:tower-strong} obtains relative equivalents for
$c_h^k(x)$ itself. Theorem~\ref{thm:tower-coeff} uses a single
coefficient. At height two, Corollary~\ref{cor:tower-high-precision}
gives an alternative with relative error $O_{k,D}((\log_2 x)^{-D})$
for any fixed $D>0$. At height two both formulas require only
$(\log x)^{o(1)}$ operations by Corollary~\ref{cor:tower-small-primes}.
Here we count exact real arithmetic, elementary function evaluations,
comparisons and integer parts. This is an operation count and
makes no assertion about bit complexity.
At $\omega^\omega$ a real-variable saddle-point
argument leads to the explicit product in
Theorem~\ref{thm:primorial-product}.

Among the endpoints $\omega^{\omega^k}$ with positive integral $k$,
the first case with nonmonotone digit costs is $k=2$.
A grouping across adjacent rows gives a scalar saddle point
(Theorem~\ref{sc2:theorem}), which we evaluate explicitly
in Theorem~\ref{sim:theorem}. For every fixed $k\ge3$,
Theorem~\ref{flow:greedy-thm} gives a product of factorials and
powers whose arguments are determined jointly by a finite rule.
Theorems~\ref{sk:thm} and~\ref{sh:thm} quantify the role of prime
positions in this range. In particular a typical long prefix is
shorter than the estimate from the least cost of its group by a
factor exponential in a fractional power of $\log_2 x$
(Corollary~\ref{sh:typical}). A simultaneous estimate for all groups
then gives a product with only $O_{k,D}(Y^{k-1})$ coupled layers
for $\asymp_k Y^k$ digits, where $Y=\log_2 x/\log_3 x$ and the
relative error is $O_{k,D}((\log_2 x)^{-D})$ for any prescribed
$D>0$ (Theorem~\ref{thin:thm}).

\paragraph{Growth at the full endpoints.}
Section~\ref{sec:full-endpoint-asymptotics} derives the logarithmic
equivalents directly from multiplicity boxes and the transition law.
For the classical code and power-comparable paired codes we quantify
the full-alphabet transition and construct a $C^1$ profile commuting
with the exponential. Theorems~\ref{thm:full-log-equivalents}
and~\ref{thm:full-profile} give relative equivalents at $\varepsilon_0$
and $\Gamma_0$, with evaluation on a fixed compact interval in
Corollary~\ref{cor:full-tower}. The new results have the same
logarithmic recursion forms as the exponential Matula results;
the dyadic comparison involves a shared-budget convolution.

\paragraph{Uniform bounds for smaller increments.}
The shell bound and the pointwise logical laws also hold for
pairings satisfying just the inverse bound of
Remark~\ref{rem:g-other-pairings}. For the increasing pairing in
Proposition~\ref{prop:pairing-obstruction}, the normalized budgets
$T_j$ and $T_j^2$ have the same digit count $K_j$. At $T_j$,
words on the oldest $K_j/8+o(K_j)$ digits contribute a proportion
tending to one. At $T_j^2$ every counted digit has small cost.
The respective limits at increment $tU/K_j$ are $e^{t/8}$ and $e^t$.
For this pairing at $\omega_2$ and start zero,
Theorem~\ref{thm:adaptive-transition} gives a budget-dependent
scale with limiting ratio $e^t$ at all large budgets.
Throughout, implied constants may depend on the fixed code. In \eqref{eq:uniform-main} the code is classical and the
remaining dependencies are $s,\theta,\epsilon$.

\begin{theorem}[Uniform classical shell]\label{thm:uniform-endpoints}
For each fixed nonnegative integer $s$, every $0\le\theta<1$, and
every $\epsilon>0$, as $U\to\infty$,
\begin{equation}\label{eq:uniform-main}
  \sup_{0<\beta\le\varepsilon_0}\ \sup_{0\le t\le U^\theta}
  \left(\frac{H^{(s)}_\beta(e^{U+t})}{H^{(s)}_\beta(e^U)}-1\right)
  \ll_{s,\theta,\epsilon} U^{\theta-1+\epsilon}.
\end{equation}
For every fixed $j\ge0$, $0<a<1$ and $0<\nu<1$,
\begin{equation}\label{eq:class-iterated-main}
\begin{split}
 \sup_{0<\beta\le\varepsilon_0}\ \sup_{0\le t\le U\exp(-B_j(U;a))}
 \left(\frac{H^{(s)}_\beta(e^{U+t})}{H^{(s)}_\beta(e^U)}-1\right)
 \ll_{s,j,a,\nu}\exp(-\nu B_j(U;a)).
\end{split}
\end{equation}
\end{theorem}

Taking $t=\log U$ and, for example, $\theta=1/2$ gives
$H^{(s)}_\beta(x\log x)\sim H^{(s)}_\beta(x)$ uniformly in $\beta$.
Monotonicity then gives slow variation for each segment. The estimate
also covers every finite tower endpoint $\omega_1=\omega$,
$\omega_{h+1}=\omega^{\omega_h}$ and their supremum $\varepsilon_0$.
We write $\Hht_h=H_{\omega_h}$ for the tower counts. Tower height
$h$ refers to this iterated-exponential sequence; finite Cantor rank
refers instead to a bound $\omega^k$ with finite exponent $k$.

Corollary~\ref{thm:word-shell} applies to all initial segments of
a single ordered alphabet. The main step is to estimate the weight
of a block of equal letters in the shell. Freeze the multiplicities
of all letters except the chosen one and the least letter. Removing
some of the chosen letters makes room for many terminal runs of the
least letter. Each resulting word stays below the cutoff, even if
the costs bear no relation to the order of the alphabet. Comparing
this family with the shell gives Theorem~\ref{thm:effective-shell}.
Theorem~\ref{thm:gshell} applies the argument to the paired Veblen code.

Theorems~\ref{thm:segment-unconditional} and~\ref{thm:finite-segment-progressions}
determine the limiting frequencies of arithmetic progressions in the
bottom Cantor coefficients. For example, the probability that the bottom
three coefficients are even is $1/8$ on the full classical segment and
$1/6$ below $\omega^2\cdot3+\omega\cdot11$. At the scale $x^c$,
Theorem~\ref{thm:power-window} determines the limiting ratio at
every endpoint for the classical code and each paired code covered by
Remark~\ref{rem:g-other-pairings}. Theorem~\ref{thm:fo-zero-one} upgrades the
coefficient estimates to uniform pointwise first-order zero-one laws.
Theorems~\ref{thm:fo-finite-rank} and~\ref{cor:fo-zero-one-classification}
classify the remaining endpoints. Theorems~\ref{thm:mso-uniform}
and~\ref{thm:mso-finite-rank} extend these results to the full monadic
second-order language of linear orders, with computable rational limits
instead of a zero-one law.

The estimates in Sections~\ref{sec:common-blocks}--\ref{sec:iterated-windows}
allow the first prime $p_{s+1}$ to vary, with effective budget
$T=U/\log p_{s+1}$. The elementary bounds in
Sections~\ref{sec:input} and~\ref{sec:thin-alphabets} also give
independent information about the growth of restricted alphabets.

For the upper bound at the transition scale, only a vanishing
fraction of the digits require the two-coordinate estimate.
For the lower bound we fix a short list of leading multiplicities
and dilate the remaining multiplicity cubes. The fixed digits
preserve the ordinal inequality and control the shift of prime
indices. For a direct route to the transition and local laws in
Sections~\ref{sec:transition-windows} and~\ref{sec:local-coefficients},
one may skip Propositions~\ref{prop:lacunary-shell}
and~\ref{prop:lacunary-fixed} on geometrically separated costs and
the alternative smoothing estimates in Section~\ref{sec:started}.

\paragraph{Related work.}
Ramanujan \cite{Ramanujan1915} proved that the exponents in the
prime factorization of a highly composite number are nonincreasing
in the order of the primes. Hardy and Ramanujan
\cite[\S\,1.1]{HardyRamanujan1917} counted all integers of this form.
In ordinal terms, their products give the positional coding
\[
  \omega^{d_1}+\cdots+\omega^{d_r}
  \longmapsto \prod_{i=1}^r p_i^{d_i},
  \qquad d_1\ge\cdots\ge d_r\ge1.
\]
Here each positive exponent $d$ codes itself. To include all ordinals
below $\omega^\omega$, Weiermann \cite[p.~134]{Weiermann2003}
used $d\mapsto d+1$, so that a final summand $\omega^0$ contributes
a prime factor. This shift preserves the set of products.

Write $Q(x)$ for the number of these products up to $x$, including
the empty product. Hardy and Ramanujan proved
\[
 \log Q(x)\sim\frac{2\pi}{\sqrt3}\sqrt{\frac{\log x}{\log_2 x}}.
\]
Richmond \cite[Theorem~3.1, p.~388]{Richmond1976} subsequently gave
a saddle-point formula for $Q(x)$ itself. In Section~\ref{sec:hr-count}
we give an independent proof and account for a factor missing from
the printed formula. We also identify the restriction on these
products imposed by the recursive code $G$, which assigns to $d$
the primorial $l_d=G(d)$, with $l_0=1$.
Section~\ref{sec:ramanujan-laws} uses the strong asymptotic to
derive a joint local limit for the Cantor coefficients and hence
logical limit laws for both readings of the Hardy--Ramanujan products.
The shift from $d$ to $d+1$ changes the limiting truth value of
the sentence asserting the existence of a greatest element.
An independent argument using counts in short intervals gives the
sharp error for the greatest-element test in the shifted reading
and for the corresponding test on block starts in the literal reading.

For the Ramanujan coding let $K$ be the saddle-point parameter of
Proposition~\ref{prop:hr-count}, so that
$K\sim(2\sqrt3/\pi)\sqrt{\log x/\log_2 x}$.
For both readings, Proposition~\ref{prop:ramanujan-sharp} computes
the coefficient of $K^{-1}$ in the signed probability error by
varying one Cantor coefficient at a time in a fixed test order.
Theorem~\ref{thm:ramanujan-hierarchy} considers all simultaneous
changes. When the higher quotient is positive, a change of truth
can require several Cantor coefficients to fall below the game
threshold. If $q$ is the least number that suffice, the absolute
error is
\[
 \frac{C}{K^q}\left(1+q\frac{\log\log K}{\log K}
                         +O_\varphi\!\left(\frac1{\log K}\right)\right)
\]
for a computable positive integer $C$. Every $q\ge1$ occurs,
with least possible constant $q!$. If the truth value changes
only when the higher quotient is zero, a finite-dimensional
count gives the asymptotic equivalent. The same test detects
identically zero error.

Kohlbecker \cite{Kohlbecker1958} proved a Tauberian theorem for
partitions when the counting function of the allowed parts is
regularly varying with positive index. Parameswaran
\cite{Parameswaran1961} treated the slowly varying case.
For the positional G\"odel code, Weiermann used Parameswaran's
theorem to obtain asymptotics for iterated logarithms of the
counts at finite tower heights
\cite[Theorem~3, (4), (6) and (8)]{Weiermann2009}.
Section~\ref{sec:input} gives direct
counting proofs for all fixed finite heights and parameters, with
the constants expressed in primorials. Section~\ref{sec:tower-strong}
passes from iterated logarithms to relative estimates of the counts.

Vernaeve, Vindas and Weiermann studied a related
prime-factor enumeration arising from Matula numbers of rooted trees
\cite{VVW2014}. For the additive norm that counts occurrences of
$\omega$ in the hereditary Cantor form, Weiermann proved monadic
second-order limit laws and Ces\`aro limit laws by sampling ordinals
of a specified norm \cite{Weiermann2020,WeiermannPAMS}. The revised
manuscript \cite{WeiermannPAMS} also treats cumulative Matula sampling
and distinguishes the zero and positive higher-quotient cases in the
spectrum. The events treated here are
progressions among specified Cantor coefficients under the cumulative
bound $G(\alpha)\le x$. For the positional code, the first-order zero-one
conjecture in \cite[concluding conjecture]{Weiermann2009} was
formulated explicitly for $\omega^\omega\le\beta<\varepsilon_0$
by Weiermann and Woods \cite[concluding remarks, item~2]{WeiermannWoods2012}.
They also asked whether the segment counts are slowly varying.
Theorem~\ref{thm:uniform-endpoints} answers the latter question.

The logarithmically averaged zero-one laws at $\varepsilon_0$
and $\Gamma_0$ are joint work with Lisa De Troy
\cite[Lemmas~5.3.31 and~6.3.23]{DeTroy2026}.
Section~\ref{sec:fo-limit-laws} proves the conjecture, extends it
to $\varepsilon_0$ and removes the averaging at both full endpoints.
The distinction between the canonical positive bijection, the
untranslated Cantor injection and the pairing used in the thesis is explained
in Sections~\ref{sec:gamma0} and~\ref{sec:fo-limit-laws}.
Section~\ref{sec:mso-limit-laws} combines the same analytic results
with the finite-state spectrum theorem used in
\cite[Theorem~9]{Weiermann2020}, proving pointwise MSO limits for the
G\"odel codes without the additive or multiplicative number-system
identities used there. Theorem~\ref{thm:sampling-comparison} gives
a direct multiset proof that the three sampling laws agree at every
fixed infinite endpoint $\omega\le\beta<\varepsilon_0$, with
Ces\`aro averaging where required.
At $\varepsilon_0$, the limiting probability that the finite Cantor
coefficient is even is $1/2$ for positional sampling and $2/3$ for
Matula sampling. This illustrates that the choice of sampling model
matters even when both laws exist.

\begin{theorem}[Summary of the logical limit laws]\label{thm:logical-main}
For the classical code and the paired codes of
Remark~\ref{rem:g-other-pairings}, every nonempty segment has pointwise
first-order and full MSO limit laws in the pure language of order.
For $\beta\ge\omega^\omega$ the limits are independent of $\beta$ and
uniform in the endpoint (for each fixed sentence); the first-order
probabilities are exactly $0,1$ and the MSO probabilities range over
$\mathbb Q\cap[0,1]$. For $0<\beta=\omega^k c+\rho<\omega^\omega$
with $1\le c<\omega$ and $\rho<\omega^k$, both laws depend only
on $k,c$, with error
$O(\log U/U)$ for fixed $\beta$ and sentence. The first-order
probability range is $\{h/c:0\le h\le c\}$; the MSO range is the same
if $k=0$ and is $\mathbb Q\cap[0,1]$ otherwise. All probabilities
are computable as exact rationals from the sentence and the indicated
endpoint data. At each endpoint common to any two of these codes
their limiting probabilities agree. The error statements here take
the outer start to be zero. For varying starts see
Corollary~\ref{cor:moving-local} and Theorem~\ref{thm:moving-finite-rank}
under their respective hypotheses.
At $\beta=\omega^\omega$ the same limiting probabilities hold for
the Ramanujan coding with exponents $d+1$. For either reading of
the Hardy--Ramanujan products the first-order convergence rates
are effectively classified in Theorem~\ref{thm:ramanujan-hierarchy}.
\end{theorem}
\begin{proof}
The assertions are proved in Theorems~\ref{thm:fo-zero-one},
\ref{thm:fo-finite-rank}, \ref{thm:mso-uniform}, and
\ref{thm:mso-finite-rank}, Corollaries~\ref{cor:fo-zero-one-classification}
and~\ref{cor:mso-computable}, and Proposition~\ref{prop:mso-all-rationals}.
For the Ramanujan coding see Theorems~\ref{thm:ramanujan-laws}
and~\ref{thm:ramanujan-hierarchy} and Corollary~\ref{cor:ramanujan-attainment}.
\end{proof}

\paragraph{Prime estimates.}
Put $l_0=1$, $l_j=\prod_{i=1}^j p_i=G(j)$ for $j\ge1$. We use
\begin{equation}\label{eq:prime-bound}
 i+1\le p_i\le C i\log(i+2)\qquad (i\ge1).
\end{equation}
The upper estimate follows from
Rosser and Schoenfeld~\cite[Theorem~3]{RosserSchoenfeld1962}.
We use a quantitative prime number theorem for the exact transition
in Section~\ref{sec:transition-windows} and for the estimates on
prime positions in Sections~\ref{sec:tower-strong}--\ref{flow:sec}.

\section{Shell estimates for initial segments of ordered words}\label{sec:common-blocks}

Let $\mathcal D$ be a linearly ordered alphabet with least letter $d_*$.
Give each $d\in\mathcal D$ a positive integer cost $a(d)$, independent
of its position, and suppose the sublevels
$M(z)=\#\{d\in\mathcal D:a(d)\le z\}$ are finite. A word is a finite
weakly decreasing sequence of letters, possibly empty. We order words
lexicographically, with a proper prefix smaller than each of its
extensions. For an integer $s\ge0$ let
\[
 W_s(w)=\sum_{i=1}^{|w|}a(w_i)\log p_{s+i},\qquad
 A_{\mathcal I,s}(U)=\#\{w\in\mathcal I:W_s(w)\le U\},
\]
where $p_i$ is the $i$th prime and $\mathcal I$ is any nonempty initial
segment, including the full word set. This count is finite. At budget
$U\ge0$ both the length and every letter cost are at most $U/\log 2$,
and the empty word always contributes. We keep the alphabet and its costs fixed. We allow $s$ to vary in the normalized estimates below;
all estimates are uniform in $\mathcal I$. The normalized-budget
symbols $T,h,L,K$ used in this section are local to its counting
estimates; in later sections heights, prime shifts and tail counts
are specified separately.

A \emph{core} is a word without $d_*$. Put $b=a(d_*)$. A letter of
cost exceeding $R\ge b$ is necessarily larger than $d_*$ in the word
order, even though letter costs need not increase with this order.

For a start $s$ set $\ell_s=\log p_{s+1}$ and normalize the weight
by $\ell_s$. For an original budget $U$ and increment $\Delta$, put
\[
 T=U/\ell_s,\qquad h=\Delta/\ell_s,\qquad
 L=\log(2T+2),\qquad K=M(2T).
\]
For $T\ge2$ and $1\le i\le4T+2$, there is an absolute constant $C_0\ge1$
such that
\begin{equation}\label{eq:normalized-primes}
 1\le\frac{\log p_{s+i}}{\ell_s}\le C_0 L.
\end{equation}
Indeed $\log p_{s+i}\ll\log(s+i+2)$ and $\ell_s\ge\log(s+2)$;
use $s+i+2\le(s+2)(i+1)$. The same argument, increasing the absolute
constant if necessary, gives the position-sensitive estimate
\begin{equation}\label{eq:prime-position}
  \frac{\log p_{s+i}}{\ell_s}\le C_2\log(2+i)\qquad(i\ge1).
\end{equation}
Write $A(v)=A_{\mathcal I,s}(\ell_s v)$
when working in this normalized budget.

\begin{lemma}[Encoding an expensive letter in a terminal run]\label{lem:high-cores}
Suppose $T\ge\max(2,b)$, $0\le h\le T$, and $b\le R\le2T$.
Let $m\ge1$ be an integer with
\begin{equation}\label{eq:high-core-condition}
    C_0 b L mK\le R.
\end{equation}
Let $C_{>R}(T+h)$ count the cores in $\mathcal I$ of normalized
weight at most $T+h$ which contain a letter of cost $>R$. Then
\[
  mC_{>R}(T+h)\le A(T+h).
\]
\end{lemma}
\begin{proof}
Index the alphabet starting at $1$ in increasing cost, breaking ties
by letter order and stopping if the alphabet is finite. Each cost
sublevel is finite, and every letter of cost at most $2T$ has index
$j\le K$. In a core counted by $C_{>R}(T+h)$ remove its rightmost
letter of cost $a>R$ and append $n$ copies of $d_*$, where
$(j-1)m<n\le jm$ for the index $j$ of the removed letter.
Above that letter the multiplicities are unchanged; its own multiplicity
has decreased, and all added letters are strictly smaller since
$a>R\ge b$. Thus at the first changed position the new letter is smaller,
or the new word ends at a proper prefix. The output is strictly smaller
in lexicographic order and belongs
to the same initial segment.

Removing the letter saves at least $a$ in normalized weight: retained
letters move only to earlier or equal positions. The old length is at
most $2T$ and $n\le mK\le R/(C_0 bL)\le2T$, so every new position
is in the range of \eqref{eq:normalized-primes}. The run adds at most
$C_0 bLn\le R<a$. Its maximal terminal run has length exactly $n$,
since the original core did not contain $d_*$. This length determines
$j$ and the choice among the $m$ lengths. Removing that run and
reinserting the indexed letter in decreasing order recovers the core.
This gives the required injection.
\end{proof}

\begin{lemma}[Weighted multiplicity fibres]\label{lem:weighted-fibres}
Let $T\ge2$, $0\le h\le T$ and $V=T+h$. Restrict the words to a
finite subalphabet of $d$ letters with costs $a_1,\ldots,a_d$. For
each $j$ choose $b_j\ge0$ bounding the normalized weight of the last
occurrence of letter $j$ in each such word at budget $V$ in which
$j$ occurs. Write $\mathcal S$ for the words in this subalphabet
and in $\mathcal I$ of normalized weight in $(T,V]$, and put
$D=|\mathcal S|$. If $w_j(w)$ is the normalized contribution of
the entire $j$-block in $w$, then for each letter separately
\begin{equation}\label{eq:one-fibre}
 \sum_{w\in\mathcal S}w_j(w)\le (h+b_j)A(V).
\end{equation}
In particular,
\begin{equation}\label{eq:weighted-fibres}
 T D\le \left(dh+\sum_{j=1}^d b_j\right)A(V).
\end{equation}
One may always take $b_j=C_0La_j$.
\end{lemma}
\begin{proof}
Fix a letter $j$ and all other multiplicities. In each nonempty fibre,
deleting letters decreases both the word and its weight. Hence the
admissible multiplicities of $j$ at budget $V$ form an interval
$0,\ldots,N$.
If the fibre meets the shell, the shell multiplicities are a terminal
interval $m_0,\ldots,N$. Denote the normalized weight of the whole
word at multiplicity $m$ by $W(m)$ and the contribution of the $j$-block
by $w_j(m)$. The first shell contribution is at most $N b_j$. For
$m>m_0$, deleting the last copy of $j$ saves its weight and possibly
more by shifting the subsequent positions. The mean weight of the
$j$-block does not exceed that of its last copy, so
\[
 w_j(m)\le m\bigl(W(m)-W(m-1)\bigr).
\]
Consequently the sum of the $j$-block weights over this fibre's shell
is at most $N b_j+N(W(N)-W(m_0))\le (N+1)(b_j+h)$.
Empty blocks have contribution zero, so the estimate also covers
$m_0=0$ and $N=0$. Summing $N+1$ over the disjoint fibres
counts the words in the subalphabet at budget $V$ within $\mathcal I$,
at most $A(V)$. This proves \eqref{eq:one-fibre}. Now sum over letters. Every shell word has total normalized weight
strictly larger than $T$, giving \eqref{eq:weighted-fibres}.
The last-copy bound $C_0La_j$ follows from
\eqref{eq:normalized-primes} since every original length is at most $2T$.
\end{proof}

We now vary two multiplicities together. The cost of a large letter
can make its last-copy bound in Lemma~\ref{lem:weighted-fibres} too
large. In that case deleting copies of the letter also makes room for
many copies of $d_*$. The next proof uses this extra freedom.

\begin{theorem}[Quantitative shell bound at the effective budget]
\label{thm:effective-shell}
Suppose $T\ge\max(2,b)$ and $0\le h\le T$. There are positive
constants $c_b,C_b$ depending only on the least-letter cost $b$
such that if
\begin{equation}\label{eq:effective-error}
 E=\frac{KL}{T}\left(1+\frac{h}{\log(2+h)}\right)\le c_b,
\end{equation}
then, uniformly in $s$ and $\mathcal I$,
\begin{equation}\label{eq:effective-shell}
 0\le \frac{A_{\mathcal I,s}(U+\Delta)}{A_{\mathcal I,s}(U)}-1
       \le C_b E .
\end{equation}
In particular, for $\sqrt T\le h\le T$ the bound is $O_b(Kh/T)$
when $Kh/T$ is sufficiently small. No asymptotic assumption on $M$
is needed.
\end{theorem}

\begin{proof}
Write $\widetilde W=W_s/\ell_s$. Retain $T$ as a reference budget
and put
\[
 B=\frac{\log p_{s+\lceil4T+2\rceil}}{\ell_s}
    \ll\frac{\log(s+T+2)}{\ell_s}\ll L.
\]
We first work with any subsidiary shell $(V-h,V]$ with
$0\le h\le T$ and $h\le V\le2T$. Its lower endpoint need not
equal $T$. This allows one reference budget for all the shells in
Section~\ref{sec:transition-windows}. Let $R_h$ be the maximum, over
cores, of the number of distinct terminal-run lengths completing a
given core to a word of $\mathcal I$ in this shell. Write $w_j(w)$
for the normalized contribution of the $j$-block. For each
$j\ne d_*$ of cost at most $2T$ we claim
\begin{equation}\label{eq:two-fibre}
 \sum_{\substack{w\in\mathcal I\\V-h<\widetilde W(w)\le V}} w_j(w)
 \le 2b B R_h A(V).
\end{equation}

Fix all multiplicities except those of $j$ and $d_*$. In a nonempty
fibre at $V$, let $N$ be the largest possible multiplicity of $j$
with no terminal run. This is also the maximum with arbitrary run,
by deletion. The $j$-block begins after a fixed prefix. Its weight
$J_m$ at multiplicity $m$ is independent of the run length, and
$J_m\le(m/N)J_N$ if $0\le m\le N$ and $N>0$, since prime weights
increase. The case $N=0$ contributes nothing.

From the word with multiplicities $(N,0)$ delete its final $N-m$
copies of $j$, for $m<N$. This saves at least $J_N-J_m$. Appending
any run of $d_*$ still leaves the word lexicographically smaller
than the original. All lengths from $0$ through
$\lfloor(J_N-J_m)/(bB)\rfloor$ are affordable, since the original
length and the added length are each at most $2T$. The fibre
population at budget $V$ is therefore at least
\[
 \sum_{m=0}^{N-1}\frac{J_N-J_m}{bB}
 \ \ge\ \frac{(N+1)J_N}{2bB}.
\]
The shell contributes at most $NR_hJ_N$ to the sum of $j$-weights
in the fibre. Summing the comparison over disjoint fibres gives
\eqref{eq:two-fibre}.

For the claimed shell bound take $V=T+h$ and $D=A(V)-A(T)$.
For $d_*$, apply \eqref{eq:one-fibre} to the finite alphabet of
letters of cost at most $2T$. This bounds the corresponding sum by
$(h+bB)A(V)$. All letters used at $V$ have cost at most $2T$, so
\begin{equation}\label{eq:total-fibre}
 TD\le\bigl(h+bB+2bB(K-1)R_h\bigr)A(V).
\end{equation}

The following bound for $R_h$ applies to every subsidiary shell
above. Suppose a core admits $k+1$ distinct completions,
$k\ge1$. The difference between the extreme weights gives
\[
 h\ell_s\ge b\sum_{a=1}^k\log p_{s+a}
       \gg b k\log(s+k+2),
\]
using the last half of the sum. In particular $h\ge1$. If
$k\ge\sqrt h$, then $\log(s+k+2)\ge\tfrac12\log(s+h+2)$.
If $k<\sqrt h$, use
$\log(s+h+2)\le\log(s+2)+\log(1+h)\ll\sqrt h\,\ell_s$.
In both cases
\begin{align*}
 R_h&\ll_b 1+\frac{h\ell_s}{\log(s+h+2)},\\
 B R_h&\ll_b L+\frac{h\log(s+T+2)}{\log(s+h+2)}
       \ll_b L\left(1+\frac{h}{\log(2+h)}\right).
\end{align*}
The last inequality uses $h\le T$ and
$\log(s+T+2)\le\log(s+h+2)+\log(T+1)$. The bound also holds
when each core has at most one completion. In particular,
$BR_h\ll_b h$ for $h\ge\sqrt T$.
Substitution in \eqref{eq:total-fibre} yields $D\ll_b E A(V)$.
Since $A(V)=A(T)+D$, absorption for sufficiently small $c_b$
proves \eqref{eq:effective-shell}.
\end{proof}

The next proposition gives a direct application of the terminal
encoding in Lemma~\ref{lem:high-cores} when the costs are
geometrically separated. It illustrates how far that encoding alone
can go. Theorem~\ref{thm:effective-shell} gives the stronger bounds
used below for the logical laws.

\begin{proposition}[Geometrically separated ordered costs]\label{prop:lacunary-shell}
Suppose the alphabet is ordered as $d_0<d_1<\cdots$, possibly stopping
after finitely many letters, and that $a_0=b$ and $a_{i+1}\ge\lambda a_i$
for a fixed $\lambda>1$. Put
\[
 r=\sqrt{\frac{(1+h)L}{T}}.
\]
Uniformly in the prime start and the initial segment, whenever
$T\ge\max(2,b)$, $0\le h\le T$ and $r$ is sufficiently small (depending
only on $b,\lambda$),
\begin{equation}\label{eq:lacunary-shell}
 \frac{A_{\mathcal I,s}(U+\Delta)}{A_{\mathcal I,s}(U)}-1
 \ll_{b,\lambda} r\log(2+1/r).
\end{equation}
\end{proposition}
\begin{proof}
Put $V=T+h$ and $R=Tr=\sqrt{T(1+h)L}$. We may take the smallness
threshold to ensure $b\le R\le T$ and $R/L=(1+h)/r$ arbitrarily
large. For each affordable letter of cost $a_i\le2T$ define
\[
 m_i=\left\lfloor\frac{a_i}{C_3 bL}\right\rfloor,\qquad
 S_i=\sum_{k=0}^i m_k,\qquad S_{-1}=0,
\]
where $C_3$ is a fixed constant sufficiently large in terms of
$C_0$ and $\lambda$. Geometric separation gives
$S_i\le \lambda a_i/((\lambda-1)C_3 bL)$, which we arrange to be
at most $a_i/(C_0 bL)$. For an expensive core remove its rightmost
letter of cost $a_i>R$ and append a run of $n$ copies of the least
letter with $S_{i-1}<n\le S_i$. As in Lemma~\ref{lem:high-cores}
this preserves the budget and cutoff: the run costs at most $a_i$,
and the output is strictly smaller because the removed letter is
not the least letter. Every new position is at most $4T+2$.
The terminal run length specifies a unique nonempty interval, hence
the removed letter and the original core, even if some $m_k=0$.
For expensive letters $m_i\gg_{b,\lambda}R/L$ by the choice of
threshold. This injection shows that the expensive-core count is
$O_{b,\lambda}(L/R)A(V)$. Reinstating their at most $1+h/b$ shell
completions bounds the expensive contribution by $O_{b,\lambda}(r)A(V)$.

For the inexpensive subalphabet, every position of the $i$-block
is preceded only by letters of cost at least $a_i$. At budget $V$
its last position is therefore at most $2T/a_i$. By
\eqref{eq:prime-position} we may use the last-copy bounds
$b_i=C_2 a_i\log(2+2T/a_i)$ in Lemma~\ref{lem:weighted-fibres}.
The geometric cost bound gives $K\ll_{b,\lambda}L$. Moreover
$x\mapsto x\log(2+2T/x)$ is increasing for $x>0$. Listing the
inexpensive costs from largest to smallest bounds the sum by the
geometric series
\[
 \sum_{a_i\le R}a_i\log(2+2T/a_i)
 \le R\sum_{k\ge0}\lambda^{-k}
      \bigl(\log(2+2T/R)+k\log\lambda\bigr)
 \ll_\lambda R\log(2+2T/R).
\]
Thus the weighted-fibre contribution divided by $A(V)$ is
$O_{b,\lambda}(Lh/T+r\log(2+2/r))$.
Since $Lh/T\le r^2$, combining the two parts and absorbing as in
Theorem~\ref{thm:effective-shell} proves \eqref{eq:lacunary-shell}.
\end{proof}

\begin{proposition}[Geometrically separated costs at fixed starts]
\label{prop:lacunary-fixed}
Under the hypotheses of Proposition~\ref{prop:lacunary-shell}, fix $s$.
For $T\ge\max(2,b)$ and $0\le h\le T$, put
\[
 h_*:=\max\{1+h,\sqrt T\},\qquad r_*:=\sqrt{h_*/T},\qquad
 E_*:=\frac{Kh}{T}+r_*\log(2+1/r_*).
\]
There exist positive constants $c,C$ depending only on $s,b,\lambda$
such that, uniformly in $\mathcal I$, if $E_*\le c$, then
\begin{equation}\label{eq:lacunary-fixed}
 0\le\frac{A_{\mathcal I,s}(U+\Delta)}{A_{\mathcal I,s}(U)}-1
 \le C E_*.
\end{equation}
The original estimate \eqref{eq:lacunary-shell} remains valid with
constants independent of the prime start.
\end{proposition}
\begin{proof}
If $h\ge\sqrt T$, then $E\ll Kh/T\le E_*$ by
\eqref{eq:effective-error}. For $h<\sqrt T$, geometric separation
gives $K\ll_{b,\lambda} L$ and hence
$E\ll_{b,\lambda} L^2/\sqrt T\ll_{b,\lambda} T^{-1/4}\ll E_*$.
Thus Theorem~\ref{thm:effective-shell} gives \eqref{eq:lacunary-fixed}.
In fact the constants here can be chosen independently of $s$.
\end{proof}

\begin{corollary}[Uniform polynomial windows, including moving starts]
\label{thm:word-shell}
Suppose $M(z)=z^{o(1)}$ as $z\to\infty$. For every fixed
$0\le\theta<1$ and $\epsilon>0$, uniformly in $s$, initial segments,
and $0\le\Delta\le\ell_s T^\theta$, as $T=U/\ell_s\to\infty$,
\begin{equation}\label{eq:word-shell}
 \frac{A_{\mathcal I,s}(U+\Delta)}{A_{\mathcal I,s}(U)}-1
 \ll_{\mathcal D,a,\theta,\epsilon} T^{\theta-1+\epsilon}.
\end{equation}
For each fixed $s$ the same estimate with $U$ in place of $T$ holds
uniformly for $0\le\Delta\le U^\theta$ (with a constant depending on
$s$).
\end{corollary}
\begin{proof}
Here $1+h\le2T^\theta$, $K=T^{o(1)}$ and $L=T^{o(1)}$. Consequently
$E\le T^{\theta-1+o(1)}$ uniformly. Theorem~\ref{thm:effective-shell}
gives the assertion. For fixed $s$ we have $T\asymp_s U$ and
$h\ll_s T^\theta$, so the same calculation applies.
\end{proof}

The condition $T\to\infty$ cannot simply be dropped for moving
starts, even at width one. The empty word and the one-letter word
$d_*$ form an initial segment $\mathcal I$. For
$U_s=b\log p_{s+1}-1/2$ one has $A_{\mathcal I,s}(U_s)=1$ and
$A_{\mathcal I,s}(U_s+1)=2$, although $U_s\to\infty$. Here $T$ is bounded.

\begin{corollary}[Sharper windows for very sparse alphabets]
\label{cor:near-linear}
Suppose that, for every $\delta>0$,
\begin{equation}\label{eq:strong-alphabet}
 \log M(z)=O_\delta((\log z)^\delta)\qquad(z\to\infty).
\end{equation}
Fix $0<a<1$ and $0<\nu<1$. Uniformly over initial segments, all starts, and
$0\le\Delta\le2U\exp(- (\log T)^a)$, as $T\to\infty$,
\begin{equation}\label{eq:near-linear}
 \frac{A_{\mathcal I,s}(U+\Delta)}{A_{\mathcal I,s}(U)}-1
 \ll_{\mathcal D,a,\nu}\exp\bigl(-\nu(\log T)^a\bigr).
\end{equation}
In particular for each fixed $s$ this holds with $U$ in place of $T$
and $0\le\Delta\le U\exp(- (\log U)^a)$.
\end{corollary}
\begin{proof}
Since $a<1$, $1/T=o(\exp(- (\log T)^a))$. The assumption with
$\delta<a$ gives $\log(KL)=o((\log T)^a)$. Thus in the stated
window $E\le\exp(- (1-o(1))(\log T)^a)$, and
Theorem~\ref{thm:effective-shell} applies for large $T$ with the stated $\nu$.
For fixed $s$, the mean-value theorem gives
$(\log T)^a=(\log U)^a+O_{s,a}((\log U)^{a-1})$. Thus the factor $2$
in the window allows the asserted fixed-start version, with a threshold
depending on $s,a,\nu$.
\end{proof}

\begin{corollary}[Finite-alphabet shell bound]\label{cor:finite-alphabet-shell}
For a fixed finite alphabet and fixed start $s$, uniformly over its
nonempty initial segments and $0\le\Delta=o(U)$,
\begin{equation}\label{eq:finite-alphabet-shell}
 \frac{A_{\mathcal I,s}(U+\Delta)}{A_{\mathcal I,s}(U)}-1
 \ll_{\mathcal D,a,s}\frac{\Delta+\log U}{U}.
\end{equation}
More precisely, for $T\ge\max(2,b)$ and $0\le h\le T$, the normalized
bound is $O_{\mathcal D,a}((h+L)/T)$ whenever $(h+L)/T$ is sufficiently
small, with constants and threshold independent of the start $s$.
\end{corollary}
\begin{proof}
Let $d=|\mathcal D|$ and $S_0=\sum_{\gamma\in\mathcal D}a(\gamma)$,
both fixed. In Lemma~\ref{lem:weighted-fibres} use the full alphabet
and $b_j=C_0La_j$. This immediately gives
\[
 A(V)-A(T)\le (dh+C_0LS_0)A(V)/T.
\]
Absorbing proves the normalized assertion. Alternatively one can
use the following direct volume argument. Let $n$ be the
multiplicity vector of a word of weight $\widetilde W(n)\le V$, and
let $n'\le n$ satisfy $n_j-n'_j\ge\eta n_j-1$ for each $j$.
Delete the rightmost copies in each block. Their mean prime weight
is at least the mean for their block, and all retained copies move
only to earlier positions. Thus
\begin{equation}\label{eq:proportional-saving}
 \widetilde W(n)-\widetilde W(n')
 \ge\eta\widetilde W(n)-C_0LS_0.
\end{equation}
Indeed each positive block contributes at least its weight times
$\eta$ minus the last-copy bound $C_0La_j$; empty blocks cause no
loss. Take $\eta=2(h+C_0LS_0+1)/T$. The union $S(V)$ of the half-open
unit cubes based at the admissible vectors at budget $V$ contracts
into $S(T)$ under $z\mapsto(1-\eta)z$: for $z$ in the cube based
at $n$, the new base $n'=\lfloor(1-\eta)z\rfloor$ satisfies the
required coordinate inequalities. If $\widetilde W(n)>T$ the saving
exceeds $h$, and otherwise deletion suffices. All cutoff conditions
are preserved. Consequently $A(V)/A(T)\le(1-\eta)^{-d}$,
which gives the same error. Returning to the original budget at
fixed $s$ proves \eqref{eq:finite-alphabet-shell}.
\end{proof}

\begin{remark}[Sharpness at finite rank]\label{rem:finite-shell-sharp}
At fixed $s$ on the one-letter alphabet of cost $b$, the full count
is $1+N(U)$ where
$N(U)=\max\{n:b\sum_{i=1}^{n}\log p_{s+i}\le U\}$.
The prime bounds give $N(U)\sim U/(b\log U)$. For
$\Delta=U^\theta$, $0<\theta<1$, both $N(U)$ and $N(U+\Delta)$
are asymptotic to $U/(b\log U)$. Each intervening jump has weight
increment $b\log U(1+o(1))$, uniformly. Since
$\Delta/\log U\to\infty$, the count increment is asymptotic to
$\Delta/(b\log U)$ (the endpoint rounding costs at most two jumps).
Thus the relative increment is asymptotic to $\Delta/U$. At bounded
width the count instead has jumps: just below a large jump, a width-one
shell has relative increment asymptotic to $b\log U/U$, whereas
some width-one shells are empty. This explains the rounding term in
\eqref{eq:finite-alphabet-shell}. For either ordinal code it applies
uniformly below every fixed finite power of $\omega$. The same
one-letter example shows that the decay exponent $1-\theta$ in
Corollary~\ref{thm:word-shell} cannot be increased uniformly over
all initial segments of an infinite alphabet.
\end{remark}

\begin{corollary}[Frequency of words omitting the least letter]\label{cor:core-frequency}
Under the hypotheses of Corollary~\ref{thm:word-shell}, fix the start
$s$ and write $Q_s(U)=A_{\mathcal I,s}(U)$. Let $C_s(U)$ count the
words in $Q_s(U)$ that omit the least letter $d_*$, including the empty
word. Suppose that appending any number of copies of $d_*$ to each such
word preserves membership in $\mathcal I$. For every fixed $0<\theta<1$,
\[
  \frac{\log U}{U}
  \ll \frac{C_s(U)}{Q_s(U)}
  \ll_{\theta} \frac{\log U}{U^\theta}.
\]
In particular $C_s(U)/Q_s(U)=U^{-1+o(1)}$. Both bounds and the
$o(1)$ are uniform over all such initial segments of the same ambient
alphabet, with that alphabet and $s$ fixed.
\end{corollary}

\begin{proof}
Put $b=a(d_*)$. Stripping the terminal run from any word of weight
at most $U$ leaves an admissible word omitting $d_*$. A run of length
$q$ costs at least $b\sum_{i=1}^{q}\log p_i\ge b\log((q+1)!)$.
Hence each stripped word has $O_b(U/\log U)$ possible extensions at
this budget, proving the lower bound.

For the upper bound put $\Delta=U^\theta$. A word of weight at most
$U$ has length at most $U/(\log 2)$. At the fixed start, each of the
next $\lfloor\Delta\rfloor$ copies of $d_*$ costs $O_{s,b}(\log U)$
by \eqref{eq:prime-bound}. Each of the $C_s(U)$ words thus admits
every extension of length $0\le q\le c_{s,b}\Delta/\log U$ at budget
$U+\Delta$, for a sufficiently small $c_{s,b}>0$. All these words
belong to $\mathcal I$ by hypothesis. Stripping the terminal run
recovers its length and its original word, so the extensions are
distinct. Thus
\[
 C_s(U)\,\frac{\Delta}{\log U}\ll_{s,b} Q_s(U+\Delta).
\]
Corollary~\ref{thm:word-shell} gives
$Q_s(U+\Delta)/Q_s(U)=1+o(1)$ uniformly in $\mathcal I$. Taking
$\theta$ arbitrarily close to one proves the stated exponent.
\end{proof}

\section{The classical shell, uniformly in the endpoint}\label{sec:classical-principal}

The cost of a classical Cantor digit $\omega^\delta$ is $G(\delta)$.
We first bound the number of available digits of bounded cost, without
restricting the endpoint.

\begin{lemma}\label{lem:H-subpower}
The classical code $G$ is injective. For $H=H_{\varepsilon_0}$ one has
\begin{equation}\label{eq:H-subpower}
 \log H(e^U)\ll \frac{U\log\log U}{\log U},
 \qquad H(x)=x^{o(1)}.
\end{equation}
Moreover, for every fixed $\delta>0$,
\begin{equation}\label{eq:H-strong-alphabet}
  \log H(z)=O_\delta((\log z)^\delta).
\end{equation}
\end{lemma}
\begin{proof}
For a code $n>1$, unique prime factorization gives the ordered list of
exponent codes. Each is at most $\log n/\log 2<n$. Induction on $n$
therefore recovers the Cantor word, with code $1$ giving the empty word.
If a word of length $r$ has code at most $e^U$, then
$(r+1)!\le p_1\cdots p_r\le e^U$, so $r\le J$ for some integer
$J\asymp U/\log U$. Each exponent has integer code at most $U/\log 2$.
By injectivity, the number of possible exponents is at most
$M_0=\lfloor U/\log 2\rfloor$. A non-increasing word is determined by
its multiplicities. There are at most $\binom{M_0+J}{J}$ such words of
length at most $J$, including the empty word. Taking logarithms and using
$\binom{M_0+J}{J}\le(e(M_0+J)/J)^J$ proves \eqref{eq:H-subpower}.
Now repeat the counting argument using the improved number of affordable
exponents, exactly $H(U/\log 2)=U^{o(1)}$. Every multiplicity is at
most $\lfloor U/\log 2\rfloor$. Hence
\[
 \log H(e^U)\le H(U/\log 2)\log(1+\lfloor U/\log 2\rfloor)
 =O_\delta(U^\delta)\quad(\delta>0).
\]
Replacing $U$ by $\log z$ proves \eqref{eq:H-strong-alphabet}.
This second count uses the already established subpower estimate,
so there is no circularity.
\end{proof}

\begin{proof}[Proof of Theorem~\ref{thm:uniform-endpoints}]
Take the alphabet of summands $\omega^\gamma$ for
$\gamma<\varepsilon_0$, in ordinal order, with cost $G(\gamma)$.
Its least letter is $1$, of cost $G(0)=1$. Its number of letters of
cost at most $z$ is exactly $H(z)=z^{o(1)}$ by Lemma~\ref{lem:H-subpower}.
Reading a weakly decreasing word as an ordinal sum identifies the word order
of Section~\ref{sec:common-blocks} with ordinal order by Cantor
normal form. Under this identification the weight is $\log G_s$,
and the words representing ordinals $<\beta$ form a nonempty
initial segment for every $0<\beta\le\varepsilon_0$.
Corollary~\ref{thm:word-shell} therefore gives \eqref{eq:uniform-main}.
The stronger assertion
\eqref{eq:class-iterated-main} follows from Corollary~\ref{cor:iterated-windows}
below, using the alphabet bounds just proved. The corresponding
normalized moving-start versions also hold for this code.
\end{proof}

\section{Iterated alphabet estimates and wider uniform windows}\label{sec:iterated-windows}

The second multiplicity count of Lemma~\ref{lem:H-subpower} can be
repeated. We use the notation $B_j(z;a)$ introduced in
Section~\ref{sec:introduction}. The argument below concerns the
alphabet count alone; the classical code satisfies the hypotheses by
Lemma~\ref{lem:H-subpower}. Section~\ref{sec:gamma0} verifies the same
hypotheses for the paired code, including the pairings of
Remark~\ref{rem:g-other-pairings}.

\begin{proposition}[Iterated alphabet estimates]\label{prop:iterated-alphabet}
Let $M(z)$ count the letters of cost at most $z$ in an ordered
alphabet as in Section~\ref{sec:common-blocks}, and write $H_*(x)$
for its full word count at unshifted prime start and code bound $x$.
Assume \eqref{eq:strong-alphabet} and, for some fixed positive
$C,A,\mu$, $M(z)\le H_*(Cz^A)^\mu$ for all large $z$.
For every fixed $j\ge0$ and $0<a<1$ one has
\begin{equation}\label{eq:iterated-alphabet}
 \log M(z)=o(B_j(z;a)).
\end{equation}
\end{proposition}
\begin{proof}
If $M$ is bounded, the assertion follows immediately from $B_j(z;a)\to\infty$.
Otherwise $M(z)>1$ for large $z$. For the full word count the
multiplicity bound gives
\[
 \log H_*(e^u)\le M(u/\log 2)\log(1+\lfloor u/\log 2\rfloor).
\]
Consequently there exist constants $C_1,C_2>0$ depending only on the
alphabet and its costs such that, for large $z$,
\begin{equation}\label{eq:alphabet-recursion}
 \log M(z)\le C_1 M(C_2\log z)\log_2 z.
\end{equation}
The case $j=0$ of \eqref{eq:iterated-alphabet} follows by using a
smaller exponent in \eqref{eq:strong-alphabet}.

For fixed $j$, $C_3>0$ and $0<a'<a<1$, one has
\[
 B_j(C_3 z;a')=o(B_j(z;a)),\qquad
 B_j(z;a)/\log_2 z\longrightarrow\infty.
\]
For the first relation, $\log_{j+1}(C_3 z)=\log_{j+1} z+O(1)$,
and the smaller power is negligible before applying the fixed number
of exponentials. For the second, it is immediate for $j=0$;
for $j\ge1$ put $t=\log_{j+1} z$ and compare
$\operatorname{Exp}_j(t^a)$ with
$\operatorname{Exp}_{j-1}(t)=\log_2 z$, using $\exp(t^a)/t\to\infty$.
Taking logarithms of \eqref{eq:alphabet-recursion} and applying the
induction hypothesis at $C_2\log z$ with a smaller exponent $a'<a$
now gives
\[
 \log\log M(z)\le \log M(C_2\log z)+O(\log_3 z)
                 =o(B_j(\log z;a)).
\]
Since $B_j(\log z;a)\to\infty$, the upper bound implies, for all
large $z$, $\log M(z)/\exp(B_j(\log z;a))\le
\exp(-B_j(\log z;a)/2)$. The exponential in the denominator is exactly $B_{j+1}(z;a)$.
This proves
\eqref{eq:iterated-alphabet} by induction.
\end{proof}

\begin{corollary}[Iterated-logarithmic stable windows]\label{cor:iterated-windows}
For either ordinal code, let $\Omega$ be its full ordinal endpoint and
$F_\beta$ its segment count at fixed outer start $s$. In the paired
case fix an injection $P:\mathbb N_{\ge1}^2\to\mathbb N_{\ge1}$
satisfying $\max\{u,v\}\le C P(u,v)^A$ for all $u,v\ge1$ and some
constants $C,A>0$, as in Remark~\ref{rem:g-other-pairings}.
For every fixed $j\ge0$, $0<a<1$ and
$0<\nu<1$,
\begin{equation}\label{eq:iterated-shell}
\begin{split}
 \sup_{0<\beta\le\Omega}\ \sup_{0\le t\le U\exp(-B_j(U;a))}
 \left(\frac{F_\beta(e^{U+t})}{F_\beta(e^U)}-1\right)
 \ll_{P,s,j,a,\nu} \exp(-\nu B_j(U;a)).
\end{split}
\end{equation}
Here and below the subscript $P$ is omitted in the classical case.
For moving starts the same estimate holds uniformly in $s$, with
$T=U/\ell_s$ in place of $U$ in $B_j$, when $T\to\infty$ and
$0\le t\le U\exp(-B_j(T;a))$.
\end{corollary}
\begin{proof}
In the classical case the digit count is $M=H_*$, and
Lemma~\ref{lem:H-subpower} verifies \eqref{eq:strong-alphabet}.
In the paired case the inverse-argument bound gives
$M(z)\le H_*(Cz^A)^2$ and the strong alphabet bound follows from
Proposition~\ref{prop:gsub} and Remark~\ref{rem:g-other-pairings}.
Thus Proposition~\ref{prop:iterated-alphabet} applies in each case.
For fixed $j,a$, one has $B_j(z;a)=o(\log z)$ since
$\log z=\operatorname{Exp}_j(\log_{j+1} z)$.
Also $\log_2 z=o(B_j(z;a))$ by the comparison in the preceding proof.
With $K=M(2T)$, Proposition~\ref{prop:iterated-alphabet} (using a
smaller exponent to allow the factor $2$) therefore gives
$\log(KL)=o(B_j(T;a))$. The parameter $E$ in
\eqref{eq:effective-error} is at most
$\exp(- (1-o(1))B_j(T;a))$, since $h/T=t/U$ and
$1/T=o(\exp(-B_j(T;a)))$. This proves the normalized assertion by
Theorem~\ref{thm:effective-shell}. At fixed $s$ the same argument uses
$T\asymp_s U$ and $\log(KL)=o(B_j(U;a))$ to prove
\eqref{eq:iterated-shell} directly.
\end{proof}

For every fixed $j,a$ the next width in this sequence is asymptotically
larger: $B_{j+1}(z;a)=o(B_j(z;a))$. Indeed, putting
$t=\log_{j+2} z$, the two arguments of $\operatorname{Exp}_j$ are
$\exp(t^a)$ and $\exp(at)$, respectively. All these widths still lie
below $U/(\log U)^p$ for every fixed $p>0$, because
$B_j(U;a)/\log_2 U\to\infty$. The bounds are asserted at each fixed
iterated-logarithmic depth, not uniformly in $j$.

\section{Cantor prefixes and finite-rank counts}\label{sec:beta}

Fixing a prefix shifts the prime positions of every remaining digit.
The next identity keeps track of that shift and of the part of the code
bound already used by the prefix.

\begin{lemma}[Cantor prefix decomposition]\label{lem:prefix}
Let $0<\beta<\varepsilon_0$, and write
$\beta=\omega^{\gamma_1}+\cdots+\omega^{\gamma_m}$ with
$\gamma_1\ge\cdots\ge\gamma_m$. For $s\ge0$, put $c_{s,0}=1$ and
$c_{s,j}=\prod_{i=1}^{j}p_{s+i}^{G(\gamma_i)}$. Then
\begin{equation}\label{eq:prefix}
 H^{(s)}_{\beta}(x)=\sum_{j=0}^{m-1}
 H^{(s+j)}_{\omega^{\gamma_{j+1}}}(x/c_{s,j}).
\end{equation}
\end{lemma}

\begin{proof}
Every $\alpha<\beta$ has a unique maximal common initial word of
length $j<m$ with $\beta$. The remaining ordinal $\eta$ satisfies
$\eta<\omega^{\gamma_{j+1}}$ and may be zero. Conversely, every such
$\eta$ can be appended to the prefix. Its first exponent, if present,
is strictly below $\gamma_{j+1}$, so the concatenation is in Cantor
normal form and its code is $c_{s,j}G_{s+j}(\eta)$.
\end{proof}

\begin{lemma}[Fixed-start finite-rank asymptotics]
\label{lem:fixed-start-finite-rank}
Fix integers $s\ge0$ and $k\ge1$.  Then
\begin{equation}\label{eq:fixed-start-finite-rank}
  H^{(s)}_{\omega^k}(x)
  \sim \kappa_k\left(\frac{\log x}{\log\log x}\right)^k,
\end{equation}
where, with $l_j=G(j)$ and $l_0=1$,
\[
  \kappa_k=\frac{1}{k!\prod_{j=0}^{k-1}l_j}.
\]
The constant is independent of $s$.
\end{lemma}

\begin{proof}
Write $n_j$ for the multiplicity of the exponent $j$,
$L=\sum_{j<k}n_j$ for the word length and $D=\sum_{j<k}l_jn_j$.
For its sorted exponent word $e_1,\dots,e_L$, the log-weight is
$W_s=\sum_{i=1}^{L}l_{e_i}\log p_{s+i}$.
For fixed $s$ the elementary prime bounds give
\[
  \log i\le\log p_{s+i}\le \log i+O_s(\log\log(i+3)).
\]
As $\sum_{i=1}^L\log(L/i)=O(L)$ and $1\le l_{e_i}\le l_{k-1}$, we have
uniformly in the multiplicities, as $L\to\infty$,
\begin{equation}\label{eq:fixed-start-weight-epsilon}
  W_s=D\log L+O_{s,k}\bigl(L\log\log(L+3)\bigr)
     =D\log D+O_{s,k}\bigl(D\log\log(D+3)\bigr).
\end{equation}
The second estimate uses $L\le D\le l_{k-1}L$. The empty word and
vectors of bounded length have bounded weight (the start and costs
are fixed); they satisfy the lower inclusion below once $U$ is large.
The upper inclusion for such vectors is then automatic as well.
For $U=\log x$ and any fixed $0<\epsilon<1$, the set $W_s\le U$ therefore contains all vectors
with $D\le(1-\epsilon)U/\log U$, and is contained among those with
$D\le(1+\epsilon)U/\log U$, for all sufficiently large $U$.

The simplex $\{t_j\ge0:\sum_{j<k}l_jt_j\le y\}$ has volume
$y^k/(k!\prod_{j<k}l_j)$. The half-open unit cubes based at the
nonnegative lattice points of this simplex cover it and lie inside the
simplex of radius $y+\sum_{j<k}l_j$. Hence the number of such lattice
points is asymptotic to its volume. Apply this to the two radii above
and let $\epsilon\downarrow0$ to obtain \eqref{eq:fixed-start-finite-rank}.

\end{proof}

Write $L(x)=\log x/\log\log x$ for sufficiently large $x$.

\begin{corollary}[Finite-rank endpoint asymptotics]\label{cor:finite-rank-endpoint}
Let $\beta=\omega^d c+\rho<\omega^\omega$, with $d\ge1$, $c\ge1$
and $\rho<\omega^d$. For every fixed $s\ge0$,
\[
 H^{(s)}_{\beta}(x)\sim c\kappa_d L(x)^d .
\]
For $0\le\beta<\omega$ the count is eventually $\beta$.
\end{corollary}

\begin{proof}
In \eqref{eq:prefix} the first $c$ summands have endpoint
$\omega^d$. Each is asymptotic to $\kappa_dL(x)^d$ by
Lemma~\ref{lem:fixed-start-finite-rank}, since
$L(x/c_{s,j})\sim L(x)$. Every later exponent is an integer
$e<d$. The corresponding summand is $O(L(x)^e)$ if $e>0$ and at
most one if $e=0$. A finite segment eventually contains every one of
its $\beta$ ordinals at the code cutoff.
\end{proof}

\section{Arithmetic progressions in finitely many Cantor coefficients}
\label{sec:coefficient-progressions}

Fix $m\ge0$. In the following formulas $\sum_{\ell=m}^{0}$ denotes
the ordinal sum in descending order of the exponents. When $m=0$ it
has the single term at exponent zero. Every ordinal
$\alpha<\varepsilon_0$ has a unique representation
\begin{equation}\label{eq:finite-coeff-decomposition}
  \alpha=\omega^{m+1}\xi+\sum_{\ell=m}^{0}\omega^\ell n_\ell,
  \qquad \xi<\varepsilon_0,\quad n_0,\ldots,n_m\in\mathbb N_0.
\end{equation}
We denote the finite coefficient vector by
\[
  \mathbf n(\alpha):=(n_m,\ldots,n_0).
\]
We first control the logarithmic cost of adding a vector of arbitrary
nonnegative coefficient shifts. The bound is uniform in the size of
the shift, allowing a growing family of distinct images of each fixed
coefficient slice. We use these images to bound the proportion at a
single coefficient value. Counting
progressions in each remaining coordinate then gives the joint law.

For a vector
$\mathbf d=(d_m,\ldots,d_0)\in\mathbb N_0^{m+1}$, define
\begin{equation}\label{eq:coefficient-shift-map}
  \tau_{\mathbf d}(\alpha)
  :=\omega^{m+1}\xi+
    \sum_{\ell=m}^{0}\omega^\ell(n_\ell+d_\ell),
\end{equation}
where $\alpha$ is written as in
\eqref{eq:finite-coeff-decomposition}.  For each fixed vector $\mathbf d$ this map is injective.

\begin{lemma}[Cost of a coefficient shift, uniformly in its size]
\label{lem:coefficient-shift}
Let $\alpha<\varepsilon_0$ have Cantor word length $r$, and let
$\mathbf d\in\mathbb N_0^{m+1}$ be arbitrary (possibly depending on
$\alpha$ or on a budget). Put $D=\sum_{\ell=0}^m d_\ell$ and
$Q_\ell=\sum_{j=\ell+1}^m d_j$. Then
\begin{equation}\label{eq:coefficient-shift-cost}
  \log\frac{G(\tau_{\mathbf d}(\alpha))}{G(\alpha)}
  \le \left(\sum_{\ell=0}^m(Q_\ell+d_\ell)l_\ell\right)
           \log p_{r+D+1}
  \ll_m D\log(r+D+2).
\end{equation}
With an outer prime start $s$ the same bound holds with
$G_s$ and $p_{s+r+D+1}$ in place of $G$ and $p_{r+D+1}$,
so the last estimate becomes $O_m(D\log(s+r+D+2))$.
More generally, for a positional code in which $\omega^\ell$ has
positive integer position-independent cost $g_\ell$ ($0\le\ell\le m$) and the
shift inserts these letters into the corresponding weakly decreasing word,
the same estimates hold with $g_\ell$ in place of $l_\ell$, allowing
the constants to depend on these finitely many costs.
In particular a fixed shift changes the unshifted code by at most a
factor polynomial in $\log(G(\alpha)+2)$.
\end{lemma}

\begin{proof}
Let $r$ be the number of terms in the Cantor normal form of $\alpha$,
let
\[
  D:=\sum_{\ell=0}^m d_\ell,
  \qquad g_\ell:=G(\ell),
  \qquad Q_\ell:=\sum_{j=\ell+1}^m d_j.
\]
For a finite exponent $\ell$, $g_\ell=l_\ell=p_1\cdots p_\ell$,
with $g_0=1$. The old block consisting of the $n_\ell$ copies of the exponent
$\ell$ is shifted $Q_\ell$ prime positions to the right.  If this
block originally occupies positions $u+1,\ldots,u+n_\ell$, its shift
changes its contribution by at most
\begin{equation}\label{eq:block-shift-telescope}
  \left(
  \frac{\prod_{j=u+Q_\ell+1}^{u+Q_\ell+n_\ell}p_j}
       {\prod_{j=u+1}^{u+n_\ell}p_j}
  \right)^{g_\ell}
  \le p_{r+D+1}^{Q_\ell g_\ell}.
\end{equation}
Indeed, when $n_\ell\ge Q_\ell$ the overlapping products cancel and
only $Q_\ell$ factors remain in the numerator. For
$n_\ell<Q_\ell$, the same upper bound follows by discarding the
denominator.  The $d_\ell$ newly inserted copies contribute at most
$p_{r+D+1}^{d_\ell g_\ell}$.  Multiplying over $0\le\ell\le m$ gives
\begin{equation}\label{eq:shift-prime-bound}
  \frac{G(\tau_{\mathbf d}(\alpha))}{G(\alpha)}
  \le p_{r+D+1}^{L_{\mathbf d}},
  \qquad
  L_{\mathbf d}:=
  \sum_{\ell=0}^m(Q_\ell+d_\ell)g_\ell.
\end{equation}

Since $L_{\mathbf d}\le D\sum_{\ell=0}^m l_\ell$ and
$\log p_{r+D+1}\ll\log(r+D+2)$, this proves
\eqref{eq:coefficient-shift-cost} without requiring $D$ to be fixed.
The same telescoping proof shifts every prime index by $s$.
For fixed $D$, the bounds $p_{r+D+1}\ll_D r\log(r+2)$ for $r\ge1$
and $\log G(\alpha)\ge\log((r+1)!)$ imply
$p_{r+D+1}\ll_D\log(G(\alpha)+2)$ (also at $r=0$), giving the
last assertion. The telescoping estimates
\eqref{eq:block-shift-telescope}--\eqref{eq:shift-prime-bound} use
only constant costs within blocks, not the particular values of
$l_\ell$. They therefore establish the general form as well.
\end{proof}
Fix $a_0,\ldots,a_m\in\mathbb N_0$ and positive moduli
$b_0,\ldots,b_m\in\mathbb N_{\ge1}$, and put $P_i=a_i+b_i\mathbb N_0$. Write
\[
  S=\{\alpha<\varepsilon_0:n_i(\alpha)\in P_i\ (0\le i\le m)\},
  \qquad
  H_{S,\Lambda}(x)=\#\{\alpha<\Lambda:\alpha\in S,\ G(\alpha)\le x\}.
\]

\begin{theorem}[Uniform progression law on larger segments]
\label{thm:segment-unconditional}
Fix $m$, the progressions $P_0,\ldots,P_m$ with positive integer multipliers,
and $0<\lambda<1$. With $B=b_0\cdots b_m$,
\begin{equation}\label{eq:general-segment-limit}
 \sup_{\omega^{m+1}\le\Lambda\le\varepsilon_0}
 \left|\frac{H_{S,\Lambda}(e^U)}{H_{\Lambda}(e^U)}-\frac1B\right|
 \ll_{m,\mathbf a,\mathbf b,\lambda}
 \frac{\exp((\log U)^\lambda)}{U}.
\end{equation}
The same bound holds for every fixed residue vector modulo
$(b_m,\ldots,b_0)$, and is in particular $O_\epsilon(U^{-1+\epsilon})$
for every $\epsilon>0$.
\end{theorem}

\begin{proof}
Let $F_{i,t,\Lambda}(x)$ count those $\alpha<\Lambda$ with
$G(\alpha)\le x$ and $n_i(\alpha)=t$. We first bound the size of one
such slice. For $h\ge0$, add $h$ to the coefficient $n_i$, leaving
all other coefficients fixed. If $\Lambda<\varepsilon_0$, write
\[
 \Lambda=\omega^{i+1}\zeta+\omega^i q+\sigma,\qquad \sigma<\omega^i.
\]
Whenever a shifted ordinal crosses $\Lambda$, the part of its input
above level $i$ must be exactly $\omega^{i+1}\zeta$. Since its
coefficient $n_i=t$ is prescribed, the input is determined by the
remaining tail $\eta<\omega^i$. Deleting the prefix moves every
letter of the tail to an earlier prime position or leaves it in place.
Thus $G(\eta)\le G(\alpha)$, and
\begin{equation}\label{eq:coefficient-crossing}
 \#\{\alpha<\Lambda\le\tau_{h\mathbf e_i}(\alpha):
            n_i(\alpha)=t,\ G(\alpha)\le x\}\le H_{\omega^i}(x).
\end{equation}
This holds independently of $h$ and $t$. At $\Lambda=\varepsilon_0$
there are no crossings. By Lemma~\ref{lem:fixed-start-finite-rank},
for all $i\le m$ and $\Lambda\ge\omega^{m+1}$,
\begin{equation}\label{eq:coefficient-boundary-ratio}
 \frac{H_{\omega^i}(e^U)}{H_{\Lambda}(e^U)}
 \le\frac{H_{\omega^m}(e^U)}{H_{\omega^{m+1}}(e^U)}
 \ll_m \frac{\log U}{U}.
\end{equation}
For $m=0$ the numerator of the right-hand ratio is eventually one.

Put $\Delta_0=U\exp(- (\log U)^{\lambda/2})$ and
$J=\lfloor c_m\Delta_0/\log U\rfloor$, with a sufficiently small
fixed $c_m>0$. Let $h$ run from $0$ to $J-1$. The images of the
slice under these $J$ injections have distinct level-$i$ coefficients
$t+h$. The uniform growing-shift estimate
\eqref{eq:coefficient-shift-cost} and the length bound $r\le U/\log 2$
show that every image has log-code at most $U+C_mJ\log U\le U+\Delta_0$.
Discarding the crossing inputs using \eqref{eq:coefficient-crossing} gives
\[
 J F_{i,t,\Lambda}(e^U)\le
 H_\Lambda(e^{U+\Delta_0})+J H_{\omega^i}(e^U).
\]
The case $j=0$ of \eqref{eq:class-iterated-main} bounds the first count by
$(1+o(1))H_\Lambda(e^U)$ uniformly in $\Lambda$. Division by
$JH_\Lambda(e^U)$ and \eqref{eq:coefficient-boundary-ratio} yield
\begin{equation}\label{eq:exact-coefficient-rate}
 \frac{F_{i,t,\Lambda}(e^U)}{H_\Lambda(e^U)}
 \ll_{m,\lambda} \frac{\exp((\log U)^\lambda)}{U}
 \qquad(0\le i\le m,\quad t\ge0).
\end{equation}
Here $J^{-1}=O_m(\log U\exp((\log U)^{\lambda/2})/U)$, and
$\log U\exp((\log U)^{\lambda/2})=o(\exp((\log U)^\lambda))$.

To count progressions, impose the conditions $n_i\in P_i$ successively.
Write $T_i$ for the count below $\Lambda$ at budget $U$ after imposing
the first $i$ conditions, starting at index zero. Thus
$T_0=H_\Lambda(e^U)$ and $T_{m+1}=H_{S,\Lambda}(e^U)$.
Fix the quotient $\xi$ in \eqref{eq:finite-coeff-decomposition} and
all coefficients except $n_i$. In every nonempty such fibre counted
by $T_i$ the allowed values of $n_i$ form an interval
$\{0,\ldots,N\}$. Indeed, deleting copies of $\omega^i$ decreases
both the ordinal and its code and preserves the earlier conditions.
On this interval the number of values in $a_i+b_i\mathbb N_0$ is
$(N+1)/b_i+O_{a_i,b_i}(1)$, uniformly in $N$. Each nonempty fibre
contains its own point with $n_i=0$. Consequently
\[
 T_{i+1}=T_i/b_i+O_{a_i,b_i}(F_{i,0,\Lambda}(e^U)).
\]
Iteration and \eqref{eq:exact-coefficient-rate} prove
\eqref{eq:general-segment-limit}. Taking each $a_i$ to be the least
nonnegative residue gives the assertion for congruences.
\end{proof}

\begin{remark}[Transfer of the coefficient argument]\label{rem:coefficient-transfer}
In the range $\beta\ge\omega^{m+1}$ the proof uses only the
ordered-word representation by ordinary
Cantor summands, positive integer position-independent digit costs, the
finite-rank boundary ratio \eqref{eq:coefficient-boundary-ratio},
and a uniform shell ratio at a chosen width $\Delta_0$. In particular,
for any such code at a fixed outer start, if $\log U=o(\Delta_0)$ and $\Delta_0\le U$
and the enlarged-to-original count ratio at $\Delta_0$ is bounded
uniformly in the endpoint, the same injection, crossing and fibre
estimates give both single-slice proportions and joint progression
frequency errors
\begin{equation}\label{eq:coefficient-transfer}
 O\left(\frac{\log U}{\Delta_0}+\frac{\log U}{U}\right).
\end{equation}
Indeed the general form of Lemma~\ref{lem:coefficient-shift} permits
$J=\lfloor c\Delta_0/\log U\rfloor$ distinct shifts. Crossings occur
in at most one fixed higher-prefix block for each slice and shift;
stripping that prefix bounds the crossing count by the corresponding
rank-$i$ count. All the surviving shifts are disjoint, and the same
one-coordinate fibres then bound the progression error. The argument
is unchanged when all prime indices are shifted by a fixed $s$.
\end{remark}

\begin{remark}
Even for parity the error cannot in general be bounded by $O(1/U)$.
Take $m=0$, $\Lambda=\omega$, and the even values of $n_0$.
At $U=\log G(2k)$ the counted ordinals are $0,1,\ldots,2k$.
The discrepancy from $1/2$ is exactly $1/(2(2k+1))$, asymptotic to
$(\log U)/(2U)$ by Lemma~\ref{lem:fixed-start-finite-rank}.
\end{remark}

\begin{corollary}[The unrestricted coefficient law]\label{thm:coefficient-progressions}
For $\Lambda=\varepsilon_0$ and fixed positive $b_i$, the limiting
proportion of $S$ is $1/(b_0\cdots b_m)$. Prescribing an exact value
for even one of the coefficients makes the limiting proportion zero.
\end{corollary}
\begin{proof}
The first assertion is \eqref{eq:general-segment-limit} at $\varepsilon_0$.
Equation~\eqref{eq:exact-coefficient-rate} gives the second.
\end{proof}

\section{The endpoint formula below the coefficient block}\label{sec:segment-progressions}

\subsection{Finite-rank cylinders}

For $j\ge1$ and $t\in\mathbb N_0$ let
\[
  X_{j,t}:=\{\omega^j t+\eta:\eta<\omega^j\},
  \qquad
  X_{j,t}(x):=\#\{\alpha\in X_{j,t}:G(\alpha)\le x\}.
\]
\begin{lemma}[Finite-rank cylinders]
\label{lem:finite-rank-cylinders}
For every fixed $j\ge1$ and $t\ge0$ there is a constant
$\kappa_j>0$, independent of $t$, such that
\begin{equation}\label{eq:cylinder-asymptotic}
  X_{j,t}(x)\sim H_{\omega^j}(x)
  \sim \kappa_j L(x)^j.
\end{equation}
More precisely, for $U=\log x$,
\begin{equation}\label{eq:cylinder-rate}
 X_{j,t}(e^U)=H_{\omega^j}(e^U)
              \bigl(1+O_{j,t}(\log U/U)\bigr).
\end{equation}
Moreover, if $\rho<\omega^j$, then
\begin{equation}\label{eq:lower-rank-negligible}
  H_{\rho}(x)=o\bigl(H_{\omega^j}(x)\bigr).
\end{equation}
\end{lemma}

\begin{proof}
The $t$ initial copies of $\omega^j$ contribute a fixed factor
$c_{j,t}=(p_1\cdots p_t)^{l_j}$, where $c_{j,0}=1$. The remaining
tail starts at the prime $p_{t+1}$, so for every $x>0$ we have exactly
\[
 X_{j,t}(x)=H^{(t)}_{\omega^j}(x/c_{j,t}).
\]
Since $L(x/c_{j,t})\sim L(x)$, Lemma~\ref{lem:fixed-start-finite-rank}
gives \eqref{eq:cylinder-asymptotic} with the stated constant.
For the rate, consider a tail of length $r$ and unshifted weight at
most $U$. In each of its $j$ constant-exponent blocks, shifting the
prime positions by $t$ increases the weight by at most
$t l_i\log p_{r+t+1}$ for exponent $i<j$, by the same telescoping
estimate as \eqref{eq:block-shift-telescope}. Since $r\le U/\log 2$,
the total increase, including the fixed prefix weight $\log c_{j,t}$,
is at most $C_{j,t}\log U$ for large $U$. Shifting to later primes
and adding a prefix cannot decrease weight. Hence
\[
 H_{\omega^j}(\exp(U-C_{j,t}\log U))
 \le X_{j,t}(e^U)\le H_{\omega^j}(e^U).
\]
Apply Corollary~\ref{cor:finite-alphabet-shell} at the lower budget
with increment $C_{j,t}\log U$. This proves \eqref{eq:cylinder-rate}.

For $\rho<\omega^j$, Corollary~\ref{cor:finite-rank-endpoint} gives
$H_\rho(x)=O(1+L(x)^{j-1})=o(L(x)^j)$, including $\rho=0$.
\end{proof}

\begin{proposition}[Lower-coefficient equidistribution in a cylinder]
\label{prop:cylinder-equidistribution}
Fix $j\ge1$ and $t\ge0$.  For residues
$r_0,\ldots,r_{j-1}$ modulo positive integers
$b_0,\ldots,b_{j-1}$,
\begin{align}
 &\#\{\alpha\in X_{j,t}:G(\alpha)\le x,
       \ n_\ell(\alpha)\equiv r_\ell\pmod{b_\ell}
       \ (0\le\ell<j)\}
 \notag\\
 &\hspace{35mm}=
 \frac{X_{j,t}(x)}{b_0\cdots b_{j-1}}+o(X_{j,t}(x)).
 \label{eq:cylinder-equidistribution}
\end{align}
The same formula holds for progressions $a_\ell+b_\ell\mathbb N_0$.
In both cases the error is $O(X_{j,t}(x)\log U/U)$, where $U=\log x$
and the cylinder and progression parameters are fixed.
\end{proposition}

\begin{proof}
Put $U=\log x$ and fix $i<j$. Every word counted by $X_{j,t}(e^U)$
has length $r=O(U/\log U)$, since $r!\le G(\alpha)$. For the points
with $n_i=0$ only $j-1$ lower multiplicities can vary, and each is
at most $r$. Their number is therefore $O_j((U/\log U)^{j-1})$,
also when $j=1$. The upper coefficient is fixed throughout the
cylinder. Deleting any number of copies of a lower digit stays in
the cylinder, so each nonempty fibre in the coordinate $n_i$ again
has the form $\{0,\ldots,N\}$. Imposing the $j$ progression
conditions successively as in the proof of
Theorem~\ref{thm:segment-unconditional} gives absolute error
$O_{j,t,\mathbf a,\mathbf b}((U/\log U)^{j-1})$.
By \eqref{eq:cylinder-asymptotic}, the relative error is
$O_{j,t,\mathbf a,\mathbf b}(\log U/U)$. This includes the stated
congruence law by taking least nonnegative residues.
\end{proof}

\subsection{An exact formula below \texorpdfstring{$\omega^{m+1}$}{omega to the power m+1}}

\begin{theorem}[Arithmetic progressions on a finite-rank segment]
\label{thm:finite-segment-progressions}
Let $0<\Lambda<\omega^{m+1}$ and write its leading Cantor term as
\begin{equation}\label{eq:Gamma-leading-term}
  \Lambda=\omega^j c+\rho,
  \qquad 0\le j\le m,\quad c\ge1,\quad \rho<\omega^j.
\end{equation}
Then the relative limit exists and equals
\begin{equation}\label{eq:finite-segment-limit}
 \boxed{
  \lim_{x\to\infty}\frac{H_{S,\Lambda}(x)}{H_{\Lambda}(x)}
  =
  \left(\prod_{\ell=j+1}^{m}
       \mathbf 1_{\{0\in P_\ell\}}\right)
  \frac{\#\bigl(P_j\cap\{0,\ldots,c-1\}\bigr)}{c}
  \prod_{\ell=0}^{j-1}\frac1{b_\ell}. }
\end{equation}
For each fixed $\Lambda$ and fixed progression parameters the difference
between the ratio and the displayed limit is $O(\log U/U)$ as
$U=\log x\to\infty$. At a finite endpoint the equality is eventual.
Here empty products are interpreted as $1$, and
\begin{equation}\label{eq:accepted-leading-coefficients}
 \#\bigl(P_j\cap\{0,\ldots,c-1\}\bigr)
 =\max\left\{0,
  1+\left\lfloor\frac{c-1-a_j}{b_j}\right\rfloor\right\}.
\end{equation}
\end{theorem}

\begin{proof}
First suppose $j=0$.  Then $\Lambda=c$ is finite.  For all sufficiently
large $x$, every ordinal below $c$ is counted.  All coefficients above
$n_0$ are identically zero, and the limiting ratio is therefore the
finite proportion displayed in \eqref{eq:finite-segment-limit}.

Now let $j\ge1$.  The segment $[0,\Lambda)$ is the disjoint union of
\[
  X_{j,t}\quad(0\le t<c)
\]
and the terminal boundary piece
\[
  Y:=\{\omega^jc+\eta:\eta<\rho\}.
\]
By \eqref{eq:cylinder-rate}, for $U=\log x$,
\[
 X_{j,t}(x)=H_{\omega^j}(x)\bigl(1+O_{j,c}(\log U/U)\bigr)
 \qquad(0\le t<c).
\]
For $\eta<\rho<\omega^j$ the Cantor word of $\omega^jc+\eta$ is the
concatenation of the $c$ copies of $\omega^j$ and the word of $\eta$.
Deleting that prefix shifts each surviving exponent to a smaller prime
position. This injects $Y$ into $[0,\rho)$ with $G(\eta)\le G(\omega^jc+\eta)$.  Hence
\[
  \#\{\alpha\in Y:G(\alpha)\le x\}
  \le H_{\rho}(x)=O_\rho(1+L(x)^{j-1})
  =O_\rho\left(H_{\omega^j}(x)\frac{\log U}{U}\right).
\]
Consequently
\begin{equation}\label{eq:Gamma-denominator-asymptotic}
 H_{\Lambda}(x)=H_{\omega^j}(x)
            \left(c+O_\Lambda(\log U/U)\right).
\end{equation}

For every ordinal below $\Lambda$, the coefficients $n_\ell$ with
$\ell>j$ are zero.  Thus the numerator is zero unless $0\in P_\ell$ for every $\ell>j$.
Assume these conditions hold.  A principal cylinder $X_{j,t}$
contributes precisely when $t\in P_j$, and then
Proposition~\ref{prop:cylinder-equidistribution} gives
\[
  \#\{\alpha\in X_{j,t}\cap S:G(\alpha)\le x\}
  =\frac{H_{\omega^j}(x)}{b_0\cdots b_{j-1}}
   +O\left(H_{\omega^j}(x)\frac{\log U}{U}\right),
\]
where we used its quantitative estimate and \eqref{eq:cylinder-rate}.
Summing over the accepted values $0\le t<c$, bounding the terminal
piece by the preceding boundary estimate, and dividing by
\eqref{eq:Gamma-denominator-asymptotic} proves the limit and the
claimed rate. The constants depend on the fixed endpoint and
progressions, not on $U$.
\end{proof}

\begin{remark}[Why the unrestricted value can fail]
\label{rem:segment-endpoint-obstruction}
The endpoint may force some coefficients to be bounded or fixed.  For
example, below $\Lambda=\omega$ every coefficient $n_\ell$ with
$\ell\ge1$ is zero.  If the prescribed progression for one of these
coefficients does not contain zero, the relative density is zero.

For a positive limiting density, take $m=2$, require all three coefficients to be
even and let $\Lambda=\omega^2\cdot3+\omega\cdot11$. The three
cylinders at leading coefficients $0,1,2$ have equal asymptotic
weight. Two qualify, and in each the lower coefficients are both even
with limiting probability $1/4$. The terminal slice contributes
$O(L(x))$ against a denominator of order $L(x)^2$. Thus the limit in
\eqref{eq:finite-segment-limit} is $(2/3)(1/4)=1/6$. The unrestricted
limit for these progressions is $1/8$.
\end{remark}

\begin{remark}\label{rem:moving-small-endpoint}
Convergence to the pointwise formula \eqref{eq:finite-segment-limit}
can fail to be uniform below $\omega^{m+1}$. Take $m=1$, prescribe
$n_1$ even and leave $n_0$ unrestricted. For every fixed finite $N$
the formula gives density $1$ below $\omega+N$. Now let
$N(U)=1+\lceil U/\log 2\rceil$. At budget $U$ every counted word
has at most $U/\log 2$ letters. Hence below $\omega+N(U)$ the cutoff
counts both full cylinders $X_{1,0}$ and $X_{1,1}$ at that budget.
Only the first is accepted. Their equal asymptotic weights give
density tending to $1/2$ along these moving endpoints.
\end{remark}

\section{Growth at finite tower heights and quantitative tail estimates}\label{sec:input}

We give independent growth and smoothing estimates for finite-exponent
words and for their complements. The growth calculation will also
determine the transition constants in Section~\ref{sec:transition-windows}.

For $s\ge0$ and $0<\beta\le\omega^\omega$, let $T_{s,\beta}(v)$ count
words $m_1\ge\cdots\ge m_r\ge0$ of finite exponents satisfying
\[
  \omega^{m_1}+\cdots+\omega^{m_r}<\beta,
  \qquad \sum_{i=1}^{r} l_{m_i}\log p_{s+i}\le v .
\]
Thus $T_{s,\beta}(v)=H^{(s)}_\beta(e^v)$. The empty word has weight zero. Write $T_s=T_{s,\omega^\omega}$, so
$T_0(v)=\Hht_2(e^v)$. The prime positions shift with $s$, while
the digit costs $l_m=\code(m)$ are the same at every start.

\subsection{Two elementary asymptotic equivalents}

\paragraph{Finite-exponent words.}
The same counting argument will also be needed for the paired code.
We state it once in terms of the digit costs.
\begin{lemma}[Growth from finite-exponent costs]\label{lem:finite-exponent-growth}
Suppose the alphabet consists of $\omega^i$, $i<\omega$, with
positive integer costs $q_i$ such that $\log q_i\sim\zeta i\log i$
for a fixed $\zeta>0$. Let $B_s(U)$ count the full decreasing-word
alphabet at logarithmic budget $U$ and fixed outer start $s$. Then
\[
 \log B_s(U)\sim\frac{1}{2\zeta}\frac{(\log U)^2}{\log_2 U}.
\]
\end{lemma}
\begin{proof}
Put $a_i=\log q_i$, $J(t)=\#\{i:a_i\le t\}$. For
$0<\epsilon<\zeta$ the increasing functions
$(\zeta\pm\epsilon)i\log i$ bound $a_i$ on either side for all
sufficiently large $i$. Invert these two bounds and let
$\epsilon\downarrow0$. The finitely many exceptions change the
count by $O_\epsilon(1)$ and no ordering of the costs is needed.
Thus $J(t)\sim t/(\zeta\log t)$ and
\[
 D(L):=\sum_i(L-a_i)_+=\int_0^L J(t)\,dt
       \sim\frac{L^2}{2\zeta\log L}.
\]
With $L=\log U$ and $L'=L-\log(\log 2)$, each multiplicity is at most
$\lfloor U/(q_i\log 2)\rfloor$. The logarithm of the number of possible
vectors is at most $D(L')+J(L')\log 2$. For the reverse estimate take
all multiplicities independently up to
$\lfloor U/(C(J(L)+1)Lq_i)\rfloor$ when $a_i\le L$, and zero otherwise.
The sum of digit costs and the length are each at most $U/(CL)$.
At fixed $s$ the largest positional prime has logarithm $O_s(L)$,
so for a sufficiently large $C$ all these words have weight at most $U$.
Their logarithmic count is at least
$D(L-\log(C(J(L)+1)L))$ because
$\log(1+\lfloor y\rfloor)\ge(\log y)_+$ for $y>0$.
Both shifts are $o(L)$, giving the result.
\end{proof}

In the classical case $q_i=l_i$ and $\log l_i\sim i\log i$ by the
prime bounds. The upper bound for $\log l_i$ differs from
$\sum_{k\le i}\log(k+1)$ by at most $O(i\log\log(i+2))$.
Lemma~\ref{lem:finite-exponent-growth} with $\zeta=1$ gives
\begin{equation}\label{eq:H2-weak}
  \log \Hht_2(e^U)\sim\frac{(\log U)^2}{2\log_2 U}.
\end{equation}
In particular
\begin{equation}\label{eq:H2-subpower}
  \Hht_2(x)=x^{o(1)}.
\end{equation}

\paragraph{Height-three blocks.}
For $h\in\{3,4,\ldots\}\cup\{\infty\}$ put $\tau_h=\omega_{h-1}$
at finite height and $\tau_\infty=\varepsilon_0$. An
$\omega$-block at height $h$ is a word $b_1\ge\cdots\ge b_r$
of exponents in $[\omega,\tau_h)$. Let $Q^{\omega}_{h,s}(U)$ count
these words of weight $\sum_{i=1}^r\code(b_i)\log p_{s+i}\le U$,
including the empty word. The least letter here is the exponent
$\omega$, of cost $\code(\omega)=4$.

For all sufficiently large $U$ put
\begin{equation}\label{eq:hdef}
  \chi(U)=\frac{(\log_2 U)^2}{\log_3 U}.
\end{equation}
At height three the number of available letters of cost at most $t$ is
$M_3(t)=\Hht_2(t)-\Hht_1(t)$. The bound $l_m\ge2^m$ gives
$\Hht_1(t)=O(\log t)$, hence $M_3(t)\sim\Hht_2(t)$ by
\eqref{eq:H2-weak}. In particular
$\log M_3(t)\sim\chi(U)/2$ for both $t=\sqrt U$ and $t=U/(\log 2)$.
A word of weight at most $U$ has length at most $U/(\log 2)$ and
uses only letters of cost at most $U/(\log 2)$. Counting the
multiplicities of these letters yields
\[
  \log Q^{\omega}_{3,s}(U)\ll M_3(U/(\log 2))\log U .
\]
For the converse, sort any subset of the $M_3(\sqrt U)$ letters of
cost at most $\sqrt U$ in decreasing ordinal order. Even the full set
has weight at most
$\sqrt U\,M_3(\sqrt U)\log p_{s+M_3(\sqrt U)}<U$ for large $U$
at each fixed $s$, by \eqref{eq:H2-subpower} and \eqref{eq:prime-bound}.
All $2^{M_3(\sqrt U)}$ subsets give different words. Since
$\log_2 U=o(\chi(U))$, the bounds give, at each fixed $s$,
\begin{equation}\label{eq:Q-growth}
 \log_2 Q^{\omega}_{3,s}(U)\sim\tfrac12\chi(U).
\end{equation}

The Cantor exponents of every ordinal below $\omega_3$ split uniquely
into an initial $\omega$-block $B$ and a finite-exponent tail.
The latter has start $|B|$ and at most $T_0(U)$ choices. The empty
tail is always available for blocks of weight at most $U$. Thus
\[
 Q^{\omega}_{3,0}(U)\le\Hht_3(e^U)
          \le Q^{\omega}_{3,0}(U)\Hht_2(e^U).
\]
Equations \eqref{eq:H2-weak} and \eqref{eq:Q-growth} give
$\log \Hht_2(e^U)=o(\log Q^{\omega}_{3,0}(U))$ and therefore
\begin{equation}\label{eq:A-growth}
 \log_2\Hht_3(e^U)\sim\tfrac12\chi(U).
\end{equation}
In terms of $x$ the two equivalents are
\begin{align}
  \log \Hht_2(x)&\sim\frac{(\log_2 x)^2}{2\log_3 x},
  \label{eq:apal-h2}\\
  \log_2 \Hht_3(x)&\sim\frac{(\log_3 x)^2}{2\log_4 x}.
  \label{eq:apal-h3}
\end{align}
\subsection{Finite towers with an arbitrary finite parameter}
\label{sec:finite-tower-weak}

Put $\omega_0(k)=k$ and $\omega_{h+1}(k)=\omega^{\omega_h(k)}$.
Thus $\omega_h(1)=\omega_h$ for $h\ge1$. Write
\[
 c_h^k(x)=H_{\omega_h(k)}(x),\qquad
 l_0=1,\quad l_j=\prod_{i=1}^j p_i,\qquad
 C_k=\frac{\kappa_k}{k+1}
     =\frac{1}{(k+1)!\prod_{j=0}^{k-1}l_j}.
\]
The following direct count gives the constants in the finite-height
equivalents of \cite[Theorem~3, (4), (6), (8)]{Weiermann2009}.
Our subscript on $C_k$ denotes the parameter $k$. The constant
in (6) and (8) of that paper is denoted there by $C_4$.

\begin{theorem}[Classical finite towers]\label{thm:finite-tower-weak}
For fixed positive integers $k,h$, as $x\to\infty$,
\begin{align}
 c_1^k(x)&\sim\kappa_k\left(\frac{\log x}{\log_2 x}\right)^k,
       \label{eq:tower-base}\\
 \log_{h-1} c_h^k(x)&\sim
 C_k\,\frac{(\log_h x)^{k+1}}{(\log_{h+1}x)^k}
                    \qquad(h\ge2).\label{eq:tower-weak}
\end{align}
In particular $C_1=1/2$, $C_2=1/12$, $C_3=1/288$ and
$C_4=1/43200$.
\end{theorem}
\begin{proof}
Equation~\eqref{eq:tower-base} is
Lemma~\ref{lem:fixed-start-finite-rank} at start zero. At height two
the letters are $\omega^\gamma$ with $\gamma<\omega^k$, of costs
$a=G(\gamma)$. Their counting function is $M(t)=c_1^k(t)$.
For $V\ge1$ put
\[
 I(V)=\sum_{a\le V}\log(V/a)=\int_1^V M(t)\,\frac{dt}{t}
 \sim C_k\frac{(\log V)^{k+1}}{(\log_2 V)^k}.
\]
Indeed, substitute $z=\log t$ and differentiate
$z^{k+1}/((k+1)(\log z)^k)$. The atom at cost one contributes
$\log V$ to both the sum and the integral.

Write $U=\log x$. For $V_+=U/\log 2$ each multiplicity is at most
$\lfloor V_+/a\rfloor$. Conversely, for a sufficiently large
constant $B$ put $V_-=U/(B M(U)\log U)$. Taking multiplicities
independently up to $\lfloor V_-/a\rfloor$ for $a\le V_-$ and zero
otherwise gives a sum of costs at most $U/(B\log U)$. This also
bounds the length, so $\log p_{\lceil U\rceil}\le B\log U$
makes every resulting word affordable. Since the multiplicities
determine the word in ordinal order,
\begin{equation}\label{eq:tower-box}
 I(V_-)\le\log c_2^k(e^U)\le I(V_+)+(\log 2) M(V_+).
\end{equation}
Both $\log V_\pm\sim\log U$ and $M(V_+)=o(I(V_+))$ follow from
\eqref{eq:tower-base}. This proves \eqref{eq:tower-weak} at height
two without requiring that costs increase with ordinal order.

For $h\ge3$ put $M(t)=c_{h-1}^k(t)$. By
Lemma~\ref{lem:H-subpower}, $M(t)\le H(t)=t^{o(1)}$.
Even the word using every digit of cost at most $\sqrt U$ once
has weight at most $\sqrt U\,M(\sqrt U)\log p_{M(\sqrt U)}<U$
eventually. Sorting arbitrary subsets gives the lower bound in
\[
 2^{M(\sqrt U)}\le c_h^k(e^U)\le
 (1+U/\log 2)^{M(U/\log 2)} .
\]
The second logarithm gives
\[
 \log M(\sqrt U)+\log(\log 2)\le\log_2 c_h^k(e^U)
 \le\log M(U/\log 2)+O(\log_2 U).
\]
Absorb the additive errors \emph{at this stage}. Indeed
$M(t)\ge c_2^k(t)$, so $\log M(\sqrt U)/\log_2 U\to\infty$
by the height-two formula. Now take $h-3$ more logarithms, none
when $h=3$. The two bounding expressions are asymptotic to
$\log_{h-2}c_{h-1}^k(t)$ at the respective arguments
$t=\sqrt U,U/\log 2$. For both arguments,
$\log_j t\sim\log_j U$ for $j\ge2$ fixed. In particular
$\log_2\sqrt U=\log_2 U-\log 2$.
The induction hypothesis therefore gives the same equivalent
at both ends, with the same $C_k$, as required.
\end{proof}

The cases $k=1$ and $h=2,3$ give \eqref{eq:apal-h2}
and \eqref{eq:apal-h3}. Exponentiating \eqref{eq:tower-weak}
does not preserve the relative error. At heights $h\ge3$ even
an equivalent for $\log c_h^k(x)$ would require more information.
Section~\ref{sec:tower-strong} obtains relative equivalents by a
separate argument.

\subsection{Smoothing with a shifted start and an ordinal cutoff}\label{sec:started}

Here we give a direct proof using the decomposition into a positive
head and a terminal run of zeros. It works in the original budget
$v$ and displays the dependence on the starting position explicitly.
The general estimates of Section~\ref{sec:common-blocks} already
suffice for the logical applications.

\begin{theorem}[Growing-window smoothing]\label{thm:started-growing}
There are absolute constants $v_0$ and $C$ such that the following holds
for every $s\ge0$ and $0<\beta\le\omega^\omega$. Suppose that
$v\ge v_0$, $1\le\Delta\le\sqrt v$, and
$C\Delta L/\sqrt v\le 1/2$, where $L=\log(s+v+\Delta+2)$. Then
\begin{equation}\label{eq:started-growing}
  0\le T_{s,\beta}(v+\Delta)-T_{s,\beta}(v)
  \le C\frac{\Delta L}{\sqrt v}\,T_{s,\beta}(v).
\end{equation}
\end{theorem}

\begin{proof}
Write $P_{s,\beta}$ for the corresponding count of words whose
entries are all positive, including the empty word. Every word has a
unique positive head followed by a run of zeros. For a fixed head the
successive weights differ by at least $\log 2$, so an interval of
width $\Delta\ge1$ admits $O(\Delta)$ run lengths.

Put $b=\sqrt v$ and call a head deep if its weight is at most $v-b$.
Only consider deep heads having an admissible extension in
$(v,v+\Delta]$. For every integer $0\le q\le\kappa b/L$, appending
$q$ zeros to such a head costs at most $b$, for a sufficiently small
absolute $\kappa$. Indeed, both the head length and $q$ are $O(v)$,
so \eqref{eq:prime-bound} bounds each added logarithmic prime weight
by $O(L)$. These extensions are shorter than the admissible extension
of weight above $v$. Removing final zeros decreases the ordinal, so
all of them are below $\beta$. Their number is
$1+\lfloor\kappa b/L\rfloor\ge\kappa b/L$, even when $b/L<1$.
Distinct heads give disjoint sets of extensions. Their total
contribution to the shell is consequently at most
\begin{equation}\label{eq:grow-deep}
 C\frac{\Delta L}{b}\,T_{s,\beta}(v).
\end{equation}

For the shallow heads we first show that for $w$ sufficiently large
and $1\le\Delta\le w/2$,
\begin{equation}\label{eq:grow-transfer}
 P_{s,\beta}(w+\Delta)-P_{s,\beta}(w)
 \le C\frac{\Delta\log(s+w+\Delta+2)}{w}\,T_{s,\beta}(w).
\end{equation}
Decompose a nonempty positive word into its entries at least $2$
and a run of ones. For each such initial word admitting a completion
in $(w,w+\Delta]$ below $\beta$, choose the shortest admissible
completion there. The interval contains $O(\Delta)$ possible
completions, by spacing of consecutive weights. The chosen completion
has weight at most $3w/2$. Append another $q$ ones, temporarily
ignoring the endpoint, for every
$0\le q\le\kappa' w/\log(s+w+\Delta+2)$. A sufficiently small
absolute $\kappa'>0$ keeps all resulting weights at most $2w$ by
\eqref{eq:prime-bound}, since an added one has digit cost $2$.
There are at least $1+\lfloor\kappa' w/\log(s+w+\Delta+2)\rfloor$
choices, including $q=0$. Now subtract $1$ from every exponent of
each extended word. This at least halves the weight, since
$l_j/l_{j-1}=p_j\ge2$ for $j\ge1$. Its leading exponent is strictly
smaller than the leading exponent of the chosen nonempty completion.
The new ordinal is therefore below that completion, hence below $\beta$.
Adding $1$ back recovers the extended word; its entries at least $2$
identify the initial word, and its length identifies $q$ relative
to the chosen completion. This proves \eqref{eq:grow-transfer} with
absolute constants, including when $w/\log(s+w+\Delta+2)<1$.

Partition $(v-b,v+\Delta]$ into $O(b/\Delta+1)$ intervals of
width at most $\Delta$. At each left endpoint $w$, use the full
width $\Delta$ in \eqref{eq:grow-transfer}. For sufficiently large
$v$, $v/2\le w\le v+\Delta$, $\Delta\le w/2$, and
$\log(s+w+\Delta+2)\ll L$. Monotonicity then bounds the number
of shallow admissible heads by
\[
 C\frac{(b+\Delta)L}{v}\,T_{s,\beta}(v+\Delta).
\]
The head of an admissible word is itself admissible. Each head admits
$O(\Delta)$ terminal zero-run lengths in the shell. Combining this
with \eqref{eq:grow-deep}, writing $D=T_{s,\beta}(v+\Delta)-T_{s,\beta}(v)$,
and using $\Delta\le b=\sqrt v$, gives
\[
 D\le C_1\frac{\Delta L}{\sqrt v}
             \bigl(2T_{s,\beta}(v)+D\bigr).
\]
Enlarging the absolute constant in the theorem absorbs the last term.
\end{proof}

\begin{corollary}[Fixed-window started-tail smoothing]\label{thm:started}
For every $c>0$ there are constants $v_c,C_c$ depending only on $c$
such that, simultaneously for $s\ge0$ and $0<\beta\le\omega^\omega$,
if $v\ge v_c$ and $C_c\log(s+v+2)/\sqrt v\le 1/2$, then
\begin{equation}\label{eq:started-bound}
  0\le T_{s,\beta}(v+c)-T_{s,\beta}(v)
  \le C_c\frac{\log(s+v+2)}{\sqrt v}\,T_{s,\beta}(v).
\end{equation}
In particular the ratio tends to one uniformly in the endpoint and
along starts with $\log(s+v+2)=o(\sqrt v)$. The case
$\beta=\omega^\omega$ gives both smoothing estimates for the full tail
$T_s$.
\end{corollary}

\begin{proof}
Apply Theorem~\ref{thm:started-growing} with $\Delta=\max(1,c)$
and use monotonicity and $\log(s+v+\Delta+2)\ll_c\log(s+v+2)$.
\end{proof}

\subsection{Blocks omitting the least infinite exponent}

\begin{corollary}[Frequency of omission at tower heights]\label{thm:deletion-h}
Fix a start $s\ge0$. Let $C^{\omega}_{h,s}(U)$ count the words in
$Q^{\omega}_{h,s}(U)$ omitting the exponent $\omega$. Then
\[
 \frac{C^{\omega}_{h,s}(U)}{Q^{\omega}_{h,s}(U)}=U^{-1+o(1)}
 \qquad(h\in\{3,4,\ldots\}\cup\{\infty\}),
\]
with the $o(1)$ uniform in $h$.
\end{corollary}

\begin{proof}
Use the ambient alphabet $[\omega,\varepsilon_0)$ with digit costs
$G(\delta)$ and least letter $\omega$ of cost $4$. Its counting
function is bounded by $H(t)=t^{o(1)}$ by Lemma~\ref{lem:H-subpower}.
Each height restriction $\delta<\tau_h$ selects an initial segment
of all weakly decreasing words. A nonempty word satisfies the restriction
exactly when its first exponent is $<\tau_h$. Appending $\omega$
preserves every height restriction. Corollary~\ref{cor:core-frequency}
therefore applies simultaneously to all these segments.
\end{proof}

\section{Blocks of infinite exponents below a finite power of
\texorpdfstring{$\omega$}{omega}}\label{sec:thin-alphabets}

This section records an independent asymptotic equivalent for thin
infinite alphabets; the abstract shell proof does not require it.

Fix $\omega<\gamma<\omega^\omega$. Let
$\mathcal A_\gamma=\{\delta:\omega\le\delta<\gamma\}$ and
$n_\gamma(y)=\#\{\delta\in\mathcal A_\gamma:G(\delta)\le y\}$.
For fixed $s\ge0$, let $Q_{\gamma,s}(U)$ count all non-increasing words
$\delta_1,\ldots,\delta_r$ on $\mathcal A_\gamma$ with
$\sum_{i=1}^r G(\delta_i)\log p_{s+i}\le U$, including the empty word.
Only infinite exponents occur in these blocks. The bounds
\eqref{eq:prime-bound} show that
$D_s:=\sup_{i\ge1}\log p_{s+i}/\log p_i<\infty$ for fixed $s$.
Termwise comparison of the weights thus gives
$Q_{\gamma,0}(U/D_s)\le Q_{\gamma,s}(U)\le Q_{\gamma,0}(U)$.

\begin{proposition}[Digit counts and block growth]\label{lem:alphabet}
Suppose $\mathcal A_\gamma$ is infinite and write
$\gamma=\omega^dc+\rho$ with $1\le d<\omega$, $c\ge1$ and
$\rho<\omega^d$. Set
\[
 a_\gamma=
 \begin{cases}
 (c-1)\kappa_1,&d=1,\\
 c\kappa_d,&d\ge2.
 \end{cases}
\]
Then $a_\gamma>0$ and, for every fixed start $s$,
\begin{align}
 n_\gamma(y)&\sim a_\gamma\left(\frac{\log y}{\log\log y}\right)^d,
       \label{eq:thin-digit-count}\\
 \log Q_{\gamma,s}(U)&\sim
 \frac{a_\gamma}{d+1}\frac{(\log U)^{d+1}}{(\log\log U)^d}.
       \label{eq:thin-block-count}
\end{align}
\end{proposition}

\begin{proof}
Exactly $H_\omega(y)$ of the ordinals below $\gamma$ with code at
most $y$ are finite. Corollary~\ref{cor:finite-rank-endpoint} applied
to $n_\gamma(y)=H_\gamma(y)-H_\omega(y)$ therefore gives
\eqref{eq:thin-digit-count}. When $d=1$, the hypothesis that
$[\omega,\gamma)$ is infinite forces $c\ge2$. For instance,
$\gamma=\omega\cdot2$ has one full cylinder of infinite digits, since
its first cylinder consists entirely of finite ordinals.

Write $a=G(\delta)$ for a digit cost and, for $V\ge1$, put
\[
 I(V)=\sum_{a\le V}\log(V/a)=\int_1^V n_\gamma(t)\,\frac{dt}{t}.
\]
Each sum and product below ranges over the available digits. By
\eqref{eq:thin-digit-count}, substitution of $z=\log t$ and
differentiation of $z^{d+1}/((d+1)(\log z)^d)$ give
\[
 I(V)\sim\frac{a_\gamma}{d+1}
          \frac{(\log V)^{d+1}}{(\log\log V)^d}.
\]
For the upper bound put $V_+=U/\log 2$. Each digit of a counted
word has $a\le V_+$ and multiplicity at most $\lfloor V_+/a\rfloor$.
The multiplicities determine the sorted word, so
\[
 \log Q_{\gamma,s}(U)
 \le \sum_{a\le V_+}\log(1+\lfloor V_+/a\rfloor)
 \le I(V_+)+(\log 2)n_\gamma(V_+).
\]

For the lower bound choose $C>0$ so that
$\log p_{s+\lceil U\rceil}\le C\log U$ for all large $U$, and set
$V_-=U/(C n_\gamma(U)\log U)$. Independently choose, for every
$a\le V_-$, a multiplicity between $0$ and $\lfloor V_-/a\rfloor$.
The sum of digit costs with multiplicities is at most
$n_\gamma(U)V_-$. Since each cost is at least one, this also bounds the
length by $U$ eventually. The weight of the resulting sorted word is
at most $C\log U\,n_\gamma(U)V_-=U$. Thus
\[
 \log Q_{\gamma,s}(U)\ge
 \sum_{a\le V_-}\log(1+\lfloor V_-/a\rfloor)\ge I(V_-).
\]
Now $\log V_\pm\sim\log U$ by \eqref{eq:thin-digit-count}, and
$n_\gamma(V_+)=o(I(V_+))$. The two bounds give \eqref{eq:thin-block-count}.
\end{proof}

\section{A paired Veblen code below \texorpdfstring{$\Gamma_0$}{Gamma0}}
\label{sec:gamma0}

Sch\"utte's fixed-point-free Veblen function $\psi$ gives a unique pair of
arguments for every nonzero additively indecomposable ordinal below $\Gamma_0$
\cite[Chap.~V]{Schutte1977}. Friedman and Weiermann identify this convention in the paragraph immediately preceding
Lemma~6.4 \cite[p.~13]{FriedmanWeiermann2023}. We encode the argument pairs by the
translated Cantor bijection on positive integers and the positions of
their summands by prime powers. The resulting shell estimate holds
uniformly over every nonempty initial segment below or at $\Gamma_0$
for each fixed outer prime shift. The canonical paired code agrees
with the classical code on finite ordinals (in particular
$G(1)=G_\psi(1)=2$), but not on all ordinals below $\varepsilon_0$:
$G(\omega)=4$ and $G_\psi(\omega)=8$.

\subsection{The coding}

Recall that $\varphi_0(b)=\omega^b$ and, for $a>0$, $\varphi_a$ enumerates
in increasing order the common fixed points of the $\varphi_i$ with
$i<a$.  The ordinal $\Gamma_0$ is the least positive fixed point of
$a\mapsto\varphi_a(0)$; it is closed under addition and the ordinary
binary Veblen function.  In particular $a<\varphi_a(0)$ for $a<\Gamma_0$.
For $a,b<\Gamma_0$, write uniquely $b=\lambda+n$, where $n<\omega$ and
$\lambda$ is zero or a nonzero limit ordinal.  Set
\begin{equation}\label{eq:psi-definition}
  \psi_a(b):=
  \begin{cases}
    \varphi_a(b+1),&\text{if }\varphi_a(\lambda)=\lambda,\\
    \varphi_a(b),&\text{otherwise}.
  \end{cases}
\end{equation}
The function denoted here by $\psi_a$ is the fixed-point-free function
in \cite[Appendix~A, before Proposition~A.1]{AraiFDWW2020}.

\paragraph{Normal form.}
For each $a<\Gamma_0$ the map $b\mapsto\psi_a(b)$ is strictly
increasing, and its range is exactly the range of $\varphi_a$ below
$\Gamma_0$ with the fixed points of $\varphi_a$ removed. Each ordinary Veblen function $\varphi_a$ is normal. The modified functions can be discontinuous, as
$\sup_{b<\varepsilon_0}\psi_0(b)=\varepsilon_0<\psi_0(\varepsilon_0)$
illustrates.
Indeed, every fixed point of $\varphi_a$ is a nonzero limit ordinal:
its values are nonzero additively indecomposable ordinals, and neither
$0$ nor $1$ is a fixed point.  On the finite successor tail
$\lambda+\mathbb N_0$, the map taking the modified argument to the
ordinary argument is the identity if $\lambda$ is not fixed, and is
$n\mapsto n+1$ if $\lambda$ is fixed.  Each of these maps is strictly
increasing, and between distinct tails the ordinal order is preserved.
Thus this change of arguments omits precisely the fixed arguments.
If $\varphi_a(t)$ is a fixed point of $\varphi_a$, injectivity of
$\varphi_a$ implies $t=\varphi_a(t)$; hence omitting fixed arguments
is equivalent to omitting fixed values.  Normality of $\varphi_a$ implies $\varphi_a(t)\ge t$ for every $t$;
strict inequality holds at each of the retained arguments.  It follows
that
\begin{equation}\label{eq:psi-subterm}
  \max\{a,b\}<\psi_a(b)<\Gamma_0 .
\end{equation}
The first inequality for the index uses
$\varphi_a(0)>a$, and the second follows from closure of $\Gamma_0$
and $b+1<\Gamma_0$.

If $a<a'$, every value of $\psi_{a'}$ is a fixed point of $\varphi_a$,
whereas no value of $\psi_a$ is such a fixed point.  Hence the ranges
of the modified functions at distinct indices are disjoint.
To see that these ranges exhaust the nonzero additively indecomposable
ordinals below $\Gamma_0$, fix such an ordinal $\gamma$.  The set of
indices $a$ for which $\gamma$ lies in the range of $\varphi_a$ contains
$0$, is an initial segment, and is closed at nonzero limit indices by
the common-fixed-point definition.  It is bounded strictly below
$\gamma$, in the sense that all its elements are $<\gamma$, since
$\varphi_a(0)>a$.  This set has a greatest element: if it had no
maximum, its supremum would be a nonzero limit index at most $\gamma$,
and closure would put that supremum in the set.  At its greatest
index $a$, the ordinal $\gamma$ is not fixed by $\varphi_a$, for
otherwise it would belong to the range of $\varphi_{a+1}$.
The range description just proved therefore gives $\gamma=\psi_a(b)$
for a unique $b<\Gamma_0$.  Disjointness and strict monotonicity prove
joint uniqueness.  Notice also that $\psi_a(0)=\varphi_a(0)$.

Consequently every $\alpha<\Gamma_0$ has a unique representation
\[
  \alpha=\gamma_1+\cdots+\gamma_n,
  \qquad \gamma_1\ge\cdots\ge\gamma_n,
  \qquad \gamma_i=\psi_{a_i}(b_i),
\]
where the nonzero additively indecomposable summands are in descending
order and their two arguments are strictly smaller than the summands.
The empty sum represents $0$.  No further normal-form side condition
is needed.

\paragraph{The canonical positive-integer Cantor bijection.}
Write $\mathbb N_0=\{0,1,2,\ldots\}$, $\mathbb N_{\ge1}=\{1,2,\ldots\}$
and $T_w=w(w+1)/2$. The usual nonnegative Cantor bijection is
$\pi(a,b)=T_{a+b}+b$ on $\mathbb N_0^2$. The ordinal code starts at
$G_\psi(0)=1$, however, so its recursive arguments are positive.
We therefore use, throughout the canonical paired code, the bijection
\begin{equation}\label{eq:positive-pairing}
 \boxed{\displaystyle
 \pi_+:\mathbb N_{\ge1}^2\longrightarrow\mathbb N_{\ge1},\qquad
 \pi_+(u,v)=1+\pi(u-1,v-1)=\binom{u+v-1}{2}+v.}
\end{equation}
On the diagonal $u+v=w+2$ ($w\in\mathbb N_0$) its values run once
through $T_w+1,\ldots,T_{w+1}$. These consecutive intervals partition
$\mathbb N_{\ge1}$. Given $k\ge1$, find the unique $w\ge0$ with
$T_w<k\le T_{w+1}$; the inverse is
$v=k-T_w$, $u=w+2-v$. In particular $\pi_+(1,1)=1$ and
$\pi_+(u,v)\ge\max\{u,v\}$, since $T_w+1\ge w+1$.
We reserve $\pi$ (without the subscript) for the nonnegative Cantor
polynomial, whose positive restriction is only injective.

Set $G_\psi(0)=1$ and define by recursion on $\alpha>0$
\begin{equation}\label{eq:gcode}
  c(\psi_a(b)):=\pi_+\bigl(G_\psi(a),G_\psi(b)\bigr),
  \qquad
  G_\psi(\alpha):=\prod_{i=1}^{n}p_i^{\,c(\gamma_i)}.
\end{equation}
The strict subterm property \eqref{eq:psi-subterm} justifies this
recursion, including when $\alpha$ is itself indecomposable.  The digit code $c(\gamma)$ records its pair of arguments. Its value as a one-term ordinal is coded by
$G_\psi(\gamma)=2^{c(\gamma)}$.
For a nonnegative integer $s$ and an endpoint $0<\beta\le\Gamma_0$,
define
\begin{equation}\label{eq:gweight}
  G_{\psi,s}(\alpha)=\prod_{i=1}^{n}p_{s+i}^{\,c(\gamma_i)},\qquad
  H^{\psi,(s)}_\beta(x)=\#\{\alpha<\beta:G_{\psi,s}(\alpha)\le x\}.
\end{equation}
Only the outer prime positions are shifted. Each $c(\gamma_i)$ uses the
unshifted argument codes in \eqref{eq:gcode}. We write
$H^\psi_\beta=H^{\psi,(0)}_\beta$ and
$\weight(\alpha)=\log G_\psi(\alpha)$.

\begin{theorem}[Injectivity of the fixed-point-free Veblen G\"odel code]
\label{thm:g-injective}
The recursively defined map $G_\psi:[0,\Gamma_0)\to\mathbb N_{\ge1}$ is
injective.  The associated digit-code map $c$ on nonzero additively
indecomposable ordinals is injective as well.
\end{theorem}

\begin{proof}
We argue by transfinite induction on $\max\{\xi,\eta\}$.  Suppose
$G_\psi(\xi)=G_\psi(\eta)$.  Since $G_\psi(0)=1$ and every nonzero code is divisible by
$2$, either both ordinals are zero or both are nonzero.  In the latter
case write
\[
  \xi=\gamma_1+\cdots+\gamma_n,
  \qquad
  \eta=\delta_1+\cdots+\delta_m
\]
in decreasing fixed-point-free Veblen normal form, writing
$\gamma=\psi_{a_\gamma}(b_\gamma)$ for every principal term.
Unique prime factorisation in
\eqref{eq:gcode} gives
\[
  n=m,
  \qquad
  c(\gamma_i)=c(\delta_i)
  \quad(1\le i\le n).
\]
The pairing function is injective, and hence
\[
  G_\psi(a_{\gamma_i})=G_\psi(a_{\delta_i}),
  \qquad
  G_\psi(b_{\gamma_i})=G_\psi(b_{\delta_i}).
\]
By \eqref{eq:psi-subterm}, both arguments of each principal term are
strictly below that term, hence strictly below $\max\{\xi,\eta\}$.  The
induction hypothesis therefore yields
\[
  a_{\gamma_i}=a_{\delta_i},
  \qquad
  b_{\gamma_i}=b_{\delta_i}.
\]
The defining function $\psi$ therefore gives
$\gamma_i=\delta_i$ for every $i$, and consequently $\xi=\eta$.
For an indecomposable $\gamma$, $G_\psi(\gamma)=2^{c(\gamma)}$, so
injectivity of $G_\psi$ also gives injectivity of $c$.
\end{proof}

In particular,
\begin{equation}\label{eq:g-trivial-count}
  H^{\psi}_{\Gamma_0}(x)\le\lfloor x\rfloor,
  \qquad
  N_\psi(t):=\#\{\gamma\text{ indecomposable}:c(\gamma)\le t\}
  \le\lfloor t\rfloor.
\end{equation}
Every integer $n$ in the image of $G_\psi$ can be decoded recursively,
and membership in the image is decidable. The value $1$ represents
the empty sum. For $n>1$, require its prime support to be an initial
segment of the primes, then recover the ordered list of positive costs
$k_i$. Inverting \eqref{eq:positive-pairing} at each $k_i$ yields the
unique positive pair of candidate argument codes $u_i,v_i$. Since
$\max(u_i,v_i)\le k_i\le\log n/\log 2<n$, recursion on the integer $n$
terminates. Reject if a child code is invalid or if the resulting
principal summands are not in nonincreasing ordinal order; otherwise
the decoded normal form is the unique ordinal with code $n$. The
pairing is bijective, but the ordinal code itself is not surjective
onto the positive integers (for example $3$ is not in its image).
The same distinction applies to the digit-code map, whose two
arguments must themselves be valid ordinal codes.

For the order test in this decoding procedure, compare two normal
forms lexicographically, with a proper prefix smaller than its
extensions. For distinct principal terms $p=\psi_a(b)$ and
$q=\psi_{a'}(b')$ use
\[
 p<q\quad\Longleftrightarrow\quad
 \begin{cases}
  b<b',&a=a',\\
  b<q,&a<a',\\
  p\le b',&a>a'.
 \end{cases}
\]
For $a<a'$, the term $q$ is a limit fixed point of $\varphi_a$.
If $b<q$, even the shifted argument $b+1$ is below $q$, so
$p<q$ by strict monotonicity. If $b\ge q$, then $p>q$ by
\eqref{eq:psi-subterm}. The last case follows by interchanging
$p,q$. In the equality case for the indices, strict monotonicity of
$\psi_a$ gives the comparison. Each recursive comparison of the
arguments, or of an argument with the other principal term,
reduces the total number of symbols in the two finite terms.
Thus the comparison and decoding tests are effective.

\begin{remark}[Code order and ordinal order]
\label{rem:order}
Since $\psi_0(0)=1$, $\psi_1(0)=\varepsilon_0$, $\psi_0(1)=\omega$,
$\psi_1(1)=\varepsilon_1$ and $G_\psi(1)=2$, one obtains
\[
  c(1)=1,\qquad c(\varepsilon_0)=2,\qquad c(\omega)=3,\qquad
  c(\varepsilon_1)=5.
\]
Thus $c(\varepsilon_0)<c(\omega)$ although $\omega<\varepsilon_0$.
In Corollary~\ref{thm:word-shell} the least letter of the full alphabet
is $1$. When counting words of nonfinite summands alone, the least letter
is $\omega$. The cost order used to index deleted letters can differ
from both ordinal orderings.
At the first fixed argument the two Veblen conventions give
$\varphi_0(\varepsilon_0)=\varepsilon_0=\psi_1(0)$ and
$\psi_0(\varepsilon_0)=\omega^{\varepsilon_0+1}$.

For a finite numerical check of the new canonical code, consider
$x=2^b$ for $b\le150$. If $\pi_+(u,v)\le150$, then
$\binom{u+v-1}{2}\le149$, hence $u+v\le18$ and $u,v\le17$.
The valid argument codes in this range are precisely
$1,2,4,6,8,12$, representing respectively
$0,1,\varepsilon_0,2,\omega,\varepsilon_0+1$.
This follows by the recursive decoding test above: the only other
integer up to $17$ with nonempty initial prime support is $16$,
whose exponent $4$ decodes to the invalid pair $(3,1)$.
For each $b$ form the list of all valid pairs of these child codes
with $\pi_+(u,v)\le b$ and sort their principal terms in descending
ordinal order. This list contains every affordable digit, though
some digits may be unaffordable at later positions.

If the sorted list has costs $a_1,\ldots,a_j$ with $a_j=1$, the
following finite recursion gives an exact integer check. For a suffix
starting at digit $i$ and prime position $r+1$, with remaining integer
code bound $X\ge1$, define
\[
 C_i(r,X)=\sum_{\substack{m\ge0\\ L_{i,r}(m)\le X}}
     C_{i+1}(r+m,\lfloor X/L_{i,r}(m)\rfloor),\qquad
 L_{i,r}(m)=\prod_{r<h\le r+m}p_h^{a_i},
\]
with $C_{j+1}(r,X)=1$. Then $H^\psi_{\Gamma_0}(2^b)=C_1(0,2^b)$.
Stopping the recursion immediately before digit $1$ counts only the
blocks of nonfinite summands. In particular exact integer enumeration
for the translated pairing gives
\[
\begin{array}{c|rrrrrr}
 b&5&10&20&50&100&150\\ \hline
 \text{digit costs }\le b&4&6&9&19&28&33\\
 \text{blocks}&4&12&45&574&7527&47521\\
 H^\psi_{\Gamma_0}(2^b)&9&27&129&2187&37717&282174
\end{array}
\]
The table uses \eqref{eq:positive-pairing}.
\end{remark}

\subsection{Subpower growth}

A small digit cost bounds both argument codes. Pairing an ordinal
code with the code of zero also gives a digit of controlled cost. For suitable
absolute constants
$0<c_\pi<C_\pi$,
\begin{equation}\label{eq:pairing-quadratic}
  c_\pi(a+b)^2\le\pi_+(a,b)\le C_\pi(a+b+1)^2
  \qquad(a,b\ge1).
\end{equation}

\begin{proposition}[Subpower growth]\label{prop:gsub}
One has
\[
  H^{\psi}_{\Gamma_0}(x)=x^{o(1)},
  \qquad
  N_\psi(t)=t^{o(1)}.
\]
In particular, $N_\psi(t)\le\sqrt t$ for all sufficiently large $t$.
Moreover for every fixed $\delta>0$,
\begin{equation}\label{eq:paired-strong-alphabet}
 \log H^\psi_{\Gamma_0}(z)+\log N_\psi(z)
   =O_\delta((\log z)^\delta)\qquad(z\to\infty).
\end{equation}
\end{proposition}

\begin{proof}
If $c(\gamma)\le t$, then
\eqref{eq:pairing-quadratic} gives
\[
  G_\psi(a_\gamma),G_\psi(b_\gamma)\le C\sqrt t.
\]
Here $\gamma=\psi_{a_\gamma}(b_\gamma)$ is its unique representation.
Every principal digit has one ordered pair of arguments.  Counting all
pairs with the indicated code bound gives
\begin{equation}\label{eq:Nfromg}
  N_\psi(t)\le H^{\psi}_{\Gamma_0}(C\sqrt t)^2.
\end{equation}

Now write $x=e^u$.  If
$\alpha=\gamma_1+\cdots+\gamma_n$ and $G_\psi(\alpha)\le e^u$, then every
digit satisfies $c(\gamma_i)\le u/\log 2$.  Also
\[
  e^u\ge G_\psi(\alpha)\ge\prod_{i=1}^n p_i\ge(n+1)!,
\]
so, for large $u$,
\begin{equation}\label{eq:g-length}
  n\le L(u):=\left\lceil C\frac{u}{\log u}\right\rceil.
\end{equation}
By \eqref{eq:g-trivial-count}, the available digit alphabet has size
\[
  J(u):=N_\psi\left(\frac{u}{\log 2}\right)=O(u).
\]
Because the Veblen terms occur in nonincreasing order, an ordinal of
length $n$ is determined by a multiset of $n$ elements of this alphabet.
Consequently
\begin{align}
  H^{\psi}_{\Gamma_0}(e^u)
  &\le\sum_{n\le L(u)}\binom{J(u)+n-1}{n}
   =\binom{J(u)+L(u)}{L(u)},\label{eq:gfromN}\\
  \log H^{\psi}_{\Gamma_0}(e^u)
  &\le L(u)\log\left(\frac{e(J(u)+L(u))}{L(u)}\right)
   =O\left(\frac{u\log_2 u}{\log u}\right)=o(u).
     \label{eq:gfromN-log}
\end{align}
Together \eqref{eq:gfromN} and \eqref{eq:gfromN-log} prove
$H^{\psi}_{\Gamma_0}(x)=x^{o(1)}$.  Substitution into
\eqref{eq:Nfromg} then gives
\[
  \log N_\psi(t)\le2\log H^{\psi}_{\Gamma_0}(C\sqrt t)=o(\log t),
\]
and hence $N_\psi(t)=t^{o(1)}$. With this improved alphabet bound,
a second independent multiplicity count gives
\[
 \log H^\psi_{\Gamma_0}(e^u)\le
 N_\psi(u/\log 2)\log(1+\lfloor u/\log 2\rfloor)=O_\delta(u^\delta).
\]
This implies the claimed bound for the full count; substituting it
into \eqref{eq:Nfromg} gives the bound for $N_\psi$ as well.
\end{proof}

\begin{theorem}[Uniform shells for the paired Veblen code]\label{thm:gshell}
Fix $s\in\mathbb N_0$, $0\le\theta<1$ and $\epsilon>0$. As $U\to\infty$,
\[
 \sup_{0<\beta\le\Gamma_0}\ \sup_{0\le t\le U^\theta}
 \left(\frac{H^{\psi,(s)}_\beta(e^{U+t})}
              {H^{\psi,(s)}_\beta(e^U)}-1\right)
 \ll_{s,\theta,\epsilon} U^{\theta-1+\epsilon}.
\]
The iterated-logarithmic bound of Corollary~\ref{cor:iterated-windows}
also holds, for every fixed $j\ge0$, $0<a<1$ and $0<\nu<1$.
In particular $H^{\psi,(s)}_\beta(x\log x)\sim H^{\psi,(s)}_\beta(x)$
uniformly in $\beta$, and each $H^{\psi,(s)}_\beta$ is slowly varying.
\end{theorem}

\begin{proof}
Use Corollary~\ref{thm:word-shell} on the alphabet of nonzero additively
indecomposable ordinals below $\Gamma_0$, with its ordinal order, digit
costs $c(\gamma)$, and least letter $1$ of cost $1$. Its counting
function is $N_\psi(t)=t^{o(1)}$ by Proposition~\ref{prop:gsub}.
Uniqueness of the decreasing-sum normal form identifies its
lexicographic word order with ordinal order, with a proper prefix
preceding its extensions. Thus every $[0,\beta)$ is a nonempty initial
segment of this one alphabet, and \eqref{eq:gweight} gives exactly the
weight at start $s$. The stronger estimate
\eqref{eq:paired-strong-alphabet} is the input to
Corollary~\ref{cor:iterated-windows}. The normalized moving-start
versions again hold with the same alphabet.
\end{proof}

\begin{remark}[Other pairings]\label{rem:g-other-pairings}
Theorem~\ref{thm:gshell} also holds if the canonical positive bijection in
\eqref{eq:gcode} is replaced by any injection
$P:\mathbb N_{\ge1}^2\to\mathbb N_{\ge1}$ for which
\[
  \max\{u,v\}\le C P(u,v)^a\qquad(u,v\ge1)
\]
for fixed $C,a>0$. Constants in the estimate may depend on $P$.
Indeed, the ordinal induction in Theorem~\ref{thm:g-injective} gives
injectivity of the new code and digit costs. For its full ordinal count
$H_P$ and digit count $N_P$, the length and multiset bounds
\eqref{eq:g-length}--\eqref{eq:gfromN-log} give $H_P(x)=x^{o(1)}$
using only $N_P(t)\le t$. The bound on arguments then gives
$N_P(t)\le H_P(Ct^a)^2=t^{o(1)}$. Repeating the multiplicity
count as in Proposition~\ref{prop:gsub} gives
$\log H_P(e^u)=O_\delta(u^\delta)$ for every $\delta>0$, and the
inverse-argument bound then gives
$\log N_P(t)=O_{P,\delta}((\log t)^\delta)$. Thus
Corollaries~\ref{thm:word-shell},~\ref{cor:near-linear}
and~\ref{cor:iterated-windows} all apply with least-letter cost $P(1,1)$;
for the last, $N_P(t)\le H_P(Ct^a)^2$ is precisely the additional
hypothesis of Proposition~\ref{prop:iterated-alphabet}. This counting assertion uses
no computability hypothesis on $P$. The numerical decoding procedure
above uses the explicit inverse and decreasing child codes of the
canonical positive bijection.

The unshifted Cantor polynomial on positive arguments,
\[
 \pi(u,v)=\binom{u+v+1}{2}+v,
\]
remains a useful comparison code. Its restriction to positive pairs
is injective but not surjective: on $u+v=w\ge2$ its values are
$T_w+1,\ldots,T_{w+1}-2$, omitting the two end values of the original
nonnegative diagonal. In particular $\pi(1,1)=4$, whereas
$\pi_+(1,1)=1$. These give different ordinal codes. The counts in
Remark~\ref{rem:order} use only the positive bijection
\eqref{eq:positive-pairing}. The pairing used in De Troy's thesis
is a quadratic injection whose image omits the positive triangular
numbers (Section~\ref{sec:fo-limit-laws}). The asymptotic theorems below
continue to apply to all three conventions.

A familiar sufficient hypothesis for the sharper results is
comparability to a power, for a fixed real $\kappa\ge2$.
\begin{equation}\label{eq:power-P}
 P(u,v)\asymp_P (u+v)^\kappa\qquad(u,v\ge1).
\end{equation}
The lower bound implies the inverse bound above with $a=1/\kappa$.
We call the case $\kappa=2$ \emph{quadratic}. Both $\pi$ and
$\pi_+$ are quadratic. More generally, we allow an error on the
logarithmic scale. For some fixed $\kappa\ge2$ and $0<\sigma<1$ assume,
as $L=\log(u+v)\to\infty$,
\begin{equation}\label{eq:log-power-P}
 \log P(u,v)=\kappa L+O_P(E_\sigma(L)),\qquad
 E_\sigma(v)=v\exp(-(\log v)^\sigma)\quad (v\ge e).
\end{equation}
Set $E_\sigma(v)=0$ for $0\le v<e$. For large $v$ the function is
increasing, $E_\sigma'(v)\to0$, and $E_\sigma(cv)\sim cE_\sigma(v)$
for each fixed $c>0$. The last assertion follows from
$(\log(cv))^\sigma-(\log v)^\sigma=o(1)$.
Since $E_\sigma(L)=o(L)$, we have $\log P(u,v)\ge(\kappa/2)L$ for
large $L$, yielding a polynomial inverse bound. The condition includes
every error $O(1+L^\gamma)$ with $0\le\gamma<1$, since
$L^\gamma=o(E_\sigma(L))$. A bounded error gives \eqref{eq:power-P}.
Injectivity itself explains the restriction $\kappa\ge2$ in a global
estimate $\log P(u,v)\sim\kappa\log(u+v)$ as $u+v\to\infty$.
There are $r^2/2+O(r)$ positive pairs with $u+v\le r$. Their images
are distinct integers of size $O_\delta(r^{\kappa+\delta})$ for each $\delta>0$.
Letting $\delta\downarrow0$ gives the claim independently of
surjectivity.

For examples take $n=\pi_+(u,v)$, so $\log n=2L+O(1)$.
The injection $n(1+\lfloor\log n\rfloor)$ has logarithmic error
$O(\log L)$. A pairing attaining the larger order of error is
\[
 P(u,v)=n\left\lceil\exp(E_\sigma(\log n))\right\rceil .
\]
The positive integer multiplier is nondecreasing in $n$, hence $P$
is injective. Its logarithmic error $\log P(u,v)-2L$ is asymptotic
to $2E_\sigma(L)$ and exceeds every fixed power $L^\gamma$ with
$\gamma<1$ eventually.
\end{remark}

\subsection{Finite rank and ordinary Cantor coefficients}

For the canonical pairing $\pi_+$, or any $P$ satisfying
Remark~\ref{rem:g-other-pairings}, let $G_P$ denote the unshifted ordinal
code and let $c_P$ denote its digit costs. Write $H^{P,(s)}_\beta$ for
the resulting shifted segment count. Its restriction to finite powers
of $\omega$ uses the fixed weights
\[
 q_j=c_P(\omega^j)=P(1,G_P(j))\qquad (j\in\mathbb N_0),
\]
since $\omega^j=\psi_0(j)$. Thus $q_0=P(1,1)$, which equals $1$ for
the canonical pairing. For this pairing $G_\psi(j)=l_j$ and
$q_j=\pi_+(1,l_j)=l_j(l_j+1)/2$, where $l_0=1$ and
$l_j=\prod_{i=1}^j p_i$. In this subsection $n_i(\alpha)$ counts the summands
$\omega^i$ in the ordinary Cantor normal form of $\alpha$.

\begin{corollary}[Finite rank and coefficient laws for the paired code]
\label{cor:g-coefficients}
For fixed $s\ge0$ and $0<\beta=\omega^d h+\rho<\omega^\omega$ with
$d\ge1$, $h\ge1$ and $\rho<\omega^d$, one has
\[
 H^{P,(s)}_\beta(e^U)\sim
 \frac{h}{d!\prod_{j<d}q_j}\left(\frac{U}{\log U}\right)^d .
\]
Finite endpoints have eventual count $\beta$. Fix $m\ge0$ and
progressions $P_i=a_i+b_i\mathbb N_0$ with $a_i\ge0$ and $b_i\ge1$.
Let $S=\{\alpha:n_i(\alpha)\in P_i,\ 0\le i\le m\}$ and write
$H^{P,(s)}_{S,\beta}$ for the count restricted to $S$. For every
$0<\lambda<1$,
\[
 \sup_{\omega^{m+1}\le\beta\le\Gamma_0}
 \left|\frac{H^{P,(s)}_{S,\beta}(e^U)}{H^{P,(s)}_\beta(e^U)}
       -\frac{1}{\prod_{i=0}^m b_i}\right|
 \ll_{P,s,m,\mathbf a,\mathbf b,\lambda}
 \frac{\exp((\log U)^\lambda)}{U}.
\]
The proportion at any prescribed value of a single $n_i$, $i\le m$,
has the same error bound (with constants depending on $P,s,m,\lambda$)
in this range, uniformly in that value. At each fixed
$0<\beta<\omega^{m+1}$ the limit is given by
\eqref{eq:finite-segment-limit} with $\Lambda=\beta$, and the frequency
error is $O(\log U/U)$ with constants depending on the fixed parameters,
including $\beta$.
\end{corollary}

\begin{proof}
For the finite-rank formula, write a tail with multiplicities $n_i$
($i<d$), length $r=\sum n_i$ and total cost $D=\sum q_i n_i$.
The proof of Lemma~\ref{lem:fixed-start-finite-rank}, using
$1\le q_i\le\max_{i<d}q_i$, gives weight
$D\log D+O_{P,s,d}(D\log\log(D+3))$ for nonempty words.
The simplex $\sum_{i<d}q_i n_i\le y$ has volume
$y^d/(d!\prod_{i<d}q_i)$, and the same unit-cube comparison gives the
finite-rank equivalent. Each of the $h$ leading prefixes is fixed,
so its factor and its prime-start shift do not affect the leading
constant. The terminal boundary has rank less than $d$ and hence
contributes $O(1+(U/\log U)^{d-1})$ words, proving the endpoint formula.

For the uniform coefficient law use the transfer principle in
Remark~\ref{rem:coefficient-transfer}. The finite letters $\omega^i$
have costs $q_i$, so Lemma~\ref{lem:coefficient-shift} applies, and
stripping any fixed Cantor prefix or block moves the remaining
letters to no later prime positions. The finite-rank equivalents
just proved give the required boundary estimate uniformly for
$0\le i\le m$ and $\beta\ge\omega^{m+1}$:
\[
 \frac{H^{P,(s)}_{\omega^i}(e^U)}{H^{P,(s)}_\beta(e^U)}
 \ll_{P,s,m}\frac{\log U}{U}.
\]
Take $\Delta_0=U\exp(- (\log U)^{\lambda/2})$. The near-linear
shell bound for $P$ makes the enlarged count $(1+o(1))$ times the
original count uniformly in the endpoint. Formula
\eqref{eq:coefficient-transfer} now gives the asserted slice and
progression errors, since
$\log U\exp((\log U)^{\lambda/2})=o(\exp((\log U)^\lambda))$.

Finally let $\beta=\omega^j c+\rho<\omega^{m+1}$ be fixed. For $j=0$
all counts are eventual finite counts. For $j\ge1$, the complete
cylinders at leading coefficients $t=0,\ldots,c-1$ have counts equal
to the unprefixed rank-$j$ count up to relative $O(\log U/U)$:
shifting the $j$ lower blocks by $t$ and adding the fixed prefix
costs $O_{P,s,j,t}(\log U)$ as above, and the finite-alphabet shell
bound applies. The partial last cylinder contributes
$O(1+(U/\log U)^{j-1})$ by deletion of its prefix and the finite-rank
formula at $\rho$. In each accepted complete cylinder a
zero-coordinate slice in a lower coefficient has at most
$O((U/\log U)^{j-1})$ vectors (the factorial bound gives length
$O(U/\log U)$). The fibre argument thus gives the product of the
lower progression proportions up to frequency error
$O(\log U/U)$. Coefficients above $j$ vanish, and the accepted leading
coefficients are exactly $P_j\cap\{0,\ldots,c-1\}$. Summing and
normalizing yields \eqref{eq:finite-segment-limit} with the same rate.
\end{proof}

\subsection{Independent lower alphabet estimates and omission of the least nonfinite digit}

The next lower bounds describe the size of the available alphabet.
They are no longer used for the shell estimate or for the omission
corollary below, which requires only the upper bound. They are
retained to record the contrast between the polylogarithmic lower
bounds and the stronger upper bound \eqref{eq:paired-strong-alphabet}.

\begin{lemma}[Arbitrarily high polylogarithmic lower bounds]
\label{lem:g-polylog-lower}
For every fixed integer $d\ge1$,
\begin{equation}\label{eq:g-H-lower}
  H^{\psi}_{\Gamma_0}(x)
  \gg_d\left(\frac{\log x}{\log_2 x}\right)^d,
\end{equation}
and
\begin{equation}\label{eq:g-N-lower}
  N_\psi(t)
  \gg_d\left(\frac{\log t}{\log_2t}\right)^d.
\end{equation}
\end{lemma}

\begin{proof}
Choose fixed distinct indecomposables
$\delta_1>\cdots>\delta_d$ and put
$C_d:=\max_j c(\delta_j)$.  For every vector
$(m_1,\ldots,m_d)\in\mathbb N_0^d$ with
$m_1+\cdots+m_d\le L$, the ordinal
\[
  \delta_1m_1+\cdots+\delta_dm_d
\]
is distinct, and its logarithmic weight is at most
\[
  C_d\sum_{i\le L}\log p_i\ll_d L\log(L+2).
\]
Taking $L=\lfloor c_d\log x/\log_2 x\rfloor$ with $c_d>0$ sufficiently
small gives code at most $x$.  There are
$\binom{L+d}{d}\gg_d L^d$ such vectors, proving
\eqref{eq:g-H-lower}.

For $\alpha<\Gamma_0$, the term $\psi_\alpha(0)$ is an
indecomposable below $\Gamma_0$, and the map
$\alpha\mapsto\psi_\alpha(0)$ is injective by joint uniqueness of
principal terms.  Moreover,
\[
  c\bigl(\psi_\alpha(0)\bigr)
  =\pi_+(G_\psi(\alpha),1)\le C G_\psi(\alpha)^2.
\]
It follows that $N_\psi(t)\ge H^{\psi}_{\Gamma_0}(c\sqrt t)$ for a suitable constant $c>0$.
Applying \eqref{eq:g-H-lower} at $c\sqrt t$ proves
\eqref{eq:g-N-lower}.
\end{proof}

\begin{proposition}[Quantitative alphabet separation]
\label{prop:g-alphabet-separation}
If $R=R(U)$ satisfies
\[
  \log R(U)=O(\log_2 U),
\]
then
\begin{equation}\label{eq:g-alphabet-separation}
  N_\psi(R(U))=o\bigl(N_\psi(U^{1/2})\bigr).
\end{equation}
The same conclusion holds with
\[
  M_\psi(t)
  :=\#\{\gamma\ge\omega:\gamma\text{ indecomposable},\ c(\gamma)\le t\}
  =N_\psi(t)-1\qquad(t\ge1)
\]
in place of $N_\psi$.
\end{proposition}

\begin{proof}
There is a constant $A$ such that $R(U)\le(\log U)^A$ eventually.
By injectivity of $c$,
\[
  N_\psi(R(U))\le R(U)\le(\log U)^A.
\]
Choose an integer $d>A$.  Lemma~\ref{lem:g-polylog-lower} gives
\[
  N_\psi(U^{1/2})
  \gg_d\left(\frac{\log U}{\log_2 U}\right)^d.
\]
Therefore
\[
  \frac{N_\psi(R(U))}{N_\psi(U^{1/2})}
  \ll_d (\log U)^{A-d}(\log_2 U)^d\longrightarrow0.
\]
Since $N_\psi(U^{1/2})\to\infty$, subtracting the single non-block digit
$1$ does not change the conclusion.
\end{proof}

\begin{corollary}[Omission of $\omega$ in the nonfinite alphabet]\label{thm:gdel}
Fix $s\ge0$. Let $Q_{\psi,s}(U)$ count all words of nonfinite
indecomposables of shifted logarithmic weight at most $U$, and
$C_{\psi,s}(U)$ those omitting $\omega$. Then
\[
  \frac{C_{\psi,s}(U)}{Q_{\psi,s}(U)}=U^{-1+o(1)} .
\]
The same conclusion holds for every pairing of Remark~\ref{rem:g-other-pairings}.
\end{corollary}

\begin{proof}
The full word family on this alphabet is closed under appending copies of
its least letter $\omega$. Its digit count is subpower by
Proposition~\ref{prop:gsub} or Remark~\ref{rem:g-other-pairings}.
Apply Corollary~\ref{cor:core-frequency}.
\end{proof}

If $P$ in Remark~\ref{rem:g-other-pairings} also satisfies
$P(u,1)\le C'u^b$ for constants $C',b>0$, then
$N_P(t)\ge H_P((t/C')^{1/b})$ by considering $\psi_\alpha(0)$.
The lower bound of Lemma~\ref{lem:g-polylog-lower} and the separation
estimate of Proposition~\ref{prop:g-alphabet-separation} consequently
hold for its digit counts as well.

\subsection{Iterated-logarithmic progression errors}

\begin{corollary}[Iterated-logarithmic progression errors]
\label{cor:iterated-progressions}
Fix an outer prime start, $m\ge0$ and progressions
$P_i=a_i+b_i\mathbb N_0$ with $a_i\ge0$ and $b_i\ge1$ for $i\le m$.
For the classical code or a pairing as in
Remark~\ref{rem:g-other-pairings}, write $\Omega$ for the full endpoint.
Uniformly for $\omega^{m+1}\le\beta\le\Omega$, both the discrepancy
of the joint progression frequency from $\prod_{i=0}^m b_i^{-1}$
and the proportion of a slice $n_i=t$, $0\le i\le m$, are
$O(\exp(B_j(U;a))/U)$ for every fixed $j\ge0$ and $0<a<1$.
The slice bound is uniform in $t\in\mathbb N_0$. For a single
coordinate $i$ the threshold $\omega^{i+1}$ suffices, by taking $m=i$.
\end{corollary}
\begin{proof}
Choose $0<a'<a$ and in the growing-shift proof take $J$ of order
$U\exp(-B_j(U;a'))/\log U$, with a sufficiently small fixed constant.
All shifted words lie in the window of Corollary~\ref{cor:iterated-windows}
with exponent $a'$. Thus the enlarged count is $(1+o(1))$ times the
old one uniformly in the endpoint. The unchanged crossing estimate
and the fibre count give error
$O(J^{-1}+\log U/U)=O(\exp(B_j(U;a))/U)$, since
$B_j(U;a')+\log_2 U=o(B_j(U;a))$.
For each fixed smaller endpoint the appropriate formula is
\eqref{eq:finite-segment-limit} or its paired counterpart in
Corollary~\ref{cor:g-coefficients}. For instance, at $\beta=\omega$
the slice $n_1=0$ has probability one at every budget. At
$\beta=\omega\cdot2$ its limiting probability is $1/2$, since just
the first of the two complete blocks lies in that slice.
\end{proof}

\begin{corollary}[Sharper coefficient errors at height two]
\label{cor:height2-progressions}
For the classical code and every pairing satisfying \eqref{eq:log-power-P}, at each fixed
outer prime start, the single-slice proportions and joint progression
frequency errors in Theorem~\ref{thm:segment-unconditional} and
Corollary~\ref{cor:g-coefficients} are
\begin{equation}\label{eq:height2-progression-rate}
 O\left(\frac{(\log U)^2}{U\log_2 U}\right)
\end{equation}
uniformly for $\omega^{m+1}\le\beta\le\omega^\omega$ (and uniformly
in the prescribed value for a single slice). The parameters of the
coefficient event and the start are fixed.
\end{corollary}
\begin{proof}
For $\beta\le\omega^\omega$ we may use the alphabet $\omega^i$,
$i<\omega$. Its costs are $q_i=l_i$ for the classical code. For a pairing
satisfying \eqref{eq:log-power-P}, $G_P(i)=l_i^{P(1,1)}$ and $q_i=P(1,G_P(i))$. Thus
\[
 \log q_i\sim\zeta\log l_i\sim\zeta i\log i,\qquad
 \zeta=\begin{cases}
 1&\text{for the classical code},\\
 \kappa P(1,1)&\text{under \eqref{eq:log-power-P}}.
 \end{cases}
\]
Counting the indices on either side of this asymptotic gives
$K=M(2T)\sim\log T/(\zeta\log_2 T)$. No separation of successive
costs is needed. Put $\Delta_0=dU\log_2 U/\log U$
with $d>0$ sufficiently small. Then $h=\Delta_0/\ell_s\ge\sqrt T$
eventually and $Kh/T=O(d)$. Theorem~\ref{thm:effective-shell} bounds
the enlarged count by a constant times the original one, uniformly
in the endpoint. In the proof of the coefficient
law use $J=\lfloor c\Delta_0/\log U\rfloor$ disjoint shifts, with $c>0$
sufficiently small for their logarithmic costs to be at most $\Delta_0$.
The same crossing bound and fibre argument give an error
$O(J^{-1}+\log U/U)$, proving \eqref{eq:height2-progression-rate}.
\end{proof}

\section{Pointwise first-order limit laws}\label{sec:fo-limit-laws}

Can one remove the logarithmic averaging in the zero-one laws at
$\varepsilon_0$ and $\Gamma_0$? This question was raised in
De Troy's master's thesis \cite[pp.~82--83, 102, 115]{DeTroy2026}.
We give an affirmative answer for both G\"odel codes.

The classical code in the thesis agrees with ours.
For $\Gamma_0$ the modified Veblen function in
\cite[Theorem~1.1.14, pp.~9--10]{DeTroy2026} agrees with
\eqref{eq:psi-definition}. Indeed the shifted argument occurs exactly
when the limit part of $b$ is a fixed point of $\varphi_a$.
The pairing used with this normal form in
\cite[p.~89 and Definition~6.3.1, p.~92]{DeTroy2026} is
\[
 P_{\mathrm{DT}}(u,v)=T_{u+v}-u=\binom{u+v}{2}+v .
\]
The bijectivity assertion on p.~89 needs a qualification.
On $\mathbb N_0^2$ one has $P_{\mathrm{DT}}(0,0)=P_{\mathrm{DT}}(1,0)=0$.
On positive pairs with $u+v=w$, the values run once through
$T_{w-1}+1,\ldots,T_w-1$. Thus the positive restriction is
injective and omits precisely the positive triangular numbers.
Only positive pairs occur in the recursion, and injectivity together
with $P_{\mathrm{DT}}(u,v)\asymp(u+v)^2$ suffices for
Remark~\ref{rem:g-other-pairings}. The pointwise law therefore covers
the printed code as well. It has $G_{P_{\mathrm{DT}}}(1)=2^2=4$,
whereas our canonical positive bijection gives $G_\psi(1)=2$.
For comparison, the untranslated Cantor polynomial on positive
arguments gives $G_\pi(1)=16$.
The coefficient bounds estimate the exceptional first-order types
directly. The logical input is the ordinal Ehrenfeucht--Fra\"iss\'e
lemma of Weiermann and Woods~\cite[Lemma~1]{WeiermannWoods2012}.

Throughout this section $C$ is either the classical code $G$, with
$\Omega=\varepsilon_0$, or the paired code $G_P$ for a fixed pairing
as in Remark~\ref{rem:g-other-pairings}, with $\Omega=\Gamma_0$.
We use outer prime start zero. For $0<\beta\le\Omega$ and $x\ge1$
write
\[
 H^C_\beta(x)=\#\{\alpha<\beta:C(\alpha)\le x\},\qquad
 \mathbb P^C_{\beta,x}(\varphi)=
 \frac{\#\{\alpha<\beta:C(\alpha)\le x,\ (\alpha,<)\models\varphi\}}
      {H^C_\beta(x)}.
\]
The language consists of order and equality; the ordinal $\alpha$ is
the domain of the order, rather than a code or a notation tree. We use
the usual interpretation of quantifiers on the empty order when
$\alpha=0$. Recall that $n_i(\alpha)$ denotes the coefficient of
$\omega^i$ in the ordinary Cantor normal form, for each finite $i$.

\subsection{A common basic-cylinder theorem}

Following the terminology of the revised additive and multiplicative
limit-law manuscript \cite{WeiermannPAMS}, let a \emph{basic cylinder}
be specified by a nonnegative integer $r$, a set $Q\subseteq\{0,1\}$,
and sets $P_i$ ($0\le i\le r$), each either a singleton $\{a_i\}$
or a progression $a_i+b_i\mathbb N_0$, where
$a_i\in\mathbb N_0$ and $b_i\in\mathbb N_{\ge1}$. Its ordinals are
those with
\[
 \alpha=\omega^{r+1}\xi+\omega^rn_r+\cdots+n_0,\qquad
 \mathbf1_{\{\xi>0\}}\in Q,\quad n_i\in P_i\ (0\le i\le r).
\]
Call the resulting set $\mathcal C$. In particular the zero-quotient
condition is allowed; it is not equivalent to an unrestricted prefix.
Write $\mu(P)=0$ for a singleton and $\mu(a+b\mathbb N_0)=1/b$ for
$b\ge1$. We use $\mathbb P^C_{\beta,x}(\mathcal C)$ for the relative
count of this set, just as for a spectrum.

\begin{theorem}[Quantitative basic-cylinder law]\label{thm:basic-cylinder}
For fixed cylinder data and $\beta\ge\omega^{r+2}$, the probability of
$\mathcal C$ is
\begin{equation}\label{eq:cylinder-large-law}
 \mathbf1_{\{1\in Q\}}\prod_{i=0}^r\mu(P_i)
 +O\left(\frac{\exp(B_j(U;a))}{U}\right)
\end{equation}
for every fixed $j\ge0$, $0<a<1$, uniformly up to the coding endpoint.
For the classical code and every pairing satisfying \eqref{eq:log-power-P} the error improves
to \eqref{eq:height2-progression-rate} if also $\beta\le\omega^\omega$.

For a fixed $0<\beta=\omega^k c+\rho<\omega^\omega$ with
$1\le c<\omega$ and $\rho<\omega^k$, put
\[
 e_{k,r}(t)=\begin{cases}
 0,&k\le r,\\
 \mathbf1_{\{t>0\}},&k=r+1,\\
 1,&k\ge r+2,
 \end{cases}
 \qquad(0\le t<c).
\]
Then the probability is
\begin{equation}\label{eq:cylinder-small-law}
 \frac1c\sum_{t=0}^{c-1}\mathbf1_{\{e_{k,r}(t)\in Q\}}
 \prod_{\substack{0\le i\le r\\ i<k}}\mu(P_i)
 \prod_{\substack{0\le i\le r\\ i=k}}\mathbf1_{\{t\in P_i\}}
 \prod_{\substack{0\le i\le r\\ i>k}}\mathbf1_{\{0\in P_i\}}
 +O(\log U/U).
\end{equation}
For $k=0$ this formula is exact for all sufficiently large $U$.
The conclusions also hold for each fixed outer prime start, with
constants allowed to depend on it. Finite disjoint unions of cylinders
have the corresponding sums of these limits and error bounds.
\end{theorem}
\begin{proof}
For the large-endpoint formula, the zero-quotient event is exactly
$[0,\omega^{r+1})$. By the finite-rank equivalents,
\begin{equation}\label{eq:zero-quotient-small}
 \mathbb P^C_{\beta,e^U}(\xi=0)
 \le\frac{H^C_{\omega^{r+1}}(e^U)}{H^C_{\omega^{r+2}}(e^U)}
 =O_{C,r}(\log U/U).
\end{equation}
If a singleton is prescribed, Corollary~\ref{cor:iterated-progressions}
with $m=r$ gives probability $O(\exp(B_j(U;a))/U)$. Otherwise that
corollary gives the product of reciprocal periods, and imposing $Q$
changes the probability by at most \eqref{eq:zero-quotient-small}
when $1\in Q$, or leaves an event of at most that size otherwise.
Corollary~\ref{cor:height2-progressions} supplies the improved error.

For the finite-rank formula with $k\ge1$, the complete leading-term
blocks $\omega^kt+[0,\omega^k)$, $0\le t<c$, have relative weights
$1/c+O(\log U/U)$; the remaining partial block has relative weight
$O(\log U/U)$. This is Lemma~\ref{lem:finite-rank-cylinders} and its
paired analogue in Corollary~\ref{cor:g-coefficients}. In each full
block, the lower coefficients are jointly equidistributed in fixed
progressions by Proposition~\ref{prop:cylinder-equidistribution}
and the same fibre proof for the paired code. A singleton condition
in any lower coefficient has relative probability $O(\log U/U)$:
fixing that coordinate leaves at most $O((U/\log U)^{k-1})$ words
by the factorial length bound, while the block has order
$(U/\log U)^k$ words. The upper coefficients are fixed as in
\eqref{eq:cylinder-small-law}. If $k\ge r+2$, a zero higher quotient
forces $n_{r+1}=0$, which is a lower-coordinate singleton and hence
negligible in every full block. In the other two cases the quotient
sign is exactly $e_{k,r}(t)$. This proves the formula. When $k=0$
all coefficients are fixed by the finite ordinal $t$, and counting
is eventual. The fixed-start assertion follows from the same
prefix, slice and fibre estimates with shifted primes.
\end{proof}

\subsection{First-order laws}

\begin{theorem}[Uniform pointwise first-order zero-one law]
\label{thm:fo-zero-one}
Let $\varphi$ be a first-order sentence in the language of linear
orders, and choose an integer $r\ge\max(1,\operatorname{qr}(\varphi))$.
Put
\[
 \sigma_r=\omega^{r+1}+\omega^r\cdot2^r+\cdots+\omega\cdot2^r+2^r,
 \qquad \delta(\varphi)=\mathbf1_{\{(\sigma_r,<)\models\varphi\}}.
\]
For every fixed integer $j\ge0$ and $0<a<1$, each such code $C$ satisfies
\begin{equation}\label{eq:fo-uniform-rate}
 \sup_{\omega^{r+2}\le\beta\le\Omega}
 \left|\mathbb P^C_{\beta,e^U}(\varphi)-\delta(\varphi)\right|
 \ll_{C,r,j,a}\frac{\exp(B_j(U;a))}{U}.
\end{equation}
In particular there is a pointwise zero-one law, uniformly over
$\omega^\omega\le\beta\le\Omega$, with error $O(U^{-1+\epsilon})$
for every $\epsilon>0$. The limit is independent of the endpoint in
that range, of the indicated code, and of the choice of $r$ above
the quantifier rank. The limiting first-order theory is complete
and decidable. For the classical code and every pairing satisfying \eqref{eq:log-power-P}, in the
subrange $\omega^{r+2}\le\beta\le\omega^\omega$ the error in
\eqref{eq:fo-uniform-rate} improves to \eqref{eq:height2-progression-rate}.
\end{theorem}

\begin{proof}
By ordinal division, every $\alpha<\Omega$ has a unique decomposition
\[
 \alpha=\omega^{r+1}\xi+\omega^r n_r(\alpha)+\cdots+n_0(\alpha).
\]
The ordinal game lemma of Weiermann--Woods cited above states, in
particular, that ordinals of this form with positive higher quotient
$\xi$ and all $r+1$ displayed coefficients at least $2^r$ agree on
all sentences of quantifier rank at most $r$. Its version without a
higher quotient says that two polynomials in $\omega$ of degree at
most $r$ agree at that rank if their respective coefficients agree
below $2^r$, or are both at least $2^r$.

It is sufficient, therefore, to consider the basic cylinder
\[
 \mathcal P_r=\{\alpha:\xi>0,\ n_i(\alpha)\ge2^r\ (0\le i\le r)\}.
\]
For every ordinal in this cylinder $\varphi$ has the constant truth
value $\delta(\varphi)$. By Theorem~\ref{thm:basic-cylinder} its
probability is $1+O(\exp(B_j(U;a))/U)$, uniformly for
$\beta\ge\omega^{r+2}$. The zero-quotient part itself has the sharper
bound \eqref{eq:zero-quotient-small}; no condition on $n_{r+1}$ is
needed. This proves \eqref{eq:fo-uniform-rate}. Since
$B_j(U;a)=o(\log U)$ for fixed $j,a$, the polynomial form follows.
For the classical code and every pairing satisfying \eqref{eq:log-power-P} the error improves to
\eqref{eq:height2-progression-rate} if also $\beta\le\omega^\omega$.
The common limit at $\beta=\omega^\omega$ shows that it is unchanged
by the choice of admissible $r$.

For effectiveness, $\sigma_r<\omega^{r+2}$. The elements of
$\omega^{r+2}$ are represented by $(r+2)$-tuples of nonnegative
integers ordered lexicographically from highest to lowest exponent.
The domain of $\sigma_r$ is the initial segment cut out by its fixed
coefficient tuple. Translating order and equality into this tuple
language, and relativizing each quantifier to that initial segment,
reduces the evaluation of $\varphi$ to first-order arithmetic with
addition and order (indeed only order and constants are needed).
The decidability of Presburger arithmetic supplies an algorithm for
$\delta(\varphi)$. Completeness follows because the limiting truth
values respect finite Boolean operations, and any finitely many
sentences with limit one hold simultaneously in a sufficiently large
sample with positive probability. Thus compactness gives a model of
the resulting complete theory.
\end{proof}

\begin{theorem}[All finite-rank endpoints]\label{thm:fo-finite-rank}
Let $0<\beta<\omega^\omega$ have leading term $\omega^k c$, so
$\beta=\omega^k c+\rho$ with $k\in\mathbb N_0$, $c\ge1$ and
$\rho<\omega^k$. For $k\ge1$ take
$r\ge\max(1,k,\operatorname{qr}(\varphi))$ and put
\[
 \sigma_{k,t,r}=\omega^k t+\omega^{k-1}\cdot2^r+\cdots+2^r
 \qquad(0\le t<c),
\]
where the lower sum consists of the $k$ terms of exponents
$k-1,k-2,\ldots,0$. Then for each such code $C$,
\begin{equation}\label{eq:fo-finite-rank-limit}
 \mathbb P^C_{\beta,e^U}(\varphi)=
 \frac1c\sum_{t=0}^{c-1}\mathbf1_{\{(\sigma_{k,t,r},<)\models\varphi\}}
 +O_{C,\beta,\varphi}(\log U/U).
\end{equation}
For $k=0$ the ratio is eventually the uniform finite proportion over
$0,\ldots,c-1$. Thus for every such code $C$ and every
$0<\beta\le\Omega$, the segment below $\beta$ has a first-order limit
law. The limit at a given endpoint is independent of the code.
\end{theorem}

\begin{proof}
For $k\ge1$ apply Theorem~\ref{thm:basic-cylinder} to the disjoint
cylinders at parameter $r\ge k$ with zero higher quotient,
$n_i=0$ for $i>k$, $n_k=t$ and $n_i\ge2^r$ for $i<k$. For each
$t=0,\ldots,c-1$, formula \eqref{eq:cylinder-small-law} gives
probability $1/c+O(\log U/U)$. Together they exhaust the sample up
to an $O(\log U/U)$ exceptional probability. By the polynomial
case of the ordinal game lemma each such cylinder has the same
truth value for $\varphi$ as the test order $\sigma_{k,t,r}$.
Summing proves \eqref{eq:fo-finite-rank-limit}. If $k=0$ the entire
finite segment is counted eventually.
\end{proof}

\begin{corollary}[Exact first-order probability ranges and zero-one laws]
\label{cor:fo-zero-one-classification}
For $0<\beta=\omega^k c+\rho<\omega^\omega$, the set of attainable
first-order limiting probabilities is exactly
\[
 \{h/c: h=0,1,\ldots,c\}.
\]
For $\beta\ge\omega^\omega$ it is $\{0,1\}$. In particular a nonempty
segment has a first-order zero-one law if and only if
$\beta\ge\omega^\omega$, or $\beta<\omega^\omega$ has leading Cantor
coefficient $1$.
\end{corollary}
\begin{proof}
The upper inclusions follow from Theorems~\ref{thm:fo-zero-one} and
\ref{thm:fo-finite-rank}; the constant truth and falsity sentences
realize $1$ and $0$. For $k\ge1$ define the first-order predicates
$D_i(x)$ recursively by $D_0(x)\equiv(x=x)$ and
\[
 D_{i+1}(x)\equiv (\exists y\ (y<x))\ \land\
 \forall y\,(y<x\ \longrightarrow\ \exists z\,(y<z<x\ \land\ D_i(z))).
\]
For an element $x$ of an ordinal, $D_i(x)$ for $i\ge1$ says that
$x$ is a nonzero ordinal of the form $\omega^i\xi$ with $\xi>0$. This follows by induction: $D_1$
means a nonzero limit, and the positive multiples of $\omega^i$
are strictly cofinal below $x>0$ exactly when the quotient by
$\omega^i$ is a nonzero limit and the remainder is zero. In the test orders $\sigma_{k,t,r}$ there are exactly $t$ points
satisfying $D_k$, namely the positions $\omega^k,\ldots,\omega^kt$;
the last of these belongs to the order because the lower tail is
nonzero. For each $0\le t<c$ the first-order sentence saying that
there are exactly $t$ such points distinguishes that test block.
Choose the game parameter $r$ at least the quantifier rank of the
sentence in question. Formula~\eqref{eq:fo-finite-rank-limit} gives
probability $1/c$ for each such sentence and $h/c$ for a disjunction
of any $h$ distinct ones. For $k=0$, use the sentences specifying the
finite cardinalities $0,\ldots,c-1$. This gives the exact range and
therefore the asserted zero-one classification.
\end{proof}

\begin{remark}[Scope]
The conclusion concerns the pointwise \emph{cumulative} sampling
probabilities for the G\"odel codes, without logarithmic averaging
in $x$. It does not assert an exact-code-layer law, nor remove the
averaging for the Mahler or exponential Matula norms treated in the
thesis. Those sampling schemes have different counting functions.
Section~\ref{sec:mso-limit-laws} extends the argument to full
monadic second-order logic. The proof for paired codes uses their
ordinary Cantor coefficients of finite exponent. No additional
Veblen game lemma is required. The coefficient estimates also
apply at each fixed nonzero outer prime start. For large endpoints,
Corollary~\ref{cor:moving-local} treats moving starts for the
classical code and pairings satisfying \eqref{eq:log-power-P}.
\end{remark}

\section{Pointwise monadic second-order limit laws}\label{sec:mso-limit-laws}

The preceding counting results also yield a limit law for the full
monadic second-order language of linear orders (with quantification
over all subsets of the ordinal). This extends the approach of
\cite[Theorem~9, p.~13]{Weiermann2020}, in the corrected cylinder
formulation of \cite{WeiermannPAMS}, to the positional G\"odel codes. We retain the notation and empty-order
convention of Section~\ref{sec:fo-limit-laws}. In particular the
structures being sampled are the ordinals themselves, with their
order, not their finite notation trees. We take $C=G$ or $C=G_P$
with the corresponding $\Omega=\varepsilon_0$ or $\Gamma_0$, and
use a fixed outer prime start (zero in the displayed notation).

\subsection{The countable ordinal spectrum}

We state the part of the countable ordinal spectrum theorem of
B\"uchi and Siefkes~\cite{BuchiSiefkes1973} that we need, following
\cite[Theorem~9]{Weiermann2020}, and give a direct proof below. For a monadic second-order sentence
$\varphi$ there are an integer $r\ge0$, a finite set $K$, an initial
state $a_0\in K$, an accepting set $W\subseteq K$, and maps
$F_i:K\to K$ ($0\le i\le r+1$) such that, for every countable ordinal
\[
 \alpha=\omega^{r+1}\xi+\omega^r n_r+\cdots+\omega n_1+n_0,
\]
we have
\begin{equation}\label{eq:mso-buchi}
 \alpha\models\varphi\quad\Longleftrightarrow\quad
 F_0^{n_0}\circ\cdots\circ F_r^{n_r}\circ
 F_{r+1}^{\mathbf1_{\{\xi>0\}}}(a_0)\in W.
\end{equation}
We may and do take the high-quotient map to be idempotent. Indeed,
put $v=F_{r+1}(a_0)$ and replace $F_{r+1}$ by the map $J$ sending
$a_0$ to $v$, fixing $v$, and fixing all other states. (If $v=a_0$,
this is the identity.) Then $J^2=J$, and the replacement preserves
\eqref{eq:mso-buchi} because the high-quotient map is applied at most
once to $a_0$. With this choice $r$ may be increased if necessary:
use $J$ for each extra finite-level map and for the new high-quotient
map. A product of its powers detects exactly whether any of the old
higher terms was present.

\paragraph{Why the sign suffices.}
Here is a direct verification of the reduction to \eqref{eq:mso-buchi}.
Fix the quantifier rank $q$ of $\varphi$. There are finitely many
MSO $q$-types of linear orders, by induction on rank with finitely
many named elements and sets. Equivalence $\equiv_q$ at rank $q$
is preserved by sums over a common index order. In the monadic game
maintain the following invariant after $j$ rounds. Matched points
belong to corresponding summands. In each summand, with all
previous sets restricted to it and its chosen points named,
Duplicator can still answer $q-j$ local moves. Answer a point move
in its own summand. In every other summand the available number of
moves merely decreases by one. For a set move, play the intersection
in every summand and take the union of the replies. Each local
position then satisfies the invariant for the next round. At the
end, these local partial isomorphisms preserve membership and
comparisons within summands, and the common index order preserves
all comparisons between them.

Choose $1\le a<b$ with $\lambda=\omega^a\equiv_q\omega^b=\mu$.
Then $\lambda+\lambda\equiv_q\lambda+\mu=\mu\equiv_q\lambda$
and $\omega^{b-1}+\lambda\equiv_q\omega^{b-1}+\mu=\mu\equiv_q\lambda$.
Taking $\omega$-sums in the latter equivalence gives
$\lambda\omega\equiv_q(\omega^{b-1}+\lambda)\omega=\mu$.
It follows by induction that $\lambda\xi\equiv_q\lambda$ for
every positive countable $\xi$. At a limit split $\xi$ into an
$\omega$-sum of nonempty intervals of smaller order type.
Thus with $r=a-1$ every positive quotient gives the same initial
type. Let $K$ be the set of $q$-types of countable ordinals, $a_0$ the
type of the empty order and $W$ the types satisfying $\varphi$.
Define $F_i$ by appending $\omega^i$ on the right, for $0\le i\le a$.
Preservation under sums makes these maps well defined. Applying
$F_a$ once to $a_0$ gives the type of every positive higher block.
Appending the remaining blocks in descending order proves
\eqref{eq:mso-buchi}.

For $0\le i\le r$, finiteness of the transformation monoid of $K$
gives integers $A_i\ge0$ and $b_i\ge1$ with
\[
 F_i^{A_i}=F_i^{A_i+b_i}.
\]
Composing with further powers proves that every $F_i^{n_i}$ for
$n_i\ge A_i$ is determined by $u_i=(n_i-A_i)\bmod b_i$, where
$0\le u_i<b_i$. Thus on the set $\xi>0$, $n_i\ge A_i$ for all
$i\le r$, the sentence is determined by a finite residue vector.
The exceptional coefficient values are handled separately, not by
assuming that the powers are periodic from the start.

\subsection{The common rational limit at large endpoints}

\begin{theorem}[Uniform pointwise MSO limit law]\label{thm:mso-uniform}
Let $\varphi$ be a monadic second-order sentence in the language of
linear orders, and choose its data as in \eqref{eq:mso-buchi}. Define
\[
 Q_\varphi=\#\left\{(u_0,\ldots,u_r):
 \begin{array}{l}
 0\le u_i<b_i\ (0\le i\le r),\\
 F_0^{A_0+u_0}\circ\cdots\circ F_r^{A_r+u_r}\circ F_{r+1}(a_0)\in W
 \end{array}\right\},\qquad
 q_\varphi=\frac{Q_\varphi}{\prod_{i=0}^r b_i}.
\]
For every fixed integer $j\ge0$ and $0<a<1$, each such code $C$ satisfies
\begin{equation}\label{eq:mso-uniform-rate}
 \sup_{\omega^{r+2}\le\beta\le\Omega}
 \left|\mathbb P^C_{\beta,e^U}(\varphi)-q_\varphi\right|
 \ll_{\varphi,C,j,a}\frac{\exp(B_j(U;a))}{U}.
\end{equation}
In particular there is a pointwise MSO limit law, uniformly over
$\omega^\omega\le\beta\le\Omega$, with rational limits independent
of both the code and the endpoint. The error in this range
is $O_{\varphi,C,\epsilon}(U^{-1+\epsilon})$ for every $\epsilon>0$.
For the classical code and every pairing satisfying \eqref{eq:log-power-P} the error improves to
\eqref{eq:height2-progression-rate} in the subrange
$\omega^{r+2}\le\beta\le\omega^\omega$.
\end{theorem}
\begin{proof}
Put $E(U)=\exp(B_j(U;a))/U$. For each residue vector $\mathbf u$
consider the basic cylinder with positive quotient and with
$n_i\in A_i+u_i+b_i\mathbb N_0$ for $0\le i\le r$.
Its probability is $1/\prod b_i+O(E(U))$ by
Theorem~\ref{thm:basic-cylinder}. These cylinders are pairwise
disjoint. Their union has probability $1+O(E(U))$, so the omitted
zero-quotient and finite-threshold cases have probability $O(E(U))$.
In fact the zero-quotient part alone has size $O(\log U/U)$ by
\eqref{eq:zero-quotient-small}. On each cylinder the truth value
in \eqref{eq:mso-buchi} is constant. Summing over the accepting
vectors proves \eqref{eq:mso-uniform-rate}. For the classical code and
every pairing satisfying \eqref{eq:log-power-P} the same argument gives the error
\eqref{eq:height2-progression-rate} in the subrange
$\omega^{r+2}\le\beta\le\omega^\omega$.
Since $B_j(U;a)=o(\log U)$, the polynomial rate follows.
The value $q_\varphi$ is unchanged by any valid spectrum data because
it equals the limit at the fixed endpoint $\omega^\omega$.
\end{proof}

\begin{remark}[Profinite description of the common law]
For large endpoints the joint residue law is that of independent
Haar-uniform variables $Z_i$ on the profinite completion
$\widehat{\mathbb Z}$, indexed by $i<\omega$. In the finite-state
representation of any sentence, use the positive higher-quotient
case, the eventual periodic powers, and the residue of $Z_i-A_i$
modulo $b_i$ at level $i$. The accepting probability is exactly
$q_\varphi$. In fact the clopen event itself is independent of
the table. Raise two tables to a common level $r$, take the larger
thresholds and use common multiples of the periods. Every resulting
residue vector has representatives $n_i$ above all thresholds.
The ordinal $\omega^{r+1}+\omega^r n_r+\cdots+n_0$ realizes this
vector with positive higher quotient. Tables for the same spectrum
must agree there and hence on the whole residue cell. The same
refinement shows compatibility with Boolean operations.

The product Haar probability is countably additive. The limiting
probability on the Boolean algebra of ordinal spectra is finitely
additive, as is also clear by taking limits of finite sums.
Countable additivity fails on this algebra. Indeed, the disjoint
spectra $S_t=\{\alpha:n_0(\alpha)=t\}$, $t\in\mathbb N_0$, are
MSO-definable by Proposition~\ref{prop:cell-definability}. Each
has limiting probability zero by Corollary~\ref{cor:iterated-progressions},
whereas their union is the whole domain and has probability one.
Thus the profinite representation does not give a random countable
ordinal with the prescribed probabilities.
\end{remark}

\subsection{All smaller endpoints}

\begin{theorem}[Pointwise MSO limits at finite-rank endpoints]
\label{thm:mso-finite-rank}
Let $0<\beta<\omega^\omega$ and write $\beta=\omega^k c+\rho$,
where $c\ge1$ is finite and $\rho<\omega^k$. For $k\ge1$, enlarge
$r$ in \eqref{eq:mso-buchi} to be at least $k$, and choose the
periodicity data $A_i,b_i$ for $0\le i<k$. For $0\le t<c$ and
$0\le u_i<b_i$, set
\[
 \sigma_{t,\mathbf u}=\omega^k t+
 \sum_{i=k-1,\ldots,0}\omega^i(A_i+u_i),
\]
where the sum is in descending exponent order. For each such code $C$,
\begin{equation}\label{eq:mso-finite-rank-limit}
 \mathbb P^C_{\beta,e^U}(\varphi)=
 \frac{\displaystyle\sum_{t=0}^{c-1}
 \sum_{\mathbf u\in\prod_{i<k}\{0,\ldots,b_i-1\}}
 \mathbf1_{\{\sigma_{t,\mathbf u}\models\varphi\}}}
 {c\prod_{i<k}b_i}
 +O_{C,\beta,\varphi}(\log U/U).
\end{equation}
For $k=0$ the probability is eventually the uniform finite proportion
of the ordinals $0,\ldots,c-1$ satisfying $\varphi$.
\end{theorem}
\begin{proof}
For $k\ge1$ and $r\ge k$, consider the basic cylinders with zero
higher quotient, coefficient $n_k=t$, coefficients $n_i=0$ for
$i>k$, and lower progressions $n_i\in A_i+u_i+b_i\mathbb N_0$ for
$i<k$. The finite-rank formula \eqref{eq:cylinder-small-law} assigns
probability $1/(c\prod_{i<k}b_i)+O(\log U/U)$ to each cylinder.
They are disjoint, and the union of all of them has probability
$1+O(\log U/U)$. In each cylinder the truth value is read from
$\sigma_{t,\mathbf u}$ by \eqref{eq:mso-buchi}. Summing the accepting
cylinders and bounding their complement proves the formula. If $k=0$
the entire finite segment is counted eventually.
\end{proof}

Consequently, for each such code and every $0<\beta\le\Omega$,
the segment below $\beta$ has a pointwise MSO limit law. Any two
of these codes give the same probability at every common endpoint.
At finite rank only the leading Cantor term of the endpoint enters
the formula.

\subsection{Effectiveness and nontrivial limits}

\begin{proposition}[Effective cylinder descriptions]\label{prop:cell-definability}
A class of countable ordinals is definable by a full MSO sentence in
the language of order if and only if it is a finite union of basic
cylinders. Every basic cylinder is effectively MSO-definable.
\end{proposition}
\begin{proof}
The forward direction follows from \eqref{eq:mso-buchi}: split
according to the sign of the higher quotient and, in each coefficient,
the singleton values below $A_i$ or the eventual progressions
$A_i+u_i+b_i\mathbb N_0$. The accepting cells are a finite disjoint
union of basic cylinders.

For the converse, work in a well-order and define $E_0(x)$ to be
true, and
\[
 E_{i+1}(x)\equiv\forall y<x\ \exists z\,(y<z<x\wedge E_i(z)).
\]
Unlike the predicates $D_i$ in Corollary~\ref{cor:fo-zero-one-classification},
these include the least point. Induction shows that the $E_i$-points
are exactly the positions divisible by $\omega^i$, including zero.
For $i>0$, an order type is divisible by $\omega^i$ precisely when
$\forall y\,\exists z\,(y<z\wedge E_{i-1}(z))$ holds in it; the empty
order satisfies this by vacuity. A nonempty well-order has length at
least $\omega^i$ precisely when it is itself divisible by $\omega^i$
or contains a nonleast $E_i$-point. These formulas may be relativized
to intervals, with the nonempty condition included where required.

Existentially partition the domain by $r+2$ monadic sets into consecutive
intervals, allowing empty intervals. This can be expressed by requiring
that the sets are disjoint, cover the domain, and every element of an
earlier set precedes every element of a later set. Require the first
interval to have length divisible by $\omega^{r+1}$ with emptiness
specified by $Q$, and the subsequent intervals (indexed $r,\ldots,0$)
to be divisible by $\omega^i$ and of length less than $\omega^{i+1}$.
For $i=0$ divisibility is automatic. Such an interval has length
$\omega^i n_i$ and exactly $n_i$ points satisfying the relativized
$E_i$. The consecutive-interval conditions and ordinal division make
these lengths unique even when some intervals are empty.
A singleton condition on $n_i$ is finite counting. A progression
condition $a_i+b_i\mathbb N_0$ is the conjunction of a lower bound
$n_i\ge a_i$ and the residue $n_i\equiv a_i\pmod{b_i}$. Express the
residue on the finite ordered set of $E_i$-points by a cyclic colouring
with $b_i$ monadic classes, starting with colour zero and requiring
successive points to advance by one modulo $b_i$. The last colour
must be $a_i-1$ modulo $b_i$; handle the empty set separately. The
successor relation on the set is definable by relativizing order.
This constructs the required formulas effectively. Taking disjunctions
proves the converse.
\end{proof}

\begin{corollary}[Effective rational probabilities]\label{cor:mso-computable}
The limiting MSO probabilities can be computed as exact rational
numbers from the sentence and, below $\omega^\omega$, the leading
Cantor term of the endpoint. At a finite endpoint the finite size
is used instead. In particular the sets of almost-sure and almost-never
MSO sentences are decidable (for each given endpoint regime and the
finite data just specified).
\end{corollary}
\begin{proof}
The existence proof of \eqref{eq:mso-buchi} need not compute a
rank cutoff. We use the decision theorem for the MSO theory of all
countable ordinals \cite{BuchiSiefkes1973}. Enumerate finite cell
tables, including the threshold and period data and a Boolean truth
value for every cell.
Proposition~\ref{prop:cell-definability} effectively constructs the
sentence of each such table. Apply the decision theorem to the
biconditional of this sentence and the input sentence over nonempty
countable ordinals. Check the empty order separately. Some table is
equivalent by \eqref{eq:mso-buchi}, so the search terminates.
The accepting fraction in
Theorem~\ref{thm:mso-uniform}, or its finite-rank counterpart, is a
finite arithmetic calculation: first refine the table to parameter
at least $k$ if necessary, splitting the higher-quotient case into
zero and positive cases of the new higher coefficients and quotient.
Equivalently apply the general formula
\eqref{eq:cylinder-small-law} directly to the disjoint cells.
Finite orders can also be evaluated directly. Tests for equality
with $0$ or $1$ are exact rational tests. This computation uses only
the sentence and the stated endpoint data. A modulus of convergence
would also have to account for the code-dependent constants and
thresholds in the estimates.
\end{proof}

\begin{proposition}[The range of the limit law]\label{prop:mso-all-rationals}
For each infinite endpoint $\omega\le\beta\le\Omega$, the set of
limiting probabilities of MSO sentences is exactly
$\mathbb Q\cap[0,1]$. Thus no infinite segment satisfies an MSO
zero-one law for either of these codes.
\end{proposition}
\begin{proof}
Rationality was proved above. For any positive integer $b$, the
congruence $n_0(\alpha)\equiv u\pmod b$ is MSO-definable. For the
empty order or an order with no greatest element, $n_0=0$.
Otherwise the last element belongs to a final finite interval whose
first point is the greatest among the least element and the nonzero
limit points of the order. Such a point exists because
$\alpha=\lambda+n$ with $0<n<\omega$ and $\lambda$ zero or limit.
The final interval $[\lambda,\alpha)$ has exactly $n=n_0$ elements.
Quantification over $b$ monadic colour classes, requiring successive
points of the interval to have consecutive colours modulo $b$, with
first colour zero and last colour $u-1$ modulo $b$, expresses the
congruence. The empty-tail case is handled separately. These are
sentences in the pure language of order with monadic quantification.

For every infinite $\beta\ge\omega$ the coefficient law with $m=0$
assigns probability $1/b$ to each residue for every such code. Hence
accepting any $h$ distinct residues, $0\le h\le b$, gives probability
$h/b$. In particular the parity sentence has probability $1/2$.
\end{proof}

\begin{remark}[Almost-sure MSO sentences and full semantics]
\label{rem:mso-no-model}
At every infinite endpoint the set of almost-sure full MSO sentences
has no model under full second-order semantics, although each finite
subset has an ordinal model. Indeed, the coefficient law for $m=0$
shows that $n_0\ge N$ has probability tending to one for every fixed
$N$. Hence the order has a greatest element and, for each fixed
$N$, a chain of $N$ consecutive descending elements beginning at
that element, with limiting probability one. Being a linear well-order
is also an almost-sure MSO sentence (every nonempty subset has a
least element). In a model of all these sentences the consecutive
predecessors are unique and form an infinite descending chain, which
contradicts well-foundedness. The finite satisfiability assertion is
the finite union bound on exceptional events. This is not a failure
of the limit law but an instance of noncompactness for full MSO;
it contrasts with the complete consistent first-order theory in
Theorem~\ref{thm:fo-zero-one}.
\end{remark}

\subsection{Comparison with additive and Matula sampling}

For comparison with \cite{WeiermannPAMS}, let $\|0\|=0$ and $M(0)=1$.
For $\alpha=\omega^{\alpha_1}+\cdots+\omega^{\alpha_l}$ in expanded
Cantor form define the additive tree norm and the Matula code by
\[
  \|\alpha\|=\sum_{j=1}^l(1+\|\alpha_j\|),\qquad
  M(\alpha)=\prod_{j=1}^l p_{M(\alpha_j)}.
\]
The norm counts occurrences of $\omega$ in the hereditary form.
Its sublevel sets are finite by induction on the bound, since both
the number of summands and the norms of the exponents are bounded
and the latter are strictly smaller than the bound for a nonzero
term. The code $M$ is multiplicative for natural sum and bijective
from $[0,\varepsilon_0)$ onto the positive integers. Indeed, each
prime factor $p_i$ of an integer $m>1$ has $i<m$. Recursively
decoding the indices with multiplicity and sorting the exponents
in decreasing order gives the unique inverse.
For an infinite $\beta\le\varepsilon_0$ and a spectrum $S$ write
\[
 d^{\mathrm{add}}_{\beta,n}(S)=
 \frac{\#\{\alpha<\beta:\|\alpha\|=n,\ \alpha\in S\}}
 {\#\{\alpha<\beta:\|\alpha\|=n\}},\qquad
 d^M_{\beta,x}(S)=
 \frac{\#\{\alpha<\beta:M(\alpha)\le x,\ \alpha\in S\}}
 {\#\{\alpha<\beta:M(\alpha)\le x\}}.
\]
The exact-norm denominator is nonzero since all finite ordinals
belong to an infinite initial segment.

We give a direct proof of the comparison below $\varepsilon_0$.
Its counting ingredient concerns multisets of letters. Call an
eventually positive count $A$ \emph{smooth under fixed shifts} if
$A(t-h)/A(t)\to1$ as $t\to\infty$ for every fixed $h>0$.
For integer arguments we require this only for integer shifts.

\begin{primelemma}[Smoothing for multisets]\label{lem:multiset-smoothing}
Let the letters $i$ have positive weights $w_i$ with finite sublevel
sets. If $A(t)=\#\{i:w_i\le t\}$ is smooth under fixed shifts, so
is the number $B(t)$ of finite multisets of total weight at most $t$.
Letters of equal weight are distinguished.
\end{primelemma}
\begin{proof}
Extend all counts by zero on negative arguments. The empty alphabet
gives $B(t)=1$ for $t\ge0$. Otherwise put
\[
 R(t)=\sum_{w_i\le t}w_i\lfloor t/w_i\rfloor,\qquad
 \tfrac12 t A(t)\le R(t)\le t A(t)\quad(t\ge0).
\]
In $R(t)-R(t-h)$, sum $w_i$ over $t-h<mw_i\le t$ with $m\ge1$.
For each fixed $m$ the contribution is at most
\[
 (t/m)\bigl(A(t/m)-A((t-h)/m)\bigr)=o(tA(t)).
\]
For $m>J$ only letters of weight at most $t/J$ contribute, each at
most $h/w_i+1$ times. Their total contribution is at most
$(h+t/J)A(t)$. Letting $t\to\infty$ and then $J\to\infty$ proves
smoothness of $R$.

Write $W(v)=\sum_i v_iw_i$ for the weight of the multiset $v$.
Expanding each $v_iw_i$ as $\sum_{m=1}^{v_i}w_i$ and removing $m$
copies of $i$ gives
\[
 S(t):=\sum_{W(v)\le t}W(v)=\sum_{W(v)\le t} R(t-W(v)).
\]
Given $\eta>0$, choose $L$ so that $R(u)-R(u-h)\le\eta R(u)$ for
$u\ge L$. For $u<L$ the difference is at most $R(L)$. Thus
\[
 \begin{aligned}
 (t-h)\bigl(B(t)-B(t-h)\bigr)
   &\le S(t)-S(t-h)\\
   &\le\eta S(t)+R(L)B(t)\le(\eta t+R(L))B(t).
 \end{aligned}
\]
Divide by $(t-h)B(t)$, let $t\to\infty$ and then let $\eta\downarrow0$.
\end{proof}

\begin{theorem}[Agreement strictly below $\varepsilon_0$]
\label{thm:sampling-comparison}
For every full MSO sentence $\varphi$, with spectrum $S$, and every
fixed $\omega\le\beta<\varepsilon_0$,
\begin{equation}\label{eq:comparison}
 \lim_{x\to\infty}\mathbb P^C_{\beta,x}(\varphi)
 =\lim_{x\to\infty}d^M_{\beta,x}(S)
 =\lim_{N\to\infty}\frac1N\sum_{n=1}^N d^{\mathrm{add}}_{\beta,n}(S).
\end{equation}
Here $C$ may be either positional code, at any fixed outer prime
start. For $\omega^\omega\le\beta<\varepsilon_0$ the last limit can
be replaced by the ordinary exact-norm limit. The assertions concern
fixed endpoints, not uniform convergence in the additive or Matula
models.
\end{theorem}
\begin{proof}
\emph{Smoothness of the counts.}
For each $0<\beta<\varepsilon_0$ we prove by transfinite induction
that both cumulative counts on $[0,\beta)$, with weights
$\|\alpha\|$ and $\log M(\alpha)$, are smooth under fixed shifts.
This is immediate at $\beta=1$. At $\beta=\omega^\delta>1$ we have
$\delta<\beta$. The ordinals in the segment correspond exactly to
finite multisets of exponents $\xi<\delta$. For all $\xi<\varepsilon_0$,
including the prefix exponents used below, the two weights are
\[
  w_\xi=1+\|\xi\|\qquad\text{or}\qquad w_\xi=\log p_{M(\xi)}.
\]
For large $t$ the alphabet counts at $t$ are the cumulative counts
at endpoint $\delta$ evaluated at $t-1$ and
$\log\pi_{\rm pr}(e^t)$, where $\pi_{\rm pr}$ counts primes.
By the prime number theorem the latter argument is
$t-\log t+o(1)$ and changes by $O_h(1)$ under $t\mapsto t-h$.
Monotonicity and the induction hypothesis give smoothness in each
case. Apply Lemma~\ref{lem:multiset-smoothing}. For a nonprincipal
endpoint use Lemma~\ref{lem:prefix}. Both weights add under the
indicated Cantor concatenations, so we obtain a finite sum of
translates of smooth counts.

For a principal segment with $\beta\ge\omega$, the \emph{exact}
additive count at integer $n$ is also smooth. It equals the
cumulative count at $n$ for the alphabet with $\xi=0$ removed,
since this letter has weight one and fills the remaining budget
uniquely. Deleting a letter preserves smoothness of an unbounded
alphabet count. A nonempty finite alphabet has eventually constant
count, and the empty alphabet gives just one multiset. The lemma
therefore applies in all the required cases.

\emph{Infinite rank.}
First let $\gamma=\omega^\delta\ge\omega^\omega$ with
$\gamma<\varepsilon_0$, and let $D(t)$ denote either the exact
additive count or the cumulative log-Matula count on this segment.
Use integer $t$ in the first case. Write $n_\xi$ for the multiplicity
of $\omega^\xi$ in the expanded Cantor form. For fixed $\xi<\delta$
and positive integer $h$, deleting $h$ copies gives
\[
  \mathbb P(n_\xi\ge h)=D(t-hw_\xi)/D(t)\longrightarrow1 .
\]
In particular a bounded coefficient has negligible probability,
as does a zero higher quotient at any fixed level $r$ since it
forces $n_{r+1}=0$.

Fix residue moduli for $n_0,\ldots,n_r$. In the Matula model
inserting one copy of the letter $i\le r$ maps the sample at
$t-w_i$ bijectively onto the part of the sample at $t$ with
$n_i\ge1$. Both sets have relative size $1-o(1)$ inside the latter
sample. Hence translating residue $i$ by one changes every cell
probability by $o(1)$. In the exact additive model translate the
multiplicities by
\[
   e_i+(i+1)e_{r+1}-(i+1)e_{r+2},
\]
where $e_j$ is a unit vector. The three costs are $i+1,r+2,r+3$,
so this translation preserves weight. Both it and its inverse are
defined on sets of relative size $1-o(1)$ by the deletion estimate.
Thus in either model the finitely many residue cells have
probabilities differing by $o(1)$. Their sum is one, proving joint
equidistribution. Removing finitely many initial values from a
progression costs $o(1)$ in probability.

Now let $\beta=\gamma c+\rho$, $c\in\mathbb N_{\ge1}$ and
$0\le\rho<\gamma$. Each of the $c$
full blocks has count $D(t-jw_\delta)\sim D(t)$ for $0\le j<c$,
and its prefix leaves the finite coefficients unchanged. If
$\rho>0$ has leading exponent $\xi<\delta$ with coefficient $h$,
the last partial block is bounded by the slice $n_\xi\le h$ in
the principal sample at $t-cw_\delta$. It is negligible. This
gives the limiting cylinder probabilities in
\eqref{eq:cylinder-large-law}. Summing over the disjoint accepting
cells of \eqref{eq:mso-buchi} proves the assertion at infinite rank.

\emph{Finite rank.}
Let $\beta=\omega^kc+\rho$ with $k,c\in\mathbb N_{\ge1}$ and
$0\le\rho<\omega^k$. Use \eqref{eq:mso-buchi} with parameter at
least $k$. Each full block has fixed higher coordinates. For the
cumulative counts the lower coordinates lie in a simplex
$\sum_{i<k}w_i n_i\le t-jw_k$. Its lattice count is asymptotic to
$t^k/(k!\prod_{i<k}w_i)$, by the simplex comparison in the proof
of Lemma~\ref{lem:fixed-start-finite-rank}. Substitution of
$n_i=a_i+b_i m_i$ divides this leading term by $b_i$ for each
restricted coordinate. A fixed lower coordinate loses a dimension,
as does the partial block, where $n_{k-1}$ is bounded. Thus both
cumulative models give the limiting cylinder probabilities in
\eqref{eq:cylinder-small-law}. Denote by $p$
the resulting probability after summing the disjoint accepting cells.

For the exact additive model write $D_\beta(n)$ for the total
and $a_n$ for the accepted count. Eliminating the cost-one
coordinate in each full block gives
\[
 D_\beta(n)\sim L_{k,c}n^{k-1},\qquad L_{k,c}=\frac{c}{(k-1)!\,k!}.
\]
Indeed the other weights are $2,\ldots,k$, and for $k\ge2$ the
partial block contributes $O(n^{k-2})$ by boundedness of $n_{k-1}$.
For $k=1$ the partial block is eventually empty and $D_\beta(n)=c$
eventually. The cumulative law gives
$\sum_{1\le n\le N}(a_n-pD_\beta(n))=o(N^k)$. Partial summation
with weight $n^{1-k}$ gives a weighted sum $o(N)$, since the
boundary term is $o(N)$ and the inner summands are
$o(n^k)O_k(n^{-k})=o(1)$. Replacing $n^{1-k}/L_{k,c}$ by $1/D_\beta(n)$
changes the sum by $o(N)$ because $0\le a_n\le D_\beta(n)$.
Division by $N$ proves the Ces\`aro assertion.
\end{proof}

\begin{remark}[Separation at $\varepsilon_0$]
At the full Matula endpoint $\varepsilon_0$, $n_0$ is the $2$-adic
valuation of a uniformly sampled positive integer up to $x$.
Its limiting distribution is $\mathbb P(n_0=k)=2^{-(k+1)}$,
$k\ge0$. Therefore the MSO sentence $n_0$ even has probability $2/3$
there, but $1/2$ for positional sampling. The first-order successor
sentence (existence of a greatest element) has probability $1/2$
in the Matula model and $1$ in the positional model.

For the additive norm put
$c_{\varepsilon_0}(n)=\#\{\alpha<\varepsilon_0:\|\alpha\|=n\}$.
The multiset of exponents gives the unordered family of subtrees
at the root. Recursion gives a bijection with unlabelled rooted
trees on $n+1$ vertices, as the norm counts edges.
Otter's rooted-tree asymptotic \cite{Otter1948} gives
$c_{\varepsilon_0}(n)\sim C\rho^{-n}n^{-3/2}$ with $C>0$ and
$0<\rho<1$. Deleting $h$ copies of the exponent zero therefore yields
\[
 \mathbb P(n_0\ge h)=
 \frac{c_{\varepsilon_0}(n-h)}{c_{\varepsilon_0}(n)}
 \longrightarrow\rho^h\qquad(h\in\mathbb N_0\text{ fixed}).
\]
Since $\rho^h\to0$, these tails also give tightness. We recover
the law $\mathbb P(n_0=k)\to(1-\rho)\rho^k$ of
\cite[Theorem~6]{WeiermannPAMS}. The even and successor probabilities
tend to $1/(1+\rho)$ and $\rho$, respectively. Thus the positional
law differs from both laws at the full endpoint. The companion paper
also treats other
additive notation norms at $\Gamma_0$ and Bachmann--Howard; the
present comparison makes no claim about positional codes beyond
our stated domains.
\end{remark}

\begin{remark}[Scope of the extension]
These are full MSO limit laws in the relational language of linear
orders. They also imply the corresponding weak MSO limit laws in
that language: within a well-order, finiteness of a set can be
expressed in full MSO by requiring every nonempty subset of it to
have a greatest element. No claim is made for added arithmetic
operations or predicates on notation trees. The limits are for
cumulative G\"odel-code bounds, not for individual exact-code layers.
The argument by finite types in Section~\ref{sec:mso-limit-laws}
proves the spectrum representation needed for existence. The
B\"uchi--Siefkes decision theorem enters the computation of the
rational limits in Corollary~\ref{cor:mso-computable}. Neither
step uses the additive generating-function asymptotics of
\cite{Weiermann2020}. The finite-rank error estimate is for each
fixed endpoint, as illustrated by Remark~\ref{rem:moving-small-endpoint}.
\end{remark}

\section{Power changes of the code bound}\label{sec:power-windows}

Fix an outer starting position $s\ge0$. In this section write $F_\beta$
for either $H^{(s)}_\beta$ with $\Omega=\varepsilon_0$, or
$H^{P,(s)}_\beta$ with $\Omega=\Gamma_0$ and a fixed pairing as in
Remark~\ref{rem:g-other-pairings}. Let $q_j$ be the digit cost of
$\omega^j$ for $j<\omega$. Thus $q_j=l_j$ for the classical code and
$q_j=P(1,G_P(j))$ for the paired code.

\begin{theorem}[Power windows]\label{thm:power-window}
Fix $c>1$. If $0<\beta<\omega^\omega$ has leading Cantor exponent $k$,
then
\[
 \lim_{x\to\infty}\frac{F_\beta(x^c)}{F_\beta(x)}=c^k .
\]
The remaining endpoints satisfy
\[
 \lim_{x\to\infty}\ \inf_{\omega^\omega\le\beta\le\Omega}
       \frac{F_\beta(x^c)}{F_\beta(x)}=+\infty .
\]
\end{theorem}

\begin{proof}
For a finite nonzero endpoint both counts are eventually constant.
For $1\le k<\omega$, the fixed-rank equivalent
$F_\beta(e^U)\sim C_{\beta}(U/\log U)^k$ is given by
Corollaries~\ref{cor:finite-rank-endpoint} and~\ref{cor:g-coefficients}
for the respective codes. Replacing $U$ by $cU$ gives the first assertion.

Now fix an integer $d\ge1$ and choose $1<r<c$. In the decreasing
word of indecomposable summands, separate the initial summands
$\ge\omega^d$ from the tail. For a fixed such prefix $B$ of
logarithmic weight $w$ and length $h$, the tail is determined by
$n=(n_0,\dots,n_{d-1})$. Denote its length by $L=\sum_{j<d}n_j$,
its starting position by $t=s+h$, and its weight by $W_t(n)$.
Put $D(n)=\sum_{j<d}q_jn_j$. A word of weight at most $U$ has
length $O(U/\log U)$ since its first $k$ positions cost at least
$\log(k!)$. Uniformly for $t,L\le C U/\log U$ with any fixed $C$,
\begin{equation}\label{eq:power-window-tail}
 W_t(n)=D(n)\log U+
 O_{d,C,q_0,\ldots,q_{d-1}}\left(\frac{U\log\log U}{\log U}\right).
\end{equation}
Indeed the first $\lfloor U/(\log U)^2\rfloor$ tail positions
contribute $O(U/\log U)$ to the absolute error for fixed $d,C$ and costs, since each
digit cost is at most $\max_{j<d}q_j$ and each
prime logarithm is $O_C(\log U)$. At every later position $i$,
\eqref{eq:prime-bound} gives $\log p_{t+i}=\log U+O_C(\log\log U)$.

Suppose all completions of $B$ lie below $\beta$. Take the union
of the half-open unit cubes $n+[0,1)^d$ with $w+W_t(n)\le U$ and
dilate it about the origin by $r$. If $y$ belongs to the dilated
cube for $n$, put $n'_j=\lfloor y_j\rfloor$. Its length is at most
$r(L+d)$ and $D(n')\le rD(n)+r\sum_{j<d}q_j$.
Choose the constant $C$ in \eqref{eq:power-window-tail} large enough
for both vectors: if $t,L\le C_*U/\log U$ initially, then
$r(L+d)\le 2r(C_*+d)U/\log U$ for all large $U$. The new constant is
fixed by $d,r,s$ and the original length bound, independently of $B$.
Applying \eqref{eq:power-window-tail} to both vectors yields
\[
 w+W_t(n')\le w+rW_t(n)+o(U)\le rU+o(U)<cU
\]
uniformly in $B$. The dilated union therefore lies in the cubes of
completions affordable at $cU$. Comparison of volumes shows that this
prefix contributes at least $r^d$ times its original count.

Writing $B$ also for the ordinal value of the prefix, its completions
form $[B,B+\omega^d)$. These are exactly the consecutive intervals
$[\omega^d\xi,\omega^d(\xi+1))$ of ordinal division by $\omega^d$.
Thus a cutoff $\beta<\Omega$ can truncate at most one such interval.
The endpoint $\Omega$ contains only complete intervals. At budget
$U$ the partial interval contains $O_d((1+U/\log U)^d)$ words:
the factorial length bound gives $O(U/\log U)$ for each tail
multiplicity as well as for the total length. Uniformly for
$\beta\ge\omega^\omega$, the denominator is at least
$F_{\omega^{d+1}}(e^U)\asymp (U/\log U)^{d+1}$, so the partial
interval contributes $O(\log U/U)$ of the count. Summing over the
complete intervals gives
\[
 \liminf_{U\to\infty}\inf_{\omega^\omega\le\beta\le\Omega}
       \frac{F_\beta(e^{cU})}{F_\beta(e^U)}\ge r^d .
\]
With $r>1$ fixed, $d$ is arbitrary.
\end{proof}

\begin{corollary}[Some sublinear increments have divergent ratios]
\label{cor:sublinear-counterexample}
For each fixed code and start as above there is a function $v(U)=o(U)$
such that
\[
 \lim_{U\to\infty}\inf_{\omega^\omega\le\beta\le\Omega}
       \frac{F_\beta(e^{U+v(U)})}{F_\beta(e^U)}=+\infty .
\]
\end{corollary}
\begin{proof}
For each $n\ge1$ apply Theorem~\ref{thm:power-window} with
$c_n=1+1/n$. Choose thresholds $U_n\to\infty$ strictly increasing
so that for every $U\ge U_n$ the infimum of the ratios at $c_n$ is
at least $n$. On $[U_n,U_{n+1})$ put $v(U)=U/n$, with arbitrary
values below $U_1$. Then $v(U)/U\to0$, and the displayed infimum is
at least $n$ throughout that interval.
\end{proof}

At finite rank Corollary~\ref{cor:finite-alphabet-shell} gives ratio
one at every nonnegative increment $v(U)=o(U)$, uniformly below each
fixed finite power of $\omega$. Above finite rank the iterated-logarithmic shell theorem gives ratio one uniformly for
all increments at most $U\exp(-B_j(U;a))$, for each fixed $j\ge0$
and $0<a<1$. These windows exceed
every fixed $U^\theta$ with $\theta<1$. Corollary~\ref{cor:sublinear-counterexample}
shows why allowing all sublinear increments would change the
conclusion. Section~\ref{sec:transition-windows} determines the
transition scale for the classical code and pairings satisfying \eqref{eq:log-power-P}.

The polynomial exponent in \eqref{eq:uniform-main} is optimal even
at each fixed $\beta\ge\omega^\omega$. Indeed $A(U)=F_\beta(e^U)$
grows faster than every fixed power of $U$, by the finite-rank
lower bounds. If $1\le w(U)\le U$ eventually and
$A(U+w(U))/A(U)\le1+Cw(U)/U$ eventually, set $U_{n+1}=U_n+w(U_n)$
starting sufficiently far out. Then
\[
 \log A(U_{n+1})-\log A(U_n)
 \le 2C\bigl(\log U_{n+1}-\log U_n\bigr).
\]
Summation and $U_{n+1}\le2U_n$ give $A(U)=O(U^{2C})$, a contradiction.
Taking $w(U)=U^\theta$ shows why $\epsilon=0$ is excluded.
Taking $w(U)=U\exp(-B_j(U;a))$ likewise excludes $\nu=1$ in
\eqref{eq:iterated-shell}.

\section{Exact transition scales for ordinal cutoffs}
\label{sec:transition-windows}

We consider the classical code and each fixed injective pairing
with the logarithmic growth condition \eqref{eq:log-power-P} of
Remark~\ref{rem:g-other-pairings}.
Write $F_\beta$ for the count at outer start $s$, $\Omega$ for the
full endpoint and $q(d)$ for the cost of a principal digit $d$.
As before, $q_i=q(\omega^i)$ and $\ell_s=\log p_{s+1}$.
Set
\[
 \zeta=\begin{cases}1&\text{for the classical code},\\
            \kappa P(1,1)&\text{under \eqref{eq:log-power-P}},\end{cases}
 \qquad \mathfrak k=\frac1{2\zeta}.
\]
The following constants apply to the four specific codes used
in the comparisons. For the last three rows $\kappa=2$.
\[
\begin{array}{l|ccc}
 \text{Code or pairing}& P(1,1)&\zeta&\mathfrak k\\ \hline
 \text{Classical}&\text{--}&1&1/2\\
 \text{Canonical }\pi_+\ \text{of \eqref{eq:gcode}}&1&2&1/4\\
 \text{Untranslated Cantor }\pi&4&8&1/16\\
 \text{De Troy }P_{\mathrm{DT}}&2&4&1/8
\end{array}
\]
Constants in estimates may depend on the code. Recall
$\omega_2=\omega^\omega$, $\omega_3=\omega^{\omega^\omega}$ and
$\chi(U)=(\log_2 U)^2/\log_3 U$ from \eqref{eq:hdef}.
At height three and a fixed outer start, $\mathfrak k$ is the
critical exponent in the family of widths $U\exp(-c\chi(U))$.
The exact width $U/K_{\omega_3}(T)$ is smaller even at
$c=\mathfrak k$.
In particular for the canonical paired code $\zeta=2$ and
$\mathfrak k=1/4$: the leading logarithmic growth constants at
heights two and three are both $1/4$, and the height-two critical
width is asymptotic to $2U\log_2 U/\log U$ for fixed start.

\subsection{Elementary upper and lower estimates}

\begin{lemma}[Growth at the two tower endpoints]\label{lem:transition-growth}
For each of these codes and each fixed start,
\begin{align}
 \log F_{\omega_2}(e^U)&\sim\mathfrak k\frac{(\log U)^2}{\log_2 U},
 \label{eq:transition-h2}\\
 \log_2 F_{\omega_3}(e^U)&\sim\mathfrak k\chi(U).
 \label{eq:transition-h3}
\end{align}
For the alphabet of indecomposable ordinals below $\omega_3$, if
$M_3^*(z)$ counts all digits of cost at most $z$ (including those
of the form $\omega^i$ with $i<\omega$), then
\begin{equation}\label{eq:transition-alphabet}
 \log M_3^*(z)\sim\mathfrak k\frac{(\log_2 z)^2}{\log_3 z}.
\end{equation}
\end{lemma}
\begin{proof}
In the classical case $q_i=l_i$. In the paired case
$G_P(i)=l_i^{P(1,1)}$ and $q_i=P(1,G_P(i))$. In both cases
\begin{equation}\label{eq:finite-cost-zeta}
 \log q_i=\zeta\log l_i+O\bigl(E_\sigma(\log l_i)\bigr)
       \sim\zeta i\log i .
\end{equation}
For the paired code use $\log(1+G_P(i))=P(1,1)\log l_i+o(1)$
and the fixed-factor estimate for $E_\sigma$ from
Remark~\ref{rem:g-other-pairings}. The classical code has
$q_i=l_i$ exactly. Lemma~\ref{lem:finite-exponent-growth}
proves \eqref{eq:transition-h2}
with $\mathfrak k=1/(2\zeta)$ at each fixed start.

Let $H^*_2(x)$ denote the unshifted count for the chosen code at
$\omega_2$. In the classical code the alphabet at $\omega_3$ consists
of $\omega^\xi$ with $\xi<\omega_2$, hence $M_3^*(z)=H^*_2(z)$.
In the paired code the same principal ordinals have the unique
representation $\psi_0(\xi)=\omega^\xi$, since $\xi<\omega_2
<\varepsilon_0$ and no fixed point of $\varphi_0$ is reached there.
Their costs are $P(1,G_P(\xi))$. For $z$ large set
\begin{equation}\label{eq:paired-inner-bounds}
 x_\pm(z)=\exp\!\left((\log z)/\kappa\ \pm
               D E_\sigma(\log z)\right).
\end{equation}
For sufficiently large fixed $D$, \eqref{eq:log-power-P} gives
$H^*_2(x_-(z))\le M_3^*(z)\le H^*_2(x_+(z))$. Indeed, all argument
codes up to $x_-(z)$ have paired cost at most $z$, while all argument
codes above $x_+(z)$ have paired cost greater than $z$. This follows
by bounding $\log P(1,v)$ between
$\kappa w\pm C E_\sigma(w)$ at $w=\log(1+v)$. Both envelopes
are eventually increasing, and $E_\sigma((\log z)/\kappa)
\sim E_\sigma(\log z)/\kappa$. Since
$\log_2 x_\pm(z)=\log_2 z-\log\kappa+o(1)$, the unshifted
height-two equivalent \eqref{eq:transition-h2} gives
\eqref{eq:transition-alphabet} for the paired code as well.

At budget $U$ there are at most $M_3^*(U/\log2)$ affordable letters,
with at most $1+\lfloor U/\log2\rfloor$ choices of each multiplicity.
This bounds $\log F_{\omega_3}(e^U)$ from above by
$M_3^*(U/\log2)\log(1+\lfloor U/\log2\rfloor)$. For a lower bound
sort every subset of the letters of cost at most $\sqrt U$. Even the
full set of these letters has weight at most
\[
 \sqrt U\, M_3^*(\sqrt U)\log p_{s+M_3^*(\sqrt U)}=U^{1/2+o(1)}<U,
\]
by \eqref{eq:transition-alphabet} and the prime bounds. Thus
$F_{\omega_3}(e^U)\ge 2^{M_3^*(\sqrt U)}$ for large $U$. Taking
logarithms twice and using $\log_2 U=o(\chi(U))$ proves
\eqref{eq:transition-h3}.
\end{proof}

\begin{theorem}[Stable windows adapted to the endpoint]\label{thm:endpoint-stable}
Fix the start $s$. Uniformly over $0<\beta\le\omega_2$, with
$0\le\Delta\le U$ and the right side sufficiently small, one has
\begin{equation}\label{eq:height2-sharp-window}
 \frac{F_\beta(e^{U+\Delta})}{F_\beta(e^U)}-1
 \ll_s\frac{(\log U)^2}{U\log_2 U}
       \left(1+\frac{\Delta}{\log(2+\Delta)}\right).
\end{equation}
In particular there is uniform stability at $\Delta=o(U\log_2 U/\log U)$.
For every $\epsilon>0$, uniformly over $0<\beta\le\omega_3$ and
$0\le\Delta\le U\exp(-(\mathfrak k+\epsilon)\chi(U))$,
\begin{equation}\label{eq:height3-stable}
 \frac{F_\beta(e^{U+\Delta})}{F_\beta(e^U)}-1
 \ll_{s,\epsilon}\exp(-\epsilon\chi(U)/2).
\end{equation}
\end{theorem}
\begin{proof}
Use all principal digits below the stated tower endpoint in
Theorem~\ref{thm:effective-shell}. At height two, inversion of
\eqref{eq:finite-cost-zeta} gives $K\sim\log T/(\zeta\log_2 T)$.
Since $T=U/\ell_s$ and $h=\Delta/\ell_s$, \eqref{eq:effective-error}
gives \eqref{eq:height2-sharp-window}. For $\Delta\le\sqrt U$
the bound tends to zero, and for $\Delta\ge\sqrt U$ it is
$O_s(\Delta\log U/(U\log_2 U))$.

For the classical and the two Cantor-paired costs one can also apply
Propositions~\ref{prop:lacunary-shell} and~\ref{prop:lacunary-fixed}
with $\lambda=2$. Indeed $l_{i+1}\ge2l_i$, and for the canonical
pairing $\pi_+(1,2v)-2\pi_+(1,v)=v^2\ge0$. Therefore
$q_{i+1}=\pi_+(1,l_{i+1})\ge2\pi_+(1,l_i)=2q_i$.
For the untranslated comparison code,
$\pi(1,2v)-2\pi(1,v)=v^2-1\ge0$ and
$l_{i+1}^4\ge 16l_i^4$, so the same separation holds there.
The estimate \eqref{eq:height2-sharp-window} uses no separation
hypothesis.

At height three \eqref{eq:transition-alphabet} gives
$\log K=(\mathfrak k+o(1))\chi(U)$ at fixed $s$. It suffices by
monotonicity to consider the largest permitted increment. There
$h\ge\sqrt T$ eventually and
$Kh/T=\exp(-(\epsilon+o(1))\chi(U))$. The last assertion of
Theorem~\ref{thm:effective-shell} gives \eqref{eq:height3-stable}.
\end{proof}

For comparison, the following elementary observation detects large
ratios from growth alone. It will help distinguish what the leading
growth equivalent gives from what is needed at the boundary.

\begin{lemma}[An obstruction from a growing budget]\label{lem:window-growth-obstruction}
Let $A(U)\ge1$ be nondecreasing. Suppose $w(U)>0$ is eventually
nonincreasing and at most one. If $A(U+Uw(U))/A(U)$ is eventually
bounded, then
\begin{equation}\label{eq:window-growth-obstruction}
 \log A(U)=O(\log U/w(U)).
\end{equation}
\end{lemma}
\begin{proof}
Choose $U_0$ so that the hypotheses hold for all $U\ge U_0$ and
$A(U+Uw(U))\le C A(U)$ there. Define
$U_{n+1}=U_n(1+w(U_n))$. This sequence tends to infinity, since if it
were bounded above by $V$, all its relative increments would be at
least $w(V)>0$. For $U_n\le U<U_{n+1}$, the inequalities
$\log(1+w(U_i))\ge w(U_i)/2\ge w(U)/2$ for $i<n$ imply
$n w(U)/2\le\log U_n-\log U_0\le\log U-\log U_0$.
Monotonicity and the ratio bound give
$\log A(U)\le\log A(U_{n+1})\le\log A(U_0)+(n+1)\log C$.
This proves \eqref{eq:window-growth-obstruction}.
\end{proof}

At every fixed $\beta\ge\omega_3$, apply the lemma to
$A(U)=F_\beta(e^U)$ and $w(U)=\exp(-c\chi(U))$ with
$0<c<\mathfrak k$. An eventual bound on the ratios would imply
$\log_2 A(U)\le(c+o(1))\chi(U)$, contrary to \eqref{eq:transition-h3}.
This proves an unbounded limsup by elementary means. We next
obtain a limit and settle the case $c=\mathfrak k$.

\subsection{Counting the digits below a moving cutoff}

Allow the starting position $s$ to vary. Write
$T=U/\ell_s$ and $\widehat A_{\beta,s}(T)=F_\beta(e^{\ell_s T})$.
For $\omega_2\le\beta<\Omega$ write $\beta=\delta_\beta c+\rho$,
where $\delta_\beta$ is the largest principal summand, $1\le c<\omega$
and $\rho<\delta_\beta$. Let $\mathcal D_\beta$ consist of all
nonzero principal digits strictly below $\delta_\beta$. At $\Omega$
use the full alphabet. Put
\begin{equation}\label{eq:Kbeta}
 K=K_\beta(T)=\#\{d\in\mathcal D_\beta:q(d)\le2T\}.
\end{equation}
This count uses the individual digit costs. It includes digits of
cost in $(T,2T]$, even though none can occur at budget $T$.
For $\beta<\Omega$ it excludes $\delta_\beta$ even when a copy
of that digit can occur.
Every finite weakly decreasing word on $\mathcal D_\beta$ lies below
$\beta$ by additive indecomposability. A word below $\beta$ can
use at most one other distinct digit, namely $\delta_\beta$ if
$\beta<\Omega$. We keep its multiplicity as a separate coordinate.

\begin{lemma}[Digits of small cost]\label{lem:cheap-digits}
Let $y=\log T$, $R=T\exp(-\sqrt y)$ and
$\mathcal C=\{d\in\mathcal D_\beta:q(d)\le R\}$, with $n=|\mathcal C|$.
Uniformly in $\omega_2\le\beta\le\Omega$ as $T\to\infty$,
\begin{equation}\label{eq:cheap-comparison}
 K\gg y/\log y,\qquad
 \log K=o(y^\eta)\ \ (\eta>0),\qquad n/K\longrightarrow1 .
\end{equation}
In particular $K_\beta(T')/K_\beta(T)\to1$ uniformly whenever
$T/2\le T'\le2T$.
\end{lemma}
\begin{proof}
Every $\mathcal D_\beta$ contains all $\omega^i$ with finite $i$.
Use \eqref{eq:finite-cost-zeta} for the first bound and the full
alphabet estimates \eqref{eq:H-strong-alphabet} and
Remark~\ref{rem:g-other-pairings}, with exponent $\eta/2$, for the
second. For the classical code the digits are indexed by an initial
segment of exponents, with costs given by the unshifted classical
code. In comparing the bounds $R$ and $2T$, the lower logarithmic
budget is asymptotic to $y$ and the increment is $O(\sqrt y)$.
Theorem~\ref{thm:uniform-endpoints} with $\theta=2/3$ gives
$K\le(1+o(1))n$.

For the paired code the set of pairs $(a,b)$ for which
$\psi_a(b)\in\mathcal D_\beta$ is downward closed in each variable.
Monotonicity in $b$ was shown in Section~\ref{sec:gamma0}.
If $a<a'$, then $\psi_{a'}(b)$ is a limit above $b$ fixed by
$\varphi_a$. Hence
\[
 \psi_a(b)\le\varphi_a(b+1)<\varphi_a(\psi_{a'}(b))=\psi_{a'}(b).
\]
Let $S(X,Y)$ count the pairs in this set with $G_P(a)\le X$ and
$G_P(b)\le Y$. For a sufficiently large constant $D$ depending on
the pairing, set
\[
 X=\exp(y/\kappa-D E_\sigma(y)),\qquad
 Y=\exp(y/\kappa+D E_\sigma(y)).
\]
The two logarithmic envelopes $\kappa z\pm C E_\sigma(z)$ are
eventually increasing. At $z=\log(2X)$ and at $z=\log Y$ one has
$E_\sigma(z)\sim E_\sigma(y)/\kappa$ by monotonicity and the
fixed-factor estimate. Choose $\kappa D>C/\kappa+1$. Since
$E_\sigma(y)/\sqrt y\to\infty$, the upper envelope at $\log(2X)$
is at most $y-\sqrt y$ and the lower envelope at $\log Y$ exceeds
$y+\log 2$ eventually. Thus pairs of argument codes at most $X$ have
cost at most $R$, and a code exceeding $Y$ forces cost above $2T$.
The finitely many small pairs are absorbed as $R\to\infty$. Hence
\[
 S(X,X)\le n\le K\le S(Y,Y).
\]
On each nonempty section in one coordinate the count is an
unshifted segment count. Put $v=\log X\sim y/\kappa$ and fix
$0<\theta<\sigma$. Since $(\log v)^\theta=o((\log y)^\sigma)$,
\[
 \log(Y/X)=2D E_\sigma(y)
       =o\!\left(v\exp(-(\log v)^\theta)\right).
\]
The polynomial inverse bound gives the full-alphabet estimate
\eqref{eq:strong-alphabet} by Remark~\ref{rem:g-other-pairings}.
Corollary~\ref{cor:near-linear} at start zero therefore bounds the
count increase by a relative $o(1)$ uniformly in the initial segment.
Apply it to the first coordinate and sum over the second, then
interchange their roles. Empty sections contribute zero. This gives
\[
 S(Y,Y)\le(1+o(1))S(X,Y)\le(1+o(1))S(X,X),
\]
uniformly even when the sections depend on $T$.
Finally, for $T/2\le T'\le 2T$ the small-cost threshold at the larger
budget is below twice the smaller budget for large $T$. The last
claim follows by squeezing the intermediate count.
\end{proof}

\subsection{The ratio at the transition scale}

\begin{primelemma}[Uniform control of prime positions]\label{lem:prime-displacement}
Let $J,K\to\infty$ with $\log K=o(\sqrt{\log J})$. For each
fixed $D>0$ and all sufficiently large $J,K$ along this limit,
\[
  \log p_{i'}\le\log p_i+(D+1)/K
  \qquad\bigl(i\ge J,\quad 1\le i'\le(1+D/K)i+2K+2\bigr)
\]
uniformly in the positive integer indices $i,i'$.
\end{primelemma}
\begin{proof}
Write $\pi_{\rm pr}$ for the prime counting function. By
\cite[Corollary~1.3, (1.6)]{JohnstonYang2023}, absorbing a power
of the logarithm into the exponential for a smaller $c>0$,
\[
  \pi_{\rm pr}(x)=\operatorname{li}(x)+O(xe^{-c\sqrt{\log x}}).
\]
For $x=p_i$, the integral from $x$ to $x(1+(D+1)/K)$ is
asymptotic to $(D+1)x/(K\log x)$. The error relative to
$x/(K\log x)$ is $O(K\log x\,e^{-c\sqrt{\log x}})=o(1)$ uniformly
for $x\ge p_J$, since $\log x\ge\log J$ and
$\log K=o(\sqrt{\log J})$. Hence
\[
 \pi_{\rm pr}(x(1+(D+1)/K))-\pi_{\rm pr}(x)
    =(D+1+o(1))i/K .
\]
This exceeds $Di/K+2K+2$ eventually because $K^2=o(J)$.
Taking logarithms proves the estimate.
\end{proof}

\begin{wordproposition}[A sufficient condition for the word-count ratio]
\label{prop:cheap-word-transition}
Use the ordered words, prime weights and lexicographic order of
Section~\ref{sec:common-blocks}, with positive integer letter costs
$q(d)$ having finite sublevels. Admit either all words or all words
strictly below a given nonempty word $w^*$. In the first case let
$\mathcal E$ be the whole alphabet. In the second let $\mathcal E$
consist of the letters strictly smaller than the first letter $d_0$
of $w^*$. Let $A(V)$ count admissible words of weight at most
$\ell_s V$. For $T\to\infty$ put $y=\log T$, $R=T e^{-\sqrt y}$ and
\[
 K=\#\{d\in\mathcal E:q(d)\le2T\},\qquad
 \mathcal C=\{d\in\mathcal E:q(d)\le R\},\qquad n=|\mathcal C|.
\]
The alphabet, costs, cutoff and start may vary with $T$.
Suppose the least-letter cost stays bounded and
\begin{equation}\label{eq:word-concentration}
 K\gg y/\log y,\qquad \log K=o(y^\eta)\quad(\eta>0),
 \qquad n/K\longrightarrow1.
\end{equation}
Then for each $D>0$,
\[
  \sup_{|t|\le D}
  \left|\frac{A(T+tT/K)}{A(T)}-e^t\right|\longrightarrow0 .
\]
Each ratio uses the same alphabet, costs, cutoff and start in both
counts.
\end{wordproposition}
\begin{proof}
First fix $t>0$ and normalize weights by $\ell_s$. Every word on
$\mathcal E$ is admitted. In the case of a cutoff $w^*$, an admissible
word can use at most one further distinct letter, $d_0$, which may
occur several times. Every letter of the word is at most $d_0$.

\paragraph{Upper bound.}
Divide the increment into $m$ equal parts for a fixed integer $m>t$.
Keep the same $K$ and $\mathcal C$ throughout. Each normalized width
is $h=tT/(mK)\ge\sqrt T$ eventually. All upper budgets are at most
$2T$. Write $(X,X+h]$ for one part, $A_-=A(X)$ and $A_+=A(X+h)$.

Restrict to the $K$ letters counted above and, in the cutoff case,
the leading letter $d_0$ if affordable. This finite
alphabet contains every word counted at the two budgets. Apply
\eqref{eq:one-fibre} at lower endpoint $X$ and width $h$ to each of
the $n$ letters in $\mathcal C$, leaving the other multiplicities
unrestricted. The last-copy bound
is $O(R\log T)$ by \eqref{eq:normalized-primes}. There are at most
$K-n+1$ remaining letters, including the possible leading digit.
None is the least letter when $T$ is large. For each, use
\eqref{eq:two-fibre} and the bound $B R_h\ll_b h$ from that proof.
Each word in the shell has normalized weight greater than $X$.
Summing the block weights gives
\[
 X(A_+-A_-)
 \le \bigl(nh+O(nR\log T)+O((K-n+1)h)\bigr)A_+ .
\]
Here $X\ge T$, and \eqref{eq:word-concentration} gives
$K R\log T=o(T)$ and $n/K\to1$.
Thus $(A_+-A_-)/A_+\le t/m+o(1)$. Multiplication over the $m$ parts
gives a uniform upper limit at most $(1-t/m)^{-m}$. Let $m\to\infty$
to obtain $e^t$.

\paragraph{A fixed set of leading digits.}
For the lower bound put
\[
 J=\lceil\exp(y^{1/4})\rceil,\qquad
 l=\lceil K y^{-1/4}\rceil,\qquad
 B_0=\sum_{\substack{d\in\mathcal E\\q(d)\le2T}}
       \log\frac{2T}{q(d)} .
\]
List the $n$ digits of $\mathcal C$ in decreasing order.
For large $T$ we have $l<n$. On the first $l$ digits keep all
multiplicities fixed during the dilation below. We show that, apart
from $o(A(T))$ words, at least one of these $l$ digits occurs
at least $J$ times and, when there is a cutoff, has a multiplicity
different from its multiplicity in $w^*$.

Indeed, for the $K$ letters counted at $2T$ choose each
multiplicity independently between $0$ and
$\lfloor T/(C K y q(d))\rfloor$, with all other multiplicities zero.
The length and the sum of the digit costs are at most $T/(Cy)$.
For a sufficiently large absolute $C$, \eqref{eq:normalized-primes}
puts the whole box inside budget $T$. These words are below the
cutoff. Since $1+\lfloor x\rfloor\ge x$,
\begin{equation}\label{eq:transition-box}
 \log A(T)\ge B_0-O(K\log(Ky)).
\end{equation}
Conversely each of the $K$ multiplicities has at most $4T/q(d)$
choices, and the possible extra leading multiplicity has at most
$1+\lfloor T\rfloor$ choices. A word failing our requirement has at
most $J+1$ choices on each of the first $l$ digits, since the
multiplicity there must be below $J$ or equal to one specified value.
For the full word set omit the latter alternative. Each such digit has
$T/q(d)\ge e^{\sqrt y}$. Thus the number of failures is at most
\[
 \exp\!\left(B_0+O(K+y)-l\bigl(\sqrt y-\log(J+1)\bigr)\right).
\]
This is $o(A(T))$ by \eqref{eq:transition-box}, since
$K\log(Ky)+y=o(Ky^{1/4})$ by \eqref{eq:word-concentration}.

For each retained word vary only the last $f=n-l$ digits of
$\mathcal C$. All other multiplicities are frozen. The prefix
consisting of all entries at least as large as the $l$th digit of
$\mathcal C$ has at least $J$ positions. When there is a cutoff, comparison with $w^*$ is already decided
at or above that digit. Indeed, at least one multiplicity there
differs, and the largest differing digit decides the lexicographic
order, even if it occurs only in $w^*$. Consequently every change of
the free multiplicities preserves the cutoff. We have $f/K\to1$,
and the set of free coordinates is common to all retained words.

Choose $0<t'<t$ and put $r=1+t'/K$. With our choice of $J$,
\eqref{eq:word-concentration} gives $\log K=o(y^{1/8})=
o(\sqrt{\log J})$. Lemma~\ref{lem:prime-displacement} with $D=t$ therefore
gives, including the outer shift $s$ in the indices,
\begin{equation}\label{eq:prime-dilation}
 \log p_{i'}\le\log p_i+O_t(1/K)
 \quad(i\ge J,\ 1\le i'\le ri+2K+2).
\end{equation}

\paragraph{Dilation of the free coordinates.}
For each choice of the frozen multiplicities take the disjoint
half-open unit cubes based at the retained free vectors and dilate
them by $r$ about the origin in $\mathbb R^f$. Round a point of the
image down coordinatewise. If an old block has multiplicity $m_0$
and $a$ preceding positions, the new multiplicity $m_1$ and number
$a'$ of preceding positions satisfy
\[
 m_1\le r m_0+2,\qquad a'\le ra+2K .
\]
This includes frozen blocks, where $m_1=m_0$. The total new length
is at most $rT+2K\le2T$ eventually.

The fixed prefix costs the same as before. For each block after it,
of digit cost $q$, write the new block weight as
\[
 \frac{q}{\ell_s}\int_0^{m_1}\log p_{s+a'+\lceil u\rceil}\,du .
\]
Integrate first up to $\min(m_1,rm_0)$ and set $u=rv$. For $v>0$
the old index $i=s+a+\lceil v\rceil$ is at least $J$ and
\[
 s+a'+\lceil rv\rceil\le r(s+a+\lceil v\rceil)+2K+1 .
\]
By \eqref{eq:prime-dilation} this part costs at most $r$ times the
old block weight plus $O_t(qm_0/(K\ell_s))$. The same estimate
covers frozen blocks that move. Any excess length is at most two,
occurs only in a free block, and costs $O(R\log T)$ per block. This
includes a new block with $m_0=0$. Since all positions after the
prefix have prime logarithm at least $\log J$, their old digit
costs sum to at most $T\ell_s/\log J$. The new normalized weight
is therefore at most
\[
 rT+O_t\!\left(\frac{T}{K\log J}+KR\log T\right)
       =rT+o(T/K)< T+tT/K.
\]
Here $K^2 e^{-\sqrt y}\log T\to0$ by \eqref{eq:word-concentration}.

Each dilated cube lies in the union of the admissible unit cubes
at the new budget. Dilation preserves disjointness for given frozen
data, and distinct frozen data label disjoint families. Comparing
volumes and then summing over those data yields
\[
 \frac{A(T+tT/K)}{A(T)}\ge (1-o(1))r^f .
\]
The uniform lower limit is at least $e^{t'}$. Let $t'\uparrow t$
to finish the positive case.

\paragraph{Uniformity and negative increments.}
The case $t=0$ is immediate. Monotonicity and a finite grid in $t$
give uniform convergence on every compact subinterval of $[0,\infty)$.
For $0\le t\le D$ put $V=T-tT/K$. The same positive-step estimates
apply with base budget $V$ and with the $K$ letters and cheap set
chosen at $T$. To see this, $V/T=1+O_D(1/K)$ and every upper budget
for a bounded positive step from $V$ is below $2T$. In the upper
bound each subsidiary shell has lower endpoint $X\ge V$, so its
left side is at least $V(A_+-A_-)$. The last-copy estimate for
the cheap letters remains $O(R\log T)$ throughout. In the box
estimate replacing $T$ by $V$ changes
$\sum_{q(d)\le 2T,\ d\in\mathcal E}\log(2T/q(d))$
by $K\log(V/T)=O_D(1)$ when the numerator inside the logarithm is
changed to $2V$. Each cheap letter satisfies
$V/q(d)\ge (V/T)e^{\sqrt y}$, so the exceptional-word estimate
still applies. Finally $K^2 R\log V=o(V)$ gives the same rounding
bound. All estimates are uniform over these base budgets. The reverse
step from $V$ to $T$ has parameter $(T-V)K/V=t+o(1)$.
A finite grid and monotonicity in the positive step give the ratio
$A(T)/A(V)=e^t+o(1)$ uniformly, and taking reciprocals completes
the proof.
\end{proof}

\begin{theorem}[Exact transition at a moving endpoint]\label{thm:exact-transition}
For the classical code and for each fixed injective pairing satisfying
\eqref{eq:log-power-P}, the following holds for every $D>0$.
\begin{equation}\label{eq:exact-transition}
 \sup_{\substack{s\ge0,\ \omega_2\le\beta\le\Omega\\ |t|\le D}}
 \left|
 \frac{\widehat A_{\beta,s}(T+tT/K_\beta(T))}{\widehat A_{\beta,s}(T)}-e^t
 \right|\longrightarrow0\qquad(T\to\infty).
\end{equation}
In particular, along any sequence of starts and endpoints in this
range with $T\to\infty$, a nonnegative increment $\Delta$ of the
original logarithmic budget $U=\ell_s T$ gives ratio tending to one
if and only if $\Delta K_\beta(T)/U\to0$. It gives ratio tending to
infinity if and only if $\Delta K_\beta(T)/U\to\infty$.
\end{theorem}

\begin{proof}
Expand each ordinal into its decreasing word of principal summands.
Below $\Omega$ the cutoff is the word for $\beta$, and at $\Omega$
all words are admitted. Lemma~\ref{lem:cheap-digits} verifies the
three hypotheses of Proposition~\ref{prop:cheap-word-transition},
uniformly in the endpoint. This proves \eqref{eq:exact-transition}
for every sequence of starts and endpoints. The assertions for
nonnegative increments follow by monotonicity and comparison with
fixed positive parameters, passing to a subsequence for the converses.
\end{proof}

\subsection{Evaluation at the two tower endpoints}

\begin{corollary}[The two transitions]\label{thm:explicit-divergent}
Fix the outer start $s$. At height two, for every fixed $d>0$,
\begin{align}
 \lim_{U\to\infty}\frac{F_{\omega_2}(\exp(U+dU\log_2 U/\log U))}
                              {F_{\omega_2}(e^U)}
 &=\exp(2d\mathfrak k),\label{eq:height2-critical}\\
 \lim_{U\to\infty}\ \inf_{\omega_2\le\beta\le\Omega}
 \frac{F_\beta(\exp(U+dU\log_2 U/\log U))}{F_\beta(e^U)}
 &=\exp(2d\mathfrak k).\label{eq:height2-minimum}
\end{align}
For $\Delta/(U\log_2 U/\log U)\to\infty$ the ratios tend to infinity
uniformly over $\beta\ge\omega_2$.

At height three put $\Delta_c=U\exp(-c\chi(U))$. Then
\begin{align}
 \sup_{0<\beta\le\omega_3}
 \frac{F_\beta(e^{U+\Delta_c})}{F_\beta(e^U)}
       &\longrightarrow 1 &&(c>\mathfrak k),\label{eq:height3-upper}\\
 \inf_{\omega_3\le\beta\le\Omega}
 \frac{F_\beta(e^{U+\Delta_c})}{F_\beta(e^U)}
       &\longrightarrow+\infty &&(0<c\le\mathfrak k).
       \label{eq:height3-divergent}
\end{align}
In particular the equality case belongs to the divergent range.
\end{corollary}
\begin{proof}
The function $K_\beta(T)$ is nondecreasing in $\beta$. At the
first endpoint, $K_{\omega_2}(T)\sim\log U/(\zeta\log_2 U)$ at
fixed $s$. Apply Theorem~\ref{thm:exact-transition} at $\omega_2$.
For the infimum, compare at each $\beta$ with the increment
$tU/K_\beta(T)$ for any fixed $t<d/\zeta$ with $t>0$, and let
$t\uparrow d/\zeta$. The matching upper bound comes from $\omega_2$.
The assertion for larger widths follows by letting $d$ grow.

At height three, \eqref{eq:height3-stable} proves stability for
$c>\mathfrak k$. When $0<c<\mathfrak k$ we have
$K_{\omega_3}(T)e^{-c\chi(U)}\to\infty$ by \eqref{eq:transition-alphabet}.
Uniform divergence follows from Theorem~\ref{thm:exact-transition}
and monotonicity of $K_\beta$. To decide the case $c=\mathfrak k$
we prove the more precise estimate
\begin{equation}\label{eq:second-order-K}
 \log K_{\omega_3}(T)
 =\mathfrak k\chi(U)
  \left(1+\frac{3/2+\log\zeta+o(1)}{\log_3 U}\right).
\end{equation}

Indeed $p_j\sim j\log j$ by the prime number theorem. Summing
$\log p_j=\log j+\log_2 j+o(1)$ from $j=2$ to $i$, Stirling's
formula and partial summation give
$\log l_i=i(\log i+\log_2 i-1+o(1))$. Since
$E_\sigma(v)=o(v/\log v)$ and $\log l_i\sim i\log i$, the error
$O(E_\sigma(\log l_i))$ in \eqref{eq:finite-cost-zeta} is $o(i)$.
It follows that
\[
 \log q_i=\zeta i(\log i+\log_2 i-1+o(1)).
\]
Here $\sum_{2\le j\le i}\log_2 j=i\log_2 i+O(i/\log i)$.
To count all indices below a cost threshold, fix $\epsilon>0$. For
all sufficiently large $i$, the two increasing functions
$g_\pm(i)=\zeta i(\log i+\log_2 i-1\pm\epsilon)$ bound $\log q_i$.
At $i=\lfloor v(1+a/\log v)/(\zeta\log v)\rfloor$, for fixed $a$,
\[
 g_\pm(i)=v\left(1+\frac{a-1-\log\zeta\pm\epsilon+o(1)}{\log v}\right).
\]
Use $a=1+\log\zeta-2\epsilon$ for the upper envelope and
$a=1+\log\zeta+2\epsilon$ for the lower envelope. The first index
and all smaller ones eventually have $\log q_i\le v$, and every index
from the second onward has $\log q_i>v$. Letting $\epsilon\downarrow0$
gives the count of Lemma~\ref{lem:finite-exponent-growth} even for
oscillating costs,
\[
 J(v)=\frac{v}{\zeta\log v}
       \left(1+\frac{1+\log\zeta+o(1)}{\log v}\right).
\]
Integration by parts, once for the leading term, yields
\[
 D(L)=\int_0^L J(v)\,dv
     =\frac{L^2}{2\zeta\log L}
       \left(1+\frac{3/2+\log\zeta+o(1)}{\log L}\right).
\]
To apply Lemma~\ref{lem:finite-exponent-growth} at start zero, let
$x$ denote the inner code bound, $V=\log x$ its logarithmic budget
and $L=\log V$. The upper and lower estimates there for
$\log H^*_2(x)$ shift $L$ by at most $O(\log L)$, with an extra
$O(J(L+O(1)))$ on the upper side. Since $J(L+O(\log L))=O(L/\log L)$, their total
error from $D(L)$ is $O(L)$, negligible at the displayed precision.

Finally $K_{\omega_3}(T)=M_3^*(2T)$. By the comparison with $H^*_2$
in Lemma~\ref{lem:transition-growth}, we use
$x=2T$ in the classical case and $x=x_\pm(2T)$ from
\eqref{eq:paired-inner-bounds} in the paired case. Each choice gives
$L=\log_2 x=\log_2 U+O_s(1)$ at fixed $s$. A bounded change in $L$
changes $D(L)$ by $O(L/\log L)$, which is $o(L^2/(\log L)^2)$.
This proves \eqref{eq:second-order-K}. As $3/2+\log\zeta>0$,
\[
 \frac{\Delta_{\mathfrak k}}{U/K_{\omega_3}(T)}
   =K_{\omega_3}(T)e^{-\mathfrak k\chi(U)}
   \longrightarrow\infty .
\]
Thus the boundary width is already above the exact transition
scale by a factor tending to infinity. The same comparison as for
$c<\mathfrak k$ completes the proof.
\end{proof}

With a moving start the alternatives
\eqref{eq:height3-upper} and \eqref{eq:height3-divergent} hold
uniformly as $T\to\infty$ for $\Delta_c=U\exp(-c\chi(T))$.
Indeed $L=\log_2 T+O(1)$ in the preceding calculation,
independently of $s$. This gives \eqref{eq:second-order-K} with
$T$ replacing $U$ on the right. For $c>\mathfrak k$ use
Theorem~\ref{thm:effective-shell} with the full height-three
alphabet and normalized increment $h=T\exp(-c\chi(T))\ge\sqrt T$.
Then $Kh/T=\exp(-[c-\mathfrak k+o(1)]\chi(T))$, which absorbs any
fixed power of $\log T$. For $c\le\mathfrak k$ with $c>0$ the
comparison with Theorem~\ref{thm:exact-transition} is unchanged.
The distinction between the two arguments of $\chi$ matters.
For example, if $s=\lceil\exp(\exp T)\rceil$ and $U=T\ell_s$,
then $U\sim Te^T$ and $\chi(U)\sim(\log T)^2/\log_2 T$.
Thus $K_{\omega_3}(T)e^{-c\chi(U)}\to0$ for every fixed $c>0$,
giving stability at $\omega_3$ for these widths.

At a fixed outer start, increments $U/(\log U)^p$ give uniform
divergence at and above $\omega_3$ for every fixed $p>0$, and at
and above $\omega_2$ for $0<p<1$. The scale $U/K_\beta(T)$ also applies at
intermediate and higher endpoints, even when no explicit equivalent
for the digit count is available. Condition \eqref{eq:log-power-P} ensures that the digits of small
cost account for a proportion tending to one, as required by
Proposition~\ref{prop:cheap-word-transition}. The shell and logical laws of
the earlier sections require only the inverse bound of
Remark~\ref{rem:g-other-pairings}.

\subsection{Why the inverse bound alone does not suffice}

The number of digits available at a budget can overstate the
number of multiplicities that can vary substantially. This can
happen even if every digit counted by $K_\beta(T)$ fits individually
at budget $T$.

\begin{proposition}[Two subsequential transitions for an irregular pairing]
\label{prop:pairing-obstruction}
There is an injection $P$ on positive pairs, strictly increasing
in each variable, such that
\[
 (u+v)^2\ll P(u,v)\ll (u+v)^{17},
\]
and a sequence $T_j\to\infty$ with the following property.
Put $A=\widehat A_{\omega_2,0}$ and $W_j=T_j^2$. For all sufficiently
large $j$ the two budgets give the same count
$K_j=K_{\omega_2}(T_j)=K_{\omega_2}(W_j)$. Uniformly for $t$ in
every compact real interval,
\[
 \frac{A(T_j+tT_j/K_j)}{A(T_j)}\longrightarrow e^{t/8},
 \qquad
 \frac{A(W_j+tW_j/K_j)}{A(W_j)}\longrightarrow e^t .
\]
For each fixed $c>0$ and $t\ne0$, the ratio at increment
$ctT/K_{\omega_2}(T)$ therefore has two distinct subsequential limits.
\end{proposition}
\begin{proof}
Put $N_0=0$, $N_j=8^j$ and $T_j=8l_{N_j}^2$ for $j\ge1$, where
$l_i$ is the product of the first $i$ primes. Using the translated
Cantor pairing, put $z_i=\pi_+(1,l_i)=l_i(l_i+1)/2$. Define
\[
 f(n)=
 \begin{cases}
 n,&1\le n<z_1,\\
 n+5T_j/8,&z_{N_{j-1}+1}\le n<z_{N_j+1}\quad(j\ge1),
 \end{cases}
 \qquad P(u,v)=f(\pi_+(u,v)).
\]
The map $f$ is strictly increasing, and $P$ is injective and strictly
increasing in each argument.
The lower growth bound follows from $f(n)\ge n$. In the $j$th
interval, $\pi_+(u,v)\ge z_{N_{j-1}+1}$ gives
$u+v\gg l_{N_{j-1}+1}$. Since $\log l_n\sim n\log n$,
$T_j=l_{N_{j-1}+1}^{16+o(1)}$ as $j\to\infty$, proving the upper
bound after adjusting the constant on finitely many intervals.

Here $P(1,1)=1$, so $G_P(i)=l_i$ and $q_i=f(z_i)$. The new
digits $N_{j-1}<i\le N_j$ satisfy
\[
  5T_j/8<q_i\le 3T_j/4 .
\]
All later digits cost more than $2T_j$. Thus $K_j=N_j+1$,
including $i=0$, and each of these digits occurs as a one-letter
word at $T_j$.

Fix $D>0$ and, for $|t|\le D$, write $T=T_j$, $K=K_j$,
$V=T+tT/K$, $y=\log T$ and $Z=T\log 2/y$. Let $B_j(V)$ count
words using only the $d=N_{j-1}+1$ old digits, including $i=0$,
at normalized budget $V$ and start zero. Their maximum cost $Q_j$
satisfies $Q_j\ll T_{j-1}=T^{1/8+o(1)}$ for $j\ge2$,
and $d/K\to1/8$.

At budget $V$ every word using a new digit has exactly one such
entry, in the first position. Indeed, each costs more than $5T/8$
even at the first prime, and digits with index $i>N_j$ cost more than $2T$.
The positional weight of the old tail, before division by $\log2$,
is at most $(3T/8+DT/K)\log2$. Its first $\lceil\sqrt T\rceil$
entries have total unweighted digit cost at most
$\lceil\sqrt T\rceil Q_j=o(Z)$. All subsequent prime logarithms
are at least $y/2$. Consequently the total unweighted cost of the
tail is at most $(3/4+o(1))Z$, uniformly in $t$.
Conversely, an old multiplicity vector of unweighted cost at most
$0.95Z$ has length at most $0.95Z<T$. All prime logarithms in its
word are at most $y+O(\log y)$, so its positional weight fits
within $V\log2$ for all large $j$, uniformly in $t$.

Let $L_j(W)$ count nonnegative integer vectors $(m_i)_{i<d}$ with
$\sum_{i<d}q_i m_i\le W$. Rounding down in the weighted simplex
and covering its lattice points by unit cubes gives
\[
 \frac{W^d}{d!\prod_{i<d}q_i}\le L_j(W)\le
 \frac{(W+\sum_{i<d}q_i)^d}{d!\prod_{i<d}q_i}.
\]
Since $\log T\sim2N_j\log N_j$, we have $dQ_j=o(Z)$.
There are at most $K$ choices of the new digit, and
$B_j(V)\ge L_j(0.95Z)$. Thus for all large $j$,
\[
 0\le \frac{A(V)-B_j(V)}{B_j(V)}
 \le \frac{K L_j((3/4+o(1))Z)}{L_j(0.95Z)}
 \le K\left(\frac{0.8}{0.95}\right)^d=o(1)
\]
uniformly for $|t|\le D$.

For the ordered alphabet of the $d$ old digits, the least cost is
$1$. At every reference budget $X\in[T/2,2T]$ the maximum cost
$Q_j$ lies below $X\exp(-\sqrt{\log X})$ for all large $j$.
Thus both digit counts in Proposition~\ref{prop:cheap-word-transition}
equal $d$. The remaining size hypotheses follow from
$d\asymp y/\log y$ and $\log d=O(\log y)$. That proposition for
unrestricted decreasing words on this alphabet gives
\[
 \frac{B_j(T+vT/d)}{B_j(T)}=e^v+o(1)
\]
uniformly on compact $v$-intervals. Taking $v=td/K$ and using
$A(V)/B_j(V)\to1$ at both budgets proves the first limit.

Since $N_{j+1}=8N_j$ and $\log l_n\sim n\log n$, we have
$T_{j+1}=T_j^{8+o(1)}$. At budget $W_j$, the costs up to index $N_j$
are at most $3T_j/4$, while all subsequent costs exceed
$5T_{j+1}/8>2W_j$ for large $j$. Thus $K_{\omega_2}(W_j)=N_j+1=K_j$.
Every counted cost lies below $W_j\exp(-\sqrt{\log W_j})$.
Moreover $\log W_j\sim4N_j\log N_j$, so
$K_j\asymp\log W_j/\log_2 W_j$ and
$\log K_j=o((\log W_j)^\eta)$ for each $\eta>0$. Apply
Proposition~\ref{prop:cheap-word-transition} to all decreasing words
on the finite-exponent digits at reference budget $W_j$. This gives
the second limit uniformly on compact intervals. Substitution of
$ct$ for $t$ gives the respective limits $e^{ct/8}$ and $e^{ct}$.
\end{proof}

The example satisfies the inverse bound in
Remark~\ref{rem:g-other-pairings}, so the earlier pointwise logical
laws still apply. The two subsequences suggest that the scale should
depend on how much of the budget is spent on the latest group of digits.

\subsection{An adaptive transition scale for the irregular pairing}

\begin{samepage}
\begin{theorem}[Transition at all large budgets for the pairing of
Proposition~\ref{prop:pairing-obstruction}]\label{thm:adaptive-transition}
Use the injection $P$ constructed in the proof of
Proposition~\ref{prop:pairing-obstruction} and let
$A(V)=\widehat A_{\omega_2,0}(V)$, with log-weight budget $V\log 2$.
For $N_j=8^j$, $T_j=8l_{N_j}^2$ $(j\ge1)$, choose $j$ so that
$T_j/2\le V<T_{j+1}/2$. For $j\ge2$ put
\[
 d=N_{j-1}+1,\qquad D=N_j-N_{j-1}=7(d-1),\qquad
 a=5T_j/8,\qquad v_V=\frac{V\log 2}{a\,d\log d}.
\]
For $0<v<\infty$ let $x_v$ be the unique solution in $(0,1)$ of
\[
 v\log\!\left(1+\frac{7}{v x_v}\right)=\frac{1}{1-x_v}.
\]
Set $x_0=0$ and $x_\infty=7/8$. Then as $V\to\infty$,
uniformly for $t$ in each compact real interval,
\[
 w(V)=(1-x_{v_V})V/d,\qquad
 \frac{A(V+t w(V))}{A(V)}\longrightarrow e^t .
\]
In the original units $U=V\log 2$ the increment is
$t(1-x_{v_V})U/d$.
\end{theorem}
\end{samepage}

\begin{proof}
\emph{The old alphabet.}
Write $V_h=V+hV/d$ for bounded real $h$. Keep $j$ and both
alphabets fixed in the comparison, even if $V_h$ crosses an
endpoint of the interval defining $j$. For large $V$ no digit
beyond $N_j$ is affordable at $V_h$, since even its first-position
cost in normalized units exceeds $5T_{j+1}/8$. Every decreasing
word therefore consists of a prefix on the $D$ new digits
$N_{j-1}<i\le N_j$ followed by a tail on the $d$ old digits
$0\le i\le N_{j-1}$. For a prefix of length $r$ and normalized
cost $C$, the tail contributes exactly $B_r(V_h-C)$, where
$B_r(X)$ counts old tails starting at position $r+1$ with
log-weight budget $X\log 2$ and is zero for $X<0$. The normalizing
factor stays $\log 2$ for every $r$. Write $B=B_0$.

The maximum old cost satisfies $Q\ll T_{j-1}=T_j^{1/8+o(1)}$.
Since $\log T_j\sim 2N_j\log N_j$ and
$\log T_{j+1}\sim8\log T_j$, we have $d\asymp\log V/\log_2 V$.
For $X/V$ in any fixed compact subinterval of $(0,\infty)$,
$Q\le X\exp(-\sqrt{\log X})$ eventually.
Proposition~\ref{prop:cheap-word-transition} applies to the old
alphabet with $n=K=d$ and least cost one. Its hypotheses hold
along every such sequence of $X,V$, so uniformly there for bounded $b$,
\begin{equation}\label{eq:old-tail-local}
 \frac{B(X+bX/d)}{B(X)}=e^b+o(1).
\end{equation}
Iteration in steps of factor $1+1/d$ and monotonicity at the last
step give
\[
 \frac1d\log\frac{B(cV)}{B(V)}=\log c+o(1)
\]
uniformly on compact subintervals of $0<c<\infty$. Indeed there
are $d|\log c|+O(1)$ full steps with log error $o(1)$ per step.
For $c<1$ start at the smaller argument.

Every relevant prefix has $r\le 2V/a$. For old tails at $X\asymp V$
the increase in normalized cost caused by shifting their positions
by $r$ is at most $E_r\ll Qr\log V=o(V/d)$. In fact the tail
length $m$ is at most $X$, and cancellation gives
\[
  \sum_{i=1}^m\log(p_{i+r}/p_i)\le r\log p_{m+r+1}.
\]
Multiply by $Q/\log 2$ and use $dQ\log V/a\to0$. Consequently
$B(X-E_r)\le B_r(X)\le B(X)$, and \eqref{eq:old-tail-local} gives $B_r(X)/B(X)\to1$
uniformly in this range.

\emph{Counting new prefixes.}
Put $S(r)=\sum_{i=1}^r\log p_i$, $S(0)=0$ and
$R(z)=\max\{r:aS(r)\le zV\log 2\}$.
Let $H_V(z)$ count all new prefixes with $C\le zV$.
For fixed $0<\eta<1$ and $z>0$ we have eventually
\[
 \left(1-\frac1{\eta D}\right)\binom{D+R((1-\eta)z)}{D}
 \le H_V(z)\le \binom{D+R(z)}{D}.
\]
Indeed each new cost is $a+z_i$, where $z_i=l_i(l_i+1)/2$.
The bound $q_i\ge a$ and the count of weak compositions of total
at most $R(z)$ give the upper estimate. For $i=N_j$ we have
$z_i\le a/5$, while for $i<N_j$ we have $z_i=o(a)$ uniformly
since $l_{N_j-1}=l_{N_j}/p_{N_j}$. In a uniform weak composition
of $r>0$ into $D$ parts, the mean multiplicity of the largest
digit is $r/D$. Except for a fraction at most $1/(\eta D)$ its
multiplicity $m$ is at most $\eta r$. These copies come first,
and $S(m)\le\eta S(r)$ by monotonicity of the prime logarithms.
Thus $C\log 2\le(1+\eta/5+o(1))aS(r)$ for the retained compositions.
Since $(1-\eta)(1+\eta/5)<1$, summing up to $R((1-\eta)z)$ and
including the empty prefix gives the lower estimate.

\emph{The exponential rate of the prefix count.}
Pass to a subsequence on which $v_V\to u\in[0,\infty]$.
For every fixed $b>0$, $S(\lfloor bd\rfloor)\sim bd\log d$,
so $R(z)/d\to uz$ for every fixed $z>0$, also in the extended sense.
Write
\[
 \begin{aligned}
 M_V&=\binom{D+R(1)}{D},\\
 \mathcal E_7(y)&=(7+y)\log(7+y)-7\log 7-y\log y,\qquad 0\log0=0 .
 \end{aligned}
\]
Then
\[
 \frac1d\log\frac{H_V(z)}{M_V}\longrightarrow g_u(z),\qquad
 g_u(z)=
 \begin{cases}
 \mathcal E_7(uz)-\mathcal E_7(u),&u<\infty,\\
 7\log z,&u=\infty .
 \end{cases}
\]
For finite $u$ this follows by Stirling's formula and then
$\eta\downarrow0$, with $R(1)=0$ allowed when $u=0$.
For $u=\infty$, $S(r)\sim r\log r$ implies $R(z)/R(1)\to z$,
by comparison at lengths $\lfloor bR(1)\rfloor$ with $b$ on
either side of $z$. In the ratio of the two binomials each of
the $D$ factors $(R(z)+i)/(R(1)+i)$ tends uniformly to $z$ since
$D=o(R(1))$. Apply the same argument to $(1-\eta)z$ and then
let $\eta\downarrow0$.

\emph{Concentration of the prefix cost.}
Set $f_u(z)=g_u(z)+\log(1-z)$ for $0<z<1$, using the right
limit at zero and $f_u(1)=-\infty$. In particular
$g_\infty(0)=-\infty$. This strictly concave function has its
unique maximum at $x_u$. Indeed for $0<u<\infty$,
$g'_u(z)=u\log(1+7/(uz))$ decreases from infinity while
$1/(1-z)$ increases to infinity. For $u=0$ and $u=\infty$
the respective maxima occur at $0$ and $7/8$. The derivative
$g'_u(z)$ at fixed $z>0$ tends to zero as $u\downarrow0$ and to
$7/z$ as $u\to\infty$. Comparing the two sides of the defining
equation at fixed $z$ proves continuity of $x_u$ on $[0,\infty]$.
Also $x_u\le7/8$ by $\log(1+t)\le t$ for $t>0$.

For fixed $0<z<1$ retain every prefix with $C\le zV$ and use the
shifted-tail estimate at $(1-z+h/d)V$. This gives
\[
 \liminf\frac1d\log\frac{A(V_h)}{M_V B(V)}\ge f_u(z).
\]
Taking the supremum also covers the boundary maximum at $u=0$.
For an upper estimate fix $\delta=1/m$ and partition $C/V$ into
intervals $[i\delta,(i+1)\delta)$ for $0\le i\le m$.
For large $V$ these cover all contributing prefixes uniformly for
bounded $h$. The contribution in each interval is at most
\[
 H_V((i+1)\delta)\,B((1-i\delta+\delta)V).
\]
After division by $M_VB(V)$ the upper limit of its logarithm
divided by $d$ is at most
$g_u((i+1)\delta)+\log(1-i\delta+\delta)$.
Take the largest of the finitely many bounds and then let
$\delta\downarrow0$. This gives $\max f_u$, since the second term
tends to $-\infty$ near one and the right limit of $g_u$ applies
near zero.

Restricting the upper estimate to intervals meeting
$|C/V-x_u|\ge\epsilon$ gives a strictly smaller limiting maximum
for each fixed $\epsilon>0$ by uniqueness of the maximizer.
Thus for some $c_\epsilon>0$ the excluded prefixes contribute
at most a fraction $\exp(-c_\epsilon d)$ at both budgets,
uniformly for bounded $h$ along the subsequence.

\emph{Comparison on the same prefixes.}
For $0<\epsilon<1/16$, on $|C/V-x_u|<\epsilon$ both residual
budgets are comparable to $V$. The shifted-tail estimate and
\eqref{eq:old-tail-local} give uniformly
\[
 \frac{B_r(V_h-C)}{B_r(V-C)}
       =\exp\!\left(\frac{h}{1-C/V}\right)+o(1).
\]
The two central sums range over the same prefixes, so their ratio
is a weighted average of these ratios. Put $h=t(1-x_{v_V})$.
First let $V$ tend to infinity along the subsequence and then let
$\epsilon\downarrow0$. By continuity of $x_u$ the upper and lower
bounds both tend to $e^t$. Every sequence admits a subsequence
with $v_V$ convergent in $[0,\infty]$. This proves the claimed
limit, with compact uniformity also following from monotonicity in $t$.
\end{proof}

At $V=T_j$ we have $v_V\to0$ and $w(V)\sim V/d$.
At $V=T_j^2$ we have $v_V\to\infty$ and
$w(V)\sim V/(8d)\sim V/K_j$. Since $d/K_j\to1/8$, these
specializations recover both limits of
Proposition~\ref{prop:pairing-obstruction}. The construction uses
the particular groups of costs in that proposition.

\section{A joint local limit for the Cantor coefficients}
\label{sec:local-coefficients}

Fix the start $s$ and take the classical code or a fixed injective
pairing satisfying \eqref{eq:log-power-P} for the results uniform
in $\beta$. Corollary~\ref{cor:height-two-digit-law} below gives the
weaker cost hypothesis at the single endpoint $\omega_2$.
For $\omega_2\le\beta\le\Omega$ let $\mathbb P_{\beta,U}$ be uniform on
the ordinals counted by $A_\beta(U)=F_\beta(e^U)$. In this section
we use the original logarithmic budget $U$. Thus, at $s=0$,
$\mathbb P_{\beta,U}=\mathbb P^C_{\beta,e^U}$ in the notation of
Section~\ref{sec:fo-limit-laws}. Write
\[
 K=K_\beta(U/\ell_s),\qquad w=U/K,\qquad
 \lambda_i=\frac{q_i\log U}{w}\quad(i<\omega).
\]
Here $q_i$ is the cost of $\omega^i$. For each fixed $i$, $\lambda_i$ tends to zero uniformly in $\beta$, by
\eqref{eq:cheap-comparison}.

\begin{theorem}[Joint local limit]\label{thm:joint-local}
For a fixed nonempty finite set $I\subset\mathbb N_0$ the variables
$(\lambda_i n_i)_{i\in I}$ converge jointly to independent exponential
variables of mean one, uniformly in the endpoint. More precisely,
uniformly in $\omega_2\le\beta\le\Omega$ and all threshold vectors
$\mathbf x\in[0,\infty)^I$,
\begin{equation}\label{eq:joint-survival}
 \mathbb P_{\beta,U}(\lambda_i n_i\ge x_i\text{ for all }i\in I)
       =\exp\left(-\sum_{i\in I}x_i\right)+o(1).
\end{equation}
Moreover,
\begin{equation}\label{eq:joint-local}
 \sup_{\substack{\omega_2\le\beta\le\Omega\\
                      \mathbf m\in\mathbb N_0^I}}
 \left|\frac{\mathbb P_{\beta,U}(n_i=m_i\text{ for all }i\in I)}
              {\prod_{i\in I}\lambda_i}
           -\exp\left(-\sum_{i\in I}\lambda_i m_i\right)\right|
 \longrightarrow0 .
\end{equation}
\end{theorem}
\begin{proof}
Write $k=|I|$ and $a=\max I$. All estimates below are uniform over
the stated endpoints. By Lemma~\ref{lem:cheap-digits} and
Theorem~\ref{thm:exact-transition}, whenever $|v|\le D$ for fixed $D$,
\begin{equation}\label{eq:local-budget}
 \frac{A_\beta(U+vw)}{A_\beta(U)}=e^v+o(1),\qquad
 \frac{\lambda_i(U+vw)}{\lambda_i(U)}=1+o(1)\quad(i\in I).
\end{equation}
In the second formula both $K$ and $w$ are recomputed at the new
budget. We have $w=o(U)$ and $\log w\sim\log U$.

\paragraph{Cost and cutoff for several insertions.}
Insert $m_i$ copies of $\omega^i$ for each $i\in I$, in a fixed
order, where $z=\sum_{i\in I}\lambda_i m_i\le D$. For every starting
word of weight at most $2U$, the total increase in weight is
\begin{equation}\label{eq:local-insertion}
 (z+o(1))w .
\end{equation}
At the step for $i$, insert $m=m_i$ copies at the end of the existing
$i$-block, using its place in the word if it is empty. All positions in the
construction are at most $CU$ for a fixed $C$, since the number
of insertions is $O(w/\log U)$. The new copies cost between
$q_i\log(m!)$ and $q_i m\log p_{s+\lceil CU\rceil}$. For $j<i$
the shift of the old $j$-block costs at most
\[
 q_j\bigl(m\log p_{s+\lceil CU\rceil}-\log(m!)\bigr).
\]
Indeed, for any old consecutive block, the ratio of shifted and
original prime products equals the product of the $m$ primes just
after the block divided by the product of the $m$ primes starting
at its first position, also for a block shorter than $m$.
For $0\le m\le M=\lceil C' w/\log U\rceil$ with $C'$ fixed and
sufficiently large, the expression in parentheses increases with $m$
and is $o(w)$ at $M$, by Stirling's formula and $\log M\sim\log U$.
The same comparison gives $m\log U+o(w)$ for the prime logarithms
of the inserted copies. This proves \eqref{eq:local-insertion},
including zero multiplicities.

At each step crossing $\beta<\Omega$ forces the higher prefix of
the current word, as in \eqref{eq:coefficient-crossing}. For a given
lower tail the admissible $i$th multiplicities form an initial
interval, of which at most $m_i$ values can cross. If $n_i$ was
prescribed, only one value is possible. All intermediate words have
weight at most $3U$ for large $U$. Deleting the prefix and $i$-block
therefore gives at most $H=F_{\omega^a}(e^{3U})$ possible lower
tails at any step. Since each previous shift is injective, counting
the first crossing gives at most $H\sum_i m_i$ lost inputs, or
$kH$ for a prescribed joint slice. There are no crossings at $\Omega$.
The finite-rank estimates at $\omega^a$ and $\omega^{a+k+2}$ give
\begin{equation}\label{eq:local-boundary}
 \frac{H}{A_\beta(U)}
   \ll \left(\frac{\log U}{U}\right)^{k+2}.
\end{equation}
For $a=0$ the numerator is one. In particular the first loss is
$o(A_\beta(U))$ and the second is
$o(A_\beta(U)\prod_{i\in I}\lambda_i)$.

\paragraph{Joint tails.}
First fix $\mathbf x$. Put $m_i=\lceil x_i/\lambda_i\rceil$, so $z=\sum_i x_i+o(1)$.
For any $\epsilon>0$, insert the prescribed copies into all words
at budget $U-(z+\epsilon)w$, discarding crossings. Conversely,
deleting those copies from a word in the event at budget $U$ yields
a word of weight at most $U-(z-\epsilon)w$ by
\eqref{eq:local-insertion}. These injections sandwich the probability
between $e^{-z-\epsilon}+o(1)$ and $e^{-z+\epsilon}+o(1)$ by
\eqref{eq:local-budget}. Letting $\epsilon\downarrow0$ proves
\eqref{eq:joint-survival}. The convergence also holds for bounded
varying thresholds, by a finite grid and monotonicity. If
some $x_i>B$, the joint probability is at most $e^{-B}+o(1)$
by the estimate with threshold $B$ in that coordinate and zero
in the others. The proposed limit is at most $e^{-B}$ as well.
Letting $B\to\infty$ proves uniformity over the whole orthant.
Inclusion-exclusion now gives convergence on boxes with lower
corner zero to the product exponential probabilities.

\paragraph{The zero slice.}
Let $C_I(U)$ count words with $n_i=0$ for every $i\in I$. Fix $x>0$,
put $m_i=\lceil x/\lambda_i\rceil$ and let $B(V)$ count the words
at budget $V$ with $0\le n_i<m_i$ for every $i\in I$, keeping these
integer thresholds fixed. For $\epsilon>0$ set $V=U+(kx+\epsilon)w$.
Deleting the indicated blocks from each individual slice of the box
at $U$ is injective on that slice. Conversely, insert every vector
in the box into the zero slice at $U$. Its noncrossing images lie at
budget $V$ by \eqref{eq:local-insertion}, and different vectors give
disjoint images. Consequently
\[
 B(U)\le\Bigl(\prod_i m_i\Bigr) C_I(U),\qquad
 \Bigl(\prod_i m_i\Bigr)(C_I(U)-kH)\le B(V).
\]
The same integer thresholds work at the two budgets, since
$m_i\lambda_i(V)=m_i\lambda_i(U)\cdot\lambda_i(V)/\lambda_i(U)\to x$
by \eqref{eq:local-budget}. Thus $B(U)/A_\beta(U)$ and $B(V)/A_\beta(V)$
both tend to $(1-e^{-x})^k$ by the box convergence just proved.
Dividing by $A_\beta(U)\prod_i m_i\lambda_i(U)$ and using
$A_\beta(V)/A_\beta(U)\to e^{kx+\epsilon}$, we find, after
$\epsilon\downarrow0$, that the lower and upper limits of
$C_I(U)/(A_\beta(U)\prod_i\lambda_i)$ lie between
$((1-e^{-x})/x)^k$ and $((e^x-1)/x)^k$.
Let $x\downarrow0$ to obtain
\begin{equation}\label{eq:zero-slice-local}
 C_I(U)\sim A_\beta(U)\prod_{i\in I}\lambda_i .
\end{equation}

\paragraph{All lattice points.}
For $z\le D$ the same insertions and deletions as for the joint
tails sandwich the size of the exact slice between
$C_I(U-(z+\epsilon)w)-kH$ and $C_I(U-(z-\epsilon)w)$.
Equations \eqref{eq:local-budget}, \eqref{eq:local-boundary} and
\eqref{eq:zero-slice-local} give \eqref{eq:joint-local} in this
range after $\epsilon\downarrow0$. If $z>D$, delete copies until
the new parameter lies in $[D-\max_{i\in I}\lambda_i,D]$, with
a fixed deletion vector for the given slice. Deletion is injective
on that slice, so the normalized probability is at most
$e^{-D}+o(1)$. Letting $D\to\infty$ proves the full assertion.
\end{proof}

The error in \eqref{eq:joint-local} is absolute after division by
$\prod_i\lambda_i$. It gives a relative equivalent on bounded
$\sum_i\lambda_i m_i$, with no relative estimate asserted in the far
tails.

\begin{corollary}[Largest single slice]\label{cor:largest-slice}
For any fixed finite $i$, uniformly in $\omega_2\le\beta\le\Omega$,
\[
 \max_{m\ge0}\mathbb P_{\beta,U}(n_i=m)
  =\mathbb P_{\beta,U}(n_i=0)
  \sim \frac{q_i K_\beta(U/\ell_s)\log U}{U}.
\]
At $\beta=\omega_2$ this is asymptotic to
$(q_i/\zeta)(\log U)^2/(U\log_2 U)$. Thus the order of
\eqref{eq:height2-progression-rate} is attained even for the
single progression $n_0\in1+\mathbb N_0$.
\end{corollary}
\begin{proof}
Deleting all copies of $\omega^i$ injects each prescribed slice
into the zero slice. Apply \eqref{eq:zero-slice-local} and the
equivalent for $K_{\omega_2}$ in the proof of
Corollary~\ref{thm:explicit-divergent}. The discrepancy for the
stated progression is exactly the probability of $n_0=0$.
\end{proof}

\begin{corollary}[Sharp error for the logical laws]\label{cor:sharp-logical}
For every fixed full MSO sentence $\varphi$, with limiting probability
$q_\varphi$ from Theorem~\ref{thm:mso-uniform}, uniformly in
$\omega_2\le\beta\le\Omega$,
\[
 \bigl|\mathbb P_{\beta,U}(\varphi)-q_\varphi\bigr|
   \ll_{\varphi,s}\frac{K_\beta(U/\ell_s)\log U}{U}.
\]
The constant may depend on the code. The first-order sentence
$\sigma$ asserting the existence of a greatest element attains
this order. With $q_0$ the cost of the digit $1$, we have
\[
 1-\mathbb P_{\beta,U}(\sigma)
       \sim q_0\,\frac{K_\beta(U/\ell_s)\log U}{U}.
\]
\end{corollary}
\begin{proof}
Use the finite disjoint cylinder decomposition of
Proposition~\ref{prop:cell-definability}. By Corollary~\ref{cor:largest-slice}
each prescribed coefficient contributes at most the asserted error.
For a progression the counting argument at the end of the proof of
Theorem~\ref{thm:segment-unconditional} bounds the rounding error
in the frequency by a constant times the zero-slice proportion. The zero higher quotient
has probability $O(\log U/U)$ by \eqref{eq:zero-quotient-small}
at the fixed start. Summing over the cylinders proves the bound.
Finally $\alpha$ has a greatest element exactly when $n_0(\alpha)>0$,
so the last assertion follows from Corollary~\ref{cor:largest-slice}.
\end{proof}

\subsection{The joint law when the starting prime varies}

The effective budget $T=U/\ell_s$ still controls the number of
available digits. For insertion costs we need the logarithm of
a prime near the end of a long word. At a moving start this can
differ considerably from $\log U$.

For $T\to\infty$ and arbitrary $s\in\mathbb N_0$ put
\[
 U=T\ell_s,\qquad L_s=\log(s+T+2),\qquad N_s=U/L_s,\qquad
 S_s(m)=\sum_{j=1}^m\log p_{s+j}.
\]
In particular $S_s(0)=0$. By \eqref{eq:prime-bound},
$T/\log T\ll N_s\ll T$, since $\log(s+2)\le\ell_s\ll\log(s+2)$
and $L_s\le\log(s+2)+\log(T+1)$.

\begin{primelemma}[Prime sums and fixed finite alphabets]\label{lem:moving-prime-sums}
For fixed $B>0$ put $P_s=\log p_{s+\lceil BT\rceil}$.
For $1\le M\le\lceil BT\rceil$ one has
\begin{equation}\label{eq:shifted-prime-average}
 M\bigl(\log(s+M+2)-O(1)\bigr)\le S_s(M)\le M P_s,
 \qquad P_s=L_s+O_B(\log L_s).
\end{equation}
In particular $S_s(M)\sim M L_s$ if $\log M\sim\log T$,
uniformly whenever this condition is uniform.

For fixed $d\ge1$, $c>0$ and any fixed positive integer costs
$q_i$ on the digits $\omega^i$ for $i<d$, the full count on this
alphabet satisfies, uniformly in $s$,
\begin{equation}\label{eq:moving-rank}
 F_{\omega^d}(e^{cU})=
 \frac{(cN_s)^d}{d!\prod_{i<d}q_i}
 \left(1+O_{c,d,\mathbf q}\left(\frac{\log L_s}{L_s}
                                   +\frac1{N_s}\right)\right).
\end{equation}
For $d=0$ the count is exactly one.
\end{primelemma}
\begin{proof}
For the lower bound in \eqref{eq:shifted-prime-average} use
$p_{s+j}\ge s+j+1\ge (s+M+2)j/(M+1)$ and sum logarithms using
Stirling's formula. The estimate for $P_s$ follows from
\eqref{eq:prime-bound}. The equivalent follows since
$|\log(s+M+2)-L_s|\le|\log(M/T)|$.

Now choose $M=\lceil(c+1)N_s\rceil$, taking $B$ sufficiently
large in terms of $c$. Since $M/T\asymp_c\ell_s/L_s$ and
$\log 2\le\ell_s\ll L_s$, we have $|\log(M/T)|=O_c(\log L_s)$.
Consequently $S_s(M)=(c+1+o(1))U>cU$ and
\[
 \sum_{j=1}^M|\log p_{s+j}-L_s|
 \le MP_s-S_s(M)+M|P_s-L_s|
 =O_c(M\log L_s).
\]
Every word counted at $cU$ has length less than $M$, since each
digit costs at least one. For all words of length at most $M$,
their weight differs from $L_s\sum_{i<d}q_i n_i$ by
$O_{c,d,\mathbf q}(M\log L_s)$. The count is therefore between the
numbers of lattice points in the two simplices
\[
 \sum_{i<d}q_i n_i\le(c\pm\eta)N_s,\qquad n_i\ge0,\qquad
 \eta=C_{c,d,\mathbf q}\frac{\log L_s}{L_s}
\]
for a sufficiently large constant. Indeed even the larger simplex
has length below $M$ eventually. The half-open unit cubes at the
lattice points of a simplex of bound $z$ cover it and lie inside
the simplex of bound $z+\sum_{i<d}q_i$. Its volume is
$z^d/(d!\prod_{i<d}q_i)$. This gives \eqref{eq:moving-rank},
including the separate lattice error $O(1/N_s)$.
\end{proof}

\begin{corollary}[Moving prime starts]\label{cor:moving-local}
Use the classical code or a fixed injective pairing satisfying
\eqref{eq:log-power-P}. Let
$T\to\infty$ and $\omega_2\le\beta\le\Omega$. With $N_s$ as above put
\[
 K=K_\beta(T),\qquad \lambda_{i,s}=\frac{q_i K}{N_s}.
\]
With uniform sampling at prime start $s$ and logarithmic budget $U$,
both \eqref{eq:joint-survival} and \eqref{eq:joint-local} hold with
$\lambda_{i,s}$ in place of $\lambda_i$, uniformly in $s$ as well as
in the indicated endpoints. In particular, for every fixed $i$,
\[
 \max_{m\ge0}\mathbb P_{\beta,U}(n_i=m)
 =\mathbb P_{\beta,U}(n_i=0)\sim q_i K/N_s .
\]
For every fixed full MSO sentence $\varphi$ the corresponding error is
\[
 \bigl|\mathbb P_{\beta,U}(\varphi)-q_\varphi\bigr|
       \ll_{\varphi,C} K/N_s ,
\]
where $C$ is the chosen code. Individual sentences can have
smaller errors. For the first-order sentence asserting
the existence of a greatest element the error is asymptotic to
$q_0 K/N_s$.
\end{corollary}
\begin{proof}
We verify the three estimates used in the proof of
Theorem~\ref{thm:joint-local}, keeping $s$ unchanged when comparing
nearby budgets. First, $T/\log T\ll N_s\ll T$ gives
$N_s/K=T^{1+o(1)}$
uniformly by \eqref{eq:cheap-comparison}. If $U'=U+vU/K$ with $v$
bounded, then $T'/T=1+O(1/K)$ and $L_s(T')=L_s(T)+O(1/K)$.
Thus $N_s(T')/N_s(T)\to1$. Lemma~\ref{lem:cheap-digits} and
Theorem~\ref{thm:exact-transition} give both parts of
\eqref{eq:local-budget} with the new parameters.

Second, put $w=U/K$ and take $B=4$ in the prime-sum estimate
\eqref{eq:shifted-prime-average} of Lemma~\ref{lem:moving-prime-sums}. For insertions with $\sum_{i\in I}\lambda_{i,s}m_i$
bounded we may take $M=\lceil B' N_s/K\rceil$ with $B'$ fixed
and sufficiently large to bound all $m_i$. Then $\log M\sim\log T$.
A starting word of weight at most $2U$ has length at most $2T$,
and the insertions add $o(T)$ positions. For $0\le m\le M$,
\[
 0\le mP_s-S_s(m)\le MP_s-S_s(M)=o(w),
\]
by monotonicity in $m$ and $ML_s=O(w)$. The sum of the prime
logarithms on $m$ inserted positions lies between $S_s(m)$ and
$mP_s$, hence equals $mL_s+o(w)$. The telescoping product for
each displaced lower block bounds its extra weight by
$q_j(mP_s-S_s(m))$. Summing over the finitely many insertions and
lower levels gives \eqref{eq:local-insertion} with
$z=\sum_{i\in I}\lambda_{i,s}m_i$.

Third, in the notation of the joint proof,
\eqref{eq:moving-rank} at
$d=a$ and $d=a+k+2$ gives $H/A_\beta(U)\ll N_s^{-k-2}$.
This is $o(\prod_{i\in I}\lambda_{i,s})$, and multiplying by
$\sum_i m_i=O(N_s/K)$ still gives $o(1)$. Thus both crossing losses
are negligible. The tail, box and exact-slice comparisons of
Theorem~\ref{thm:joint-local} now apply without further changes.
Finally, \eqref{eq:moving-rank} at $d=r+1,r+2$ bounds the zero
higher quotient by $O(1/N_s)$. Applying the fibre count in
Corollary~\ref{cor:sharp-logical} proves the logical estimate.
The greatest-element assertion follows from the zero slice at $i=0$.
\end{proof}

For fixed $s$, $L_s\sim\log U$, recovering the preceding
normalization. If $s\ge T$, then $L_s\sim\ell_s$ uniformly and
$\lambda_{i,s}\sim q_i K/T$.

\begin{corollary}[Approximation in total variation]\label{cor:tv}
Under the hypotheses of Corollary~\ref{cor:moving-local}, let
$I\subset\mathbb N_0$ be fixed, finite and nonempty. The joint law
of $(n_i)_{i\in I}$ has total variation distance $o(1)$ from
the law of independent variables $Y_i$ with
\[
 \mathbb P(Y_i=m)=(1-e^{-\lambda_{i,s}})e^{-\lambda_{i,s}m}
 \qquad(m\in\mathbb N_0),
\]
uniformly in $s$ and $\omega_2\le\beta\le\Omega$. At a fixed start
one may also use the parameters $\lambda_i$ of
Theorem~\ref{thm:joint-local}.
\end{corollary}
\begin{proof}
Use $\lambda_i$ for either choice of parameters and let
$p_{\mathbf m}$ and $g_{\mathbf m}$ denote the actual and product
masses. Since $\max_i\lambda_i=o(1)$, \eqref{eq:joint-local} gives
$\sup_{\mathbf m}|p_{\mathbf m}-g_{\mathbf m}|
=o(\prod_i\lambda_i)$. For fixed $B>0$ the box
$\lambda_i m_i\le B$ for all $i$ contains
$O_{B,I}(1/\prod_i\lambda_i)$ lattice points, so the sum of the
absolute errors there is $o(1)$. Total variation equals
$\sum_{\mathbf m}(g_{\mathbf m}-p_{\mathbf m})_+$.
Outside the box this sum is bounded by the product law's tail
probability, at most $|I|e^{-B}$. Let $B\to\infty$.
\end{proof}

\subsection{Moving starts at fixed finite-rank endpoints}

Lemma~\ref{lem:moving-prime-sums} also gives a moving-start analogue
of the logical laws below $\omega^\omega$. At a fixed endpoint
the proof uses only the positive integer costs of the finitely many
digits in the segment.

\begin{theorem}[Finite rank with a moving start]\label{thm:moving-finite-rank}
Use the classical code or the paired code of \eqref{eq:gcode}
with any injection $P:\mathbb N_{\ge1}^2\to\mathbb N_{\ge1}$. Fix
$0<\beta=\omega^d a+\rho<\omega^\omega$ with $d\ge1$,
$1\le a<\omega$, $\rho<\omega^d$, and fix $c>0$. As $T\to\infty$,
uniformly in $s$, one has
\[
 F_\beta(e^{cU})
   =aF_{\omega^d}(e^{cU})+O_{C,\beta,c}(N_s^{d-1})
   \sim\frac{a(cN_s)^d}{d!\prod_{i<d}q_i}.
\]
At start $s$ and logarithmic budget $cU$, the limits in
\eqref{eq:cylinder-small-law}, \eqref{eq:fo-finite-rank-limit}
and \eqref{eq:mso-finite-rank-limit} hold with error $O(1/N_s)$,
uniformly in $s$ for each fixed cylinder or sentence. At each
fixed positive finite endpoint the probabilities are eventually
exact, uniformly in $s$.
\end{theorem}
\begin{proof}
For $0\le t<a$ the complete block with leading coefficient $t$
is obtained by prefixing $t$ copies of $\omega^d$ to a word below
$\omega^d$. For tails of weight at most $cU$ the length is
$O_c(N_s)$ by the proof of \eqref{eq:moving-rank}. The prefix
costs $O(L_s)$ and shifting all the old positions also costs
$O(L_s)$. Indeed, if the tail has length $m$, the latter cost
is at most
\[
  \max_{i<d}q_i
   \sum_{j=1}^m\bigl(\log p_{s+j+t}-\log p_{s+j}\bigr)
   \le t\max_{i<d}q_i\log p_{s+m+t}=O(L_s)
\]
when $t>0$, and is zero for $t=0$.

Thus the loss from each complete block is bounded by the shell
of the unprefixed count of width $C_1L_s$ at upper budget $cU$.
Apply Lemma~\ref{lem:weighted-fibres} on the full $d$-letter alphabet
with normalized upper budget $cT$ and width $h=C_1L_s/\ell_s$.
The lower budget $cT-h$ is asymptotic to $cT$, and each last-copy
bound is $O(L_s/\ell_s)$ by \eqref{eq:shifted-prime-average}.
The relative shell size is therefore $O(L_s/U)=O(1/N_s)$.
The incomplete block with leading coefficient $a$ has tail below
$\rho$, so its coefficient of $\omega^{d-1}$ is bounded. Each
other multiplicity has $O(N_s)$ choices. This gives
$O(N_s^{d-1})$ words, including $O(1)$ when $d=1$.
Together with \eqref{eq:moving-rank} this proves the count.

Each complete block now has probability $1/a+O(1/N_s)$.
Prescribing a lower coefficient leaves $O(N_s^{d-1})$ words.
With all other coordinates fixed, its admissible values form an
initial interval by deletion. A fixed progression has bounded
rounding error in each such interval. Summing over the
$O(N_s^{d-1})$ choices of the other coordinates and applying the
tests successively gives the product of their densities with
error $O(1/N_s)$ in each block. If $d\ge r+2$, a zero quotient
above level $r$ forces $n_{r+1}=0$ and has the same error bound.
Otherwise the quotient sign is fixed by $t$ as in
\eqref{eq:cylinder-small-law}. This proves the cylinder formula.
The finite decompositions in the proofs of
Theorems~\ref{thm:fo-finite-rank} and~\ref{thm:mso-finite-rank}
give the two logical conclusions. For a finite endpoint all its
words have weight $O_\beta(L_s)=o(U)$ for the fixed code, so
eventually the whole segment is sampled.
\end{proof}

The error $O(1/N_s)$ for probabilities comes from comparison with
the same unprefixed count in each block. Approximating that count
by its volume alone incurs the additional term in
\eqref{eq:moving-rank}.

\subsection{The cost hypothesis at height two}

\begin{corollary}[The full finite-exponent alphabet]\label{cor:height-two-digit-law}
Fix $\beta=\omega_2=\omega^\omega$. Use the classical code or any fixed
injection $P:\mathbb N_{\ge1}^2\to\mathbb N_{\ge1}$ in the paired
code. Assume only that the costs $q_i$ of the digits $\omega^i$
satisfy $\log q_i\sim\zeta i\log i$ as $i\to\infty$, for some $\zeta>0$.
Put $K=K_{\omega_2}(T)$, where $U=T\ell_s$. Then
\[
 K\sim\frac{\log T}{\zeta\log_2 T},\qquad
 \frac{F_{\omega_2}(\exp(U+tU/K))}{F_{\omega_2}(e^U)}
 \longrightarrow e^t .
\]
The convergence is uniform in the prime start $s$ and in $t$ on compact
real intervals as $T\to\infty$. Equivalently, the increment
$dU\log_2 T/\log T$ gives limiting ratio $e^{d/\zeta}$, uniformly in
$s$ and bounded real $d$. At fixed $s$ one may replace $T$ by $U$
in the two logarithms.

For any fixed nonempty finite set $I$ of indices, the joint survival
and local limits \eqref{eq:joint-survival} and \eqref{eq:joint-local}
hold at this endpoint with $\lambda_{i,s}=q_iK/N_s$. The joint law
of $(n_i)_{i\in I}$ is within $o(1)$ in total variation of the product
of the geometric laws in Corollary~\ref{cor:tv}, uniformly in $s$.
In particular, the hypothesis on $q_i$ holds if
$\log P(u,v)\sim\kappa\log(u+v)$ as $u+v\to\infty$, with
$\zeta=\kappa P(1,1)$.
\end{corollary}
\begin{proof}
Below $\omega^\omega$ the Cantor normal forms are precisely all
finite weakly decreasing words on the digits
$\omega^i$, $i<\omega$, including the empty word. In the paired
code their costs are $q_i=P(1,l_i^{P(1,1)})$.
Since $\log l_i\sim i\log i$, this proves the assertion about the
global asymptotic for $P$.

Put $J(v)=\#\{i:\log q_i\le v\}$. For $0<\epsilon<1$, the increasing
functions $(1\pm\epsilon)\zeta i\log i$ bound $\log q_i$ for all
sufficiently large $i$. Inverting both bounds and letting
$\epsilon\downarrow0$ gives $J(v)\sim v/(\zeta\log v)$, also for
costs that oscillate. With $y=\log T$, the two counts in
Proposition~\ref{prop:cheap-word-transition} are
$K=J(y+\log 2)$ and $n=J(y-\sqrt y)$. Thus $n/K\to1$,
$K\sim y/(\zeta\log y)$ and $\log K=O(\log y)$. The least-letter
cost $q_0$ is fixed. Applying that proposition to the full word
alphabet proves the ratio limit. For the explicit increment, its
parameter $t=dK\log_2T/\log T$ tends to $d/\zeta$ uniformly for
bounded $d$. At fixed start $U=T\ell_s$.

For the coefficient law keep $s$ fixed within each budget comparison.
When $T'=T(1+v/K)$ with $v$ bounded, the equivalent for $K$ gives
$K_{\omega_2}(T')/K\to1$ uniformly. Also $N_s(T')/N_s(T)\to1$ by
$N_s=U/\log(s+T+2)$. These facts and the ratio just proved give
both comparisons in \eqref{eq:local-budget} with the moving-start
parameters. Since $T/\log T\ll N_s\ll T$, we have
$\log(N_s/K)\sim\log T$ uniformly in $s$. The prime-sum estimate
\eqref{eq:shifted-prime-average} therefore gives the insertion estimate
\eqref{eq:local-insertion} by the block calculation in the proof of
Corollary~\ref{cor:moving-local}. Here every insertion of finitely
many finite-exponent digits stays below $\omega^\omega$, so all
crossing losses are zero. The tail, zero-slice and lattice-point
arguments in Theorem~\ref{thm:joint-local} now give the two coefficient
limits. Summation on a bounded rescaled box and the geometric tail
bound from Corollary~\ref{cor:tv} give the total variation assertion.
\end{proof}

\section{Asymptotics at \texorpdfstring{$\varepsilon_0$ and $\Gamma_0$}{epsilon0 and Gamma0}}
\label{sec:full-endpoint-asymptotics}

We now use the full alphabet, with outer prime start zero. The aim is
to give both a logarithmic equivalent and a relative equivalent
from a fixed profile at each of the two full ordinal endpoints. We
distinguish the effect of the arity of the notation system from that
of the positional prime weights. The corresponding multiplicative
and dyadic results are discussed at the end of the section.

\subsection{The full-alphabet counting equation}

To treat the two cases together write $\mathcal H(x)$ for the full
count $H_{\varepsilon_0}(x)$ in the classical case, and for
$H^\psi_{\Gamma_0}(x)$ (or the analogous $H_P(x)$ for a fixed pairing)
in the paired case. Use the parameters
\[
 \begin{array}{c|c|c}
  \text{code}&d&\kappa\\ \hline
  \text{classical at }\varepsilon_0&1&1\\
  \text{paired at }\Gamma_0&2&\text{power of the pairing}
 \end{array}
\]
where the paired case initially assumes \eqref{eq:log-power-P}.
In particular $\kappa=2$ for the canonical positive bijection
\eqref{eq:positive-pairing}, as well as for the untranslated and
De Troy comparison pairings. Put
\begin{equation}\label{eq:full-new-def}
 F(U)=\mathcal H(e^U),\qquad D(U)=\#\{\gamma:q(\gamma)\le U\},
 \qquad \Phi(y)=d F(y/\kappa)^d,\qquad
 J(y)=\int_0^y\Phi(v)\,dv.
\end{equation}
Here $q(\gamma)$ is the individual principal-digit cost, not the
logarithmic cost of the one-term ordinal. Thus $D(U)$ differs by a
constant rescaling of its argument from $K_\Omega(T)$ in
\eqref{eq:Kbeta}. For the classical code $D(U)=\mathcal H(U)$
exactly. For a paired code, the unique fixed-point-free Veblen
representation gives one type for every ordered pair of ordinal
arguments.

\begin{lemma}[Full-alphabet dimension and logarithmic volume]
\label{lem:full-volume}
For either code under the indicated hypotheses,
\begin{equation}\label{eq:full-dimension}
 D(U)\sim \mathcal H(U^{1/\kappa})^d
       =F((\log U)/\kappa)^d.
\end{equation}
If the pairing satisfies the stronger power-comparability condition
\eqref{eq:power-P}, then, as in the classical case, the relative error
in \eqref{eq:full-dimension} is $O_\delta((\log U)^{-1+\delta})$
for every $\delta>0$. Moreover for some fixed $C>1$, with
\[
 V(U)=\sum_{q(\gamma)\le U}\log(U/q(\gamma))
     =\int_0^U D(v)\frac{dv}{v},
\]
we have
\begin{equation}\label{eq:full-volume-est}
 \log F(U)=V(U)+O\bigl(D(CU)\log(2+D(CU)\log U)\bigr).
\end{equation}
\end{lemma}
\begin{proof}
The classical dimension identity follows from the costs of Cantor
summands. In the paired case take the full alphabet in the rectangular
comparison in Lemma~\ref{lem:cheap-digits}. At the full endpoint the
number of pairs whose two child codes are at most $X$ is precisely
$\mathcal H(X)^2$; there is no ordinal restriction on these two arguments.
The two bounding values for $X$ have logarithms
$(\log U)/\kappa\pm O(E_\sigma(\log U))$, and the iterated shell bound
makes both rectangle counts asymptotic to
$\mathcal H(U^{1/\kappa})^2$. If \eqref{eq:power-P} holds, the two
bounds for $X$ may instead be taken as fixed positive multiples of
$U^{1/\kappa}$. Applying the polynomial shell bound to the resulting
bounded logarithmic shifts gives the stated error. All constants are
for the fixed code. In particular $D(cU)/D(U)\to1$ for every fixed
$c>0$, with error $O_\delta((\log U)^{-1+\delta})$ in the
power-comparable or classical case. Monotonicity makes these
comparisons uniform for $c$ in a fixed compact subset of $(0,\infty)$.

For the volume estimate, let $C>\max(1,1/\log2)$ and $M=D(CU)$.
Every affordable word has at most $U/\log2$ letters, each with cost
at most $CU$. Independently bounding each multiplicity gives
\[
 F(U)\le\prod_{q\le CU}(1+\lfloor CU/q\rfloor),\qquad
 \log F(U)\le V(CU)+M\log2.
\]
Products and sums here run over individual types. Conversely, for a
sufficiently large fixed $C_1$ take all multiplicities in the box
\[
 0\le m_q\le\left\lfloor\frac{U}{C_1M\log U\,q}\right\rfloor
       \quad(q\le CU).
\]
The sum of their costs is at most $U/(C_1\log U)$ and their length
is no larger than this, as the costs are positive integers. The prime
bound \eqref{eq:prime-bound} therefore bounds every prime logarithm
used by $C_1\log U$ for large $U$. Every such vector is affordable;
the decreasing word on a full alphabet is unique. Using
$\log(1+\lfloor r/q\rfloor)\ge (\log(r/q))_+$ with
$r=U/(C_1M\log U)$ gives $\log F(U)\ge V(r)$. Finally
$V(CU)-V(r)\le M\log(CU/r)$, proving \eqref{eq:full-volume-est}.
\end{proof}

We record the growth facts used below. The full-alphabet bounds of
Lemma~\ref{lem:H-subpower}, Proposition~\ref{prop:gsub} and
Remark~\ref{rem:g-other-pairings} give
\begin{equation}\label{eq:full-growth-facts}
 \log F(U)=O_\eta(U^\eta),\qquad
 \log D(U)=o((\log U)^\eta)\quad(\eta>0).
\end{equation}
For every fixed integer $r$ the subalphabet of $r$ fixed distinct
digits gives $F(U)\gg_r(U/\log U)^r$ by the length-box argument
of Lemma~\ref{lem:g-polylog-lower}; this argument applies to the
classical code as well. Hence $F(U)/U^r\to\infty$ for every $r$,
and \eqref{eq:full-dimension} gives $D(U)/(\log U)^r\to\infty$.
In particular, the critical window $U/D(U)$ tends to infinity.

\subsection{Integration at the upper endpoint}

\begin{lemma}[An integrated transition]\label{lem:full-integrated}
For either full code in \eqref{eq:full-new-def} and every fixed
$a>0$,
\begin{equation}\label{eq:full-integrated}
 \int_0^U F(v)^a\,dv\sim\frac{U F(U)^a}{aD(U)}.
\end{equation}
\end{lemma}
\begin{proof}
By Theorem~\ref{thm:exact-transition} and
Lemma~\ref{lem:full-volume}, with $h=U/D(U)$, we have
$F(U+th)/F(U)\to e^t$ uniformly for bounded real $t$.
To integrate this convergence, we need a bound outside bounded
intervals of $t$. For $U/2\le v\le U$ we have
$D(v)/D(U)\to1$ uniformly by monotonicity and slow variation of $D$.
Thus a step of size $h$ at a base budget in $[U/2,U]$ is at least
one half of its own transition scale for all large $U$.
The transition theorem and monotonicity give a ratio at least
$e^{1/4}$ for each such step. Multiplying along complete steps gives
\[
 \frac{F(U-th)}{F(U)}\le C_2 e^{-t/4}
 \quad(0\le t\le D(U)/2).
\]
The ratio on the earlier half of the budget interval is at most
$C_2 e^{-D(U)/8}$. After the substitution $v=U-th$ the contribution
of that earlier half is $O(D(U)e^{-aD(U)/8})$ in the normalized
integral. Dominated convergence on the remaining interval gives
$\int_0^\infty e^{-at}\,dt=1/a$, proving the lemma.
\end{proof}

\begin{theorem}[Logarithmic equivalents at the full endpoints]
\label{thm:full-log-equivalents}
For the classical code at $\varepsilon_0$,
\begin{equation}\label{eq:full-eps}
 \boxed{\displaystyle
 \log H_{\varepsilon_0}(x)\sim
  (\log_2 x)\frac{H_{\varepsilon_0}(\log x)}
                         {H_{\varepsilon_0}(\log_2 x)}.}
\end{equation}
For the paired code at $\Gamma_0$ with \eqref{eq:log-power-P},
\begin{equation}\label{eq:full-gamma}
 \boxed{\displaystyle
 \log H_P(x)\sim\frac{\log_2 x}{2}
 \left(\frac{H_P((\log x)^{1/\kappa})}
             {H_P((\log_2 x)^{1/\kappa})}\right)^2.}
\end{equation}
In particular the square roots occur for the canonical positive
bijection and for either of the two quadratic comparison pairings. In both cases the simpler logarithmic growth relation is
\begin{equation}\label{eq:full-simple}
 \log\mathcal H(x)=\mathcal H((\log x)^{1/\kappa})^{d+o(1)}.
\end{equation}
\end{theorem}
\begin{proof}
By \eqref{eq:full-dimension} and the substitution $v=e^z$,
$V(e^y)\sim J(y)/d$. Equation \eqref{eq:full-integrated} with $a=d$
gives
\begin{equation}\label{eq:full-J}
 J(y)\sim\frac{y F(y/\kappa)^d}{D(y/\kappa)},\qquad
 \frac{\Phi(y)}{J(y)}\sim\frac{dD(y/\kappa)}{y}=y^{-1+o(1)}.
\end{equation}
For $U=e^y$ we have $D(CU)\asymp \Phi(y)$ and
$\log(2+D(CU)\log U)=y^{o(1)}$, by \eqref{eq:full-growth-facts}.
Thus the error in \eqref{eq:full-volume-est} is $o(J(y))$.
We conclude that $\log F(e^y)\sim J(y)/d$. Applying
\eqref{eq:full-J} and \eqref{eq:full-dimension} to $y/\kappa$
yields, with $y=\log_2 x$,
\[
 \log\mathcal H(x)\sim\frac{y}{d}
       \frac{\mathcal H((\log x)^{1/\kappa})^d}
            {\mathcal H((y/\kappa)^{1/\kappa})^d}.
\]
Slow variation removes the constant $\kappa^{-1/\kappa}$ in the
denominator. This proves both formulas. The factor multiplying
$F(y/\kappa)^d$ is $y^{1+o(1)}$, whereas $F(y/\kappa)$ grows
faster than every power of $y$, giving \eqref{eq:full-simple}.
\end{proof}

\subsection{A quantitative transition on the full alphabet}

For the relative, rather than logarithmic, asymptotics below we use
the classical code or a pairing satisfying \eqref{eq:power-P}. The
weaker hypothesis \eqref{eq:log-power-P} suffices for the preceding
logarithmic equivalents. We quantify the dilation proof of
Proposition~\ref{prop:cheap-word-transition}; no derivative of a
step-function count is used.

\begin{lemma}[A summable transition error]\label{lem:full-quant-transition}
Under this stronger hypothesis, for every fixed $A>0$,
\begin{equation}\label{eq:full-quant-transition}
 \frac{F(U+tU/D(U))}{F(U)}=e^t+O_A((\log U)^{-1/8})
 \qquad(|t|\le A).
\end{equation}
For each fixed $a>0$,
\begin{equation}\label{eq:full-quant-integral}
 \int_0^U F(v)^a\,dv=\frac{UF(U)^a}{aD(U)}
                  \bigl(1+O_a((\log U)^{-1/16})\bigr).
\end{equation}
\end{lemma}
\begin{proof}
Use the normalized budget $T=U/\log2$ and the notation $y=\log T$,
$R=Te^{-\sqrt y}$, $K=D(2T)$, and $n=D(R)$ of
Proposition~\ref{prop:cheap-word-transition}. The rectangular bounds
for power-comparable pairings (the exact identity for the classical
code) and the polynomial shell estimate now give
\[
 1-n/K=O(y^{-1/2+\epsilon})
\]
for any fixed $\epsilon>0$: the argument logarithms to be compared
are asymptotic to $y/\kappa$ and differ by $O(\sqrt y)$, including
the constant factors in the pairing bounds. We may, for instance,
use the shell exponent $\theta=1/2$ with a fixed constant enlargement
of the width, or subdivide that width into a bounded number of
pieces. Also $K/y^r\to\infty$ and $\log K=o(y^\eta)$ for every
fixed $r,\eta>0$ by \eqref{eq:full-growth-facts}. Write $\xi=y^{-1/8}$.

For $2\xi\le t\le A$ use $m=\lceil1/\xi\rceil$ subdivisions in
the upper-bound paragraph of the proof of
Proposition~\ref{prop:cheap-word-transition}. Each width
$h=tT/(mK)$ is larger than $\sqrt T$ eventually, uniformly in
this range. Its displayed weighted-fibre bound shows that the shell
fraction is at most
\[
 \frac{t}{m}\bigl(1+O((K-n)/K)\bigr)
       +O(KR\log T/T).
\]
All constants are uniform for these widths, as the one- and two-fibre
bounds apply to every subsidiary shell. The sum of the fractions
is at most $t+O_A(\xi)$, and the sum of their squares is $O_A(\xi)$.
Here $mKR\log T/T=o(\xi)$ by the growth bound on $K$.
Taking logarithms of the product of successive ratios gives the
upper bound $\exp(t+O_A(\xi))$.

For the lower bound retain the proof's prefix of
$l=\lceil K y^{-1/4}\rceil$ cheap digits and
$J_0=\lceil\exp(y^{1/4})\rceil$ positions. Its exceptional proportion
is bounded by
\[
 \exp\bigl(O(K\log(Ky)+y)-l(\sqrt y-\log(J_0+1))\bigr)
      \le \exp(-c_1 K y^{1/4})
\]
for some $c_1>0$ and all large $T$. Indeed $\log K=o(y^{1/4})$
and $y=o(Ky^{1/4})$. There are $f=n-l$ free coordinates with
$f/K=1+O(y^{-1/4})$, on taking $\epsilon<1/4$. Dilate with
$r=1+(t-\xi)/K$. The prime-position lemma with fixed constant
$A+1$ bounds every displaced prime uniformly, including as $t$
approaches $2\xi$. The block-weight bound of that proof gives
normalized weight at most
\[
 rT+O_A(T/(K\log J_0)+KR\log T)
        =rT+o(\xi T/K).
\]
The slack $\xi T/K$ therefore absorbs the rounding and displacement.
The disjoint-cube comparison gives the lower ratio
$(1-O(e^{-c_1Ky^{1/4}}))r^f=\exp(t+O_A(\xi))$ in this range.
For $0\le t<2\xi$ use monotonicity and the bound at $2\xi$.
For negative $t$ put $V=T+tT/K$. By the fixed-factor comparison
of Lemma~\ref{lem:full-volume}, $D(2V)/K=1+O(y^{-1+\delta})$,
so the positive reverse step has parameter
$-t(1+O(y^{-1+\delta}+1/K))$. Taking reciprocals gives the same
error. Finally $K/D(U)=1+O((\log U)^{-1+\delta})$ and replacing
the transition parameter changes the estimates by at most
$O_A(\xi)$ (choose $\delta<1/2$). This proves
\eqref{eq:full-quant-transition}.

For \eqref{eq:full-quant-integral} write $z=\log U$, $h=U/D(U)$,
and $L_0=C_3\log z$ for a fixed large $C_3$ depending on $a$.
For $0\le t\le L_0$ subdivide $[U-th,U]$ into at most $1+t$
steps of length at most $h$. Every base budget is $U(1+O(L_0/D(U)))$;
its dimension differs from $D(U)$ by a relative
$O_\delta(z^{-1+\delta})$ by the fixed-factor estimate. The local
transition parameter of a step of length $bh$, $0\le b\le1$,
therefore equals $b(1+O(z^{-1+\delta}+L_0/D(U)))$.
Multiplying \eqref{eq:full-quant-transition} over the steps yields
\[
 \log\frac{F(U-th)}{F(U)}=-t+O_a((1+L_0)z^{-1/8})
       =-t+O_a(z^{-1/16}).
\]
The exponential tail bound in Lemma~\ref{lem:full-integrated}
is uniform beyond $L_0$. Choose $C_3$ large enough that its
integral after raising to the power $a$ is $O(z^{-1/16})$.
The first half of the budget interval contributes
$O(D(U)e^{-aD(U)/8})=o(z^{-1/16})$. Integration proves
\eqref{eq:full-quant-integral}.
\end{proof}

\subsection{A relative equivalent from a fixed profile}

The preceding estimates supply a value and a slope bridge of the
same kind as those in the dyadic and exponential Matula papers
\cite{WeiermannDyadic2026,WeiermannExpMatula2026,WeiermannGammaMatula2026}.
We give the argument in full because the positional weights prevent
an immediate use of a multiplicative Euler product.

\begin{lemma}[Two independent bridges]\label{lem:full-bridges}
Under the hypotheses of Lemma~\ref{lem:full-quant-transition},
for every fixed $0<\delta<1$,
\begin{align}
 \log\Phi(e^y)&=J(y)(1+O_\delta(y^{-1+\delta})),
       \label{eq:full-value-bridge}\\
 \frac{e^y\Phi(e^y)}{J(e^y)}
      &=\Phi(y)(1+O(y^{-1/16})).\label{eq:full-slope-bridge}
\end{align}
Also $\Phi(y)/J(y)=y^{-1+o(1)}$ and
$\Phi(y+t)/\Phi(y)=1+O_{A,\delta}(y^{-1+\delta})$ for $|t|\le A$.
\end{lemma}
\begin{proof}
The last assertions follow from \eqref{eq:full-J} and the bounded
logarithmic-shift shell bound. To quantify the logarithmic volume,
use \eqref{eq:full-dimension} with its error in $V(e^y)$. For
$0<\eta<1$, the monotonicity of $\Phi$ and the decreasing function
$v^{-1+\eta}$ gives
\[
 \int_0^y \Phi(v)v^{-1+\eta}\,dv
       \le J(y)y^{-1+\eta}/\eta.
\]
This is the integral rearrangement inequality (or follows by
integrating $(\Phi(u)-\Phi(v))(u^{-1+\eta}-v^{-1+\eta})\le0$
over the square). The bounded initial part of the integral is
negligible, since $J$ grows faster than all powers. Consequently
$V(e^y)=J(y)/d+O_\eta(J(y)y^{-1+\eta})$. The error in
\eqref{eq:full-volume-est} divided by $J(y)$ is $y^{-1+o(1)}$
by \eqref{eq:full-J}. It follows that
$\log F(e^y)=J(y)/d+O_\delta(J(y)y^{-1+\delta})$. Evaluate
this relation at $y-\log\kappa$, multiply by $d$ and add $\log d$.
Since $J(y)-J(y-\log\kappa)=O(\Phi(y))$, this proves
\eqref{eq:full-value-bridge}.

For the slope bridge use \eqref{eq:full-quant-integral} with $a=d$:
\[
 \frac{z\Phi(z)}{J(z)}=dD(z/\kappa)
             (1+O((\log z)^{-1/16})).
\]
At $z=e^y$ the quantitative dimension relation and the bounded-shift
estimate give $dD(e^y/\kappa)=dF(y/\kappa)^d(1+O(y^{-1/2}))$.
This proves \eqref{eq:full-slope-bridge} independently of the
value estimate.
\end{proof}

\begin{theorem}[Full-endpoint log-star profiles]\label{thm:full-profile}
Under the hypotheses of Lemma~\ref{lem:full-quant-transition},
on each compact interval in $\mathbb R$ the functions
$A_j(y)=\log_j(\Phi(\operatorname{Exp}_j(y)))$ are defined for all
sufficiently large $j$, and the limit
\begin{equation}\label{eq:full-profile-def}
 \mathcal A(y)=\lim_{j\to\infty}\log_j\bigl(\Phi(\operatorname{Exp}_j(y))\bigr)
\end{equation}
exists locally uniformly on $\mathbb R$.
It is continuously differentiable, with $\mathcal A'>0$, and satisfies
\[
 \mathcal A(e^y)=e^{\mathcal A(y)},\qquad y<\mathcal A(y)<e^y.
\]
For every fixed $0<\delta<1$,
\begin{align}
 \mathcal A(y)&=J(y)(1+O_\delta(y^{-1+\delta})),
                    \label{eq:full-Aval}\\
 \mathcal A'(y)&=\Phi(y)(1+O(y^{-1/16})).
                    \label{eq:full-Ader}
\end{align}
In particular the following are relative asymptotic equivalents,
with the profile associated to the indicated code:
\begin{equation}\label{eq:full-relative}
 \boxed{\displaystyle
 H_{\varepsilon_0}(x)\sim \mathcal A_{\varepsilon_0}'(\log x),\qquad
 H^\psi_{\Gamma_0}(x)\sim
       \sqrt{\mathcal A_{\Gamma_0}'(2\log x)/2}.}
\end{equation}
More generally $\mathcal H(x)=(\mathcal A'(\kappa\log x)/d)^{1/d}
(1+O((\log x)^{-1/16}))$.
\end{theorem}
\begin{proof}
First work on a sufficiently large half-line. Put
\[
 S(y)=\int_0^1 J(y+t)\,dt,\qquad v(y)=\log S(y),\qquad
 u(y)=\log v(e^y).
\]
Since $S'=J(y+1)-J(y)=\int_0^1\Phi(y+t)\,dt$, the last assertions
of Lemma~\ref{lem:full-bridges} give
\[
 v(y)=\log J(y)+O_\delta(y^{-1+\delta}),\qquad
 v'(y)=\frac{\Phi(y)}{J(y)}(1+O_\delta(y^{-1+\delta})).
\]
In particular $v'>0$ and $v$ is $C^1$, even though $\Phi$ is a
step function. As $\log J(e^y)=\log\Phi(e^y)+O(y)$ and
$J(y)$ grows faster than all powers, the two bridge estimates imply
\[
 v(e^y)=J(y)(1+O_\delta(y^{-1+\delta})),\qquad
 e^y v'(e^y)=\Phi(y)(1+O(y^{-1/16})).
\]
Hence $u-v=O_\delta(y^{-1+\delta})$ and
$u'/v'=1+O(y^{-1/16})$; in deriving the second relation use,
for example, $\delta=1/2$ in the value estimate. These are separate
estimates, not the formal differentiation of the value error.

Write $L_i=\log^{\circ i}$, with $L_0$ the identity, and let
$V_j(y)=L_j v(\operatorname{Exp}_j(y))$ and
$z=\operatorname{Exp}_j(y)$. Then
$V_{j+1}(y)=L_j u(z)$. On a sufficiently large half-line both
$u(z)$ and $v(z)$ are at least $\log z$, because $J(z)$ grows
faster than every power of $z$. All the intermediate arguments of
these $j$ logarithms are then at least $\log y$; choose the
half-line so that $\log y\ge e^2$. The logarithm is contracting
there, so
$|V_{j+1}-V_j|=O_\delta(z^{-1+\delta})$. The chain rule gives
\[
 \frac{V_{j+1}'(y)}{V_j'(y)}=
 \frac{u'(z)}{v'(z)}
       \prod_{i=0}^{j-1}\frac{L_i v(z)}{L_i u(z)}.
\]
The logarithm of this product is bounded in absolute value by
$2|\log v(z)-\log u(z)|$, because in logarithmic coordinates
successive differences contract by at least a factor $1/2$ on the
indicated ranges. Thus the logarithm of the derivative ratio is
$O(z^{-1/16})$. Since $e^z\ge2z$ on the half-line, both the
value differences and the logarithmic derivative differences have
summable majorants, uniformly on compact intervals there. The
positive derivatives converge locally uniformly to a continuous
positive function. By the fundamental theorem of calculus the
limit $V$ is $C^1$. The sums give
\[
 V(y)=v(y)+O_\delta(y^{-1+\delta}),\qquad
 V'(y)=v'(y)(1+O(y^{-1/16})).
\]
Set $\mathcal A=\exp V$. The recurrence
$V_{j+1}(y)=\log V_j(e^y)$ gives the commutation identity in the
limit, and the estimates for $v,v'$ imply
\eqref{eq:full-Aval}--\eqref{eq:full-Ader}.

To identify the limit with \eqref{eq:full-profile-def}, for $j\ge1$
we have $\exp V_j(y)=L_{j-1}v(z)$. The estimate
$v(z)=\log\Phi(z)+O(\log z)$ and the value bridge at $\log z$ imply
that $\log\Phi(z)/\log z\to\infty$. Replacing $v(z)$ by
$\log\Phi(z)$ therefore costs $o(1)$ after one more logarithm,
and subsequent logarithms contract the error. This gives
$\exp V_j(y)=L_j\Phi(\operatorname{Exp}_j(y))+o(1)$,
locally uniformly on the half-line. The strict bounds
$y<\mathcal A(y)<e^y$ follow there from
\eqref{eq:full-Aval} and \eqref{eq:full-growth-facts}.
For arbitrary real $y$ choose $l$ with $\operatorname{Exp}_l(y)$
in the half-line and set
$\mathcal A(y)=L_l\mathcal A(\operatorname{Exp}_l(y))$.
The strict bounds ensure that the logarithms are defined, and
commutation makes this independent of $l$. A single $l$ works on
each compact interval $I$. On $\operatorname{Exp}_l(I)$ the limit
values lie in a compact subset of the domain of $L_l$ by the
strict lower bound. Uniform convergence there shows that, for
all sufficiently large $j$, the identity
\[
 A_{j+l}(y)=L_l\bigl(A_j(\operatorname{Exp}_l(y))\bigr)
\]
is defined throughout $I$ and gives uniform convergence there.
The extension has positive continuous derivative by the chain rule.
Finally
$\Phi(\kappa\log x)=d\mathcal H(x)^d$ gives
\eqref{eq:full-relative} and its error bound.
\end{proof}

\begin{corollary}[Evaluation on a fixed compact interval]
\label{cor:full-tower}
Let $Y=\kappa\log x$, $k=\min\{j:L_jY\le1\}$,
$t=L_kY\in(0,1]$ and $b=\mathcal A(t)$. Then
\begin{equation}\label{eq:full-tower-relative}
 \boxed{\displaystyle
 \mathcal H(x)=
 \left(\frac{\mathcal A'(t)}{d}
       \frac{\operatorname{Exp}_k'(b)}{\operatorname{Exp}_k'(t)}\right)^{1/d}
 (1+O(Y^{-1/16})).}
\end{equation}
In particular $\operatorname{Exp}_k'(v)=\prod_{i=1}^k
\operatorname{Exp}_i(v)$, with the empty product interpreted as one.
The simpler logarithmic and phase descriptions are
\begin{equation}\label{eq:full-tower-log}
 \log\mathcal H(x)\sim\frac1d\operatorname{Exp}_{k-1}(b),
 \qquad L_k\mathcal H(x)=b+o(1).
\end{equation}
All profile evaluations in \eqref{eq:full-tower-relative} take
place on $[0,1]$. They depend on the code but not on $k$.
\end{corollary}
\begin{proof}
Commutation gives $\mathcal A(Y)=\operatorname{Exp}_k(b)$.
Differentiating this identity as a function of $t$ at fixed $k$
gives $\mathcal A'(Y)=\mathcal A'(t)\operatorname{Exp}_k'(b)/
\operatorname{Exp}_k'(t)$, which, with \eqref{eq:full-Ader}, proves
\eqref{eq:full-tower-relative}. From the value bridge we have
$\log\Phi(Y)\sim J(\log Y)\sim\mathcal A(\log Y)$.
Since $\log\Phi(Y)=\log d+d\log\mathcal H(x)$ and
$\mathcal A(\log Y)=\operatorname{Exp}_{k-1}(b)$, the first
formula of \eqref{eq:full-tower-log} follows. Taking another
logarithm produces an additive error $-\log d+o(1)$; the next
logarithm reduces it to $o(1)$. The remaining logarithms contract
until a fixed compact range is reached, and the finitely many last
steps preserve the $o(1)$ error, since $b$ ranges in the compact
interval $\mathcal A([0,1])\subset(0,\infty)$. This gives the
phase formula uniformly in $t$.
\end{proof}

\begin{remark}[What the tower formula means]
The functional equation alone does not determine the profile.
Equation \eqref{eq:full-profile-def} specifies it for the code in
question. In particular, replacing $b$ by an approximation with
an uncontrolled $o(1)$ error before applying $k$ exponentials
need not give even a logarithmic equivalent. Formula
\eqref{eq:full-tower-log} uses the exact limiting profile; its
proof uses the bridge at the large argument. Formula
\eqref{eq:full-tower-relative} also retains the derivative and the
tower derivative quotient; it is a relative equivalent, not just
an asymptotic statement after iterating logarithms. Neither formula
is automatically a numerically efficient evaluation algorithm.
There is a unique $\vartheta\in(0,1)$ with $\mathcal A(\vartheta)=1$.
For fixed positive separation from $\vartheta$, the log-star height
of $\mathcal H(x)$ is $k$ when $t<\vartheta$ and $k+1$ when
$t>\vartheta$. This follows from the phase formula, the strict
bounds $0<\mathcal A(0)<1<\mathcal A(1)<e$, and the penultimate
logarithm being greater than one away from the threshold. No
uniform assertion is made in a shrinking neighbourhood of that
threshold. We have not proved the quantitative derivative bridge
for the entire larger class \eqref{eq:log-power-P}, although
Theorem~\ref{thm:full-log-equivalents} covers that class.
\end{remark}

\subsection{Comparison with the exponential Matula and dyadic codes}

For clarity, let $E_\varepsilon,E_\Gamma$ be the cumulative
exponential Matula counts of \cite{WeiermannExpMatula2026,WeiermannGammaMatula2026},
and let $B_\varepsilon,B_\Gamma$ count exact dyadic weights as in
\cite{WeiermannDyadic2026,WeiermannGammaMatula2026}. The exponential
Matula code is not the ordinary Matula bijection. The comparison
with the companion results is particularly simple at the level of
logarithmic equivalents. In each formula the functions and their
dimension counts belong to the same code. For exponential Matula
at $\varepsilon_0$, \cite[Theorem~1.1]{WeiermannExpMatula2026} gives
\[
 \log E_\varepsilon(x)\sim(\log_2 x)
          \frac{E_\varepsilon(\log x)}{E_\varepsilon(\log_2 x)};
\]
for the preserving quadratic pairing at $\Gamma_0$,
\cite[Section~1.4]{WeiermannGammaMatula2026} gives
\[
 \log E_\Gamma(x)\sim\frac{\log_2 x}{2}
          \left(\frac{E_\Gamma(\sqrt{\log x})}
                     {E_\Gamma(\sqrt{\log_2 x})}\right)^2.
\]
These are exactly the same forms as \eqref{eq:full-eps} and
\eqref{eq:full-gamma}, respectively. The dyadic formulas from
\cite[Section~1, The Mahler norm]{WeiermannDyadic2026} and
\cite[Section~1.4]{WeiermannGammaMatula2026}, written with
$m=\lfloor\log n/\log2\rfloor$, are
\begin{align*}
 \frac{\log B_\varepsilon(n)}{\log2}
   &\sim B_\varepsilon(m)(m/K_\varepsilon(m))^2,\\
 \frac{\log B_\Gamma(n)}{\log2}
   &\sim\frac{mQ_\Gamma(m)}{2D_\Gamma(m)}
    \sim\frac{\sqrt\pi\,m\,C_\Gamma(m/2)^2}
                  {2\sqrt{D_\Gamma(m)}}.
\end{align*}
Here $K_\varepsilon$ is the affordable-type count of the dyadic
$\varepsilon_0$ paper, $C_\Gamma$ is the cumulative dyadic count
and $Q_\Gamma$ counts ordered pairs under one shared weight budget;
$D_\Gamma$ is the individual affordable-type count. The logarithm
with base two is displayed as division by $\log2$ to avoid conflict
with our notation $\log_2=\log\log$. The shared-budget comparison
accounts for the additional factor in the dyadic formula.

Thus the leading exponent in the coarse growth relation is one at
$\varepsilon_0$ and two at $\Gamma_0$, expressing the change from
one Cantor argument to two Veblen arguments. All three constructions
admit descriptions using variable-height exponential towers. The
profiles are specific to their codes: the agreement of the
logarithmic recursion forms does not identify their profiles or
imply relative equivalence of the different counting functions.
In particular the profile $\mathcal A_{\Gamma_0}$ in
\eqref{eq:full-relative} is constructed from the canonical positive
bijection \eqref{eq:positive-pairing}; one must construct a separate
profile for each comparison pairing. Bijectivity of the pairing is
not a hypothesis of the analytic proofs, but fixes the intended
coding convention.
The results of this section are proved from the positional counting
arguments; none of the companion asymptotics is used as a hypothesis.

\section{Strong asymptotics for classical finite towers}\label{sec:tower-strong}

We give two ways of recovering a count with relative error $o(1)$.
The first uses a single coefficient of a finite product of matrices.
At height two it uses only the finite-rank digits, prime counts and
elementary functions. The second gives an explicit product of scalar factors
when the endpoint is $\omega^\omega$. The proof of the latter is
independent of the transition theorem.

\subsection{A positive coefficient formula}\label{sec:tower-coeff}
Fix $h\ge2$ and $k\ge1$. In this subsection put
\[
 A(U)=c_h^k(e^U),\quad K(U)=c_{h-1}^k(2U/\log 2),\quad
 \lambda=\lambda(U)=
 \begin{cases}
 \displaystyle\kappa_k\left(\frac{\log U}{\log_2 U}\right)^k,& h=2,\\
 K(U),& h>2.
 \end{cases}
\]
In either case $\lambda\sim K(U)\to\infty$. The distinction at
height two makes the scale explicit. Set $r=\lfloor\lambda^2\rfloor$.
For $s>0$ define
\[
 D_{h,k}(s)=\sum_{\alpha<\omega_h(k)}G(\alpha)^{-s}.
\]
Lemma~\ref{lem:H-subpower} gives absolute convergence and permits
termwise differentiation of every fixed order at each $s>0$.

\begin{theorem}[A relative equivalent on the transition scale]
\label{thm:tower-moment}
With $U=\log n$ and the above conventions,
\begin{equation}\label{eq:tower-moment}
 c_h^k(n)\sim
 \frac{e^r}{\sqrt{2\pi e}\,U^r}
       (-1)^r D_{h,k}^{(r)}(r/U).
\end{equation}
The derivative is taken with $r$ held fixed at its value for the
given $U$. The finite formula \eqref{eq:finite-tower-coefficient}
below eliminates the series and its derivatives.
\end{theorem}
\begin{proof}
The endpoint $\omega_h(k)$ is principal, so $K(U)$ is exactly the
dimension in Theorem~\ref{thm:exact-transition} at start zero.
Applying that theorem with parameter $tK(U)/\lambda$ and using
\eqref{eq:tower-base} gives
\begin{equation}\label{eq:tower-local}
 \frac{A(U+tU/\lambda)}{A(U)}\longrightarrow e^t
\end{equation}
locally uniformly in real $t$. We first bound the same ratio for
all $t\ge0$. The function $\lambda$ is eventually nondecreasing
and $\lambda(2v)/\lambda(v)\to1$. For $h>2$ this follows from
Theorem~\ref{thm:uniform-endpoints} applied to the exponent segment.
In particular $\lambda(2v)\le2\lambda(v)$ for all sufficiently large
$v$. Iterating on dyadic intervals gives
$\lambda(v)/v\le 2\lambda(U)/U$ for $v\ge U$.
Starting at $U$, advance from $v$ by $v/\lambda(v)$ at each step.
Equation~\eqref{eq:tower-local} at $t=1$ bounds every successive
ratio by $e^2$ for all large $U$. Each step has length at least
$U/(2\lambda)$, whence
\begin{equation}\label{eq:tower-tail}
 A(U+tU/\lambda)/A(U)\le \exp(2\lceil2t\rceil)
 \qquad(t\ge0).
\end{equation}

Write $V=\log G(\alpha)$ and put one atom of mass $1/A(U)$ at
$t=\lambda(V/U-1)$ for every $\alpha<\omega_h(k)$. By subtraction
in \eqref{eq:tower-local}, these measures converge on bounded
intervals to $e^t\,dt$. Let
\[
 f_r(v)=\exp\{r(\log v-v+1)\}\quad(v>0),\qquad f_r(0)=0.
\]
Taylor expansion gives $f_r(1+t/\lambda)\to e^{-t^2/2}$ uniformly
on compact intervals. For $0<v\le2$,
$\log v-v+1\le-(v-1)^2/8$ by the second derivative.
For $v\ge2$ the same left side is at most
$-(1-\log 2)(v-1)$ by concavity. Thus the kernel on
$-\lambda\le t\le\lambda$ is bounded by $e^{-t^2/16}$ eventually.
The whole negative half has mass at most one. On positive unit
intervals \eqref{eq:tower-tail} gives mass at most $e^{4t+6}$
for left endpoint $t$. Beyond $\lambda$ the kernel is bounded by
$\exp(-(1-\log 2)rt/\lambda)$, whose rate tends to infinity.
These bounds give uniformly negligible tails after integration.
Consequently
\begin{equation}\label{eq:tower-gauss}
 \frac{1}{A(U)}\sum_{\alpha<\omega_h(k)}f_r(V/U)
 \longrightarrow\int_{\mathbb R}e^{t-t^2/2}\,dt=\sqrt{2\pi e}.
\end{equation}
Writing the sum as $e^r U^{-r}(-1)^r D_{h,k}^{(r)}(r/U)$
proves the theorem. The factor $\sqrt e$ comes from the increase
of the counting measure across the window.
\end{proof}

\paragraph{Finite data.}
Set $N=\lfloor2U/\log 2\rfloor$ and $m=K(U)$.
List the $\gamma<\omega_{h-1}(k)$ with $G(\gamma)\le N$ in
\emph{decreasing ordinal order}, as $\gamma_1,\ldots,\gamma_m$.
Set $q_j=G(\gamma_j)$ and $q_{m+1}=0$. The last state ends a word.
At height two the list is obtained from
$\gamma=\omega^{k-1}a_{k-1}+\cdots+\omega^0a_0$. Each of its $k$
multiplicities is at most $\log N/\log 2$, so the whole list is found
in a box of $O_k((1+\log U)^k)$ vectors, by testing their ordinary
codes. The required initial primes for these codes can be sieved
up to $O_k(\log U\log_2 U)$ by \eqref{eq:prime-bound}.
At greater heights one can form the digit list recursively
by the same prefix rule, decreasing the height at each stage.
No value of $c_h^k$ is needed.

For a positive integer $b$ put $\delta_b=(\log 2)/b^2$ and define
\[
 n_a=\min\{N,\pi_{\rm pr}(\exp(a\delta_b))\},\quad n_0=0,\qquad
 B_b=\left\lceil\frac{3\log U}{\delta_b}\right\rceil .
\]
Here $\pi_{\rm pr}$ counts primes and $n_{B_b}=N$ for all large $U$,
by \eqref{eq:prime-bound}. With indices $1\le i,j\le m+1$ let
\[
 (P_a(z))_{ij}=\mathbf1_{\{i\le j\}}
   \exp\!\left((z-1)\frac{b}{U}\,q_j a\delta_b\right),
 \qquad
 \mathcal P_b(z)=\mathbf e_1^{\,T}
  \left(\prod_{a=1}^{B_b} P_a(z)^{\,n_a-n_{a-1}}\right)\mathbf1 ,
\]
where the factors are in increasing order and $\mathbf1$ on the
right is the column of ones. Only degrees through $b$ are needed.

\begin{theorem}[Finite strong asymptotics]\label{thm:tower-coeff}
For every fixed $h\ge2$ and $k\ge1$,
\begin{equation}\label{eq:finite-tower-coefficient}
 \boxed{\displaystyle c_h^k(n)\sim
          \frac{\lambda}{\sqrt e}\,[z^r]\mathcal P_r(z).}
\end{equation}
In particular, at $\omega_2(k)$ the matrix size is
$(1+o(1))\kappa_k(\log_2 n/\log_3 n)^k$.
Given the indicated prime counts, the number of arithmetic operations
on real coefficients, with evaluation of elementary functions, is
polynomial in $\log U$ for fixed $k$ at height two. This is an
operation count, with no assertion about fixed-precision accuracy.
\end{theorem}
\begin{proof}
At position $i\le N$ replace $\log p_i$ by
$\delta_b\lceil(\log p_i)/\delta_b\rceil$. Every nonempty step
moves to a letter no greater than the last in ordinal order.
Entry into state $m+1$ forces that state for all remaining positions.
Each word of length at most $N$ on the list occurs exactly once,
including the empty word and words of length exactly $N$.
The prime counts group equal rounded weights. Thus a word of
original weight $V$ contributes $\exp((z-1)b\bar V/U)$, where
\[
                   V\le\bar V\le(1+b^{-2})V .
\]
Every word with $V\le2U$ occurs, since each prime costs at least
$\log 2$ and every genuine digit costs at least one.

For $b=r$, the coefficient from the word is
$r^re^{-r}f_r(\bar V/U)/r!$. For $0<V\le2U$ the logarithms of
the two kernels at $\bar V/U$ and $V/U$ differ by at most $3/r$.
The zero word contributes zero to this coefficient. For $V>2U$
the replacement can only decrease the kernel, and the sum over
that entire range is $o(A(U))$ by the tail proof of
\eqref{eq:tower-gauss}. Thus \eqref{eq:tower-gauss} and Stirling's
formula give
\[
 [z^r]\mathcal P_r(z)\sim
 \frac{\sqrt{2\pi e}}{\sqrt{2\pi r}}\,A(U),
\]
which proves \eqref{eq:finite-tower-coefficient}.
There are $O(r^2\log U)$ factors. Binary powering modulo $z^{r+1}$
uses $O(1+\log N)$ matrix multiplications per factor, and all
coefficients are nonnegative. At height two, both $m$ and $r$
are polynomially bounded in $\log U$. This proves the asserted
work bound after the prime counts have been supplied.
\end{proof}

\begin{corollary}[A relative error bound without the exact transition]
\label{cor:tower-high-precision}
For fixed $k\ge1$, $h=2$ and any $D>0$, set $y=\log U$,
$b=\lceil y^{\,3k+2D+4}\rceil$. Then
\begin{equation}\label{eq:tower-cumulative}
 \sum_{j=0}^{b-1}[z^j]\mathcal P_b(z)
       =c_2^k(e^U)\bigl(1+O_{k,D}(y^{-D})\bigr).
\end{equation}
The orders of the matrices and the degrees of the polynomials
are still bounded by powers of $y$.
\end{corollary}
\begin{proof}
Let $Z$ be the mean of $b$ independent exponential random variables
of mean one. Integrating the gamma density by parts gives
$\mathbb P(Z\ge v)=e^{-bv}\sum_{j<b}(bv)^j/j!$ for $v\ge0$.
Hence the left side is the expectation of the finite word count
at rounded budget $\bar V\le UZ$. Put $\eta=y^{(k+2)/2}/\sqrt b$.
On $|Z-1|\le\eta$ this count lies between
$A(U(1-2\eta))$ and $A(U(1+\eta))$, since
$(1+b^{-2})(1-2\eta)\le1-\eta$ eventually and all words of
weight at most $2U$ are included. Apply
Theorem~\ref{thm:effective-shell} at start zero on the alphabet
$\{\omega^\gamma:\gamma<\omega^k\}$, of least cost one.
The normalized widths $\eta U/\log 2$ and $2\eta U/\log 2$
exceed $\sqrt{U/\log 2}$ eventually, and the dimension at either
lower budget is at most $K(U)$. Thus both bounds are
$A(U)(1+O_k(K(U)\eta))$. Indeed, by
\eqref{eq:tower-base}, $K(U)\eta=O_k(y^{-D-1})$.

The exponential moment $(1-t)^{-1}$ of a single summand yields
$\mathbb P(|Z-1|>\eta)\le2e^{-b\eta^2/4}$ for $0<\eta<1/2$,
by applying Markov's inequality at $t=\eta/(1+\eta)$ and
$t=-\eta/(1-\eta)$. There are at most $(N+1)^m$
words in the finite problem, with logarithm $O_k(y^{k+1})$.
Thus the exceptional expectation tends to zero faster than any
negative power of $y$. This proves \eqref{eq:tower-cumulative}.
\end{proof}

\begin{corollary}[Using only small primes]\label{cor:tower-small-primes}
At height two both \eqref{eq:finite-tower-coefficient} and
\eqref{eq:tower-cumulative} hold with a matrix product requiring
exact primes only up to $\exp((\log y)^3)$, where $y=\log U$.
Including the sieve, the work is $U^{o(1)}$ arithmetic operations
in the real arithmetic model above, allowing integer parts.
\end{corollary}
\begin{proof}
For either degree $b$ let $x_a=a\delta_b$ and keep the exact
$n_a$ while $x_a\le(\log y)^3$. Beyond this point form the
integer
\[
 v_a=\left\lfloor
       \int_{\log 2}^{x_{a-1}}\frac{e^t}{t}\,dt
       \right\rfloor .
\]
An absolute error of at most two in $v_a$ is harmless. Put
$\widetilde n_a=\min(N,\max(\widetilde n_{a-1},v_a))$
on this part of the grid, with $\widetilde n_a=n_a$ on the
exact part. We claim that
\[
             n_{a-2}\le\widetilde n_a\le n_a
\]
with negative indices interpreted as zero. Indeed the quantitative
prime number theorem in the proof of Lemma~\ref{lem:prime-displacement}
gives an error $O(e^x e^{-c\sqrt x})$ at $e^x$ for the integral
up to $x$. The integrals over either adjacent interval at
$x=x_{a-1}$ are $\asymp \delta_b e^x/x$.
They tend uniformly to infinity and dominate the error since
$x\ge(\log y)^3-o(1)$ and $1/\delta_b$ is polynomially bounded
in $y$. This proves the claim before taking the running maximum
and clipping, with the corresponding uncapped prime counts. The
two operations preserve the stated bounds.

As $n_{B_b-2}=N$ eventually, the new grid still covers all $N$
positions. Each position moves later by at most two bins. Thus
\[
                    V\le\bar V\le(1+3b^{-2})V .
\]
This changes $3/r$ to $9/r$ in the single-coefficient proof and
still gives $(1+3b^{-2})(1-2\eta)\le1-\eta$ in the cumulative
proof. All conclusions follow with the stated errors.

To evaluate the integral, expand $e^t$ through degree
$\lceil20y\rceil$ and integrate after division by $t$. The omitted
terms contribute $o(1)$ uniformly, since $x_{a-1}\le3y$ and
$j!\ge(j/e)^j$ for $j\ge1$. Store cumulative prime counts during the sieve, so each exact bin
takes one lookup at $\lfloor e^{x_a}\rfloor$.
The work after the sieve is polynomial in $y$. The sieve covers
the digit primes too and takes $\exp(O((\log y)^3))=U^{o(1)}$
operations.
\end{proof}

\subsection{The primorial product at \texorpdfstring{$\omega^\omega$}{omega to the omega}}
\label{sec:primorial-product}

At $h=2$, $k=1$ the digit costs $l_j$ increase in the same order as
the exponents. This permits a simpler answer. Write $c=c_2^1$,
$\vartheta_m=\log l_m$, $d_0=1$, $d_j=l_j-l_{j-1}$ for $j\ge1$,
and use the local notation
\begin{equation}\label{eq:prime-saddle-notation}
 U=\log n,\qquad J=\max\{j:l_j\log 2\le U\},\qquad
 s_0=J/U,\qquad \Phi(t)=\sum_{m\ge0}e^{-t\vartheta_m}.
\end{equation}
All assertions below concern $U\to\infty$.
In particular $J\sim\log U/\log_2 U$ and $p_J\sim\log U$.
Let $\gamma_{\rm E}$ be Euler's constant.

\begin{theorem}[A scalar relative equivalent]\label{thm:primorial-product}
One has
\begin{equation}\label{eq:primorial-Phi}
 \boxed{\displaystyle c(n)\sim
        \frac{e^J}{\sqrt{2\pi J}}\prod_{j=0}^{J}\Phi(s_0 l_j).}
\end{equation}
In terms of a finite product and one short sum this becomes
\begin{equation}\label{eq:primorial-finite}
 c(n)\sim
 \frac{e^{J+\gamma_{\rm E}}}{\sqrt{2\pi J}}
 \left(\prod_{j=0}^{J-1}
 \frac{U}{J l_j\log(U/(J l_j))}\right)
 \sum_{m=0}^{\lceil(\log J)^2\rceil} l_m^{-J l_J/U}.
\end{equation}
These equivalents hold through the changes of $J$, without a
restriction on the position of $U$ between consecutive thresholds.
\end{theorem}

\paragraph{Exact coordinates.}
Write $\alpha=\omega^{m_1}+\cdots+\omega^{m_r}$ with
$m_1\ge\cdots\ge m_r\ge0$ finite. The numbers
$N_j=\#\{i:m_i\ge j\}$ are nonincreasing and eventually zero.
Conversely the multiplicity at $j$ is $N_j-N_{j+1}$, so these
sequences parameterize the ordinals exactly. Since
$l_m=\sum_{j\le m}d_j$, summing over the first $N_j$ prime positions
gives
\begin{equation}\label{eq:primorial-exact}
        G(\alpha)=\prod_{j\ge0}l_{N_j}^{\,d_j},\qquad
        \log G(\alpha)=\sum_{j\ge0}d_j\vartheta_{N_j}.
\end{equation}
Set
\[
 D(s)=D_{2,1}(s),\qquad D_0(s)=\prod_{j\ge0}\Phi(sd_j),\qquad
 M_J=\prod_{j=1}^J(1-1/p_j).
\]
Here $D_0$ removes the ordering of the $N_j$. Since
$\vartheta_m\ge m\log 2$ and $d_j$ grows at least geometrically
from $j=1$ on, the product converges for $s>0$. Both series,
with all their derivatives, converge locally uniformly there.
We use Mertens' product theorem in the form
$M_J\sim e^{-\gamma_{\rm E}}/\log p_J$
\cite[Theorem~7]{RosserSchoenfeld1962}.

\begin{theorem}[Ordering correction and saddle point]\label{thm:prime-saddles}
Uniformly for $J/2\le sU\le 2J$,
\begin{equation}\label{eq:order-prob}
                       D(s)\sim M_J D_0(s).
\end{equation}
Let $\sigma$ minimize $e^{sU}D(s)/s$ over $s>0$ and let
$\mathcal V=\sigma^2(sU+\log D(s)-\log s)''|_{s=\sigma}$.
The minimizer is unique, $\sigma U=J+o(\sqrt J)$ and
$\mathcal V\sim J$. Moreover
\begin{align}
 c(n)&\sim\frac{e^{\sigma U}D(\sigma)}{\sqrt{2\pi\mathcal V}}
       \sim \frac{e^J M_J D_0(s_0)}{\sqrt{2\pi J}},
        \label{eq:saddle-primary}\\
 c(n)&\sim\frac{M_J}{\sqrt{2\pi J}}\,\min_{s>0} e^{sU}D_0(s)
 \sim\frac{e^{-\gamma_{\rm E}}}{\sqrt{2\pi(\log U)\log_2 U}}\,
       \min_{s>0} e^{sU}D_0(s).
        \label{eq:saddle-unconstrained}
\end{align}
\end{theorem}

The ordering event has probability tending to zero. A local
estimate must therefore control an error smaller than
$M_J/\sqrt J$. We obtain it on the real axis by first spreading
each of the lower levels over its own prime interval and then
using the independence of the radius and proportions of
exponential variables.

\subsection{One prime interval at a time}

\begin{lemma}[One level]\label{lem:prime-spread}
Give $N$ the law $\mathbb P(N=m)=e^{-t\vartheta_m}/\Phi(t)$
and put $X=t\vartheta_N$. Given $N=m$, take $Y$ uniformly on
$[t\vartheta_m,t\vartheta_{m+1})$. Let $R_t$ be the density
of $Y$ relative to the exponential probability measure
$d\nu(x)=e^{-x}dx$ on $[0,\infty)$. As $t\downarrow0$, with
$B=\log(1/t)$,
\begin{align}
 \|R_t-1\|_{L^2(\nu)}&=O(B^{-1}),\qquad
 \|Y-X\|_{L^4}=O(tB),\label{eq:prime-spread}\\
 tB\Phi(t)&=1+\gamma_{\rm E}/B+o(B^{-1}).
                          \label{eq:prime-one-term}
\end{align}
For every fixed integer $a\ge1$, $\mathbb E X^a$ is bounded
on $t>0$ and is $O_a(e^{-ct})$ for $t\ge1$, with $c>0$.
Also $\mathbb E N\le(2^t-1)^{-1}$.
\end{lemma}
\begin{proof}
The increments of $\vartheta_m$ increase, so
$\vartheta_{2m}\ge2\vartheta_m$ and $\Phi(t/2)\le2\Phi(t)$
by pairing consecutive terms. Thus
$\mathbb E e^{X/2}\le2$. Restricting to $N\ge1$ gives the
exponential bound on positive moments for $t\ge1$, by
$\Phi(t/2)-1\le(2^{t/2}-1)^{-1}$.
The inequality $\vartheta_{m+a}\ge\vartheta_m+a\log 2$ implies
$\mathbb P(N\ge a)\le2^{-ta}$ and proves the mean bound.

For $x\in[t\vartheta_m,t\vartheta_{m+1})$ set
$b(x)=\log p_{m+1}$ and
\[
 g_t(x)=\frac{B}{b(x)}e^{x-t\vartheta_m}.
\]
Integration on each interval gives $\int g_t\,d\nu=tB\Phi(t)$
and $R_t=g_t/\int g_t\,d\nu$. The prime number theorem implies
$\vartheta_m\sim p_{m+1}\sim\vartheta_{m+1}$.
Consequently, uniformly for $x\ge\sqrt t$,
\[
 b(x)=B+\log x+o(1),\qquad b(x)\ge B/3
\]
for small $t$, since the least such index $m$ tends to infinity.
Also $0\le x-t\vartheta_m\le t b(x)$. On this range
\[
 |g_t(x)-1|\le C\frac{1+|\log x|}{B}
             +Ct(B+1+\log^+ x)(1+x)^t,
 \qquad \log^+x=\max(0,\log x).
\]
For $0<x<\sqrt t$ use $g_t(x)\ll B$.
These estimates give $\|g_t-1\|_2=O(B^{-1})$. For each fixed
$x>0$, $B(g_t(x)-1)\to-\log x$. The $L^2$ bound after multiplication
by $B$ gives uniform integrability, so the integrals converge to
$-\int_0^\infty e^{-x}\log x\,dx=\gamma_{\rm E}$. This proves
\eqref{eq:prime-one-term} and the density estimate.
Finally $p_{m+1}\ll 1+\vartheta_m$, so
$0\le Y-X\le Ct(1+B+X)$ for small $t$. The fourth moment bound
proves the other part of \eqref{eq:prime-spread}.
\end{proof}

\subsection{Ordering on a shell of bounded width}
\label{sec:angular-transfer}

\begin{proof}[Proof of Theorem~\ref{thm:prime-saddles}]
For $J/2\le sU\le2J$ put $t_j=sd_j$. Take the $N_j$ independent
with the preceding law at $t_j$, and set
\[
 S=\sum_{j\ge0}X_j,\quad X_j=t_j\vartheta_{N_j},\qquad
 E=\{N_0\ge N_1\ge\cdots\}.
\]
Only finitely many $N_j$ are nonzero almost surely by the geometric
tail bound. Under this product law, denoted by $\mathbb P_s$,
\eqref{eq:primorial-exact} gives the exact identities
\begin{equation}\label{eq:exact-tilt}
 \mathbb P_s(E)=\frac{D(s)}{D_0(s)},\qquad
 c(n)=e^{sU}D_0(s)\,\mathbb E_s[\mathbf1_E w_{sU}(S)],
 \qquad
 w_v(x)=e^{x-v}\mathbf1_{\{x\le v\}} .
\end{equation}
The closed endpoint here includes all jumps of the counting function.

\paragraph{Bulk and last levels.}
Let $m=J-2$ and $b=m+1=J-1$. Put $B_j=\log(1/t_j)$ for $j\le m$.
We record the uniform estimates
\begin{equation}\label{eq:prime-bulk}
 t_m\ll\frac{1}{J(\log J)^2},\qquad
 \sum_{j\le m}B_j^{-2}\ll(\log J)^{-2},\qquad
 \sum_{j\le m}t_j B_j\ll\frac{1}{J\log J}.
\end{equation}
Indeed $l_J\log2\le U<l_{J+1}\log2$ and $p_J\sim J\log J$.
For $2\le a\le J/2$ the product $l_J/l_{J-a}$ gives
$B_{J-a}\gg (a-1)\log J$. For $j<J/2$ one has
$B_j\gg J\log J$. Finally $B_m=O(\log J)$ by the upper
bound on $U$. The weights $d_j$ at least double after $j=1$
and $d_0=d_1=1$. Summing the decreasing geometric majorant
$t_{m-i}\le 2^{1-i}t_m$ in $t\log(1/t)$ gives the last bound.
Also $t_{J+1}\gg J$ and the subsequent parameters at least double.
Thus $Z=\sum_{j>m}X_j$ has uniformly bounded moments of each
fixed positive integer order, by Lemma~\ref{lem:prime-spread}
and the triangle inequality for moment norms.

Spread the first $b$ variables as in Lemma~\ref{lem:prime-spread},
independently, and put
\[
 R=\sum_{j=0}^m Y_j,\qquad T=R+Z,\qquad
 E_*=\{Y_0/d_0\ge\cdots\ge Y_m/d_m\}.
\]
Here $T$ denotes the spread sum only in this proof.
By \eqref{eq:prime-bulk}, $0\le T-S$ and
$\|T-S\|_4\ll1/(J\log J)$. Furthermore
\begin{equation}\label{eq:order-mismatch}
                   \mathbb P_s(E\mathbin{\triangle} E_*)=O(1/J).
\end{equation}
Indeed $Y_j/d_j$ belongs to the interval with endpoints
$s\vartheta_{N_j},s\vartheta_{N_j+1}$. On the first $b$ levels
only adjacent ties can change the order. The sum of their
probabilities is bounded by
$\sum_{j\le m}1/\Phi(t_j)\ll\sum_{j\le m}t_j B_j$.
For $j=m,m+1$ independence gives
\[
 \mathbb P_s(N_j<N_{j+1})
 \le\frac{\mathbb E_s N_{j+1}}{\Phi(t_j)}
 \ll \frac{t_j\log(1/t_j)}{t_{j+1}}\ll J^{-1}.
\]
Here $t_{J-1}\ll1/\log J$, both logarithms are $O(\log J)$,
and $d_{j+1}/d_j\asymp J\log J$. The probability of a nonzero
level from $J+1$ onwards is $O(e^{-cJ})$.

\paragraph{The exponential reference law.}
Keep the law of $Z$ and replace the independent $Y_j$, $j\le m$,
by independent mean-one exponentials, still independent of $Z$.
Write $\mathbb E_*$ for this law. The change to the sum $R$ and
proportions $Y_j/R$ has Jacobian $R^{b-1}$ with the last proportion
omitted. Thus $R$ has gamma density
$g_b(x)=x^{b-1}e^{-x}/(b-1)!$ for $x>0$, extended by zero otherwise,
and $E_*$ is independent of $(R,Z)$. To compute its probability,
set $u_j=Y_j/d_j$, $u_{m+1}=0$ and use the nonnegative differences
$u_j-u_{j+1}$ on the ordered cone. Since
$\sum_{j\le m} d_j u_j=\sum_{j\le m}l_j(u_j-u_{j+1})$,
\begin{equation}\label{eq:cone-probability}
       \mathbb P_*(E_*)=\prod_{j=0}^m d_j/l_j=M_m\sim M_J.
\end{equation}

Write $\mathcal R=\prod_{j\le m}R_{t_j}(Y_j)$ for the density of
the spread variables relative to the reference law.
For any subset $I$ of the bulk indices, its partial product
$\mathcal R_I$ satisfies
\[
 \mathbb E_*[(\mathcal R_I-1)^2]
   =\prod_{j\in I}\bigl(1+\|R_{t_j}-1\|_2^2\bigr)-1
   \ll(\log J)^{-2}.
\]
By Cauchy--Schwarz the error on $E_*$ is at most
$O(\sqrt{M_m}/\log J)=o(M_J)$. Together with
\eqref{eq:order-mismatch} this proves \eqref{eq:order-prob}.

\paragraph{Relative accuracy on the short shell.}
For $v=J+o(\sqrt J)$ and an independent mean-one exponential $V$,
\[
 \mathbb E_*[\mathbf1_{E_*}w_v(T)]
   =M_m\,\mathbb E_* g_b(v-Z-V)
   \sim \frac{M_J}{\sqrt{2\pi J}} .
\]
Indeed the equality is integration in the gamma variable.
Stirling's formula gives $\sup g_b\ll J^{-1/2}$ and
$\sqrt{2\pi J}\,g_b(J+o(\sqrt J))\to1$.
The sum $Z+V$ is bounded in probability, uniformly in $s$.

A direct use of the density bound on the whole product would
lose accuracy here. Split the $b$ indices into two parts of sizes
differing by at most one. Write
$\mathcal R=(1+\Delta_1)(1+\Delta_2)$ using their partial products.
Conditional on either part and $Z$, the other sum has density
bounded by $C/\sqrt J$ under the reference law. Since $w_v$
integrates to one on the real line,
\[
 \mathbb E_*[\Delta_i^2 w_v(T)]\ll
           \frac{1}{\sqrt J(\log J)^2}\qquad(i=1,2).
\]
Weighted Cauchy--Schwarz gives
\[
 \big|\mathbb E_*[\Delta_i\mathbf1_{E_*}w_v(T)]\big|
 \le \big(\mathbb E_*[\Delta_i^2 w_v(T)]\,
          \mathbb E_*[\mathbf1_{E_*}w_v(T)]\big)^{1/2}
 \ll\frac{\sqrt{M_m}}{\sqrt J\log J}.
\]
For the cross term the same inequality gives
\[
 \big|\mathbb E_*[\Delta_1\Delta_2\mathbf1_{E_*}w_v(T)]\big|
 \le\prod_{i=1}^2\bigl(\mathbb E_*[\Delta_i^2w_v(T)]\bigr)^{1/2}
 \ll\frac{1}{\sqrt J(\log J)^2}.
\]
Both error bounds are $o(M_J/\sqrt J)$.
This proves the same shell estimate under $\mathbb P_s$ for
$(E_*,T)$.

Take $\epsilon=J^{-1/2}$. The fourth moment bound gives
$\mathbb P_s(T-S>\epsilon)=O(J^{-2})$. Elsewhere
\[
 e^{-\epsilon} w_v(T)\le w_v(S)
                   \le e^\epsilon w_{v+\epsilon}(T).
\]
Both outer terms have the same equivalent on $E_*$, and replacing
$E_*$ by $E$ costs $O(J^{-1})=o(M_J/\sqrt J)$.
We conclude that
\begin{equation}\label{eq:true-shell}
 \mathbb E_s[\mathbf1_E w_v(S)]\sim
            M_J/\sqrt{2\pi J}\qquad(v=J+o(\sqrt J)).
\end{equation}
In particular \eqref{eq:exact-tilt} at $s=s_0$ proves the second
equivalent in \eqref{eq:saddle-primary}.

\paragraph{Centering and curvature.}
Under the reference law $W=(T-J)/\sqrt J$ has bounded eighth
moment, mean $o(1)$ and second moment $1+o(1)$, uniformly in $s$.
These facts follow by expanding centered moments of the $b$
exponentials, where any nonzero term has each index occurring at
least twice, and using the bounded moments of $Z$.
Since $W$ is independent of $E_*$ under that law,
for $a=1,2$ the density change in
$\mathbb E_*[\mathbf1_{E_*}W^a]$ costs
$O(\sqrt{M_m}/\log J)=o(M_J)$ by Cauchy--Schwarz.
Also $\mathbb E_s W^4=O(1)$ by the density bound and the reference
eighth moment. Changing the event costs $O(J^{-1/2})$ by
\eqref{eq:order-mismatch}, and changing $T$ to $S$ in the
normalized moments costs $O(J^{-3/2})$ by the spread bound.
Dividing by $\mathbb P_s(E)\sim M_J$ therefore gives
\[
 \mathbb E_s[S\mid E]=J+o(\sqrt J),\qquad
 \operatorname{Var}_s(S\mid E)\sim J .
\]
The same estimates without conditioning follow by omitting the
event throughout the moment calculation.

For $H_U(s)=sU+\log D(s)-\log s$ we now have
\[
 sH_U'(s)=sU-\mathbb E_s[S\mid E]-1,\qquad
 s^2H_U''(s)=1+\operatorname{Var}_s(S\mid E)>0.
\]
The first derivative has opposite signs at the two ends of the
specified interval for large $U$. This yields the unique minimizer
and the claimed centering and curvature. For any $U>0$ existence
also follows from divergence at both ends of $(0,\infty)$.
Apply \eqref{eq:true-shell} at $s=\sigma$, $v=\sigma U$ to obtain
the first equivalent in \eqref{eq:saddle-primary}.
For $sU+\log D_0(s)$ use the unconditioned moments and omit the
terms from $-\log s$. The minimum occurs at $s_*U=J+o(\sqrt J)$.
On the interval joining $s_0$ to $s_*$ the derivative with respect
to $\log s$ is $o(\sqrt J)$ and the interval in $\log s$ has length
$o(J^{-1/2})$. Thus $e^{s_*U}D_0(s_*)\sim e^JD_0(s_0)$.
Mertens' theorem and $J\sim\log U/\log_2 U$ finish
\eqref{eq:saddle-unconstrained}.
\end{proof}

\subsection{Evaluation of the product and the highest exponent}
\label{sec:primorial-evaluation}

\begin{proof}[Proof of Theorem~\ref{thm:primorial-product}]
For $w_j=d_j$ or $w_j=l_j$ put $B_j(w)=\log(U/(Jw_j))$ for
$0\le j<J$. We first show
\begin{equation}\label{eq:prime-harmonic}
 \min_{j<J} B_j(w)\longrightarrow\infty,\qquad
 \sum_{j<J}\frac{1}{B_j(w)}\longrightarrow1,\qquad
 \sum_{j<J}\frac{1}{B_j(w)^2}\longrightarrow0.
\end{equation}
The minimum is at least $\log(p_J\log 2/J)=\log_2 J+O(1)$.
For $2\le a\le J/2$ we have
\[
 B_{J-a}(w)
 =\sum_{i=J-a+1}^J\log p_i-\log J+\log(U/l_J)
     +\log(l_{J-a}/w_{J-a}).
\]
Here $\log(U/l_J)=O(\log J)$ and is bounded below by
$\log(\log 2)$. The final term belongs to $[0,\log 2]$.
By the prime number theorem the summands are
$\log J+O(\log_2 J)$ uniformly, and are at least $\log J$
eventually. Thus $B_{J-a}(w)\gg(a-1)\log J$ on this range
and $B_{J-a}(w)\sim a\log J$ uniformly for
$\log J\le a\le J/2$. This latter range contributes
\[
  (1+o(1))\frac{1}{\log J}
         \sum_{\log J\le a\le J/2}\frac1a=1+o(1)
\]
to the middle sum of \eqref{eq:prime-harmonic}.
The part $2\le a<\log J$ contributes $O(\log_2 J/\log J)$,
and $j<J/2$ contributes $O(1/\log J)$ since there
$B_j(w)\gg J\log J$. The minimum bound handles $a=1$ and
also gives the last assertion of \eqref{eq:prime-harmonic}.

We can now multiply the one-level expansion
\eqref{eq:prime-one-term}. Its logarithmic correction at level $j$
is $\gamma_{\rm E}/B_j(w)+o(1/B_j(w))$, with a uniform little-oh
by the minimum bound. Summing yields
\begin{equation}\label{eq:prime-multiply}
 \prod_{j<J}\Phi(s_0w_j)\sim
 e^{\gamma_{\rm E}}\prod_{j<J}\frac{1}{s_0w_jB_j(w)} .
\end{equation}
Moreover,
\[
 0\le\sum_{1\le j<J}\log\frac{B_j(d)}{B_j(l)}
 \le\sum_{1\le j<J}\frac{-\log(1-1/p_j)}{B_j(l)}=o(1).
\]
Indeed each fixed initial part tends to zero and the remaining
sum is bounded by an arbitrarily small constant times the bounded
sum of reciprocals. At level $J$, Lemma~\ref{lem:prime-spread}
gives $|t\Phi'(t)/\Phi(t)|=\mathbb E X=O(1)$ for all $t>0$.
Since $d_J/l_J\to1$, this gives
$\Phi(s_0d_J)/\Phi(s_0l_J)\to1$. Beyond $J$ the estimate
$\Phi(t)-1\le(2^t-1)^{-1}$ and $s_0d_{J+1}\gg J$ show that
the product of the remaining factors of $D_0(s_0)$ is
$1+O(e^{-cJ})$ for some $c>0$.

Thus $M_J=\prod_{j=0}^J d_j/l_j$ cancels the change of weights
from $l_j$ to $d_j$ in \eqref{eq:prime-multiply}, up to a factor
tending to one. Substituting into \eqref{eq:saddle-primary}
proves \eqref{eq:primorial-Phi}. For $t=s_0l_J$ one has
$t>J/(p_{J+1}\log 2)\gg1/\log J$. Consequently, for
$L=\lceil(\log J)^2\rceil$,
\[
 \sum_{a>L}l_a^{-t}\le\frac{2^{-t(L+1)}}{1-2^{-t}}=o(1).
\]
Since $\Phi(t)\ge1$, this is a relative estimate too. Using
\eqref{eq:prime-multiply} at $w=l$ for the lower levels gives
\eqref{eq:primorial-finite}.
\end{proof}

\begin{corollary}[Size of the last factor]\label{cor:primorial-last}
For a fixed integer $J\ge1$ and $l_J\log 2\le U<l_{J+1}\log 2$, the last factor
$\Phi(Jl_J/U)$ in \eqref{eq:primorial-Phi} increases with $U$.
As $J\to\infty$, its minimum tends to one and its supremum is
asymptotic to
\[
                (\log 2)\,\frac{\log J}{\log_2 J}.
\]
\end{corollary}
\begin{proof}
The extreme values for real budgets are $\Phi(J/\log 2)$
and the left limit $\Phi(J/(p_{J+1}\log 2))$. The first tends to
one by the geometric bound. Apply \eqref{eq:prime-one-term} at
the second argument, which is asymptotic to $1/((\log 2)\log J)$.
The integer choices $n=2^{l_J}$ and $n=2^{l_{J+1}}-1$ give
the same asymptotic extremes by the bounded logarithmic derivative.
\end{proof}

In particular the last factor cannot be dropped from this
normalization.

\subsection{Comparison with the Hardy--Ramanujan count}\label{sec:hr-count}

For a product counted by $Q$, write $e_j$ for the exponent of $p_j$,
with $e_j=0$ beyond the last prime factor. Successive differences
$b_j=e_j-e_{j+1}$ give the factorization
\[
 \prod_{j\ge1}p_j^{e_j}=\prod_{j\ge1}l_j^{b_j}.
\]
Every finitely supported sequence of nonnegative integers $b_j$
occurs exactly once, since $e_j=\sum_{i\ge j}b_i$.
For $G$ below $\omega^\omega$, each positive tail sum must
be a primorial $l_d$ with $d\ge0$. This is precisely the restriction
that distinguishes $c_2^1(x)$ from $Q(x)$.

Richmond's \emph{$q$-numbers} \cite[p.~385]{Richmond1976} are the
integers counted by $Q$. His partition weights are
$\lambda_j=\Theta(p_j)=\log l_j$, where $\Theta$ is Chebyshev's
function. Unique factorization shows that changing the cutoff from
$<x$ to $\le x$ affects the count by at most one. We choose the
saddle by matching the mean to the cutoff and compare it with
Richmond's choice after the proof.

\begin{proposition}[Hardy--Ramanujan products]\label{prop:hr-count}
Put $U=\log x$ and $\vartheta_j=\log l_j$. Define
\[
 F(s)=-\sum_{j\ge1}\log(1-e^{-s\vartheta_j}),\qquad
 -F'(s)=U,\qquad K=\#\{j\ge1:s\vartheta_j\le1\},
\]
where the middle equality determines $s=s(U)>0$ for $U>0$.
As $x\to\infty$,
\begin{equation}\label{eq:hr-strong}
 Q(x)=\frac{\exp(sU+F(s))}{s\sqrt{2\pi F''(s)}}
       \bigl(1+O(K^{-1/5})\bigr).
\end{equation}
\end{proposition}
\begin{proof}
Since $\vartheta_j\ge j\log 2$, the series and its derivatives
converge locally uniformly for $s>0$. The sum
$-F'(s)=\sum_{j\ge1}\vartheta_j/(e^{s\vartheta_j}-1)$ decreases
strictly from infinity to zero. Thus $s\to0$ and $K\to\infty$.

Take independent mean-one exponential variables $E_j$ and set
$a_j=s\vartheta_j$, $X_j=a_j\lfloor E_j/a_j\rfloor$,
$S=\sum_{j\ge1}X_j$ and $v=sU$. The integers $X_j/a_j$ have
probabilities $(1-e^{-a_j})e^{-a_j b}$ at $b\ge0$. Since
$\sum_j e^{-a_j}<\infty$, only finitely many are nonzero almost
surely. Summing over the differences $b_j$ and using the kernel
in \eqref{eq:exact-tilt} gives
\[
 Q(x)=e^{v+F(s)}\mathbb E w_v(S),\qquad
 \mathbb E S=v,\qquad V=\operatorname{Var}S=s^2F''(s).
\]
Since the prime logarithms increase, so do their averages
$\vartheta_j/j$. Thus $a_j\le j/K$ for
$j\le K$ and $a_j\ge j/(K+1)$ for $j>K$. For $r=1,2,3$,
$\mathbb E X_j^r\le\int_{a_j}^\infty y^r e^{-y}\,dy\ll e^{-a_j/2}$.
Hence the sum of the third absolute centred moments is $O(K)$,
and $V\asymp K$ since
$\operatorname{Var}X_j=a_j^2e^{-a_j}/(1-e^{-a_j})^2\asymp1$
for $j\le K$.

For later use we allow a truncation and a shift in the kernel.
Take $N\ge\tfrac34K\log K$, allowing $N=\infty$, and put
$S_{<N}=\sum_{j<N}X_j$. We claim that, uniformly for
$|z-v|\le 2K^{2/5}$,
\begin{equation*}
 \mathbb E w_z(S_{<N})=
 \frac{1+O(K^{-1/5})}{\sqrt{2\pi V}} .
\end{equation*}
For $j\ge N$ the first two raw moments of $X_j$ are
$O(e^{-9a_j/10})$ by the same integral bound. Their sums are
$O(K e^{-9N/(10(K+1))})=O(K^{1/3})$.

Put $m=\lfloor K^{2/5}\rfloor$, $R=\sum_{m<j<N}X_j$ and
$T=R+\sum_{j\le m}E_j$. Then
$0\le T-S_{<N}\le\delta=\sum_{j\le m}a_j=O(m^2/K)$, whence
\[
 e^{-\delta}w_z(T)\le w_z(S_{<N})\le e^\delta w_{z+\delta}(T).
\]
Write $\mu=\mathbb E R=v-m+O(\delta+K^{1/3})$ and
$\tau^2=\operatorname{Var}R=V+O(m)$. For $t=z,z+\delta$,
integration over the first $m$ exponentials gives
$\mathbb E w_t(T)=\mathbb E g_{m+1}(t-R)$, where
$g_{m+1}(y)=e^{-y}y^m/m!$ for $y\ge0$ and zero otherwise.
By the Berry--Esseen inequality \cite[Theorem~3.6]{CGS2011},
the distribution functions of $R$ and $Z\sim N(\mu,\tau^2)$
differ uniformly by $O(K/\tau^3)=O(K^{-1/2})$. Apply the inequality
first to finite sums and pass to the limit by monotone convergence
of the sums and convergence of their first two moments.
Since $g_{m+1}$ has total variation $2g_{m+1}(m)=O(m^{-1/2})$
by Stirling's formula, integration by parts gives
\[
 \mathbb E w_t(T)
 =\mathbb E g_{m+1}(t-Z)+O((mK)^{-1/2})
 =\frac{\mathbb E\exp(-(t-\mu-Y)^2/(2\tau^2))}
        {\sqrt{2\pi}\,\tau}+O((mK)^{-1/2}),
\]
where $Y$ has density $g_{m+1}$. Its mean and variance are both
$m+1$, so $\mathbb E(t-\mu-Y)^2=O(K^{4/5})$ throughout the
stated range. By $0\le1-e^{-u}\le u$ for $u\ge0$, the exponential
has expectation $1+O(K^{-1/5})$. The two bounds for
$\mathbb E w_z(S_{<N})$ prove the claim since
$\delta+m/K+m^{-1/2}=O(K^{-1/5})$.
Taking $N=\infty$ and $z=v$ proves \eqref{eq:hr-strong}.
\end{proof}

\paragraph{Richmond's normalization.}
In our notation the parameters of
\cite[Theorem~3.1, p.~388]{Richmond1976} are
\[
 U=-F'(\alpha)-2/\alpha,\qquad K_1=F''(\alpha),\qquad K_2=F(\alpha).
\]
The factor $1/\alpha$ in both parts of Richmond's general
Theorem~2.2 \cite[p.~384]{Richmond1976} is absent from the printed
specialization. For a discussion of the general formula see
\cite[pp.~649--650]{BCOR1997}. We show directly from
\eqref{eq:hr-strong} that the corrected specialization is
\[
 Q(e^U)=\frac{\exp(\alpha U+K_2)}{\alpha\sqrt{2\pi K_1}}
 \left(1+O\left(\left(\frac{\log U}{U}\right)^{1/10}\right)\right).
\]

Indeed, $M(t)=-tF'(t)=\sum_{j\ge1}t\vartheta_j/(e^{t\vartheta_j}-1)$
decreases continuously from infinity to zero, since each summand
decreases from one to zero and the series converges locally uniformly.
The first $K$ terms at $s$ are bounded below by a positive constant
and the first-moment estimate above gives $M(s)=sU\asymp K$.
Thus $M(\alpha)=\alpha U+2$ has a unique solution, with
$0<\alpha<s$ and $0<(s-\alpha)U<2$. In particular
$\alpha/s=1+O(K^{-1})$.

Uniformly for $s/2\le t\le s$ we have $t^2F''(t)\asymp K$ by the
variance estimate above. Writing $y_j=t\vartheta_j$ gives
\[
 t^3|F'''(t)|
 =\sum_{j\ge1}\frac{y_j^3 e^{-y_j}(1+e^{-y_j})}{(1-e^{-y_j})^3}
 \ll\sum_{j\ge1}e^{-s\vartheta_j/4}\ll K.
\]
Since $tU+F(t)$ is stationary at $s$, Taylor's theorem gives
\[
 \alpha U+F(\alpha)=sU+F(s)+O(K^{-1}),\qquad
 \frac{F''(\alpha)}{F''(s)}=1+O(K^{-1}).
\]
Hence changing saddles alters the corrected main term by a relative
$O(K^{-1})$. Without the factor $1/\alpha$, the ratio of the
printed main term to $Q(e^U)$ is $\alpha(1+o(1))\to0$.
By \eqref{eq:prime-bound}, $\vartheta_j\asymp j\log j$ as
$j\to\infty$, whence $1/s\asymp K\log K$
and $U\asymp K^2\log K$. Substituting
$K\asymp\sqrt{U/\log U}$ into \eqref{eq:hr-strong} gives the
stated relative error, which is $o(U^{-1/12})$ and thus also
satisfies Richmond's bound $O_\varepsilon(U^{-1/12+\varepsilon})$
for every $\varepsilon>0$.

\subsection{Logical limit laws for the Ramanujan coding}
\label{sec:ramanujan-laws}

For $\alpha=\omega^{d_1}+\cdots+\omega^{d_\ell}<\omega^\omega$,
where $d_1\ge\cdots\ge d_\ell\ge0$, put
\[
 R(\alpha)=\prod_{j=1}^\ell p_j^{d_j+1},\qquad R(0)=1.
\]
Write $\mathbb P_U$ for the uniform law on $\{\alpha<\omega^\omega:
R(\alpha)\le e^U\}$. This set has cardinality $A(U)=Q(e^U)$,
since subtracting one from each positive prime exponent recovers
the unique Cantor word. The
independent variables in the proof of Proposition~\ref{prop:hr-count}
describe successive differences of prime exponents under an exponential
tilt. The Cantor coefficient $n_i$ instead counts occurrences of the
exponent $i+1$. We pass from the count to these multiplicities by
inserting rows of fixed lengths in the corresponding partition.

\begin{proposition}[Cantor coefficients for the Ramanujan coding]
\label{prop:ramanujan-local}
Use $s,K$ from Proposition~\ref{prop:hr-count} and put $T=\log U$.
Then
\[
 \frac1K=\frac{\pi}{2\sqrt3}\sqrt{\frac TU}
 \left(1+\frac{\log T}{2T}+O\!\left(\frac1T\right)\right).
\]
For any fixed nonempty finite $I\subset\mathbb N_0$ put
$\lambda_i=(i+1)/K$. The variables $(\lambda_i n_i)_{i\in I}$
converge jointly to independent mean-one exponentials. Moreover,
\begin{equation}\label{eq:ramanujan-local}
 \sup_{\mathbf m\in\mathbb N_0^I}
 \left|\frac{\mathbb P_U(n_i=m_i,\ i\in I)}
                  {\prod_{i\in I}\lambda_i}
       -\exp\left(-\sum_{i\in I}\lambda_i m_i\right)\right|
 \longrightarrow0 .
\end{equation}
\end{proposition}
\begin{proof}
Put $w=1/s$, $J=\log K$ and $H=\log J$. As in the proof of
\eqref{eq:second-order-K}, the prime number theorem gives
$\vartheta_j=j(\log j+\log\log j-1+o(1))$. Since
$\vartheta_K\le w<\vartheta_{K+1}$, we have $w=K(J+H+O(1))$.

We keep one more term in the conversion from $K$ to $U$ because
it affects the convergence rates below. Write $a_j=s\vartheta_j$,
$y_j=j/K$ and $g(y)=y/(e^y-1)$, with $g(0)=1$. For $j\ge\sqrt K$
the estimate for $\vartheta_j$ gives
\[
 |a_j-y_j|\ll y_j(1+|\log y_j|)/J ,
\]
since $\log j\ge J/2$ and $|\log\log j-H|\le2|\log y_j|/J$.
We have $|g'(y)|\ll e^{-y/2}$ and $a_j\ge j/(K+1)$ for $j>K$.
Thus the sum of $|g(a_j)-g(y_j)|$ over $j\ge\sqrt K$ is
$O(K/J)$, by summing $y_j(1+|\log y_j|)e^{-y_j/4}/J$
up to a constant. The remaining terms cost $O(\sqrt K)$.
Since $g$ decreases, the saddle equation gives
\[
 \frac{sU}{K}=\frac1K\sum_{j\ge1}g(a_j)
 =\int_0^\infty g(y)\,dy+O(J^{-1})
 =\frac{\pi^2}{6}+O(J^{-1}).
\]
Here the integral follows by expanding in exponentials. Hence
\[
 U=\frac{\pi^2}{6}K^2(J+H+O(1)),\qquad T=2J+H+O(1).
\]
Substitution of $J+H=(T+\log T+O(1))/2$ and expansion of the
square root give the stated formula for $1/K$.
Similarly $s^2F''(s)/K\to\int_0^\infty y^2e^{-y}/(1-e^{-y})^2\,dy
=\pi^2/3$ by dominated convergence, using
$a_{\lceil Ky\rceil}\to y$ and the same exponential bound at infinity.

At $V=U+tw$ with $t$ bounded, $K(V)/K(U)$ and $s(V)/s(U)$ tend
uniformly to one. To keep the error term, hold $s=s(U)$ fixed.
Then $A(U+tw)=e^{v+t+F(s)}\mathbb E w_{v+t}(S)$.
The kernel estimate in the proof of Proposition~\ref{prop:hr-count},
with $N=\infty$, gives uniformly for bounded $t$
\begin{equation}\label{eq:ramanujan-transition}
 \frac{A(U+tw)}{A(U)}=e^t\bigl(1+O(K^{-1/5})\bigr).
\end{equation}

We first exclude very long words. Put $L=\lceil K(\log K)^2\rceil$.
If $\ell>L$, then $b_\ell>0$ in the factorization of
Section~\ref{sec:hr-count}. Removing one factor $l_\ell$ is injective
at fixed $\ell$. Since $\sum_\alpha R(\alpha)^{-s}=e^{F(s)}$, we have
$A(v)\le e^{sv+F(s)}$ for every real $v$. The number of long words at
$V$ is therefore at most
\[
 \sum_{j>L}A(V-\vartheta_j)
 \le e^{sV+F(s)}\sum_{j>L}e^{-j/(K+1)}
 \ll A(U)K^{3/2}e^{-L/(K+1)}.
\]
This is $o(A(U)K^{-B})$ for every fixed $B>0$, uniformly for bounded
$t$. The precision here will allow passage to individual lattice points.

Put $r_h=\#\{j:d_j\ge h\}$, so that
$\log R(\alpha)=\sum_{h\ge0}\vartheta_{r_h}$, with $\vartheta_0=0$.
Inserting $m_i$ copies of $\omega^i$ for $i\in I$ increases $r_h$
by $M_h=\sum_{i\in I,\,i\ge h}m_i$. Write $z=\sum_i\lambda_i m_i$.
For bounded $z$ and $\ell\le L$ the increase in logarithmic cost is
\begin{equation}\label{eq:ramanujan-insertion}
 \sum_{h=0}^{\max I}(\vartheta_{r_h+M_h}-\vartheta_{r_h})
 =\sum_h M_h\log K+o(w)=(z+o(1))w .
\end{equation}
Indeed, each difference is at least $\log(M_h!)\ge M_h\log K-O(K)$
by Stirling's formula and the lower bound on $u\log u$ for
$u=M_h/K$, with $0\log0=0$. This lower
bound holds for every length. For $\ell\le L$, the upper bound
is $M_h(\log K+O(\log\log K))$ by \eqref{eq:prime-bound}.

Insertion is a bijection onto the words with $n_i\ge m_i$ for all
$i\in I$ before imposing a cost bound. By
\eqref{eq:ramanujan-insertion}, their count at $U$ lies between
$A(U-(z+\epsilon)w)$, less the exceptional long words, and
$A(U-(z-\epsilon)w)$ for any fixed $\epsilon>0$ and all large $U$.
Taking $m_i=\lceil x_i/\lambda_i\rceil$ for fixed $x_i\ge0$ and
using \eqref{eq:ramanujan-transition} gives joint survival probability
tending to $\exp(-\sum_i x_i)$ as $\epsilon\downarrow0$.

The error in \eqref{eq:hr-strong} is too large to estimate an
individual slice by differencing at one lattice step. We therefore
use boxes as in Theorem~\ref{thm:joint-local}.
Let $k=|I|$ and let $C(V)$ count words at budget
$V$ with all indicated coefficients zero. For fixed $a>0$ take
$m_i=\lceil a/\lambda_i\rceil$ and write $B(V)$ for the count with
$0\le n_i<m_i$ for all $i\in I$, keeping these thresholds fixed.
At $V=U+(ka+\epsilon)w$ we have
\[
 \frac{B(U)}{\prod_i m_i}\le C(U)
 \le\frac{B(V)}{\prod_i m_i}+o(A(U)K^{-k}).
\]
The first inequality deletes the indicated blocks on each slice.
For the second, insert every vector in the box into each word of
the zero slice of length at most $L$. The images are disjoint and
fit at $V$ by \eqref{eq:ramanujan-insertion}. By joint convergence,
$B(U)/A(U)$ and $B(V)/A(V)$ both tend to $(1-e^{-a})^k$, since
$K(V)\sim K(U)$. After division by
$A(U)\prod_i\lambda_i$ and passage to the limit, the lower and upper
bounds are $((1-e^{-a})/a)^k$ and $e^{ka+\epsilon}((1-e^{-a})/a)^k$.
Letting $\epsilon,a\downarrow0$ gives $C(U)\sim A(U)\prod_i\lambda_i$.

For bounded $z$, insertion into the zero slice and deletion from
the slice $n_i=m_i$ bound the size of the latter between
$C(U-(z+\epsilon)w)-o(A(U)K^{-k})$ and $C(U-(z-\epsilon)w)$.
The equivalent for $C$ and \eqref{eq:ramanujan-transition} now give
\eqref{eq:ramanujan-local} uniformly for bounded $z$ by letting
$\epsilon\downarrow0$. For $z>D$,
reduce the prescribed vector coordinatewise until its weighted sum
is in $[D-\max_i\lambda_i,D]$. Deleting the excess is injective
on the original slice, so its normalized probability is at most
$e^{-D}+o(1)$ for fixed $D>0$. Let $D\to\infty$.
\end{proof}

As in the proof of Corollary~\ref{cor:tv}, summing
\eqref{eq:ramanujan-local} on a bounded rescaled box and then
letting the box grow gives total variation distance $o(1)$ from
the product of the geometric laws with masses
$(1-e^{-\lambda_i})e^{-\lambda_i m}$ at $m\ge0$.

\begin{theorem}[Ramanujan zero--one and limit laws]
\label{thm:ramanujan-laws}
For $R$ below $\omega^\omega$ the first-order zero--one law and
the full MSO limit law in the pure language of order have the same
limits $\delta(\varphi)$ and $q_\varphi$ as in
Theorems~\ref{thm:fo-zero-one} and~\ref{thm:mso-uniform}.
The error for each fixed sentence is $O_\varphi(K^{-1})$.
This order is sharp even in first-order logic, since
\[
 \mathbb P_U(\text{there is no greatest element})
 \sim\frac1K\sim\frac{\pi}{2\sqrt3}\sqrt{\frac{\log U}{U}}.
\]
For the literal coding by positive exponents $d\mapsto d$ the
same two kinds of laws hold with the same error bound. In the
limiting cylinder law one fixes $n_0=0$ and uses the previous
law for the remaining coefficients. Under either convention the
MSO limits are computable and range over $\mathbb Q\cap[0,1]$.
\end{theorem}
\begin{proof}
For fixed $i$, deletion and \eqref{eq:ramanujan-local} give
\begin{equation}\label{eq:ramanujan-zero}
 \max_{m\ge0}\mathbb P_U(n_i=m)=\mathbb P_U(n_i=0)\sim(i+1)/K.
\end{equation}
Fixing all other coefficients leaves an empty fibre or an interval
$0\le n_i\le N$, since deletion decreases the code. A singleton
or progression $P_i$ occupies $\mu(P_i)(N+1)+O_{P_i}(1)$ positions
in this interval. Even with arbitrary restrictions on the other
coefficients, the number of nonempty fibres is at most the size
of the zero slice. Applying this estimate one coordinate at a time
and observing that $\xi=0$ implies $n_{r+1}=0$ gives, for the
basic cylinder of Section~\ref{sec:fo-limit-laws} with sign set $J$,
\[
 \mathbb P_U(\mathcal C)=
 \mathbf1_{\{1\in J\}}\prod_{i=0}^r\mu(P_i)+O_{\mathcal C}(K^{-1}).
\]
The first-order game argument of Theorem~\ref{thm:fo-zero-one}
and the finite disjoint decomposition of
Proposition~\ref{prop:cell-definability} now give the asserted laws.
The absence of a greatest element is exactly $n_0=0$.

Reading the prime exponents literally gives the ordinal
$\sum_{j=1}^\ell\omega^{d_j+1}=\omega\cdot\alpha$. Thus $n_0=0$
and $n_{i+1}(\omega\cdot\alpha)=n_i(\alpha)$.
Allowing exponent zero without the shift would give infinitely many
preimages by appending copies of $1$. For the positive-exponent
reading, replace $\mu(P_0)$ by $\mathbf1_{\{0\in P_0\}}$ in the
cylinder formula. If the higher quotient of $\omega\cdot\alpha$
at level $r$ vanishes, then $n_r(\alpha)=0$, even for $r=0$.
The first-order test order is $\omega\cdot\sigma_r$.
Indeed, a winning strategy for Duplicator in the $r$-round game on
$\alpha,\sigma_r$ lifts to $\omega\cdot\alpha,\omega\cdot\sigma_r$.
Play the block indices in the original game and copy the finite
offset within each responding block. This preserves order and equality.
The block starts are first-order definable as the points with no
immediate predecessor. They form a copy of $\alpha$, so the sentence
asserting that the block starts have no greatest element has probability
asymptotic to $1/K$ in this convention as well.

In the MSO formula for the literal reading take $F_0^0$ and average
over the other residues. The effective cylinder
description applies in both cases. Unions of residue classes of
$n_0$ in the shifted convention and of $n_1$ in the positive-exponent
convention realize all rational probabilities in $[0,1]$.
\end{proof}

\paragraph{Counts in short intervals.}
We next give a second proof of \eqref{eq:ramanujan-zero} and
obtain the first relative correction for any fixed set of
coefficient values. The proof uses the tilt and the bounded-shift
estimate, independently of \eqref{eq:ramanujan-local}. The key
observation is that a first difference of $A$ is itself a
nondecreasing counting function.

\begin{lemma}[Counts in short intervals]\label{lem:ramanujan-short}
If $h=h(U)\to\infty$ and $h=o(w)$, then
\begin{equation}\label{eq:ramanujan-short}
 A(U)-A(U-h)=\frac{h}{w}A(U)
 \left(1+O\left(K^{-1/10}+\frac{h}{w}+\frac1h\right)\right).
\end{equation}
The same estimate holds with $A$ replaced by a nondecreasing
count $B$ such that $B(U)>0$,
$B(u)-B(u-\log 2)$ is nondecreasing in $u$, and
\eqref{eq:ramanujan-transition} holds for $B$ uniformly for
$|t|\le2$. The restrictions defining $B$ may depend on $U$ but
are held fixed as the argument varies.
\end{lemma}
\begin{proof}
Put $c=\log 2$ and $D(u)=A(u)-A(u-c)$, taking $A(u)=0$ for $u<0$.
Removing one factor $l_1=2$ from a product with $b_1>0$ gives a
bijection onto all products at budget $u-c$. Thus $D(u)$ counts
products with $b_1=0$ at budget $u$ and is nondecreasing.
Here $b_1=0$ means that the first two prime exponents agree,
whereas $n_0=0$ means that no prime exponent equals one.

Take $\epsilon=K^{-1/10}$ and $M=\lfloor\epsilon w/c\rfloor$.
At $z=U$ and $z=U-h$, averaging over consecutive steps gives
\[
 \frac{A(z)-A(z-Mc)}{M}\le D(z)
 \le\frac{A(z+Mc)-A(z)}{M}.
\]
Put $b=Mc/w\sim\epsilon$. After division by $cA(U)/w$,
applying \eqref{eq:ramanujan-transition} to these two bounds
gives the respective main terms
\[
 e^{(z-U)/w}\frac{1-e^{-b}}{b},\qquad
 e^{(z-U)/w}\frac{e^b-1}{b}.
\]
The error is $O(K^{-1/5}/b)$. Hence
$D(z)=cA(U)w^{-1}(1+O(K^{-1/10}+h/w))$ at both arguments.
With $m=\lfloor h/c\rfloor$, monotonicity and telescoping give
\[
 mD(U-h)\le A(U)-A(U-h)\le(m+1)D(U).
\]
Since $m=h/c+O(1)$ this proves \eqref{eq:ramanujan-short}.
The argument after the first paragraph applies verbatim to $B$.
\end{proof}

For the unrestricted count we also have
$A(U)-A(U-h)\sim hA(U)/w$ for every fixed $h>0$.
Indeed freeing $b_2$ in place of $b_1$ gives the same first-difference
estimate at step $\log 6$. A finite signed telescoping sum at
bounded shifts of $U$ proves the equivalent for every positive
$h\in(\log 2)\mathbb Z+(\log 6)\mathbb Z$. Unique factorization makes
$\log 6/\log 2$ irrational. Squeezing a fixed $h$ between two
elements of this dense group proves the assertion.

\begin{primelemma}[Fixed Cantor coefficients]\label{lem:ramanujan-fixed}
For a fixed nonempty finite set $I\subset\mathbb N_0$ and fixed
integers $m_i\ge0$, let $k=|I|$. Then
\begin{equation}\tag{\ref*{eq:ramanujan-short}a}\label{eq:ramanujan-fixed}
 \mathbb P_U(n_i=m_i,\ i\in I)
 =\frac{\prod_{i\in I}(i+1)}{K^k}
 \left(1+k\frac{\log\log K}{\log K}
                +O_{I,\mathbf m}\!\left(\frac1{\log K}\right)\right).
\end{equation}
\end{primelemma}
\begin{proof}
Put $J=\log K$, $H=\log J$ and $d=\max I$. Recall that
$w=K(J+H+O(1))$ by the proof of Proposition~\ref{prop:ramanujan-local}.
The correction in
\eqref{eq:ramanujan-fixed} comes from the difference between
$w/K$ and the logarithm of a prime at a position of order $KJ$.

\emph{Localizing the coefficients.}
Use $\mathbb P_s^{\rm tilt},\mathbb E_s^{\rm tilt}$ for the law
and expectation in Proposition~\ref{prop:hr-count}.
Set $N=\lceil 3KJ/4\rceil$ and let $\mathcal G$ be the event $e_N\ge d+2$.
On $\mathcal G$ the first $N$ rows have lengths greater than $d+1$.
Thus $\mathcal G$ and the values of $n_0,\ldots,n_d$ on $\mathcal G$ are determined
by $(b_j)_{j\ge N}$, since $e_j=\sum_{\nu\ge j}b_\nu$.

For $N\le j\le\lfloor4KJ/5\rfloor$ one has
$a_j=s\vartheta_j\le9J/10$ eventually. Each of the $n\asymp KJ$
independent events $b_j>0$ in this interval has probability
at least $K^{-9/10}$. The probability of at most $d+1$ successes
is $O_d(n^{d+1}\exp(-(n-d-1)K^{-9/10}))$. Each
success contributes at least one to $e_N$. Thus for every fixed
$D>0$ we have $\mathbb P_s^{\rm tilt}(\mathcal G^c)=O_{d,D}(K^{-D})$.
For any event $E$ the tilt identity gives
\[
 \mathbb P_U(E)=
 \frac{\mathbb E_s^{\rm tilt}[\mathbf1_E w_v(S)]}
      {\mathbb E_s^{\rm tilt}w_v(S)}
 \ll\sqrt K\,\mathbb P_s^{\rm tilt}(E).
\]
Consequently $\mathbb P_U(\mathcal G^c)=O_{d,D}(K^{-D})$ for every $D$.
Also $\mathbb P_U(\ell>C KJ)\ll K^{3/2}e^{-C KJ/(K+1)}$
by summing $e^{-a_j}$ over $j>C KJ$. Given $D$, take $C=D+4$.
Then
\begin{equation}\label{eq:ramanujan-typical}
 \mathbb P_U\bigl(\mathcal G,\ N\le r_d\le\ell\le C KJ\bigr)
                  =1-O_{d,D}(K^{-D}).
\end{equation}

\emph{The transition under fixed restrictions.}
For $I'\subseteq I$ let $E$ be the intersection of $\mathcal G$ with
$n_i=m_i$ for $i\in I'$. Write $B(z)$ for the number of words
satisfying $E$ at log budget $z$, with the same $N$ throughout.
We show that $B$ satisfies the hypotheses of
Lemma~\ref{lem:ramanujan-short} whenever
$B(U)/A(U)\gg K^{-|I'|}$. In particular, we will not have to
difference an asymptotic formula for the probability of $E$.

The difference $B(z)-B(z-\log 2)$ counts the words in $E$
with $b_1=0$, since $E$ depends only on $(b_j)_{j\ge N}$.
Put $Y=\sum_{j\ge N}X_j$, so $S=S_{<N}+Y$.
By independence and the geometric laws,
\[
 \log\mathbb E_s^{\rm tilt} e^{Y/10}
 =\sum_{j\ge N}\log\frac{1-e^{-a_j}}{1-e^{-9a_j/10}}
 \ll\sum_{j\ge N}e^{-9a_j/10}
 \ll K^{1/3}.
\]
It follows that $\mathbb P_s^{\rm tilt}(Y>K^{2/5})
\le e^{-K^{2/5}/20}$ for large $K$.
Condition on $(b_j)_{j\ge N}$. For $|t|\le2$ and $Y\le K^{2/5}$
the kernel estimate in the proof of Proposition~\ref{prop:hr-count}
applies at $z=v+t-Y$. The remaining tail contributes at most
its tilted probability since $0\le w_z\le1$. Hence, uniformly
for $|t|\le2$ and for every fixed $D>0$,
\begin{align*}
 \frac{B(U+tw)}{A(U)}
 &=e^t\frac{\mathbb E_s^{\rm tilt}[\mathbf1_E w_{v+t}(S)]}
                {\mathbb E_s^{\rm tilt}w_v(S)}\\
 &=e^t\left(\mathbb P_s^{\rm tilt}(E)(1+O(K^{-1/5}))
                       +O_D(K^{-D})\right).
\end{align*}
Under the stated lower bound, take $D>|I|+2$ and divide by the
formula at $t=0$. This gives \eqref{eq:ramanujan-transition} for
$B$ with the required relative precision.

\emph{Inserting rows.}
Start with $I'=\varnothing$, so $B(U)/A(U)=1-O_{d,D}(K^{-D})$.
Assume inductively that the formula in \eqref{eq:ramanujan-fixed}
holds for $B(U)/A(U)$ with indices $I'$ and $k=|I'|$.
Choose $i\in I\setminus I'$ and a fixed integer $a\ge1$.
Insert $a$ copies of $\omega^i$ in Cantor order. Insertion and
its inverse preserve $\mathcal G$ because these rows have length $i+1<d+2$.
They also preserve all previously specified coefficients.
Successful inputs at budget $U$ are therefore in bijection with
the outputs in $E$ with $n_i\ge a$ at that budget.

Take $D>|I|+3$ in the length estimate. Apart from
$O_{d,D}(A(U)K^{-D})$ inputs, the log cost increment is
\[
 \sum_{j=0}^i\sum_{b=1}^a\log p_{r_j+b}
       =a(i+1)(J+2H)+O_{i,a,D}(1).
\]
Indeed $N\le r_d\le r_j\le\ell\le CKJ$, so $p_{r_j+b}\asymp KJ^2$.
Let $h_\pm=a(i+1)(J+2H)\pm C'$ for a sufficiently large
constant $C'$. Outside the exceptional set every input in
$(U-h_-,U]$ fails, and every failure lies in $(U-h_+,U]$.
The number of failures equals the count in $E$ with $n_i<a$.
Since $h_\pm\asymp J$, Lemma~\ref{lem:ramanujan-short} applied to
$B$ gives
\begin{align*}
 \mathbb P_U(n_i<a\mid E)
 &=\frac{a(i+1)(J+2H)+O(1)}{w}+O(K^{|I'|-D})\\
 &=\frac{a(i+1)}K\left(1+\frac HJ+O(J^{-1})\right).
\end{align*}
Here $H^2/J^2=O(J^{-1})$. Subtract at $a=m_i+1$ and $a=m_i$,
taking the probability at $a=0$ to be zero. Multiplying by
$B(U)/A(U)$ proves the induction step. Finally drop $\mathcal G$, whose
complement is negligible at the required precision.

In particular the case $I=\{i\}$, $m_i=0$ gives the equivalent
in \eqref{eq:ramanujan-zero}. Deleting all $m$ copies from the
slice $n_i=m$ injects it into the zero slice, proving the
maximum assertion as well.
\end{proof}

\paragraph{Which first-order sentences attain the sharp rate?}
The contribution from a single small coefficient can be read
off from a finite list of test orders. Two simultaneous small
coefficients contribute only at the next order.

\begin{proposition}[First-order convergence criterion]
\label{prop:ramanujan-sharp}
Let $\varphi$ be a first-order sentence in the language of order.
Fix an integer $r\ge\max(1,\operatorname{qr}(\varphi))$ and put
$M=2^r$. For $0\le i\le r$ and $0\le m<M$ let $\sigma_{r,i,m}$ be obtained
from the test order
\[
 \sigma_r=\omega^{r+1}+\sum_{j=0}^{r}\omega^{r-j}\cdot M
\]
by replacing the coefficient of $\omega^i$ by $m$. For
$\tau=1$ (shifted reading) or $\tau=\omega$ (literal reading), put
\[
 f_\tau(\beta)=\mathbf1_{\{(\tau\cdot\beta,<)\models\varphi\}},
 \qquad P_\tau(U)=\mathbb P_U\bigl((\tau\cdot\alpha,<)\models\varphi\bigr).
\]
Define the integer
\[
 L_\tau=\sum_{i=0}^r(i+1)\sum_{m=0}^{M-1}
       \bigl(f_\tau(\sigma_{r,i,m})-f_\tau(\sigma_r)\bigr).
\]
Then
\begin{equation}\label{eq:ramanujan-fo-error}
 P_\tau(U)-f_\tau(\sigma_r)=
 \frac{L_\tau}{K}\left(1+\frac{\log\log K}{\log K}\right)
              +O_r\!\left(\frac1{K\log K}\right).
\end{equation}
The absolute error is asymptotic to a positive multiple of $K^{-1}$
exactly when at least one of these replacements changes the truth
value. Otherwise it is $O_r(K^{-2})$. In particular
$K(P_\tau(U)-f_\tau(\sigma_r))\to L_\tau$, and $L_\tau$ is
computable from $\varphi$ and the choice of reading.
\end{proposition}

\begin{proof}
Write $\alpha=\omega^{r+1}\xi+\omega^r n_r+\cdots+n_0$.
We show that $f_\tau(\alpha)$ is unchanged if we replace $\xi$
by $\mathbf1_{\{\xi>0\}}$ and each $n_i$ by $\min(n_i,M)$.
This includes the case of a zero higher quotient and any number
of small coefficients.

All positive multiples $\omega^j\zeta$ with $\zeta>0$ agree at
quantifier rank $j$. This holds trivially for $j=0$. For the
induction step, answer a first move at $\omega^j\eta+\rho$,
$\rho<\omega^j$, in either of two positive multiples of $\omega^{j+1}$
by the point $\omega^j\mathbf1_{\{\eta>0\}}+\rho$ in the other.
The left intervals agree at rank $j$ by induction and addition of
the common tail $\rho$. The right intervals are still positive
multiples of $\omega^{j+1}$ and hence agree at rank $j$.
Playing separately on the two intervals proves the induction step.

Two finite chains of size at least $2^r-1$ agree at rank $r$.
Indeed, in the first round match a side of length less than
$2^{r-1}-1$ exactly if there is one, and otherwise leave at least
$2^{r-1}-1$ points on each side. Induction applies to the remaining
intervals. Replacing each point by a copy of $\omega^i$ preserves
the strategy by copying offsets in matched blocks. Thus the blocks
$\omega^i n_i$ and $\omega^i\min(n_i,M)$ agree at rank $r$,
including when they are both empty. The leading summands also
agree at rank $r$, either by the positive-multiple argument or
because both are empty. Combining the strategies on the summands
proves the assertion for $\tau=1$. The same copying
of offsets in $\omega$-blocks proves it for $\tau=\omega$.

By Lemma~\ref{lem:ramanujan-fixed} the event $\xi=0$ has
probability $O_r(K^{-2})$, since it forces $n_{r+1}=n_{r+2}=0$.
The probability that at least two of $n_0,\ldots,n_r$ are below
$M$ is also $O_r(K^{-2})$, by summing the two-coordinate estimate
over the finitely many pairs and values. Outside these events
the test order is $\sigma_r$ or one of the $\sigma_{r,i,m}$.
For fixed $i,m$ the latter case has probability
\[
 \mathbb P_U(n_i=m)+O_r(K^{-2})
 =\frac{i+1}{K}\left(1+\frac{\log\log K}{\log K}
                         +O_r\!\left(\frac1{\log K}\right)\right)
\]
by \eqref{eq:ramanujan-fixed}. Multiplying by the corresponding
truth differences and summing proves \eqref{eq:ramanujan-fo-error}.

All nonzero differences in $L_\tau$ have the same sign, since
$f_\tau$ takes only the values zero and one. If every difference
vanishes, the truth value can change only on the two exceptional
events, giving the stated $O_r(K^{-2})$ bound directly.
Finally, all the test orders, including their products on the left
by $\omega$, are below $\omega^{r+3}$. Their truth values are
decidable by the tuple representation in the proof of
Theorem~\ref{thm:fo-zero-one}. Taking the least admissible $r$
gives the claimed computation.
\end{proof}

For example, the greatest-element sentence has $L_1=-1$.
Requiring the greatest element to have an immediate predecessor
gives $L_1=-2$, since the sentence now fails exactly on the two
slices $n_0=0,1$. Under the literal reading the same calculations
apply to the definable order of block starts. The full literal
order itself never has a greatest element.

\paragraph{The hierarchy of first-order convergence rates.}
Retain $r,M,\tau$ and $f_\tau$ from
Proposition~\ref{prop:ramanujan-sharp}. For
$\varepsilon\in\{0,1\}$ and
$\mathbf t=(t_0,\ldots,t_r)\in\{0,\ldots,M\}^{r+1}$ put
\[
 \beta_{\varepsilon,\mathbf t}=
   \omega^{r+1}\cdot\varepsilon+\omega^r t_r+\cdots+t_0,\qquad
 S(\mathbf t)=\{i:t_i<M\},\qquad F(\mathbf t)=\{i:t_i=M\}.
\]
The entry $t_i=M$ represents all values $n_i\ge M$.
Write $b_\tau=f_\tau(\sigma_r)$ and let
\[
 \mathcal D_\varepsilon=
 \{\mathbf t:f_\tau(\beta_{\varepsilon,\mathbf t})\ne b_\tau\}.
\]
Thus $\mathcal D_1$ records the changes of truth with a positive
higher quotient, and $\mathcal D_0$ those with zero quotient.

\begin{theorem}[First-order convergence rates for the Ramanujan coding]
\label{thm:ramanujan-hierarchy}
For either reading put $E_\tau(U)=|P_\tau(U)-b_\tau|$.
Exactly one of the following alternatives holds.
\begin{enumerate}
\item If $\mathcal D_1\ne\varnothing$, put
\[
 q=\min_{\mathbf t\in\mathcal D_1}|S(\mathbf t)|,\qquad
 C=\sum_{\substack{\mathbf t\in\mathcal D_1\\ |S(\mathbf t)|=q}}
                  \prod_{i\in S(\mathbf t)}(i+1).
\]
Then $q\ge1$, $C$ is a positive integer and
\begin{equation}\label{eq:ramanujan-power-rate}
 E_\tau(U)=\frac{C}{K^q}
  \left(1+q\frac{\log\log K}{\log K}
               +O_r\!\left(\frac1{\log K}\right)\right).
\end{equation}
Equivalently, for $U=\log x$ and $T=\log U$,
\[
 E_\tau(U)=C\left(\frac{\pi}{2\sqrt3}\sqrt{\frac TU}\right)^q
  \left(1+\frac{5q}{2}\frac{\log T}{T}
               +O_r\!\left(\frac1T\right)\right).
\]
\item If $\mathcal D_1=\varnothing$ and $\mathcal D_0\ne\varnothing$, put
\[
 d=\max_{\mathbf t\in\mathcal D_0}|F(\mathbf t)|,\qquad
 C_0=\sum_{\substack{\mathbf t\in\mathcal D_0\\ |F(\mathbf t)|=d}}
        \frac{1}{d!\prod_{i\in F(\mathbf t)}(i+1)} .
\]
Then
\begin{equation}\label{eq:ramanujan-finite-rate}
 E_\tau(U)\sim\frac{C_0}{A(U)}
                    \left(\frac{U}{\log U}\right)^d .
\end{equation}
This is $o(K^{-B})$ for every fixed $B>0$. For $d=0$ we have
$E_\tau(U)=C_0/A(U)$ eventually.
\item If both sets are empty, $E_\tau(U)=0$ for every $U\ge0$.
\end{enumerate}
The signed error is $(1-2b_\tau)E_\tau(U)$. The case and all
the displayed exponents and leading constants are computable
from the sentence and the reading.
\end{theorem}
\begin{proof}
For $\alpha=\omega^{r+1}\xi+\omega^r n_r+\cdots+n_0$ take
$\varepsilon=\mathbf1_{\{\xi>0\}}$ and $t_i=\min(n_i,M)$.
The game argument in Proposition~\ref{prop:ramanujan-sharp}
gives $f_\tau(\alpha)=f_\tau(\beta_{\varepsilon,\mathbf t})$.
Since $b_\tau\in\{0,1\}$, the absolute error is exactly the
probability of the disjoint union of the cases
$\mathbf t\in\mathcal D_\varepsilon$. This also gives its sign.
Every test order, after left multiplication by $\tau$, is below
$\omega^{r+3}$. Thus the finite calculation in that proposition
decides membership in both sets.

\emph{Positive higher quotient.}
For each fixed integer $a\ge1$, the event $\xi=0$ forces
$n_{r+1}=\cdots=n_{r+a}=0$. Its probability is
$O_{r,a}(K^{-a})$ by Lemma~\ref{lem:ramanujan-fixed}.
Fix $\mathbf t\in\mathcal D_1$ and put $j=|S(\mathbf t)|$.
The vector with all entries $M$ gives $\sigma_r$, so $j\ge1$.
Prescribing just $n_i=t_i$ for $i\in S(\mathbf t)$ gives the
probability in \eqref{eq:ramanujan-fixed}. Excluding $\xi=0$
and excluding $n_i<M$ at any one of the other indices changes
this probability by at most $O_r(K^{-j-1})$. Indeed, take
$a=j+1$ for the quotient and sum the fixed-slice bound in
$j+1$ coordinates over the remaining indices and small values.
Thus the probability of the specified vector and $\xi>0$ is
\[
 \frac{\prod_{i\in S(\mathbf t)}(i+1)}{K^j}
  \left(1+j\frac{\log\log K}{\log K}
                +O_r\!\left(\frac1{\log K}\right)\right).
\]
Summing the contributions with $j=q$ gives
\eqref{eq:ramanujan-power-rate}, since all larger $j$ together
contribute $O_r(K^{-q-1})$ and the zero quotient is negligible.
For the formula in $x$, the proof of
Proposition~\ref{prop:ramanujan-local} gives
$\log\log K/\log K=2(\log T)/T+O(1/T)$.
The expansion of $K^{-q}$ contributes another
$(q/2)(\log T)/T$ to the relative correction, giving $5q/2$.

\emph{Zero higher quotient.}
Suppose $\mathcal D_1=\varnothing$ and fix
$\mathbf t\in\mathcal D_0$. Write $F=F(\mathbf t)$ and $f=|F|$.
The free variables are $n_i\ge M$ for $i\in F$, and all other
coefficients are fixed. Put $Y=U/\log U$. For an affordable word,
$\vartheta_\ell\le U$ implies $\ell=O(Y)$. Uniformly for
$0\le m\le C'Y$ with any fixed $C'>0$,
\[
 \vartheta_m=m\log U+o(U).
\]
Indeed for $m\le U/(\log U)^2$ both terms are $o(U)$.
Above this threshold $\log m=\log U+O(\log\log U)$ and
$\vartheta_m\sim m\log m$ uniformly. As $\xi=0$, we therefore have
\[
 \log R(\alpha)=\sum_{h=0}^r\vartheta_{r_h}
   =(\log U)\sum_{i=0}^r(i+1)n_i+o_r(U)
\]
uniformly on the required range of lengths.

Translate the free coordinates by $M$. The fixed costs in the
linear sum are $O_r(1)$. For every fixed $0<\delta<1$ the allowed
vectors of translated coordinates lie between the lattice points
of the two simplices
\[
 \sum_{i\in F}(i+1)u_i\le (1\pm\delta)Y,\qquad u_i\ge0 .
\]
The smaller simplex also has length $O_r(Y)$, so the estimate
of the log cost applies in both directions. For $f>0$ comparison
with unit cubes and then $\delta\downarrow0$ give the count
\[
 \frac{Y^f}{f!\prod_{i\in F}(i+1)}(1+o(1)).
\]
For $f=0$ there is exactly one word once its fixed cost is
affordable. Summing over the vectors of maximal dimension and
dividing by $A(U)$ proves \eqref{eq:ramanujan-finite-rate}.
The bound for $\xi=0$ already gives decay faster than every
inverse power of $K$. If neither set contains a vector there
is no change of truth at any budget.
\end{proof}

\begin{corollary}[Attainment of the rates]\label{cor:ramanujan-attainment}
Under either reading every integer $q\ge1$ occurs in
\eqref{eq:ramanujan-power-rate}, with least possible leading
constant $q!$. Every integer $d\ge0$ occurs in
\eqref{eq:ramanujan-finite-rate}.
\end{corollary}
\begin{proof}
In the shifted reading take the first-order sentence asserting
that the suborder of multiples of $\omega^{q-1}$, including the
least point when present, has no greatest element. The predicates $E_i$ in the proof of
Proposition~\ref{prop:cell-definability} define these suborders
using only first-order quantifiers.
If $\alpha=\omega^{q-1}\gamma+\rho$ with $\rho<\omega^{q-1}$,
the suborder has type $\gamma+\mathbf1_{\{\rho>0\}}$.
It has no greatest element precisely when $n_0=\cdots=n_{q-1}=0$,
including the empty order. By \eqref{eq:ramanujan-fixed} the
probability is asymptotic to $q!/K^q$. No smaller positive
coefficient is possible since every product of $q$ distinct
positive integers is at least $q!$. In particular $q=2$ realizes
the order $K^{-2}$ in Proposition~\ref{prop:ramanujan-sharp}
with constant two.

For $d\ge1$ the assertion that there is no nonzero multiple of
$\omega^d$ in the order says exactly $\alpha\le\omega^d$.
Below $\omega^d$ there are $d$ free coefficients, and the same
simplex calculation gives probability asymptotic to
$(U/\log U)^d/((d!)^2 A(U))$. Including $\omega^d$ adds just one
word eventually. For $d=0$ the empty order alone has probability
$1/A(U)$. Finally, relativizing each sentence to the definable
suborder of block starts in $\omega\cdot\alpha$ realizes the same
probabilities in the literal reading.
\end{proof}

\paragraph{Return to the recursive code.}
For $k>1$ the increasing order of the costs used
in \eqref{eq:primorial-exact} already fails at
$2<\omega$, since $G(2)=6>4=G(\omega)$. The finite matrix in
\eqref{eq:finite-tower-coefficient} retains the ordinal order
regardless of the costs. For $k=2$ we can recover a scalar product
by grouping digits on either side of a row boundary.

\section{A scalar product at \texorpdfstring{$\omega^{\omega^2}$}{omega to the omega squared}}
\label{sc2:section}

Among the height-two endpoints $\omega^{\omega^k}$ with positive
integral $k$, the first case in which digit costs fail to increase
with the exponent is $k=2$. Here one scalar factor per row suffices.
The factors use two descriptions of the prime positions.
For a block of equal digits we can sum the successive
prime logarithms exactly. For most other digits we can use just one
prime logarithm, chosen by the lengths of two preceding blocks.
Keeping those two lengths in the same factor is important.

Write $g_i=\log p_i$, $\vartheta_m=\log l_m$ and
$\Phi(t)=\sum_{m\ge0}e^{-t\vartheta_m}$. The cost of the digit
$\omega^{\omega a+b}$ is
\[
 q_{a,b}=G(\omega a+b)=l_a l_{a+b}\qquad(a,b\ge0).
\]
Indeed the first $a$ primes occur with exponent two and the next
$b$ primes with exponent one. For $s>0$ put
\[
 u_j=s l_j^2\quad(j\ge0),\qquad
 t_{jb}=s q_{j-1,b}\quad(j\ge1,\ b\ge2).
\]
For $t>0$ and $L\in\mathbb N_0$ set
\[
 F_t(L)=\sum_{d\ge0}\exp\{-t(\vartheta_{L+d}-\vartheta_L)\}.
\]
In particular $F_t(0)=\Phi(t)$. Define $Z_0(s)=\Phi(2s)\Phi(s)$ and,
for $j\ge1$,
\begin{equation}\label{sc2:factor}
\begin{split}
 Z_j(s)={}&\sum_{L\ge0} F_{t_{j2}}(L)
       \left(\sum_{m=0}^L
        e^{-u_j(p_{j+1}\vartheta_m+\vartheta_{L-m})}\right)
       \prod_{b\ge3}\frac{1}{1-e^{-t_{jb}g_{L+1}}},\\
 Z(s)={}&\prod_{j\ge0}Z_j(s).
\end{split}
\end{equation}

\begin{theorem}[A row product for the parameter two]\label{sc2:theorem}
Let $U=\log n$ and
$K_U=\tfrac14(\log U/\log_2 U)^2$. Then as $n\to\infty$,
\begin{equation}\label{sc2:main}
 \boxed{\displaystyle
 c_2^2(n)\sim\frac{1}{\sqrt{2\pi K_U}}\,
          \min_{s>0}\left(e^{sU}\prod_{j\ge0}Z_j(s)\right).}
\end{equation}
All the sums and products in \eqref{sc2:factor} converge for $s>0$.
For every $U>0$ the minimum exists and is unique. Its location
satisfies $sU\sim K_U$ as $n\to\infty$.
\end{theorem}

\subsection{The choice of groups and the probability law}
\label{sc2:law}

The words are in decreasing lexicographic order of $(a,b)$.
For $j\ge1$ group the two digits $(j,1),(j,0)$ with the following
part of row $j-1$, consisting of all $(j-1,b)$ with $b\ge2$ in
decreasing order. Group zero consists of $(0,1),(0,0)$.
These sets partition the alphabet into intervals, larger $j$ first.
Within group $j$ denote the multiplicities of its first two digits
by $m,n$ and write $L=m+n$. For $j\ge1$ let $d$ be the
multiplicity at $b=2$ and $N_b$ those at $b\ge3$ in the following
part of row $j-1$. These letters are internal to the group.
Group subscripts on random variables are suppressed locally.

Let $W$ be the true log-weight. Define a smaller weight $W'$ by
summing group contributions, which after multiplication by $s$ are
\begin{equation}\label{sc2:cost}
 S'_j=u_j(p_{j+1}\vartheta_m+\vartheta_n)
       +t_{j2}(\vartheta_{L+d}-\vartheta_L)
       +\sum_{b\ge3}t_{jb}g_{L+1} N_b ,
\end{equation}
omitting the last two terms in group zero. Thus $sW'=\sum_j S'_j$.
The two initial blocks each start afresh. All digits $b\ge3$ in
the following part are assigned position $L+1$, and the $d$ copies
at $b=2$ use successive positions starting at $L+1$.
Every assigned weight is at most the true one. The weight $W'$
is independent of $s$.

Summing $e^{-sW'}$ over words gives precisely $Z(s)$.
Indeed $W'$ is at least $\log 2$ times the sum of the digit costs.
The unrestricted geometric product at those smaller weights is
finite since $q_{a,b}\ge2^{2a+b}$. This proves convergence, also
after any fixed number of differentiations locally on $s>0$ by
comparison at $s/2$. Under the probability law
$\mathbb P_s(w)=e^{-sW'(w)}/Z(s)$, the groups are independent.
Conditionally on $m,n$ in group $j\ge1$, the variables $d,N_b$
are independent. The law of $d$ is proportional to the summands
in $F_{t_{j2}}(L)$ and
\[
 \mathbb P_s(N_b\ge v\mid m,n)=e^{-v t_{jb}g_{L+1}}
       \qquad(v\in\mathbb N_0,\ b\ge3).
\]

We give the estimates needed both for the saddle and for restoring
the true prime positions. Write
\[
 B_j=1+\log^+(1/u_j),\qquad D_j=(u_j B_j)^{-1},
 \qquad X_j=\text{total length of group }j.
\]
Here $\log^+x=\max(0,\log x)$. In a single group abbreviate
$B=B_j$, $D=D_j$, $u=u_j$, $t_b=t_{jb}$, $p=p_{j+1}$.
For $j\ge1$,
\begin{equation}\label{sc2:ratios}
 1\le t_2/u=p_{j+1}/p_j\ll1,\qquad
 t_{b+1}/t_b=p_{j+b}\ge p\quad(b\ge2).
\end{equation}
Set $D(v)=1/(v(1+\log^+(1/v)))$. For $z\ge1$,
\begin{equation}\label{sc2:Dratio}
 D(zv)/D(v)\le(1+\log z)/z\ll z^{-19/20}.
\end{equation}

\begin{lemma}[Length and inverse length]\label{sc2:length}
Uniformly in $j,s$, for every fixed $r\ge1$,
\begin{align}
 \mathbb E_s\left(\frac{D}{L+1}\right)^{9/10}&\ll1,
 &\left\|\frac{B}{g_{L+1}}\right\|_r&\ll_r1,
                                                   \label{sc2:inverse}\\
 \|m\|_r&\ll_r Dp^{-19/20},
 & \|X_j\|_r&\ll_r D,                              \label{sc2:length-bound}\\
 \left\|\sum_{c\ge b}N_c\right\|_r
   &\ll_r D p^{-(b-2)}
        &&(j\ge1,\ b\ge3).                        \label{sc2:high-bound}
\end{align}
The first two terms in \eqref{sc2:cost}, including the cost of the
$d$ copies when present, have bounded $r$th moments.
\end{lemma}

\begin{proof}
For the probability on $a\ge0$ proportional to $e^{-v\vartheta_a}$,
one has
\begin{equation}\label{sc2:one}
 \Phi(v)\asymp 1+D(v),\qquad
 \|a\|_r\ll_r D(v),\qquad \|v\vartheta_a\|_r\ll_r1 .
\end{equation}
For $v$ small and $a\ge D(v)$ use
$\vartheta_a\asymp a\log(2+a)$ and
$\log(2+D(v))\asymp1+\log(1/v)$ for a geometric majorant
$e^{-c a/D(v)}$. For $a\le D(v)$ the summands are bounded
below by a positive constant. For $v\ge1$ use
$\vartheta_a\ge a\log 2$. The cost moment follows by comparison
with $\Phi(v/2)$. The same cost moment holds with
$\vartheta_{L+a}-\vartheta_L$ in place of $\vartheta_a$ and
normalizer $F_v(L)$, since pairing successive terms gives
$F_{v/2}(L)\le2F_v(L)$ by increasing increments.

Start $m,n$ independently with the laws in \eqref{sc2:one}
at $up,u$. The actual marginal is obtained by reweighting by
the decreasing function
\[
 Q(L)=F_{t_2}(L)\prod_{b\ge3}(1-e^{-t_b g_{L+1}})^{-1}
\]
for $j\ge1$, and $Q=1$ for $j=0$.
Averaging over the other variable gives a decreasing multiplier,
so each marginal is stochastically no larger than before.
The law of $d$ given $L$ is likewise dominated by the law at
$t_2$ with start zero since the ratio of the weights decreases in
$d$. This proves the claimed cost moments and the length bounds
for $m,n,d$ by \eqref{sc2:Dratio}.

We verify that the multiplier does not concentrate too much mass
at very small $L$. Only $B\to\infty$ needs attention. Let
$L_* =\lceil C D\rceil$ with $C$ large enough that the initial
product law gives $L\le L_*$ probability at least $1/2$.
The density relative to that law is at most $2Q(L)/Q(L_*)$.
For $j\ge1$, $F_{t_2}(L_*)\gg D$ by summing $0\le d\le D$
and $F_{t_2}(0)\ll D$. Put $M=\#\{b\ge3:t_b\le1\}$ (zero
for $j=0$). By \eqref{sc2:ratios} and the prime number theorem,
$t_b\ge u l_{b-2}$ and
\[
 M\le(1+o(1))B/\log B
\]
uniformly as $B\to\infty$. The factors with $t_b>1$ have bounded
product since the parameters $t_b$ grow at least geometrically.
By concavity of $1-e^{-x}$ on the positive half-line,
\begin{equation}\label{sc2:tilt}
 Q(L)/Q(L_*)\ll
       \max(1,g_{L_*+1}/g_{L+1})^M .
\end{equation}

Take $\delta=1/100$. If $g_{L+1}\ge\delta B$, the last bound is
$O(1)\max(1,D/(L+1))^{o(1)}$. In fact, for $i\ge r\ge1$,
$p_i\asymp i\log(2+i)$ gives
$g_i-g_r\ll1+\log(i/r)$. Divide the difference by $g_{L+1}$
and use $M/B=o(1)$. Under the initial law each value of $n$ has
probability $O(1/D)$, so the moment of $D/(L+1)$ of any fixed
positive order below one is bounded by summing first over $n<D$ and
then over $n\ge D$. This handles the indicated range.

If $g_{L+1}<\delta B$, then $L+1\le e^{\delta B}$. For
$p\le e^{\delta B}$, the initial probability of this event is
at most
\[
 \frac{O(e^{2\delta B})}{\Phi(u)\Phi(up)}
       \le \exp\{-(2-3\delta+o(1))B\}.
\]
The multiplier in \eqref{sc2:tilt} is at most
$\exp\{(1+o(1))B\}$, using $g_{L_*+1}=O(B)$.
Even multiplication by $D^{9/10}$ leaves a vanishing bound.
If $p>e^{\delta B}$, then $M=O_\delta(1)$ by
\eqref{sc2:ratios}. Now the multiplier is at most polynomial
in $B$, and the probability from the $n$ coordinate alone is
at most $\exp\{-(1-\delta+o(1))B\}$. This proves the first
bound in \eqref{sc2:inverse}. The second follows from
$B/g_{L+1}\ll1+\log^+(D/(L+1))$.

Finally $h_b=t_b g_{L+1}$ satisfies, conditionally on $m,n$,
\begin{equation}\label{sc2:geom}
 \|h_bN_b\|_r\ll_r e^{-c_r t_b}
\end{equation}
for some $c_r>0$, by the geometric law and $g_{L+1}\ge\log 2$.
Thus $\|N_b\|_r\ll_r1/(t_b B)$ by \eqref{sc2:inverse}.
Sum over $b$ using \eqref{sc2:ratios} to finish the proof.
\end{proof}

\subsection{The saddle for the product}\label{sc2:saddle-section}

Let $s\downarrow0$, $y=\log(1/s)$, $J=\max\{j:u_j\le1\}$,
and set $K=\tfrac14(y/\log y)^2$. The prime number theorem gives
$J\sim y/(2\log y)$, so $K\sim J^2$. The coefficient $1/4$ is
$\kappa_2$ in Lemma~\ref{lem:fixed-start-finite-rank}.
Use the kernel $w_v(x)=e^{x-v}\mathbf1_{\{x\le v\}}$ and write
$S'=sW'$.

\begin{lemma}[Concentration and the saddle shell]\label{sc2:shell}
We have $\mathbb E_s S'\sim K$. For every fixed $A>0$,
uniformly for $|v-\mathbb E_s S'|\le A$,
\begin{equation}\label{sc2:short}
 \mathbb E_s w_v(S')\sim(2\pi K)^{-1/2}.
\end{equation}
For any set $I$ of at most two group indices, including the empty
set, the probability that $\sum_{j\notin I} S'_j$ lies in an
arbitrary interval of length one is $O(K^{-1/2})$, uniformly in $I$.
\end{lemma}

\begin{proof}
Call the variables with $j\ge1$, $b\ge3$ and $t_{jb}\le y^{-7}$
cheap. Their number $K'$ is asymptotic to $K$. Indeed the number
of all digits of cost at most $1/(s y^7)$ is asymptotic to $K$
by Lemma~\ref{lem:fixed-start-finite-rank}, since
$\log(1/(s y^7))\sim y$. Excluding $b=0,1,2$ deletes only
$O(J+1)$ digits by $q_{a,b}\ge l_a^2$.
There are $O(y)$ cheap variables per group by the geometric ratios.

First sample the two initial lengths in each group and then,
conditionally on these lengths, all multiplicities outside the
cheap set. Let $V$ be the sum of their costs, including the initial
blocks, in the units of \eqref{sc2:cost}. Now draw independent
mean-one exponentials $E_{jb}$ independently of everything already
sampled. By the conditional product law we may realize the cheap
multiplicities as $N_b=\lfloor E_{jb}/h_b\rfloor$ with
$h_b=t_{jb}g_{L+1}$. The sum $G_*$ below is therefore independent
of $V$, although the rounding steps $h_b$ depend on the initial
lengths. We have
\begin{equation}\label{sc2:coupling}
 0\le G_*+V-S'\le\sum_{\rm cheap} h_b,
 \qquad G_*=\sum_{\rm cheap} E_{jb}.
\end{equation}
The right side has expectation $O(K' y^{-6})=o(K^{-1/2})$.
Indeed $g_{L+1}\ll\log(2+L)$, and
$\mathbb E_s L\ll D_j\le1/s$ by Lemma~\ref{sc2:length}.

Each group $j\le J$ contributes $O(1+\log y)$ in $L^2$ norm
to $V$. This follows from the cost estimates of
Lemma~\ref{sc2:length} and \eqref{sc2:geom}, since there are
$O(1+\log y)$ indices with $y^{-7}<t_{jb}\le1$ and the remaining
parameters above one grow at least geometrically. For $j>J$ the
whole group has norm $O(e^{-c u_j})$ for some absolute $c>0$.
For the initial terms this follows from \eqref{sc2:one}, using
stochastic domination and restricting to positive lengths in
the exponential sum. For the $d$ term use
$F_{t/2}(L)-1\le(2^{t/2}-1)^{-1}$ and $F_t(L)\ge1$.
For the others use \eqref{sc2:geom}.
The norms for $j>J$ thus sum to $O(1)$.
Independence of the groups gives
\[
 \mathbb E_s V=O(J\log y)=o(K),\qquad
 \operatorname{Var}_s V=O(J(\log y)^2)=o(K).
\]
In particular $\mathbb E_s S'=K'+\mathbb E_s V+o(1)\sim K$.

The variable $G_*$ is independent of $V$ and has gamma density
$f_{K'}(x)=x^{K'-1}e^{-x}/(K'-1)!$ on $x>0$, extended by zero
elsewhere. For an independent mean-one exponential $E$, integration
gives
\[
 \mathbb E_s w_v(G_*+V)=\mathbb E_s f_{K'}(v-V-E).
\]
The argument differs from $K'$ by $o(\sqrt{K'})$ in probability.
Stirling's formula gives $\sup f_{K'}\ll 1/\sqrt{K'}$ and
$f_{K'}(K'+o(\sqrt{K'}))\sim(2\pi K')^{-1/2}$.
This proves \eqref{sc2:short} for $G_*+V$.
For any fixed $\epsilon>0$ the exceptional probability that the
right side of \eqref{sc2:coupling} exceeds $\epsilon$ is
$o(K^{-1/2})$. Elsewhere
\[
 e^{-\epsilon} w_v(G_*+V)\le w_v(S')
             \le e^\epsilon w_{v+\epsilon}(G_*+V).
\]
Letting $\epsilon\downarrow0$ proves \eqref{sc2:short}.
Removing two groups deletes $O(y)=o(K)$ cheap terms at most.
The same coupling with tolerance one and the supremum bound
on the remaining gamma density give the last assertion.
\end{proof}

The function $sU+\log Z(s)$ tends to infinity at either end of
$(0,\infty)$ for $U>0$. Its second derivative equals
$\operatorname{Var}_s(W')>0$. The unique minimizer thus satisfies
$sU=\mathbb E_s S'$. It tends to zero as $U\to\infty$ since
$\mathbb E_s W'$ decreases with $s$ and is finite for fixed $s>0$.
At this minimizer $sU\sim K$, whence $\log U=y+O(\log y)$ and
$K\sim K_U$.

\subsection{Restoring the actual prime positions}
\label{sc2:restore}

We must control the discrepancy even when the weight is restricted
to an interval of bounded length. A bound for its expectation alone
would not justify this step.

\begin{lemma}[Errors depending on at most two groups]\label{sc2:errors}
For $s\downarrow0$ there is a countable family of nonnegative
variables $R_i$, each depending on at most two groups, such that
\begin{equation}\label{sc2:pair}
 0\le s(W-W')\le R:=\sum_i R_i,
 \qquad \sum_i\|R_i\|_{6/5}=o(1).
\end{equation}
\end{lemma}

\begin{proof}
Write $\alpha=3/5$, $\nu=6/5$. Two elementary inequalities for the
prime weights will be useful. For any nonnegative integers $a,r,z$,
\begin{equation}\label{sc2:blockshift}
 \sum_{i=1}^{z}(g_{a+r+i}-g_{a+i})\ll r^\alpha z^{1-\alpha}.
\end{equation}
The sum is symmetric in $r,z$ by subtraction of four primorial
logarithms. With $0<r\le z$, sum over $r$ terms, bounding the
$i$th by $C(1+\log(1+z/i))$ using $p_i\asymp i\log(2+i)$.
This gives $O(r(1+\log(z/r)))$. Interchanging $r,z$ covers the
other case, and the sum vanishes if either is zero.

For $i\ge1$, $r\ge0$, we also use
\begin{equation}\label{sc2:single}
 \frac{g_{i+r}-g_i}{g_i}
 \ll g_i^{-4}+\frac{1}{g_i}\left(\frac{r}{i}\right)^\alpha .
\end{equation}
For $r\ge i$ the same coarse prime bounds suffice. For $r<i$,
$p_{i+r}\ll p_i$, so the quantitative prime number theorem in
the proof of Lemma~\ref{lem:prime-displacement} gives
\[
 \frac{p_{i+r}-p_i}{\log p_{i+r}}
 \le r+O(p_i e^{-c\sqrt{\log p_i}}).
\]
Divide by $p_i/\log p_{i+r}\asymp i$ and use
$\log(1+x)\le x$ to obtain \eqref{sc2:single}, enlarging constants
for bounded $i$.

Let $P=\sum_{i>j} X_i$ be the length preceding group $j$,
$H_b=\sum_{c\ge b}N_c$ for $b\ge3$ in that group.
For all occurrences of $P^\alpha$ use the majorant
$\sum_{i>j}X_i^\alpha$. Then each resulting term depends on
at most two groups. We use repeatedly
\begin{equation}\label{sc2:prior}
 \sum_{i>j}(D_i/D_j)^\alpha
  \ll\sum_{i>j}(p_{j+1}\cdots p_i)^{-19\alpha/10}
  \ll p^{-57/50}
\end{equation}
by \eqref{sc2:Dratio}. The following bounds concern the
\emph{sum} of the norms of the separate terms in the majorants.

For the first two blocks and the final $d$ copies,
\eqref{sc2:blockshift} bounds their combined error by a constant
times
\[
 up P^\alpha m^{1-\alpha}
 +u(P^\alpha+m^\alpha)n^{1-\alpha}
 +t_2(P^\alpha+H_3^\alpha)d^{1-\alpha}.
\]
The last summand is absent in group zero. By H\"older's inequality,
Lemma~\ref{sc2:length} and \eqref{sc2:prior}, the corresponding
sum of norms for group $j$ is
\begin{equation}\label{sc2:low-error}
 \ll\frac1B
   \left(p^{1-57/50-(19/20)(1-\alpha)}
              +p^{-57/50}+p^{-19\alpha/20}+p^{-\alpha}\right)
 \ll\frac{p^{-1/2}}{B}.
\end{equation}

For $b\ge3$ the largest position in the block is at most
$L+1+P+H_b$. With $g=g_{L+1}$, the error is bounded by
\eqref{sc2:single} by a constant times
\[
 (t_b g N_b)\left[g^{-4}
   +\frac1g\left(\frac{D}{L+1}\right)^\alpha
       \left(\sum_{i>j}(X_i/D)^\alpha+(H_b/D)^\alpha\right)\right].
\]
Here $\|(D/(L+1))^\alpha\|_{3/2}\ll1$ by
$3\alpha/2=9/10$. The other factors have bounds in every fixed
moment norm by \eqref{sc2:inverse}--\eqref{sc2:geom}.
For instance, H\"older exponents $3/2,18,18,18$ have reciprocal
sum $1/\nu$ for the four factors involving $H_b$.
It follows from \eqref{sc2:prior} and \eqref{sc2:high-bound}
that the sum of norms for this block is
\[
 \ll e^{-c t_b}
      \left[B^{-4}+B^{-1}
                  \left(p^{-57/50}+p^{-\alpha(b-2)}\right)\right]
\]
for a fixed $c>0$. Thus the bound over $b\ge3$ in row $j-1$ is
\begin{equation}\label{sc2:upper-error}
 \ll M'_j B^{-4}+M'_j B^{-1}p^{-57/50}
                   +e^{-c t_3} B^{-1}p^{-\alpha},
 \qquad M'_j=\sum_{b\ge3} e^{-c t_b}.
\end{equation}
In particular $M'_j\ll 1+B/\log(2+B)$ by the estimate of $M$
in the proof of Lemma~\ref{sc2:length}. When $up\ge1$ this
improves to $M'_j\ll e^{-c' up}$ by \eqref{sc2:ratios}.

For $0\le j<J$ one has
$B_j\ge1+2\sum_{j<i\le J}\log p_i\gg(J-j)\log J$
by using the last half of these indices.
Consequently $\sum_{j<J}p_{j+1}^{-1/2}/B_j=o(1)$:
split at $J/2$ and use $p_i\ge i+1$.
Also $\sum_{j<J}B_j^{-3}=o(1)$.
The terms $(M'_j/B_j)p_{j+1}^{-57/50}$ sum to $o(1)$ by
dominated convergence, since $M'_j/B_j\to0$ for fixed $j$
and $\sum_j p_{j+1}^{-57/50}<\infty$.
This covers \eqref{sc2:low-error} and \eqref{sc2:upper-error}
up to $j<J$. At $j=J,J+1$, $p\to\infty$ and either
$B\ge\tfrac12\log p$ or $up\ge\sqrt p$, so both bounds
tend to zero there too.

For completeness, at $j\ge J+2$ one needs decay in $u$ in
\eqref{sc2:low-error}. Here $u_j>p_{J+2}^2$ and $u_{j+1}\ge4u_j$.
For every fixed $r\ge1$ the proof of Lemma~\ref{sc2:length}
gives $\|X_j\|_r\ll_r e^{-c_r u_j}$ and
$\|m\|_r\ll_r e^{-c_r u_j p}$ by restricting to positive
lengths, with \eqref{sc2:geom} for the higher blocks.
In \eqref{sc2:low-error} retain this last exponential estimate for
$m^{1-\alpha}$ in the first term, and the corresponding ones for
$n^{1-\alpha},d^{1-\alpha}$ in the others. Then the sum of norms
per group is $O(e^{-c''u_j})$ for some $c''>0$ after absorbing
polynomial factors in $up$ or $u$. This and the exponential
bound in \eqref{sc2:upper-error} give a vanishing tail.
Taking the indicated individual majorants for $R_i$ proves
\eqref{sc2:pair}.
\end{proof}

\begin{proof}[Proof of Theorem~\ref{sc2:theorem}]
Use the minimizer $s$ found above and put $v=sU=\mathbb E_s S'$.
The exact expression under our product law is
\[
 \frac{c_2^2(n)}{e^v Z(s)}
   =\mathbb E_s\big[e^{S'-v}\mathbf1_{\{sW\le v\}}\big].
\]
The exponential involves the auxiliary weight throughout. Since
$S'\le sW$, the right side is at most $\mathbb E_s w_v(S')$.

For a fixed $\epsilon>0$ the lower bound is
\[
 e^{-\epsilon}\left(\mathbb E_s w_{v-\epsilon}(S')
 -\epsilon^{-1}\sum_i\mathbb E_s[R_i w_{v-\epsilon}(S')]\right).
\]
Indeed $S'\le v-\epsilon$ and $R\le\epsilon$ imply $sW\le v$.
Condition on the at most two groups of $R_i$. The remaining sum
is independent of them and has the concentration bound in
Lemma~\ref{sc2:shell}. Partitioning the half-line below
$v-\epsilon$ into unit intervals from right to left shows that
the conditional expectation of $w_{v-\epsilon}(S')$ is bounded by
$O(K^{-1/2})\sum_{a\ge0}e^{-a}$. Thus by \eqref{sc2:pair},
\[
 \sum_i\mathbb E_s[R_i w_{v-\epsilon}(S')]
 \ll K^{-1/2}\sum_i\|R_i\|_{6/5}=o(K^{-1/2}).
\]
For fixed $\epsilon>0$ apply \eqref{sc2:short} at $v$ and
$v-\epsilon$, then let $\epsilon\downarrow0$. This gives
\eqref{sc2:main} since
$K\sim K_U$ at the minimizer.
\end{proof}

\subsection{Evaluation by elementary factors and the gamma function}
\label{sim:section}

The row product can itself be evaluated to relative error $o(1)$.
Only a bounded number of rows will require sums over lengths, each
in a single variable. We also give an explicit evaluation point in
place of the minimum. Keep $K_U$ from Theorem~\ref{sc2:theorem} and put
\[
 s_0=K_U/U,\qquad B=\log(1/s_0),\qquad X=B/\log B .
\]
Thus $K_U\sim X^2/4$. For sufficiently large $n$ fix the following
index sets at $s_0$ and keep them unchanged as $s$ varies.
\begin{align*}
 I&=\{j\ge1:u_j(s_0)\le B^{-6}\},&
 E&=\{j\ge1:B^{-6}<u_j(s_0)\le B\},\\
 {\cal B}_j&=\{b\ge3:t_{jb}(s_0)\le B\} &&(j\in I\cup E).
\end{align*}
In the following definitions of $A_j(s)$, $M_j(s)$, $\rho_j(s)$
and $T_j(s)$ take $s_0/2\le s\le2s_0$. For $j\in I\cup E$ write
$u=u_j(s)$, $p=p_{j+1}$, $r=p/p_j$ and $t_b=t_{jb}(s)$,
so $t_2=ru$. Put
\[
 A=A_j(s)=
 \begin{cases}
  \log(1/u),&j\in I,\\
  \log(e+1/u),&j\in E,
 \end{cases}
 \quad
 \Psi_j(v)=\prod_{b\in{\cal B}_j}(1-e^{-t_b v})^{-1}.
\]
Define
\[
 f(z)=\frac{z}{e^z-1},\qquad
 M_j(s)=\sum_{b\in{\cal B}_j} f(t_b A),\qquad
 \rho=\rho_j(s)=M_j(s)/A .
\]
For $D=\lceil B^{10}\rceil$ define
\begin{align}
 T_j(s)&=\frac{\Psi_j(A)\,\Gamma(1-\rho)}
 {p r u^3 A(A-\log p)(A-\log r)}
 \frac{1-p^{\rho-1}}{1-1/p} &&(j\in I),
 \label{sim:bulk}\\
 T_j(s)&=\Psi_j(A)
 \left(\sum_{m=0}^D l_m^{-pu}\right)
 \left(\sum_{m=0}^D(m+1)l_m^{-u}\right) &&(j\in E).
 \label{sim:edge}
\end{align}

\begin{theorem}[Finite scalar equivalent for the parameter two]
\label{sim:theorem}
With the index sets fixed at $s_0$ as above, put
\[
 s_*=\frac{2+3|I|+\sum_{j\in I} M_j(s_0)}{U}.
\]
Then $s_*/s_0\to1$ and
\begin{equation}\label{sim:main}
 \boxed{\displaystyle
 c_2^2(n)\sim
 \frac{\exp\{s_*U+(3\gamma_{\rm E}-1)/2\}}
      {2s_*^2 B^2\sqrt{2\pi K_U}}\,
       \prod_{j\in I\cup E}T_j(s_*).}
\end{equation}
All factors here are scalar. In particular \eqref{sim:main} involves
neither coefficient extraction nor a minimization.
\end{theorem}

\begin{proof}
Throughout, estimates are uniform on $s_0/2\le s\le2s_0$.
Rows with $u_j(s_0)>B$ contribute $1+O(e^{-cB})$ in total by
the geometric majorant for \eqref{sc2:factor}, since $u_j$
at least quadruples. In the retained rows replacing the product
at $g_{L+1}$ by $\Psi_j(g_{L+1})$ has relative error $O(e^{-cB})$
per row since $t_b$ at least doubles.
The prime number theorem gives $|I|\sim X/2$, $|E|=O(1)$,
$p\ll B$ throughout and $p\asymp B$ near the last row.
In the bulk $A\ge 6\log B-O(1)$ and
\begin{equation}\label{sim:scales}
 \sum_{j\in I}A_j^{-1}\longrightarrow\tfrac12,\qquad
 \sum_{j\in I}A_j^{-2}\ll(\log B)^{-2},\qquad
 |{\cal B}_j|\ll A_j/\log B .
\end{equation}
Indeed, writing $J=\max I$, one has $A_J\asymp\log B$ and
$A_{J-i}=A_J+2i(\log B+O(1))$ for $0\le i\le J/2$.
The harmonic sum gives the first two claims since $A_j\gg B$
on the other half. For $j\ge J/2$ the successive ratios of $t_b$
are at least $cB$, which proves the last bound there and gives
$|{\cal B}_j|=O(1)$ for $j\in E$. For $j<J/2$ use
$t_b\ge u l_{b-2}$ and $\log l_i\sim i\log i$.

\paragraph{The bulk correction.}
Give $n,m,d$ independent laws with weights
$e^{-u\vartheta_n}$, $e^{-pu\vartheta_m}$ and $e^{-ru\vartheta_d}$
respectively. Put $L=m+n$, $v=g_{L+1}$ and
\[
 H=ru(\vartheta_{L+d}-\vartheta_L-\vartheta_d),\qquad
 R=\Psi_j(v)/\Psi_j(A).
\]
After the truncation just made the row factor equals
\begin{equation}\label{sim:exact}
 \Phi(u)\Phi(pu)\Phi(ru)\Psi_j(A)\,\mathbb E[e^{-H}R].
\end{equation}
Independently spread $u\vartheta_n,pu\vartheta_m$ as in
Lemma~\ref{lem:prime-spread}, obtaining $Y_1,Y_2$, and write
$T=Y_1+Y_2/p$. We claim that
\begin{equation}\label{sim:replace}
 \mathbb E|R-T^{-\rho}|\ll \frac{1}{A\log B}.
\end{equation}

First discard $v<A/2$ or $v>2A$. The expectation of $R$ on
this set is $O(e^{-cA})$. To see this, for $v<A/10$ one has
$L+1\le e^{A/10}$, so the probability is at most
$O(pA^2 e^{-9A/5})$ by \eqref{sc2:one}. The factors with $t_b>1$
give a bounded ratio. The number of remaining factors is at most
$(1+o(1))A/\log A$ by $t_b\ge u l_{b-2}$.
Thus $R\le\exp((1+o(1))A)$ by concavity of $1-e^{-z}$ and
$v\ge\log 2$. Here $\log p\le A/5$ for large $B$.
For $A/10\le v<A/2$ the probability is $O(Ae^{-A/2})$
by the $n$ coordinate alone and $R\le10^{|{\cal B}_j|}=\exp(o(A))$.
For $v>2A$ one has $R\le1$ and $L\ge e^{3A/2}$ eventually by
\eqref{eq:prime-bound}, so \eqref{sc2:one} and Markov's inequality
suffice. The same exceptional sets contribute $O(e^{-c'A})$
to the expectation of $T^{-\rho}$ by Cauchy--Schwarz. Indeed
$\rho\ll1/\log B$ and $\mathbb E(T^{1/4}+T^{-1/4})\ll1$
by the $L^2$ density estimate in Lemma~\ref{lem:prime-spread},
since $A-\log p\gg A$.

On $A/2\le v\le2A$ the prime number theorem with the error
used in Lemma~\ref{lem:prime-displacement} gives by partial
summation $\vartheta_L=p_{L+1}(1+O(1/v))$.
Also $0\le\vartheta_{a+b}-\vartheta_a-\vartheta_b\ll a+b$
for all $a,b\ge0$, by comparing each prime logarithm in the
two blocks with $g_{a+b}$ and summing
$g_{a+b}-g_i\ll1+\log((a+b)/i)$. Hence
\[
 T=u\bigl(\vartheta_L+O(L+v)\bigr),\qquad
 v=A+\log T+O(1/A).
\]
The derivative of $\log\Psi_j$ at $A$ is $-\rho$ and its
second derivative on this interval is $O(|{\cal B}_j|/A^2)$
since $z^2e^z/(e^z-1)^2\le1$. Therefore
\[
 |\log R+\rho\log T|\ll\frac{1+|\log T|^2}{A\log B},
 \qquad |\log R|\ll\frac{1+|\log T|}{\log B}.
\]
The mean value theorem for the exponential and the moment
bound on $T$ prove \eqref{sim:replace}.

The joint density of $Y_1,Y_2$ relative to two independent
mean-one exponentials differs from one by $O(1/A)$ in $L^2$,
again by Lemma~\ref{lem:prime-spread}. Under either law
$\|T^{-\rho}-1\|_2=O(\rho)$ by the same moment bound.
Applying the density comparison to $T^{-\rho}-1$ gives
\begin{equation}\label{sim:gamma}
 \mathbb E T^{-\rho}
 =\Gamma(1-\rho)\frac{1-p^{\rho-1}}{1-1/p}
    +O(1/(A\log B)).
\end{equation}
Indeed the reference density of $T$ is
$(e^{-x}-e^{-px})/(1-1/p)$ for $x>0$.
The two initial lengths thus contribute a joint correction.

\paragraph{The shift at the last digit.}
The bound on the difference of the three primorial logarithms
and \eqref{sc2:one} show $H\ge0$ and $\|H\|_2\ll1/A$.
We next prove
\begin{equation}\label{sim:entropy}
 A\mathbb E H\longrightarrow1
 \qquad(j\in I,\ j\to\infty,\ B\to\infty).
\end{equation}
Write $N=e^A/A$. Uniformly for $x$ in bounded subsets of
$[0,\infty)$,
\[
 \vartheta_{\lfloor Nx\rfloor}/N-Ax
       \longrightarrow x\log x-x,\qquad 0\log 0=0.
\]
Indeed $g_{\lceil Ny\rceil}-A\to\log y$ for $y>0$ by the
prime number theorem, and on $0<y\le C$ these differences are
bounded by $O_C(1+|\log y|)$ by $p_i\asymp i\log(i+2)$.
Integrating proves the assertion. Consequently $n/N,d/N$
converge jointly to independent mean-one exponentials $V_1,V_2$
by Riemann sums in the two laws, with tightness by \eqref{sc2:one},
since $r\to1$. Also $m/N\to0$ in probability since $p\to\infty$
and $A-\log p\gg A$. The linear terms cancel in $AH$, whose
second moment is bounded. Its expectation therefore tends to
\[
 \mathbb E[(V_1+V_2)\log(V_1+V_2)-V_1\log V_1-V_2\log V_2]
 =\Gamma'(3)-2\Gamma'(2)=1,
\]
as asserted.

Since $0\le e^{-H}\le1$, replacing $R$ by $T^{-\rho}$ in
\eqref{sim:exact} costs $O(1/(A\log B))$ inside the expectation
by \eqref{sim:replace}. Expand
\[
 \begin{aligned}
 \mathbb E[e^{-H}T^{-\rho}]
  ={}&\mathbb E T^{-\rho}+\mathbb E(e^{-H}-1)\\
    &+\mathbb E[(e^{-H}-1)(T^{-\rho}-1)] .
 \end{aligned}
\]
The middle term is $-\mathbb E H+O(A^{-2})$ by
$0\le e^{-H}-1+H\le H^2/2$. By Cauchy--Schwarz the last is
$O(\rho/A)=O(1/(A\log B))$, using
$\|T^{-\rho}-1\|_2=O(\rho)$ and \eqref{sim:scales}.
Combining with \eqref{sim:gamma} gives
\[
 \mathbb E[e^{-H}R]
 =\Gamma(1-\rho)\frac{1-p^{\rho-1}}{1-1/p}
    -\mathbb E H +O(A^{-2}+(A\log B)^{-1}).
\]
The gamma factor including the quotient is $1+O(1/\log B)$.
Factoring it out and taking logarithms leaves $-\mathbb E H$
with error $O(A^{-2}+(A\log B)^{-1})$, since $\mathbb E H=O(1/A)$.
These errors sum to $o(1)$ by \eqref{sim:scales}.
By \eqref{sim:scales} and \eqref{sim:entropy},
$\sum_{j\in I}\mathbb E H=\tfrac12+o(1)$, since each fixed
initial set contributes $o(1)$. Finally apply
\eqref{eq:prime-one-term} to the three $\Phi$ factors in
\eqref{sim:exact}. Their combined logarithmic correction tends to
$3\gamma_{\rm E}/2$ since
\[
 \sum_{j\in I}\left(\frac1{A-\log p}-\frac1A\right)
 \ll(\log B)\sum_{j\in I}A^{-2}=o(1)
\]
by \eqref{sim:scales} and $A-\log p\gg A$. The estimate for $r$ follows
as well. Taking logarithms and summing proves
\[
 \prod_{j\in I} Z_j(s)\sim
 e^{(3\gamma_{\rm E}-1)/2}\prod_{j\in I}T_j(s).
\]

\paragraph{Edge rows.}
Take any sequence of edge rows. We have $p\asymp B$ and $r\to1$.
If $u$ stays bounded below, then $pu,t_3\to\infty$.
Thus $m=0$ suffices up to relative error $o(1)$ and the
geometric factors tend uniformly to one. In the remaining sum
replace $ru$ by $u$, with an $o(1)$ error by dominated convergence
for bounded $u$ and the geometric bound when $u\to\infty$.
The sum over $n,d$ becomes $\sum_{\ell\ge0}(\ell+1)l_\ell^{-u}$.

If $u\to0$, return to \eqref{sim:exact} with $A=\log(e+1/u)$.
Under its independent laws $v/A\to1$ in probability.
Indeed for fixed $0<\delta<1$ the probability of $v<(1-\delta)A$
is $O(Ae^{-\delta A})$ by the $n$ coordinate, and the upper tail
follows from $\mathbb E L\ll1/(uA)$ and \eqref{eq:prime-bound}.
Since $|{\cal B}_j|=O(1)$, the ratio $R$ tends in mean to one.
Indeed, on $v\ge A/2$ use $|\log R|\le |{\cal B}_j||\log(v/A)|$
and boundedness of $R$, and below that range use the exponential
probability bound against $R\le (A/\log 2)^{|{\cal B}_j|}$.
Again $\mathbb E H\ll1/A$ since $m$ is stochastically no larger
than $n$. Thus $\mathbb E[e^{-H}R]\to1$.
Now $\Phi(ru)\sim\Phi(u)$ by \eqref{eq:prime-one-term}, and
$\Phi(u)^2\sim\sum_{\ell\ge0}(\ell+1)l_\ell^{-u}$ by applying
the same $H$ estimate with $m=0$ and $r=1$.
These cases exhaust the possibilities by subsequences.
Both length sums may be cut at $D$ with additive error $o(1)$
since $u\ge B^{-6}/2$ and $l_\ell\ge2^\ell$.
This proves \eqref{sim:edge} as an equivalent of $Z_j$.
Together with $Z_0(s)\sim 1/(2s^2 B^2)$ we have shown uniformly
\begin{equation}\label{sim:uniform}
 Z(s)\sim P(s):=
 \frac{e^{(3\gamma_{\rm E}-1)/2}}{2s^2B^2}
 \prod_{j\in I\cup E}T_j(s).
\end{equation}

\paragraph{Explicit evaluation point.}
Use a dot for differentiation with respect to $\log s$.
We have $|\dot M_j|\ll1$ throughout, since $|\dot A|\le1$,
$A\ge1$ and $\sum_b |t_b A f'(t_b A)|\ll1$ by doubling
(the summands are $O(z)$ at $z=t_bA\le1$ and $O(z^2e^{-z})$
above one). On the bulk,
\[
 \dot{\log T_j}=-3-M_j(s)+O(1/\log B).
\]
Indeed $\dot{\log\Psi_j(A)}=-M_j(s)(1-1/A)$ and
$\dot\rho=O(1/A)$. The logarithmic derivatives with respect to
$\rho$ of $\Gamma(1-\rho)$ and $1-p^{\rho-1}$ are bounded
for $0\le\rho\le1/2$, uniformly in $p\ge2$.
On the edge $\dot{\log T_j}=O(1)$ by the bounded number of
geometric factors and the bounded mean energy in each length sum.
For the weighted sum this last bound follows from pairing consecutive
terms at $u/2$ as in Lemma~\ref{lem:prime-spread}, using
$(2m+1)+(2m+2)\le4(m+1)$. Truncation decreases the mean.

For clarity, $s_*U\sim K_U$ follows by counting the individual
digits of cost at most $1/s_0$. Their number is
$c_1^2(1/s_0)\sim K_U$ by \eqref{eq:tower-base}.
Each bulk group contributes its two initial digits, the digit
at $b=2$ and, up to $O(1)$, $M_j(s_0)$ others. In fact replacing $f(z)$ by
$\mathbf1_{\{z\le1\}}$ costs $O(1)$ per group by doubling.
Replacing $t_b A\le1$ by $t_b\le1$ adds only $O(1)$ indices.
Indeed, for $B^{-1}/2\le t_b\le 1$ we have
$l_{j+b-1}^2\ge q_{j-1,b}\ge 1/(2Bs_0)$, hence $p_{j+b}\gg B$.
Each edge group contributes $O(1)$ digits, and all later groups
contribute none. Thus the error in using $s_*U$ for the digit
count is $O(X)$.

Writing $\xi=\log(s/s_*)$, we now obtain uniformly
\[
 \frac{d}{d\xi}\log(e^{sU}P(s))
 =s_*U(e^\xi-1)+O(X|\xi|)+o(X).
\]
Here $\log(s_*/s_0)=o(1)$ and $|I|=O(X)$.
Integration from zero bounds the change of logarithm below by
$cX^2\xi^2-o(X)|\xi|\ge-o(1)$ for some $c>0$.
Consequently evaluation at $s_*$ achieves the minimum on this
interval to relative error $o(1)$. The minimizer in
Theorem~\ref{sc2:theorem} is in this interval eventually, so
\eqref{sim:uniform} proves \eqref{sim:main}.
\end{proof}

\section{Scalar formulas with coupled prime positions}
\label{flow:sec}

Fix $k\ge3$. The choice of prime positions can be separated from
the product in two ways. The first gives a single product at a
finite maximum. Its variables are integer frequencies subject to
conservation at consecutive digits. The second keeps the dependence
as an explicit positive sum, with a geometric factor for almost
every digit in every summand. In contrast with
Theorem~\ref{sim:theorem}, neither construction gives a product
of independently prescribed row factors. We quantify below the
error of one natural independent product. Finally, in
Theorem~\ref{thin:thm} we use the estimates on prime positions to
reduce the number of digits needed in the joint calculation.

\subsection{A variational product of factorials}
\label{flow:product}

Let $U=\log n$, $y=\log U$ and put
\[
 N=\lfloor 2U/\log 2\rfloor,\quad
 K=c_1^k(N),\quad L=\lceil\exp((\log y)^3)\rceil,\quad
 R=L^8,\qquad \Delta=U/L .
\]
Write $\gamma_1>\cdots>\gamma_K$ for the exponents below $\omega^k$
with $q_i=G(\gamma_i)\le N$. This is precisely the list in
Section~\ref{sec:tower-coeff} for $h=2$. In particular
$K\asymp_k(y/\log y)^k$. Two quantities suffice at a boundary
between consecutive digits, the length of the prefix and its
logarithmic cost. We round both down.

Partition $[0,N]\cap\mathbb Z$ into singletons through $L$, then
successive intervals $[d,\min(N,d+\lfloor d/L\rfloor)]$, taking
the first uncovered integer for $d$. Write $[a]_L$ for the left
endpoint of the interval containing $a$. Then
\[
 [a]_L\le a\le (1+1/L)[a]_L .
\]
There are $O(yL)$ possible left endpoints, since successive ones
above $L$ increase by a factor at least $1+1/L$.

The states at layer $i$ are $(h,r)$, where $h$ is a left endpoint
and $0\le r\le L$ is an integer. The initial state is $(0,0)$.
At layer $i-1$, a multiplicity $m\ge0$ of digit $i$ takes $(h,r)$
to the state
\begin{equation}\label{flow:map}
 h'=[h+m]_L,\qquad
 r'=r+\left\lfloor
       q_i(\vartheta_{h+m}-\vartheta_h)/\Delta
       \right\rfloor,\qquad \vartheta_j=\log l_j ,
\end{equation}
provided $h+m\le N$ and $r'\le L$. All states at layer $K$ are
allowed. For a possible edge $e=((h,r),(h',r'))$ let $d_e$ be the
number of choices of $m$ in \eqref{flow:map}. Keep only positive
$d_e$. In particular $d_e$ is the size of one integer interval,
obtained by intersecting the length interval for $h'$ with
\[
 (r'-r)\Delta\le q_i(\vartheta_{h+m}-\vartheta_h)
                                      <(r'-r+1)\Delta .
\]
Here the length interval is shifted by $-h$. The edge includes
its layer index, and its weight uses only the one digit and the
two states.

Assign nonnegative integers $a_e$ to edges. Send $R$ units from
the initial state, zero from every other state in layer zero.
At every internal state require incoming and outgoing totals to
agree. Write $a_v$ for the outgoing total at a state $v$ before
layer $K$, and $\mathcal E_i$ for the edges entering layer $i$.
No terminal distribution is prescribed.

\begin{theorem}[Finite variational product]\label{flow:thm}
For every fixed $D>0$,
\begin{align}
 \mathcal P_k(U)
 &=\max_{(a_e)}
  \prod_{i=1}^{K}
  \left[
   \left(\prod_{v\text{ in layer }i-1}a_v!\right)
   \prod_{e\in\mathcal E_i}\frac{d_e^{\,a_e}}{a_e!}
  \right]^{1/R},                                     \label{flow:max}\\
 c_2^k(n)&=\mathcal P_k(U)\big(1+O_{k,D}(y^{-D})\big).
                                                        \label{flow:main}
\end{align}
There are $O(Ky^2L^4)$ scalar variables, each between zero and
$R$. The product uses only integers and one final root. The bound
on the number of variables concerns the size of the description,
not the time for exhaustive maximization.
\end{theorem}

\begin{proof}
Let $C$ be the number of multiplicity vectors admitted by
\eqref{flow:map}. Every word of weight at most $U$ is admitted.
Indeed all digit costs and the length are at most $U/\log 2$,
and rounding can only decrease each prime position and each
recorded cost.

For the converse, after $i$ steps the true length $H_i$ and its
representative $h_i$ satisfy
\[
 h_i\le H_i\le(1+1/L)^i h_i .
\]
This follows by adding the same $m$ before rounding at each step.
In any block, for each nominal position $j$ the true position $j'$
therefore satisfies $j\le j'\le (1+O(K/L))j$. If $j'>j$ then
$j\gg L/K$. For each fixed $A>0$, apply
Lemma~\ref{lem:prime-displacement} with lower index
$\lfloor\sqrt L\rfloor$ and auxiliary parameter $\lceil y^{A+1}\rceil$.
The hypothesis on logarithms holds because
$\log y=o(\sqrt{\log L})$. This gives
$\log p_{j'}-\log p_j=O(y^{-A})$ uniformly.
The nominal weight is at most $U+K\Delta$, and the digit costs
summed over all copies are at most $(U+K\Delta)/\log 2$.
Hence every admitted word has true weight at most
$U(1+O_{k,A}(y^{-A}))$. Apply Theorem~\ref{thm:effective-shell}
on the alphabet of the $K$ digits at start zero with
$A>D+k+2$. We may enlarge the relative increment to $y^{1-A}$,
whose normalized width exceeds the square root of the budget.
Since the dimension is at most $K$, we obtain
\begin{equation}\label{flow:comparison}
                 C=c_2^k(n)(1+O_{k,D}(y^{-D})).
\end{equation}

Take $R$ labelled copies of the rounded problem. Classify their
$R$ paths by the numbers $a_e$ using each edge. At a state $v$
the arriving labels form a known set of size $a_v$ once the paths
have been constructed through that state. Partition these labels
among the outgoing edges in $a_v!/\prod_{e\text{ out of }v}a_e!$
ways. Each of the $a_e$ labels on edge $e$ can choose any of the
$d_e$ multiplicities independently. Induction over the layers
therefore gives exactly the product in \eqref{flow:max} raised
to the power $R$ for each feasible assignment.

The number $M$ of edges is $O(Ky^2L^4)$ by the state count.
There are at most $(R+1)^M$ assignments, so
\[
 \mathcal P_k(U)^R\le C^R\le(R+1)^M\mathcal P_k(U)^R .
\]
The logarithm of the relative discrepancy is at most
$M\log(R+1)/R=O_k(Ky^2L^{-4}\log L)=o(y^{-D})$
for every fixed $D$. This and \eqref{flow:comparison} prove
\eqref{flow:main}.
\end{proof}

The maximization has a specific role. The edge frequencies record
how often each group of copies uses a given range of prime positions.
Dropping the conservation equations would allow consecutive digits
to choose incompatible prefixes. The factorials count the freedom
remaining after these frequencies have been fixed.

\subsection{An explicit choice of the factors}
\label{flow:greedy}

The large maximum in \eqref{flow:max} can be eliminated.
Replace the graph by the union of all complete paths from the
initial state to layer $K$. Retain exactly their vertices and edges.
Such a path exists by taking every multiplicity zero.
In all vertex products use only retained nonterminal vertices.
Write $b_v\ge1$ for the number of outgoing edges at such a vertex.
Edges of zero final frequency still count towards $b_v$ and
contribute $0!=1$ in the edge factorials. Start with all $a_e=0$
and repeat the following rule exactly $R$ times.

\begin{enumerate}
\item For every edge $e$ out of $v$ form the positive rational number
\[
                  z_e=\frac{a_e+1}{(a_v+b_v)d_e}.
\]
\item Take a path from the initial state to layer $K$ with smallest
product of the $z_e$ along it. Break ties in lexicographic order
of the state sequences, using length first within each state.
Increase $a_e$ by one on the selected path.
\end{enumerate}

The selection in step 2 involves only scalar comparisons.
Assign value one to the terminal states. Working backwards, give
each state the least of $z_e$ times the value at the head of $e$
over its outgoing edges. Follow the first attaining edges
from the initial state. This takes at most a constant times the
number of edges in arithmetic operations per round. It never needs
the number of completions of a prefix.

\begin{theorem}[A product from deterministic frequencies]\label{flow:greedy-thm}
Use the final frequencies from the rule above and put
\[
 P_i=\left[
       \prod_{v\text{ in layer }i-1}
         \frac{(a_v+b_v-1)!}{(b_v-1)!}
       \prod_{e\in\mathcal E_i}\frac{d_e^{\,a_e}}{a_e!}
       \right]^{1/R}
 \quad(1\le i\le K),
\]
using only the retained graph. For every fixed $k\ge3$ and $D>0$,
\begin{equation}\label{flow:chosen}
 \boxed{\displaystyle c_2^k(n)=\left(\prod_{i=1}^K P_i\right)
                    \left(1+O_{k,D}((\log U)^{-D})\right).}
\end{equation}
Given the primorial logarithms up to $N$, the rule and product
take $U^{o(1)}$ operations in exact real arithmetic, counting
elementary function evaluations, comparisons and integer parts
as individual operations. In particular the final root can be
evaluated by a logarithm and an exponential. The factors have
jointly determined arguments and the bound concerns arithmetic
operations, without a bit complexity estimate.
\end{theorem}

\begin{proof}
Before a given round, use $(a_e+1)/(a_v+b_v)$ as transition
probability out of $v$, and conditional on that edge choose one
of its $d_e$ multiplicities uniformly. The sum of the probabilities
of all the $C$ rounded words is one. A word following the selected
path therefore has probability at most $1/C$. Multiply the
reciprocals of these probabilities over the $R$ rounds. The
successive denominators at a state are $b_v,\ldots,b_v+a_v-1$,
and the successive numerators on an edge are $1,\ldots,a_e$.
Thus
\[
 C^R\le\prod_{i=1}^K P_i^R
 =\left(\prod_v\binom{a_v+b_v-1}{b_v-1}\right)
   \left(\prod_v a_v!\right)\prod_e\frac{d_e^{a_e}}{a_e!}
 \le (R+1)^M C^R .
\]
Indeed the last two products together count one class of the
$R$ labelled paths in the preceding proof. The binomial at $v$
counts weak compositions of $a_v$ into $b_v$ parts and is at most
$(R+1)^{b_v}$. The comparison \eqref{flow:comparison} and the
same estimate on $M\log(R+1)/R$ prove \eqref{flow:chosen}.
Each edge size can be obtained by binary search with $O(1+y)$
queries to the primorial logarithms. The numbers of rounds,
states, edges and factors in all factorials are bounded by
$\exp(O_k((\log y)^3))=U^{o(1)}$, which proves the work estimate.
\end{proof}

Once the edge weights are known, the rounded count itself can
also be evaluated by backward summation. Set $g(v)=1$ on the
terminal layer and $g(v)=\sum_{e:v\to w}d_e g(w)$ elsewhere.
At the source this gives $C$ in $O(M)$ operations for $M$ retained
edges, by partitioning paths according to their first edge. The
purpose of the repeated selection is the factorial representation
\eqref{flow:chosen}.

\begin{corollary}[Including the prime data]\label{flow:cost}
There is a version of \eqref{flow:chosen} with the same error term
and $U^{o(1)}$ real arithmetic operations including preprocessing.
\end{corollary}
\begin{proof}
Round the prime logarithms down as follows. Use the grid
$x_a=a/L$ up to the first point beyond $3y$. Put
$n_a=\min(N,\pi_{\rm pr}(e^{x_a}))$. Use these counts exactly
through $x_a\le(\log y)^7$. Above that threshold, use the rule
in Corollary~\ref{cor:tower-small-primes}, taking the integer part of
the integral up to $x_{a-1}$, the running maximum, and clipping at
$N$. Denote the resulting counts by $\widetilde n_a$.
Again $n_{a-2}\le\widetilde n_a\le n_a$. Indeed the error to
adjacent integral ratio is
$O(L x_a e^{-c\sqrt{x_a}})=o(1)$ on the inexact part, by
$\log L\sim(\log y)^3$. The series truncation and the error of at
most two in the integer part are justified exactly as before.

If $a$ is the first index with $\widetilde n_a\ge i$, use
$\widehat g_i=\max(\log 2,x_{a-3})$, setting $x_b=0$ for $b<0$.
The bounds on the counts show
\[
             0\le \log p_i-\widehat g_i\le3/L .
\]
These weights are nondecreasing. Their prefix sums at any index
through $N$ can be obtained by binary search in the grid, storing
the accumulated sum at the end of each run of equal weights.
Use those sums in place of $\vartheta$ in \eqref{flow:map}.
All true words are still admitted, and the extra weight error
is $O(U/L)$ by the bound on the sum of digit costs. The proof of
\eqref{flow:chosen} is unchanged. The sieve extends only through
$\exp((\log y)^7)=U^{o(1)}$, which also covers the primes needed
for the exact list of $q_i$. This proves the claimed bound in the
same arithmetic model as Corollary~\ref{cor:tower-small-primes}.
In particular this argument makes no assertion about the
bit complexity of evaluating exact real expressions.
\end{proof}

\subsection{A short positive sum of scalar products at height two}
\label{sk:sec}

Here we give a different relative equivalent for fixed $k\ge3$.
It uses only positive products of geometric series and binomial
counts. Almost every digit is represented by its own geometric
factor. We sum over the positions of a much smaller family of
blocks. The sum retains the dependence on ordinal order and the
number of its terms is subexponential in the number of digits.
The proof also works for $k=2$.

Put
\[
 U=\log n,\qquad y=\log U,\qquad L=\exp((\log y)^3),\qquad
 N=\lfloor 2U/\log 2\rfloor,\qquad K=c_1^k(N).
\]
List, in decreasing ordinal order, the exponents $\gamma_i<\omega^k$
with $q_i=G(\gamma_i)\le N$. By \eqref{eq:tower-base},
$K\asymp_k(y/\log y)^k$. Partition this list into rows by fixing
all coefficients of $\gamma_i$ except its constant coefficient $b$.
If $\gamma_i=\rho+b$ with $\rho$ of Cantor length $A$ and with zero
constant coefficient, then
\[
                 q_i=G(\rho)\,l_{A+b}/l_A.
\]
Thus within each row the costs decrease by factors of at least two.
Since $l_{A+b}\le N$, we have $A+b=O(y/\log y)$, so the number
$P$ of nonempty rows is $O_k((y/\log y)^{k-1})$.

\paragraph{Finite data for the products.}
Partition the integers in $[0,N]$ into singleton intervals up to
$\lfloor L\rfloor$. Thereafter, if $d$ is the first uncovered
integer, use the interval $[d,\min(N,d+\lfloor d/L\rfloor)]$.
There are $O(yL)$ intervals. The lower endpoint $d$ represents
every $m$ in its interval, with $d\le m\le(1+1/L)d$.

A record $\mathcal S$ consists of the following choices made in row
order. Start with $h=0$. In a row starting at $h$,
\begin{enumerate}
\item Declare digits with $q_i\ge UL/(1+h)$ free. They form an
initial part of the row. For each of them set
$w_i=q_i\log p_{h+1}$.
\item Choose an interval $[a,b]$ for the sum of the multiplicities
of the other digits in this row. Put $t=h+a$ and require $t\le N$.
Among these other digits call those with $q_i\le U/(L(1+t))$
small. For each remaining digit, called intermediate, choose an
interval $[d_i,e_i]$ for its multiplicity.
\item Keep the number $B$ of choices of the nonfree multiplicities
consistent with the intervals. Discard the record if $B=0$.
With $\theta_j=\log l_j$ and
$u_i=h+\sum_{j<i}d_j$, summing only over earlier intermediate
digits of the same row, add
\[
        \sum_{i\ {\rm intermediate}}q_i(\theta_{u_i+d_i}-\theta_{u_i})
\]
to the recorded weight. Replace $h$ by $t$.
\end{enumerate}
Explicitly, if the row has $m$ nonfree digits, $I$ is the
intermediate set and $D=\sum_{i\in I}d_i$, then $B=F(b)-F(a-1)$,
where
\[
 F(v)=\sum_{S\subseteq I}(-1)^{|S|}
    \binom{v-D-\sum_{i\in S}(e_i-d_i+1)+m}{m}.
\]
The binomial is zero for upper argument less than $m$. This follows
by subtracting the lower bounds, inserting a slack variable and
using inclusion-exclusion. It includes the case $m=0$.

Let $B_{\mathcal S}$ be the product of the row counts, $W_{\mathcal S}$
the total recorded weight, $R_{\mathcal S}=U-W_{\mathcal S}$ and
$H_{\mathcal S}$ the set of free digits. Retain only records with
fewer than $K/\log y$ small digits and $R_{\mathcal S}\ge U/L$.

\begin{theorem}[A finite sum of geometric products]\label{sk:thm}
With these conventions,
\begin{equation}\label{sk:formula}
 c_2^k(n)\sim
 \frac{1}{\sqrt{2\pi K}}\sum_{\mathcal S} B_{\mathcal S}
 \min_{\substack{j\in\mathbb Z\\K/2\le j\le K}}
 \left\{ e^j\prod_{i\in H_{\mathcal S}}
           \frac{1}{1-\exp(-j w_i/R_{\mathcal S})}\right\}.
\end{equation}
There are at most $\exp(o(K))$ records, and every retained product
has $K-o(K)$ factors, uniformly. No limit in a secondary parameter
or coefficient extraction is required.
\end{theorem}
\begin{proof}
We start by bounding the number of records.
In each row the number of intermediate digits is at most
\[
 1+\frac{2\log L+\log((1+t)/(1+h))}{\log 2}.
\]
The logarithms telescope. The total is $O(P\log L+y)=o(K)$.
First specifying the $P$ row intervals fixes all three classes,
and then the intermediate intervals determine the record.
Consequently the logarithm of the number of records is at most
$O((P\log L+y)\log(yL))=o(K)$. This also proves the assertion
on the sizes of the products.

\paragraph{Accuracy of the recorded weight.}
Before imposing the last two restrictions on records, let the
nonfree multiplicities vary over the choices counted by the row
factors. All free multiplicities $m_i$ are unrestricted nonnegative
integers. This parameterization is injective, since the free set in
a row is known before reading its multiplicities, after which the
intervals are uniquely determined. Every word of actual weight
$V=\log G(\alpha)\le U$ occurs, since its length and each cost
are at most $U/\log 2$. Put
\[
                 V'=W_{\mathcal S}+\sum_{i\in H_{\mathcal S}}w_i m_i.
\]
For every fixed $D_0>0$ we claim that
\begin{equation}\label{sk:close}
 \min(V,V')\le 2U\quad\Longrightarrow\quad
                  |V-V'|\ll_{k,D_0} U y^{-D_0}.
\end{equation}
Indeed, under either budget bound the free part of a row has
length at most $2(1+h)/(L\log 2)$. The previous nonfree lengths
sum to between $h$ and $(1+1/L)h$. Thus for a free copy whose
nominal position is $j=h+1$, or a copy among the first $d_i$ of
an intermediate block with its corresponding nominal position
$j=u_i+1,\ldots,u_i+d_i$, its actual position $j'$ satisfies
\[
                         j\le j'\le j(1+O(P/L)).
\]
For the latter assertion use also $m_i-d_i\le d_i/L$ for the
earlier intermediate blocks. The small digits come last in the row.

If $j'>j$ then $j\gg L/P$ by integrality. Lemma~\ref{lem:prime-displacement}
with lower index $\lfloor\sqrt L\rfloor$ and auxiliary parameter
$\lceil y^{D_0+1}\rceil$ therefore gives
$\log p_{j'}-\log p_j=O(y^{-D_0})$, since
$\log y=o(\sqrt{\log L})$. The corresponding total error is
$O(U y^{-D_0})$ by $\log p_j\ge\log 2$ and the smaller budget.
All actual positions are $O(U)$ by the length estimates.
The extra intermediate copies have digit costs summing to
$O(U/L)$ because $W_{\mathcal S}\le\min(V,V')$.
In one row the small copies have digit costs summing to at most
$(1+1/L)aU/(L(1+t))\le2U/L$. Multiplying these last errors by
$O(y)$ for the prime logarithms proves \eqref{sk:close}.

Since $K$ is polynomially bounded in $y$, Theorem~\ref{thm:effective-shell}
on this alphabet shows that the count with $V'\le U$ is asymptotic
to the count with $V\le U$. Indeed one may sandwich it between the
actual counts at $U(1\pm y^{-k-2})$ by taking $D_0=k+3$ in
\eqref{sk:close}. The two normalized increments exceed the square
root of the budget and the relative errors are $O(Ky^{-k-2})$.

\paragraph{Discarded records.}
Set $B_0=\sum_{i\le K}\log(U/q_i)$. A box with multiplicities
up to $\lfloor U/(C K y q_i)\rfloor$ gives
$\log c_2^k(n)\ge B_0-O_k(K\log y)$ for a large constant $C$,
by \eqref{eq:prime-bound}. On $V'\le U$ we have $V\le2U$ eventually,
so each multiplicity has $O(U/q_i)$ choices. A small digit in a
row ending at $t$ has only $O(U/(Lq_i))$ choices, since its
multiplicity is at most $(1+1/L)a$ and $U/(Lq_i)\ge1+t$.
Hence the log count on records with at least $K/\log y$ small
digits is at most
\[
          B_0+O(K)-(K/\log y)\log L+o(K),
\]
including the number of records. This is negligible on the
original counting scale. On the other records there are $K-o(K)$
free digits. All but $O(P\log L)=o(K)$ of the entire list have
$q_i\le U/L^3$, by doubling within each row. When $R_{\mathcal S}<U/L$
each such free digit has only $O(U/(Lq_i))$ choices if the remaining
budget is nonnegative. Negative budgets contribute nothing.
The same box comparison disposes of these records as well.

\paragraph{A uniform scalar saddle point.}
On a retained record abbreviate $R=R_{\mathcal S}$,
$H=H_{\mathcal S}$. Write
\[
    F(s)=e^{sR}\prod_{i\in H}(1-e^{-sw_i})^{-1}.
\]
There is a unique minimum at $s>0$ with
$\sum_{i\in H}w_i/(e^{sw_i}-1)=R$, by strict decrease of this
sum from infinity to zero. We have $sR\le |H|\le K$.
The subset $H_0=\{i\in H:q_i\le U/L^3\}$ has cardinality
$m=K-o(K)$, with
\[
  \sum_{i\in H_0} s w_i\ll K^2 y/L^2=o(1).
\]
Thus $sR\ge m-o(1)$ by $x/(e^x-1)=1+O(x)$ near zero.
For $v>0$ the second derivative of $\log F(v)$ is at most
$|H|/v^2$, by $2\sinh(x/2)\ge x$ for $x\ge0$. Taking $j$
nearest to $sR$ changes the logarithm of the minimum by $O(1/K)$
when evaluating at $j/R$. This justifies the finite minimum.

Take independent exponentials $E_i$ of mean one and set
$X_i=sw_i\lfloor E_i/(sw_i)\rfloor$, $S=\sum_{i\in H}X_i$.
The geometric probabilities show that the number of free choices
of weight at most $R$ equals
\[
 F(s)\,\mathbb E\bigl[e^{S-sR}\mathbf1_{\{S\le sR\}}\bigr].
\]
Here $\mathbb E S=sR$. Replace $S$ by $T=\sum_{i\in H_0}E_i+Z$,
where $Z=\sum_{i\in H\setminus H_0}X_i$. We have
$0\le T-S\le\epsilon=\sum_{i\in H_0}sw_i=o(1)$ and
$\operatorname{Var}Z\le2(|H|-m)=o(K)$ since $X_i\le E_i$.
For $v=sR$ or $sR+\epsilon$, integration against the gamma density
$g_m(x)=x^{m-1}e^{-x}/(m-1)!$ on $x>0$, zero elsewhere, gives
\[
 \mathbb E\bigl[e^{T-v}\mathbf1_{\{T\le v\}}\bigr]
       =\mathbb E\,g_m(v-Z-E)\sim(2\pi K)^{-1/2},
\]
where $E$ is another independent exponential of mean one.
Indeed $v-\mathbb E Z=m+o(1)$, so the random argument is
$m+o(\sqrt m)$ in probability. Stirling's formula gives the
equivalent there and the uniform bound $\sup g_m\ll m^{-1/2}$.
The expectation for $S$ lies between the two displayed
expectations multiplied respectively by $e^{-\epsilon}$ and
$e^\epsilon$. All errors are uniform in the retained records.
Multiplication by $B_{\mathcal S}$ and summation prove
\eqref{sk:formula}.
\end{proof}

\subsection{The first correction to a product over individual digits}
\label{sh:sec}

We now determine, to leading order, the logarithmic cost of replacing
the variable prime positions by one deterministic scale for each
highest Cantor coefficient. Keep $k\ge3$, $U,y,N,K$ as in
Theorem~\ref{sk:thm}. Write
\[
 \lambda=\log y,\qquad Y=y/\lambda,\qquad
 \ell=l_{k-1},\qquad \kappa=\kappa_{k-1},\qquad
 \alpha=\frac{k-2}{k-1},\qquad \beta=k\alpha=k-2+\alpha.
\]
Partition the exponents now by their single highest coefficient,
$\gamma_i=\omega^{k-1}a_i+\rho_i$, where $\rho_i<\omega^{k-1}$.
Set
\[
 Q_a=l_a^{\,\ell},\qquad B_a=\log(e+U/Q_a),\qquad
 \Pi=\frac{U^K}{K!}\prod_{i=1}^{K}\frac{1}{q_i B_{a_i}} .
\]
The cost $Q_a$ is minimal in group $a$. The factor $B_a$ estimates
the logarithm of the prime at a position of order $U/Q_a$.

\begin{theorem}[Size of the correction]\label{sh:thm}
For every fixed integer $k\ge3$,
\begin{equation}\label{sh:corr}
 \boxed{\displaystyle
 \log\frac{c_2^k(n)}{\Pi}\sim
       \frac{(k-1)^2}{k^2-k-1}\,\frac{K}{y^{1/(k-1)}} .}
\end{equation}
The same equivalent holds for the logarithm of the ratio of
the expression in \eqref{sk:formula} to $\Pi$.
\end{theorem}

Thus the correction has logarithm $o(K)$, but its omission would
underestimate the count by an unbounded factor. The estimate
\eqref{sh:corr} does not give relative accuracy after exponentiation.
The origin of the correction is a tradeoff. Shortening a prefix
reduces the prime logarithms for many digits in the following group,
at the expense of restricting some multiplicities in the prefix.

\begin{proof}
We first count the suffixes in each group.
Put $A=\max\{a:Q_a\le N\}$ and
$M_a=\#\{i:a_i=a\}$. For a suffix
$\rho=\omega^{k-2}v_{k-2}+\cdots+\omega^0v_0$ let
\[
 d(\rho)=\sum_{j<k-1}l_jv_j,\qquad
 z_a(\rho)=\log\bigl(G(\omega^{k-1}a+\rho)/Q_a\bigr).
\]
The number of suffixes with $d(\rho)\le t$
is $\kappa t^{k-1}+O_k((1+t)^{k-2})$ for $t\ge0$, by comparing
unit cubes with the simplex and its enlargement by $\sum_{j<k-1}l_j$.
In particular
\begin{equation}\label{sh:suffix}
 \sum_\rho (t-d(\rho))_+
   =\frac{\kappa}{k}t^k+O_k((1+t)^{k-1}),\qquad
 \sum_\rho (t-d(\rho))_+\ge\frac{\kappa}{k}t^k,
\end{equation}
by integration, with $x_+=\max(x,0)$.

Since $\log l_a\sim a\log a$, we have $A/Y\to1/\ell$.
Whenever $a/Y\to r$ with $0<r<1/\ell$,
\begin{equation}\label{sh:bulk}
 B_a/y\to1-\ell r,\qquad M_a\sim\kappa(B_a/\lambda)^{k-1}.
\end{equation}
Indeed, for suffixes of length $O_k(Y)$ every prime logarithm
in the suffix cost is $\lambda+O_{k,r}(1)$ by the prime number
theorem. Thus $z_a(\rho)=(\lambda+O_{k,r}(1))d(\rho)$.
All affordable suffixes have length $O_k(Y)$, and
$\log(N/Q_a)=B_a+O(1)$. These observations prove the count by
squeezing between two simplices. More generally, uniformly for
$0\le a\le A$,
\begin{equation}\label{sh:uniform}
 M_a\ll_k
 \begin{cases}
 (B_a/\lambda)^{k-1}, & B_a\ge\sqrt y,\\
 y^{(k-1)/2}, & B_a<\sqrt y .
 \end{cases}
\end{equation}
In fact $z_a(\rho)\ge\log l_v$ for a suffix of length $v$, and
$z_a(\rho)\le B_a+O(1)$ on the list.

\paragraph{Lower bound by adjusting the costs.}
Take $D_a=B_a^\alpha$. For a sufficiently large constant $C$
depending only on $k$ put
\[
 q_i'=\max(q_i,Q_{a_i}e^{D_{a_i}}),\qquad
 B_a'=B_a-D_a+C\lambda .
\]
All nonnegative integer vectors in the simplex
$\sum_i q_i' B_{a_i}'m_i\le U$ are admissible.
To see this, $Q_a e^{D_a}$ increases with $a$ because the derivative
of $\log Q+(\log(e+U/Q))^\alpha$ with respect to $\log Q$
is at least $1-\alpha$. Also $B_a'\ge1$ for large $U$.
Every copy in group $a$ is therefore at a position
$j\le U/(Q_a e^{D_a})$. By \eqref{eq:prime-bound},
$\log p_j\le\log j+O(\lambda)\le B_a'$ for the chosen $C$.
The digit costs were increased, so the actual weight is at most $U$.

Rounding down in the real simplex and taking logarithms yields
\begin{align}
 \log(c_2^k(n)/\Pi)&\ge\sum_{a=0}^A L_a,\label{sh:lb}\\
 L_a&=M_a\log(B_a/B_a')
 -\sum_{i:a_i=a}(D_a-z_a(\rho_i))_+ .\nonumber
\end{align}
For $a/Y\to r\in(0,1/\ell)$, the sum on the second line is
asymptotic to $\kappa D_a^k/(k\lambda^{k-1})$. Indeed
$D_a=o(B_a)$, so all contributing suffixes are affordable, and
$D_a/\lambda\to\infty$. Use the estimates for $z_a$ in the proof
of \eqref{sh:bulk} and apply \eqref{sh:suffix}.
By $D_a\gg_r y^\alpha$ and \eqref{sh:bulk}, the first term in $L_a$
is asymptotic to $\kappa B_a^{k-2}D_a/\lambda^{k-1}$.
As $D_a^k=B_a^{k-2}D_a=B_a^\beta$, this gives
\begin{equation}\label{sh:profile}
 \frac{\lambda^{k-1}}{y^\beta}L_a
       \longrightarrow\frac{\kappa(k-1)}k(1-\ell r)^\beta.
\end{equation}
The left side is uniformly bounded. For $B_a\ge\sqrt y$ the
logarithm in \eqref{sh:lb} is $O_k(D_a/B_a)$, and
$z_a(\rho)\le D_a$ forces $v=O_k(D_a/\lambda)$ by
$\log l_v\le D_a$. Thus both terms are $O_k(B_a^\beta/\lambda^{k-1})$
by \eqref{sh:uniform}. For $B_a<\sqrt y$ use
$|L_a|\ll_k y^{(k-1)/2}(\lambda+y^{\alpha/2})$, which suffices since
$(k-1+\alpha)/2<\beta$.

\paragraph{Upper bound by capping multiplicities.}
For each word counted, let $H_a$ be the total number of copies in
groups with highest coefficient strictly greater than $a$. Fix the
profile of integers $h_a=\lfloor\log(1+H_a)\rfloor$ for $0\le a\le A$.
There are at most $\exp(O_k(Y\lambda))$ profiles, since $H_a\le N$.
Every prime logarithm in group $a$ is at least
$g_a=\max(\log 2,h_a)$. Moreover, if $a<A$ each multiplicity
in group $a+1$ satisfies $m_i+1\le H_a+1<e^{h_a+1}$, so there
are at most $e^{h_a+1}$ choices even when only the profile is fixed.

Set $x_i=K q_i g_{a_i}/U$ and $Z_i=(1-e^{-x_i})^{-1}$.
Exponential weighting bounds the count for the profile by
\[
 e^K\prod_i Z_i\,
 \exp\left\{-\sum_{a=0}^{A-1}\sum_{i:a_i=a+1}
                   (\log Z_i-h_a-1)_+\right\}.
\]
Indeed $\sum_i x_i m_i\le K$, and a geometric sum on each
restricted coordinate is at most $\min(Z_i,e^{h_a+1})$.
Uniformly in the profile,
\begin{equation}\label{sh:geom}
 K+\sum_i\log Z_i-\log\Pi
     =\sum_{a=0}^A M_a\log(B_a/g_a)
            +o_k(Yy^\beta/\lambda^{k-1}).
\end{equation}
By Stirling's formula the error is bounded by
$O(\log K)+\sum_i\log(1+x_i)$ since
$1\le x_i Z_i\le1+x_i$. For $q_i\le U/y^{k+3}$ the individual
bound is $O_k(y^{-2})$. The other digits number $O_k(Y^{k-1}\lambda)$
by the doubling within rows in the proof of Theorem~\ref{sk:thm}.
Each contributes $O_k(\lambda)$, which proves \eqref{sh:geom}
because $\beta>k-2$.

Let $d_a=(B_a-g_a)_+$. For a sufficiently large constant $C_1$
and $i$ in group $a+1$,
\[
 (\log Z_i-h_a-1)_+\ge
           (d_a-C_1\lambda-z_{a+1}(\rho_i))_+ .
\]
This follows from $\log Z_i\ge-\log x_i$,
$\log(Kg_{a+1})=O_k(\lambda)$,
$\log(Q_{a+1}/Q_a)=O_k(\lambda)$ and
$\log(U/Q_a)=B_a+O(1)$. Increase $C_1$ so that
$t_a=(d_a-C_1\lambda)_+$, whenever positive, satisfies
$t_a\le\log(N/Q_{a+1})$. At $a=A$ we have $B_A=O_k(\lambda)$
and take $t_A=0$.

Uniformly for all suffixes with $(\lambda+C_2)d(\rho)\le t_a$,
we have $z_{a+1}(\rho)\le(\lambda+C_2)d(\rho)$ for some fixed
$C_2>0$. Indeed the length is $O_k(Y)$, so every prime index is
$O_k(Y)$ and \eqref{eq:prime-bound} applies. Thus if $t_a>0$
these suffixes are on the list. The total penalty in group $a+1$
is at least
\[
 \sum_\rho(t_a-(\lambda+C_2)d(\rho))_+
       \ge\frac{\kappa t_a^k}{k(\lambda+C_2)^{k-1}}
\]
by \eqref{sh:suffix}. Distinct $a$ use disjoint groups.

\paragraph{Optimization and summation.}
By \eqref{sh:geom} and the profile count, the upper bound for
$\log(c_2^k(n)/\Pi)$ is $\sum_{a=0}^A F_a+o_k(Yy^\beta/\lambda^{k-1})$,
where
\[
 F_a=\max_{0\le d\le B_a-\log 2}
 \left\{M_a\log\frac{B_a}{B_a-d}
       -\frac{\kappa (d-C_1\lambda)_+^k}{k(\lambda+C_2)^{k-1}}\right\}.
\]
We show that $F_a$ has the same limit profile
\eqref{sh:profile} as $L_a$. Write $B=B_a$. When $B\ge\sqrt y$
a maximizer satisfies $d\ll_k B^\alpha$. In fact $d\ge B/2$
gives a negative value for large $y$, since the gain is at most
$O_k(B^{k-1}\log B/\lambda^{k-1})$ and the penalty is
$\gg_k B^k/\lambda^{k-1}$. On $2C_1\lambda\le d<B/2$ the gain
is at most $2M_a d/B$ and the penalty is $\gg_k d^k/\lambda^{k-1}$.
Nonnegativity and \eqref{sh:uniform} yield the claim, which also
holds for $d<2C_1\lambda$.
Consequently $F_a\ll_k B^\beta/\lambda^{k-1}$ on this range.
When $B<\sqrt y$, use $0\le F_a\ll_k y^{(k-1)/2}\lambda$.

Now suppose $a/Y\to r\in(0,1/\ell)$. Set $d=vB^\alpha$.
Uniformly on bounded intervals of $v\ge0$, the expression in
braces divided by $\kappa B^\beta/\lambda^{k-1}$ tends to
$v-v^k/k$ by \eqref{sh:bulk} and $\lambda=o(B^\alpha)$.
Its limiting maximum is $(k-1)/k$ at $v=1$, proving the claim.
Integrate the bounded step functions with $a=\lfloor rY\rfloor$,
extended by zero past the last group. Both sums therefore give
\[
 \log\frac{c_2^k(n)}{\Pi}
 \sim \frac{Y y^\beta}{\lambda^{k-1}}\,
         \frac{\kappa(k-1)}{k\ell(\beta+1)}.
\]
Finally $K\sim\kappa Y^k/(k\ell)$, by \eqref{eq:tower-base}.
Since $\beta+1=k-1/(k-1)$, this is \eqref{sh:corr}.
The relative equivalent \eqref{sk:formula} changes the logarithm
by $o(1)$.
\end{proof}

\begin{corollary}[Typical prime positions]\label{sh:typical}
Choose uniformly among the ordinals counted by $c_2^k(n)$.
Let $H_a$ be the number of copies in groups higher than $a$,
as above. Fix $0<\epsilon<1/(2\ell)$, $\eta>0$ and $\xi>0$.
With probability at least
\[
             1-\exp\{-cK/y^{1/(k-1)}\}
\]
for some $c=c(k,\epsilon,\eta,\xi)>0$ and all sufficiently
large $n$, fewer than $\xi Y$ of the indices
$\epsilon Y\le a\le(1/\ell-\epsilon)Y$ violate
\[
 \left|\frac{B_a-\log(1+H_a)}{B_a^{(k-2)/(k-1)}}-1\right|
                       \le\eta .
\]
\end{corollary}

\begin{proof}
On the indicated compact interval all bulk limits in the preceding
proof are uniform by subsequences. For a violating index, the
normalized deficit $d_a/B_a^\alpha$ stays at distance at least
$\min(\eta/2,1/2)$ from one eventually. Here rounding the logarithm
changes it by $O(1)$ before normalization, and truncation of a
negative deficit gives zero. By the strict maximum of $v-v^k/k$
at one, the upper bound for this index falls short of $F_a$
by at least $c_1 y^\beta/\lambda^{k-1}$ for some $c_1>0$.
This also holds for deficits outside a fixed sufficiently large
multiple of $B_a^\alpha$, where the expression being maximized
is negative. Sum the losses on $\xi Y$ such indices, retaining
the same bound on the number of profiles. The matching lower
bound in Theorem~\ref{sh:thm} has an error of smaller order than
this loss. Dividing by the full count gives the stated probability.
\end{proof}

\subsection{The cost of restarting the primes}\label{sh:restart-section}

In this subsection allow $k=2$ as well, retaining the notation
$U,y,\lambda,Y,N,K,\Pi$.
Write $\gamma_i=\omega^{k-1}v_{k-1}+\cdots+\omega^0v_0$.
For $1\le d\le k-1$, partition the digits by fixing the $k-d$
leading coefficients $v_{k-1},\ldots,v_d$. Let $C_d^{\rm res}(n)$ count
words when each such block starts with $p_1$ in the outer code,
with the original digit costs and the same total log-budget $U$.

\begin{theorem}[Independent restarts]\label{sh:restart}
For fixed $k\ge2$ and $1\le d\le k-1$,
\[
 \boxed{\displaystyle
 \log\frac{C_d^{\rm res}(n)}{c_2^k(n)}
       \sim K\sum_{j=d}^{k-1}\frac1j .}
\]
In particular even restarting only at a change of the highest
coefficient incurs a logarithmic excess asymptotic to $K/(k-1)$.
A restart at every row in Section~\ref{sk:sec} gives the whole
harmonic sum through $k-1$.
\end{theorem}

\begin{proof}
For the proof also allow $d=k$, with just one block.
Thus $C_k^{\rm res}(n)=c_2^k(n)$ and $\Pi_k=\Pi$ in the notation below.
Subdivide each block by $v_{d-1}$. Write $g$ for a resulting
group, $Q_g$ for its least cost (set the remaining $d-1$
coefficients to zero), $B_g=\log(e+U/Q_g)$ and $g(i)$ for the
group of digit $i$. We show
\begin{equation}\label{sh:restart-product}
 \log C_d^{\rm res}(n)=\log\Pi_d+o(K),\qquad
 \Pi_d=\frac{U^K}{K!}\prod_{i=1}^K(q_i B_{g(i)})^{-1}.
\end{equation}
All affordable words still use only the list of $K$ digits.
Uniformly for $\sqrt y\le x\le y/2$,
\begin{equation}\label{sh:restart-tail}
 \#\{i:B_{g(i)}\le x\}\ll_k K x/y .
\end{equation}
Indeed, then $y-x\le\log q_i\le y+O(1)$. The exponent has
Cantor length $\gg_k Y$ since each position contributes
$O_k(\lambda)$ to $\log q_i$. At fixed $v_{k-1},\ldots,v_1$
the successive costs in this range therefore have logarithmic
spacing $\gg\lambda$ by the prime number theorem. There are
$O_k(Y^{k-1})$ such rows, proving \eqref{sh:restart-tail}.

Within its own block a copy in group $g$ is preceded only by
digits of cost at least $Q_g$. Thus the simplex with weights
$q_i(B_{g(i)}+C\lambda)$ is admissible for a sufficiently large
constant $C$, by the same position bound as in \eqref{sh:lb}.
Rounding down proves the lower half of \eqref{sh:restart-product}
since each logarithmic factor changes by $o(1)$ for
$B_g\ge y/\lambda^2$ and the remaining $O(K/\lambda^2)$
factors change by $O(\lambda)$ in logarithm.

For $d=1$ the groups are individual digits. Even if every digit
starts afresh, exponential weighting gives the upper bound
$e^K\prod_i\Phi(Kq_i/U)$. When $B_{g(i)}\ge y/\lambda^2$ the
factor is uniformly asymptotic to $U/(Kq_iB_{g(i)})$ by
\eqref{eq:prime-one-term}. For the remaining digits the log of
the ratio is bounded above by $O_k(\lambda)$ since
$\Phi(t)\le1+1/(t\log 2)$ and $t=Kq_i/U=O(K)$.
Stirling's formula proves \eqref{sh:restart-product} in this case.

Let $d\ge2$ and call groups with $B_g\ge y/\lambda^2$ large.
Put $w=y/\lambda^3$. For each large group, record whether the
number $H_g$ of copies preceding it in its own block satisfies
$1+H_g<\exp(B_g-w)$. Call these groups short. The record has
at most $2^{O_k(Y^{k-d+1})}=\exp(o(K))$ possibilities.
In large groups that are not short use the lower prime logarithm
$h_g=B_g-w$, and elsewhere use $h_g=\log 2$.
For one record exponential weighting as in \eqref{sh:geom}
bounds the count by
\[
 e^K\prod_i (1-e^{-Kq_i h_{g(i)}/U})^{-1}
\]
before imposing the restrictions from the short groups.
The logarithm of this bound is at most
\[
 \log\Pi_d+o(K)+O_k(\lambda Y^{d-1})\,
                         \#\{g:g\text{ is short}\}.
\]
Indeed the geometric approximation error is $o(K)$ by the
same split at $U/y^{k+3}$ as in \eqref{sh:geom}.
The logarithmic loss per digit is $O(1/\lambda)$ on the
large groups that are not short, and $O(\lambda)$ elsewhere.
Use \eqref{sh:restart-tail} and the $O_k(Y^{d-1})$ possible
suffixes in a group.

For each short group $g$, increase $v_{d-1}$ by one within
its block. In this preceding group at least
$c_k(w/\lambda)^{d-1}$ digits have cost at most $Q_ge^{w/4}$.
Indeed take each remaining coefficient at most $c'_k w/\lambda$
with $c'_k$ sufficiently small. Each additional prime position
contributes $O_k(\lambda)$ and all these digits lie on the list.
Their geometric factors have logarithm at least
$B_g-w/4-O_k(\lambda)$ by $1-e^{-x}\le x$.
Each such multiplicity satisfies $m_i+1\le1+H_g<e^{B_g-w}$.
Thus even with only the record fixed there are at most $e^{B_g-w}$
choices for each $m_i$. The logarithmic saving is at least $c''_k w^d/\lambda^{d-1}$ per
short group, dominating $\lambda Y^{d-1}$.
Distinct short groups charge disjoint sets of digits. Summing
over records gives the upper half of \eqref{sh:restart-product}.

Finally the vectors $t_j=l_jv_j/Y$, $0\le j<k$, for the $K$
digits are asymptotically uniform on the simplex
$\sum_j t_j\le1$, $t_j\ge0$. Indeed on the box of lengths
$O_k(Y)$ one has $\log q_i/y=\sum_j t_j+o(1)$ uniformly, and
the corresponding estimate for $\log Q_{g(i)}/y$ retains only
$j\ge d-1$. To see uniformity, for fixed $\eta>0$ the first
$\eta Y$ positions contribute at most $O_k(\eta y)$ and all
later prime logarithms are $\lambda+O_{k,\eta}(1)$.
The assertion follows by Riemann sums as $\eta\downarrow0$.
By \eqref{sh:restart-product} at $d$ and $k$, the normalized
logarithmic excess tends to the mean of
\[
 \log\frac{1-t_{k-1}}{1-\sum_{j\ge d-1}t_j}.
\]
Indeed the logarithms can be truncated and then untruncated
by \eqref{sh:restart-tail}, summing dyadically down to $\sqrt y$,
below which the normalized contribution is $O_k(\lambda/\sqrt y)$.
After the higher coordinates are fixed, $t_j$ divided by the
remaining mass has density $(j+1)(1-z)^j$ on $[0,1]$.
Its mean contribution $-\log(1-z)$ is $1/(j+1)$.
Summing for $j=k-2,\ldots,d-1$ proves the formula.
\end{proof}

\begin{corollary}[Short ranges of rows do not suffice for restarts]
\label{sh:range}
Let $k\ge3$ be fixed and partition the list of $K$ digits into
consecutive intervals. Suppose that the largest number of rows
of Section~\ref{sk:sec} met by an interval is $o(Y^{k-2})$.
Restart the outer prime list at each interval. The resulting
count exceeds the true count by a factor at least $\exp(c_k K)$
eventually, for some $c_k>0$.
\end{corollary}
\begin{proof}
For digit $i$ let $Q_i^*$ be the least cost among digits up to and
including it in its interval. Then $Q_i^*\ge Q_{a_i}$ and
$B_i^*=\log(e+U/Q_i^*)\le B_{a_i}$. The simplex lower bound in
the preceding proof applies with weights $q_i(B_i^*+C\lambda)$.
The total possible logarithmic loss from adding $C\lambda$ to
the $B_{a_i}$ is $o(K)$ by \eqref{sh:restart-tail} at $d=k$.

Choose all $k$ coefficients of $\gamma_i$ between $d_0 Y$ and
$2d_0Y$ for a sufficiently small fixed $d_0>0$. These $\gg_k K$
digits have $\log q_i\le y/2$ by \eqref{eq:prime-bound}.
Before each such digit there are $\gg_k Y^{k-2}$ distinct rows
with the same highest coefficient $a_i$, next coefficient in
$[3d_0Y,4d_0Y]$ and other positive-degree coefficients in
$[d_0Y,2d_0Y]$. Indeed, setting the constant coefficient to
zero gives an affordable digit in each of these rows, by taking
$d_0$ small enough. Thus every digit up to $i$ in its interval
has the same highest coefficient and next coefficient at least
$d_0Y$. These extra copies in the exponent give
$\log(Q_i^*/Q_{a_i})\gg_k y$, since each uses a prime with
index greater than $a_i\ge d_0Y$.
Hence $B_{a_i}-B_i^*\gg_k y$ on a positive fraction of the list.
The logarithm of the simplex lower bound exceeds $\log\Pi$ by
$\gg_k K$. The result follows from \eqref{sh:corr}.
\end{proof}

Theorem~\ref{sim:theorem} keeps together digits from adjacent rows
and uses the actual prime positions within the decisive parts of a
group. The last corollary rules out extending that method by simply
restarting on short intervals when $k\ge3$.

\subsection{A bound for the shortest prefixes}\label{thin:prefix}

Corollary~\ref{sh:typical} allows a small number of exceptional
groups. To remove an explicit set of digits from the calculation
we need a lower bound that holds in \emph{every} group of a typical
word. Put
\[
           w=(y^{k-2}\lambda)^{1/(k-1)}
\]
with $y,\lambda,Y$ as in Section~\ref{sh:sec}. Keep $k\ge3$ fixed.

\begin{lemma}[Simultaneous prefix bound]\label{thin:lem}
For some $c_k>0$, outside a fraction at most
$\exp(-c_k y^{k-2}\lambda^{3-k})$ of the words counted by $c_2^k(n)$,
\begin{equation}\label{thin:all}
             1+H_a\ge U/(Q_a e^{w/2})\qquad(0\le a\le A).
\end{equation}
\end{lemma}

\begin{proof}
Put $t_b=\lfloor\log(1+H_b)\rfloor$ and let $a$ maximize
$y-\log Q_b-t_b$, taking the least index in a tie. Write $t=t_a$,
$D=y-\log Q_a-t$. A failure implies $D>w/2$. Most importantly,
\begin{equation}\label{thin:compare}
             1+H_b\ge e^t Q_a/Q_b
\end{equation}
for every $b$. There are only $O_k(Yy)$ pairs $(a,t)$.

First dispose of $D\ge y/4$ by the profile bound of
Theorem~\ref{sh:thm}. At this index $d_a\ge y/4-O(1)$ in the
notation of that proof. The penalty in the expression defining
$F_a$ is at least $c y^k/\lambda^{k-1}$, whereas the gain is
$O_k(Y^{k-1}\lambda)$ since $M_a=O_k(Y^{k-1})$. Thus one loses
at least $c' y^k/\lambda^{k-1}$ from the unrestricted maximum.
The sum of those maxima, log number of profiles and absolute error
in \eqref{sh:geom} are together $O_k(Yy^\beta/\lambda^{k-1})
=o(y^k/\lambda^{k-1})$. This gives the required bound in this
range by comparison with $\log c_2^k(n)\ge\log\Pi$ for large $n$.

\paragraph{Changing the multiplicities.}
Fix a pair $(a,t)$ with $w/2<D<y/4$. We distribute a unit of
mass from each word of this class among words of slightly larger
allowed weight. Set
\[
 s=\begin{cases}
     \lambda^3,&t\le D,\\
     C_0\lambda,&t>D,
    \end{cases}
\]
where $C_0$ is a sufficiently large constant depending on $k$. In both cases $s=o(D)$.
In group $a+1$ take all $J$ digits with $q_i\le Q_a e^{D/2}$.
There are
\[
                 J\gg_k (D/\lambda)^{k-1}
\]
such digits. Indeed increase the leading coefficient by one
and take each suffix coefficient at most $cD/\lambda$ for
sufficiently small fixed $c>0$. Each additional position contributes
$O_k(\lambda)$ to the logarithm of the cost and
$Q_a e^{D/2}=Ue^{-t-D/2}<N$. In particular group $a+1$ exists.
Each of these $J$ multiplicities has at most
$e^{t+1}$ initial choices, since its value is at most $H_a$.
Replace it independently by a uniform integer from $0$ to
$\lfloor e^{t+s}\rfloor$. At a fixed output value the sum of
the transition probabilities over all possible input values is
at most $e^{1-s}$.

All other multiplicities will only decrease or stay fixed. Thus
every retained copy moves to the right by at most
$J e^{t+s}\le e^{t+2s}$ places, if it moves to the right at all.
Here we match the first copies within each digit, and take $C_0$
large enough that $\log K\le s$. All positions are $O(U)$ since
$t+2s\le y$ eventually. The total new log-weight of the $J$
replacement blocks is
\[
             O_k(JyUe^{s-D/2})=o(Uy^{-k-8}).
\]

\paragraph{Bounding shifts.}
Groups $b>a+1$ are unchanged. Among $b\le a+1$ call a group
near if $Q_a/Q_b<e^{4s}$. In every other group \eqref{thin:compare}
puts all the original positions above or at $e^{t+4s}$. Their
relative increase is at most $e^{-2s}$. By
Lemma~\ref{lem:prime-displacement} their prime logarithms increase
by $O_k(y^{-k-8})$ at most. Indeed use lower index
$\lfloor e^{t+4s}\rfloor$ and auxiliary parameter
$\lceil y^{k+8}\rceil$. If $t\le D$ then $s=\lambda^3$, and if
$t>D$ then $t>w/2$. Both give the required condition on logarithms.
Leave all these multiplicities unchanged.

For near groups each original position $j$ satisfies
$\log j\ge t-O_k(\lambda)$ by \eqref{thin:compare} at $a+1$.
Consequently
\[
       \log p_{j+\lfloor e^{t+2s}\rfloor}
                 \le\log p_j+O_k(s)
\]
by \eqref{eq:prime-bound} or by $p_j\asymp j\log(2+j)$.
Fix $0<\theta\le1$ so that $\theta^{-1}$ bounds the ratio of
the two prime logarithms. We may take
\[
 \theta^{-1}=
 \begin{cases}
    C s,&t\le D,\\
    1+Cs/t,&t>D
 \end{cases}
\]
for a sufficiently large constant $C$ depending on $k$.

For each remaining near digit let $m$ be its old multiplicity.
Ordinarily use $m'=\lfloor\theta m\rfloor$. Its new contribution
does not exceed the old one. Indeed for $m>0$ the first $m'$
of the old copies contribute at most the fraction $m'/m$ of
the old block weight by monotonicity, and the inflation factor
is at most $\theta^{-1}$. The incoming mass per value is at
most $2/\theta$ by counting integer preimages.
If $t>D$ and $q_i\le U/y^{2k+8}$ use instead
$m'=\lfloor\theta(m+\xi)\rfloor$ with independent uniform
$\xi$ on $[0,1)$. Again $m'\le m$. For any integer $u\ge0$ the
incoming mass on the unrestricted coordinate is exactly
\[
 \begin{aligned}
 \sum_{m\ge0}\mathbb P(\lfloor\theta(m+\xi)\rfloor=u)
 &=\sum_{m\ge0}\big|[m,m+1)\cap[u/\theta,(u+1)/\theta)\big|\\
 &=1/\theta,
 \end{aligned}
\]
where the bars denote length. Restricting the inputs can only
reduce this bound.
The extra cost is at most $O(q_i y/\theta)$ by the preceding
average bound and $m'\le\theta m+1$. Here $\theta^{-1}=O(1)$,
so the total extra cost is $O_k(Uy^{-k-7})$ since $K=O_k(y^k)$.
All output words therefore have weight at most $U(1+y^{-k-4})$.
Their number is at most $2c_2^k(n)$ for large $n$, by
Theorem~\ref{thm:effective-shell}.

\paragraph{The incoming mass.}
For a fixed pair $(a,t)$ the transition on each digit depends
only on its input multiplicity and uses independent randomness.
Drop the joint constraints on the inputs but keep the individual
bounds $m_i+1<e^{t+1}$ on the $J$ replacement coordinates, since
$m_i\le H_a$. There are at most $e^{t+1}$ inputs there and
$\lfloor e^{t+s}\rfloor+1$ possible outputs per coordinate.
Thus the factor $e^{1-s}$ remains valid for each replacement.
On the resulting product of input ranges the incoming mass at
any fixed output factors into the coordinate sums.
We verify that the log loss outside the $J$ replacements is
$o(Js)$.

When $t\le D$, $\log Q_a=y-t-D\ge y/2$, so $a\asymp_k Y$.
There are $O_k(s/\lambda)=O_k(\lambda^2)$ near groups, because
the spacing of $\log Q_b$ there is $\asymp_k\lambda$.
In each such group $\log(N/Q_b)=O_k(D)$, so there are at most
$O_k((D/\lambda)^{k-1})$ digits. Indeed a suffix of length $v$
costs at least $l_v$ relative to $Q_b$ and $\log D\asymp_k\lambda$.
The total log loss is
$O_k(\lambda^2\log\lambda\,(D/\lambda)^{k-1})=o(Js)$.

When $t>D$ the number of near groups is $O_k(\lambda/\log\lambda)$.
In fact $Q_a/Q_{a-r}\ge l_r$ for $0\le r\le a$ and $s=C_0\lambda$.
Each group has $O_k((t/\lambda)^{k-1})$ digits by the same
suffix bound, since $t>D>w/2$. Of these $O_k(Y^{k-2})$ have
$q_i>U/y^{2k+8}$. To see this, fix the coefficients except the
constant one within the group. In the indicated cost range the
exponent has length $\gg_k Y$, so successive logarithmic costs
are spaced by $\gg_k\lambda$. There are $O_k(1)$ such costs
per row and $O_k(Y^{k-2})$ rows. Thus the log loss is
\[
 \ll_k \frac{\lambda}{\log\lambda}
       \left[\frac{\lambda}{t}(t/\lambda)^{k-1}+Y^{k-2}\right]
 \ll_k \frac{y^{k-2}\lambda^{3-k}}{\log\lambda}
       =o(Js),
\]
since $Js\gg_k w^{k-1}\lambda^{2-k}=y^{k-2}\lambda^{3-k}$.

In both cases the incoming mass is at most
$\exp(J(1-s)+o(Js))\le\exp(-Js/2)$. The same lower bound on
$Js$ holds in the first case. Multiply by the bound on the number
of output words and sum over the pairs $(a,t)$. This proves the
lemma since $\log(Yy)=o(y^{k-2}\lambda^{3-k})$.
\end{proof}

\subsection{The independent digit product and its correction}
\label{thin:sec}

We can now separate all but $O_{k,D}(Y^{k-1})$ digits before
computing any frequencies. The individual costs of the separated
digits enter only through a product and the numbers of these digits
in the rows. The set is chosen in advance, independently of any path.

Fix $k\ge3$ and an accuracy exponent $D>0$. Use $U,y,N,K,L,R$
from Section~\ref{flow:product}, $\lambda,Y,Q_a,B_a$ from
Section~\ref{sh:sec} and $w$ from Lemma~\ref{thin:lem}. Put
\[
           A_0=2\lceil D+2k+8\rceil,\qquad
           \epsilon=y^{-A_0/2}.
\]
The set of digits eliminated by the volume calculation below is
\[
       \mathcal F=\{i: Q_{a_i}e^{2w}\le q_i\le U/y^{A_0}\}.
\]
Write $f=|\mathcal F|$, $m=K-f$, and list the remaining indices
$i_1,\ldots,i_m$ in order. Use the rows from Section~\ref{sk:sec},
fixing all coefficients except the constant one. There are $P$ rows.
For a row $\tau$ in group $a$ let $f_\tau$ be its number of removed
digits.

Apply the rule \eqref{flow:map} only to the $m$ retained digits,
making the following changes to the steps and weights.
\begin{enumerate}
\item At the start of each row $\tau$ insert one step preserving
the state $(h_\tau,r)$, even for an entirely removed row.
Give the edge weight
\[
               \omega_e=(B_a/\log p_{1+h_\tau})^{f_\tau}.
\]
At the first row in each group $a$ allow this step only if
\begin{equation}\label{thin:guard}
            1+h_\tau\ge U/(Q_a e^w).
\end{equation}
\item In the step for digit $i=i_\nu$ of group $a$ use
\[
             \omega_e=d_e\,(f+\nu)q_i B_a/U.
\]
\item Add one last edge from each terminal state $(h,r)$ to a common
sink with weight $\omega_e=(1+\epsilon-r/L)^f$.
\end{enumerate}
Retain exactly the vertices and edges on complete paths from the
initial state to the sink. The proof below shows that such paths
exist for all sufficiently large $n$. As in Section~\ref{flow:greedy},
vertex products use only retained nonterminals, with $b_v\ge1$
counting all retained outgoing edges, even those of final frequency
zero. Use $0!=1$. Include all inserted steps in the same selection
rule, now using the positive real numbers
\[
 z_e=\frac{a_e+1}{(a_v+b_v)\omega_e}
\]
and the same lexicographic convention for ties. For the resulting
frequencies write, with $s=m+P+1$,
\[
 \mathcal R_j=\left[
 \prod_{v\text{ in layer }j-1}\frac{(a_v+b_v-1)!}{(b_v-1)!}
 \prod_{e\in\mathcal E_j}\frac{\omega_e^{a_e}}{a_e!}
 \right]^{1/R}
 \quad(1\le j\le s).
\]

\begin{theorem}[Independent digit product with a sparse correction]
\label{thin:thm}
For every fixed $k\ge3$ and $D>0$ one has
$s=O_{k,D}(Y^{k-1})=O_{k,D}(K/Y)$ and
\begin{equation}\label{thin:main}
 \boxed{\displaystyle
 c_2^k(n)=\frac{U^K}{K!}\left(\prod_{i=1}^K\frac{1}{q_iB_{a_i}}\right)
   \left(\prod_{j=1}^{s} \mathcal R_j\right)
   \big(1+O_{k,D}(y^{-D})\big).}
\end{equation}
The bound on $s$ counts the layers of the coupled calculation.
The graph depends on the prescribed accuracy $D$. The logarithm
of the correction product is asymptotic to the right hand side of
\eqref{sh:corr}.
\end{theorem}

\begin{proof}
A digit with $q_i<Q_{a_i}e^{2w}$ has suffix length
$O_k(w/\lambda)$ by the primorial bound and $\log w\asymp_k\lambda$.
There are therefore at most
\[
 O_k\bigl(Y(w/\lambda)^{k-1}\bigr)=O_k(Y^{k-1})
\]
such digits. Those with $q_i>U/y^{A_0}$ number $O_{k,D}(1)$ per
row by the spacing argument in Lemma~\ref{thin:lem}. This proves
the bound on $s$.

\paragraph{Deletion and restoration.}
Fix the multiplicities of the retained digits. Their rounded path
determines all the $h_\tau$ and the final budget index $r$.
Allow the removed multiplicities $x_i$ to be real and nonnegative,
and form the approximate weight
\[
 V'=\frac{rU}{L}
       +\sum_{i\in\mathcal F} q_i(\log p_{1+h_{\tau(i)}})x_i ,
\]
where $\tau(i)$ is the row of digit $i$. Let $\mathcal V$ be
the sum over retained multiplicities on allowed paths of the
volumes in the $x_i$ cut out by $V'\le U(1+\epsilon)$.

Every actual word of weight $V\le U$ satisfying \eqref{thin:all}
gives an allowed path. Indeed the retained length and rounded cost
never exceed the original bounds. For group $a$ all earlier
removed copies have costs at least $Q_a e^{2w}$, since
$Q_b\ge Q_a$ for $b>a$. Hence at most $U/(Q_a e^{2w}\log 2)$
copies were deleted before that group. By the rounding estimate
in the proof of Theorem~\ref{flow:thm} and \eqref{thin:all},
\[
 \begin{aligned}
 1+h_\tau
 &\ge (1+1/L)^{-K}
       \left(1+H_a-\frac{U}{Q_a e^{2w}\log 2}\right)\\
 &\ge \frac{U}{Q_a e^w}\,(1+1/L)^{-K}
       \left(e^{w/2}-\frac{e^{-w}}{\log 2}\right).
 \end{aligned}
\]
Since $K/L\to0$ and $w\to\infty$, the multiplier of
$U/(Q_a e^w)$ eventually exceeds one. This proves \eqref{thin:guard}.
At the integer vector of removed
multiplicities $V'\le V$. Moving to any point of its upper unit
cube adds at most
\[
 \sum_{i\in\mathcal F} q_i\log p_{1+h_{\tau(i)}}
          \ll KyU/y^{A_0}\le U\epsilon .
\]
The resulting unit cubes are disjoint up to boundaries for each
fixed retained vector. Hence $\mathcal V$ bounds the count of these
words from above. Lemma~\ref{thin:lem} makes that count positive
for large $n$, proving existence of a complete path.

Conversely, round down the removed coordinates of a point in the
volume. For this integer word $V'\le U(1+\epsilon)$ and the sum of all
digit costs with multiplicities is $O(U)$, since each prime
logarithm is at least $\log 2$ and the $m$ cost roundings lose
at most $mU/L$. In group $a$ compare the true position $j'$ with
the position $j$ used before cost rounding. For a retained copy
this is its position from \eqref{flow:map}, and for a removed copy
it is $1+h_{\tau(i)}$. For either kind, $j\ge U/(Q_a e^w)$ by
\eqref{thin:guard} and monotonicity of the rounded length.
Besides length rounding, the displacement for a retained copy
comes only from earlier removed copies. For a removed copy one
must also include all earlier retained copies in the same row.
By the decreasing costs within a row, these copies too cost
at least $Q_a e^{2w}$. Consequently
\[
 0\le j'-j\ll (K/L)j+U/(Q_a e^{2w})
       \ll (K/L+e^{-w})j .
\]
Here the rounding error for a removed copy uses the retained
length at row entry. As in the proof of Theorem~\ref{flow:thm},
integrality and Lemma~\ref{lem:prime-displacement} now give
$\log p_{j'}-\log p_j=O_{k,D}(y^{-A_0})$.
Restoring the cost roundings as well gives
$V\le U(1+2\epsilon)$ eventually. Each resulting integer word
determines the retained multiplicities and hence their unique
rounded path. Its removed coordinates specify a single unit cube,
so it accounts for volume at most one. Applying
Theorem~\ref{thm:effective-shell} as in \eqref{flow:comparison},
with $K\epsilon=O_{k,D}(y^{-D})$, and using Lemma~\ref{thin:lem}
proves
\[
       \mathcal V=c_2^k(n)(1+O_{k,D}(y^{-D})).
\]

\paragraph{Evaluation of the volume.}
On one path the retained multiplicities have $\prod_e d_e$
choices, with the extra steps omitted from this product. Each choice
gives the same simplex volume
\[
 \frac{U^f(1+\epsilon-r/L)^f}
      {f!\,\prod_{i\in\mathcal F}q_i\,
             \prod_\tau(\log p_{1+h_\tau})^{f_\tau}} .
\]
Since $\prod_{\nu=1}^m(f+\nu)=K!/f!$, cancellation gives
$\mathcal V=\Pi Z$, where $Z=\sum_{\rm paths}\prod_e\omega_e$.

For completeness the deterministic rule applies to any positive
edge weights. Give paths probability by transitions
$(a_e+1)/(a_v+b_v)$. The minimum over paths of probability divided
by path weight is at most $1/Z$, by summing the probabilities.
The rule attains this minimum in each round. Multiplying reciprocal
ratios gives
\[
 Z^R\le\prod_{j=1}^{s} \mathcal R_j^R\le(R+1)^M Z^R,
\]
where $M$ counts the remaining edges. Indeed, the multinomial
product in the proof of Theorem~\ref{flow:greedy-thm} now gives
the total weight of one frequency class of labelled path families,
at most $Z^R$. The binomial factors are unchanged.
The bound $M=O(Ky^2L^4)$ still holds, so the estimate after taking
roots proves \eqref{thin:main}.
\end{proof}

Formula~\eqref{thin:main} separates the individual digit factors
from a correction with $o(K)$ coupled layers. The latter factors still depend
on one another. A formula of the type of Theorem~\ref{sim:theorem}
with independently specified row factors remains open for $k\ge3$.

\section*{Acknowledgements and disclosure of AI assistance}
\addcontentsline{toc}{section}{Acknowledgements and disclosure of AI assistance}
The author used ChatGPT and Claude for proof development, critical
reading and drafting. Claude's reviews suggested the central
terminal-run argument, its uniformity over principal endpoints
and the endpoint-dependent transition problems. ChatGPT assisted
with the weighted multiplicity estimates, the logical cylinder
and sampling comparisons, the dilation argument for moving ordinal
cutoffs, the adaptive scale for the irregular pairing, the local
limit theorem and the total variation formulation. Its assistance
also covered moving prime starts at finite rank, the full-endpoint
volume and profile arguments, the finite-tower calculations,
the Ramanujan coding, the saddle-point and row products, the frequency construction
and the estimates for groups of exponents at larger finite parameters.

\end{document}